\documentclass[11pt,letterpaper]{article}
\usepackage{textcomp}
\DeclareFontFamily{TS1}{cmr}{}
\DeclareFontShape{TS1}{cmr}{m}{n}{<->ssub*lmr/m/n}{}
\usepackage{amsmath,amssymb,amsthm,mathtools,microtype,indentfirst}
\usepackage[hmargin=0.92in,vmargin=0.84in]{geometry}
\usepackage{enumitem,booktabs,needspace,tikz,multicol,array,tabularx}
\usetikzlibrary{arrows.meta,positioning,calc,fit,shapes.geometric,decorations.pathmorphing}
\colorlet{linkBlue}{blue}
\usepackage[colorlinks=true,allcolors=linkBlue,linktoc=all,bookmarksnumbered=true]{hyperref}
\hypersetup{pdftitle={A Proof of the Linear Arboricity Conjecture for Graphs with Large Constant Maximum Degree},pdfauthor={Guantao Chen, Frederic Folz and Songling Shan}}
\newtheoremstyle{paperplain}
  {6pt plus 2pt minus 2pt}{6pt plus 2pt minus 2pt}
  {\itshape}{}{\bfseries}{.}{.5em}{}
\theoremstyle{paperplain}
\newtheorem{theorem}{Theorem}[section]
\newtheorem{lemma}[theorem]{Lemma}
\newtheorem{proposition}[theorem]{Proposition}

\newtheorem{localclaim}[theorem]{Claim}
\AddToHook{env/localclaim/before}{\Needspace{7\baselineskip}}

\AddToHook{env/subclaim/before}{\Needspace{7\baselineskip}}
\newtheorem{conjecture}[theorem]{Conjecture}
\theoremstyle{remark}

\setlist[enumerate]{beginpenalty=10000}
\setlist[enumerate,1]{label=(\arabic*),topsep=4pt,itemsep=2pt,parsep=0pt,partopsep=0pt}
\AtBeginDocument{%
  \setlength{\abovedisplayskip}{6pt plus 2pt minus 2pt}%
  \setlength{\belowdisplayskip}{6pt plus 2pt minus 2pt}%
  \setlength{\abovedisplayshortskip}{2pt plus 1pt}%
  \setlength{\belowdisplayshortskip}{4pt plus 1pt minus 1pt}%
}
\numberwithin{equation}{section}
\allowdisplaybreaks[2]
\title{A Proof of the Linear Arboricity Conjecture\\ for Graphs with Large Constant Maximum Degree}
\author{Guantao Chen\thanks{\raggedright Department of Mathematics and Statistics, Georgia State University, Atlanta, GA 30303, USA. Email: \href{mailto:gchen@gsu.edu}{\texttt{gchen@gsu.edu}}.}\quad
Frederic Folz\thanks{\raggedright Altifina Discovery Lab, 66802 \"Uberherrn, Germany. Email: \href{mailto:research@altifina.com}{\texttt{research@altifina.com}}.}\quad
Songling Shan\thanks{\raggedright Department of Mathematics and Statistics, Auburn University, Auburn, AL 36849, USA. Email: \href{mailto:szs0398@auburn.edu}{\texttt{szs0398@auburn.edu}}. Partially supported by NSF grant DMS-2451895.}}
\date{December 22, 2026}
\definecolor{ofInk}{RGB}{35,39,43}
\definecolor{ofRed}{RGB}{177,48,58}
\definecolor{ofBlue}{RGB}{43,91,151}
\definecolor{ofRegionFill}{RGB}{244,247,250}
\definecolor{ofRegionBorder}{RGB}{151,165,179}
\definecolor{defColor}{RGB}{185,25,70}
\newcommand{\defn}[1]{\textcolor{defColor}{\textbf{#1}}}
\newcommand{\defq}[1]{{\color{defColor}\boldsymbol{#1}}}
\tikzset{
  of diagram/.style={x=1cm,y=1cm,font=\small,
    line cap=round,line join=round,
    every node/.style={text=ofInk,inner sep=2pt,outer sep=0pt}},
  of vertex/.style={circle,draw=none,fill=ofInk,
    inner sep=0pt,minimum size=3.6pt,outer sep=0pt,label distance=2pt},
  of open vertex/.style={circle,draw=ofInk,fill=white,line width=.6pt,
    inner sep=0pt,minimum size=4pt,outer sep=0pt,label distance=2pt},
  of edge/.style={draw=ofInk,line width=.8pt},
  of red/.style={of edge,draw=ofRed,line width=.95pt},
  of blue/.style={of edge,draw=ofBlue,line width=.95pt,
    dash pattern=on 3pt off 2pt},
  of gap/.style={preaction={draw=white,line width=3.4pt,solid}},
  of bundle/.style={of edge,line width=1.6pt},
  of region/.style={draw=ofRegionBorder,fill=ofRegionFill,
    line width=.55pt,rounded corners=3pt},
  of set/.style={draw=ofRegionBorder,fill=white,line width=.55pt,
    rounded corners=2pt,minimum width=.85cm,minimum height=.48cm},
  of panel/.style={font=\small,inner sep=0pt},
  of arrow/.style={of edge,line width=.65pt,
    -{Stealth[length=4.5pt,width=4pt]}}
}

\newcommand{\cut}{\partial}
\newcommand{\steptitle}[1]{\par\addvspace{1.1\baselineskip}\Needspace{4\baselineskip}{\centering\textbf{#1}\par}\nobreak\vspace{.45\baselineskip}\noindent\ignorespaces}

\makeatletter
\renewcommand{\@maketitle}{%
  \begin{center}
    {\LARGE\@title\par}\vspace{.65em}
    {\normalsize\@author\par}\vspace{.5em}
    {\normalsize\@date\par}
  \end{center}\vspace{.3em}}
\makeatother
\begin{document}
\maketitle
\begin{abstract}
A linear forest is a graph in which every component is a path, and the linear
arboricity of a graph \(G\) is the minimum number of linear forests that partition
its edge set. The Linear Arboricity Conjecture of Akiyama, Exoo and Harary states
that the linear arboricity of \(G\) is at most \(\lceil(\Delta(G)+1)/2\rceil\), where \(\Delta(G)\) is the maximum degree of \(G\). We
prove the conjecture when \(\Delta(G)\) is at least a large constant.
\end{abstract}

\begingroup\footnotesize
\pdfbookmark[1]{Contents}{papercontents}
\setlength{\columnsep}{1.5em}
\raggedcolumns
\begin{multicols}{2}[\section*{\normalsize Contents}]
\makeatletter
\renewcommand{\l@section}[2]{\addvspace{.35em}\@dottedtocline{1}{0em}{1.6em}{#1}{#2}}
\@starttoc{toc}
\makeatother
\end{multicols}
\endgroup
\clearpage

\section{Introduction}\label{sec:intro}

A \defn{linear forest} is a graph in which every component is a path, where a path
may consist of a single vertex. The \defn{linear arboricity}
\(\defq{\operatorname{la}(G)}\) of a finite simple graph \(G\) is the minimum number
of linear forests whose edge sets partition \(E(G)\). For easier description, we simply say that we partition \(E(G)\) into linear forests, and we use the same wording for other subgraphs. A Hamilton path is a linear forest with
the largest possible number of edges, so linear arboricity measures how close a
graph is to having a \defn{decomposition} into Hamilton paths, that is, a partition of its edge set into Hamilton paths. A linear forest contains at
most two edges at each vertex, and therefore
\(\operatorname{la}(G)\ge\lceil\Delta(G)/2\rceil\). If \(k\ge1\), then a \(2k\)-regular graph \(G\)
on \(n\ge1\) vertices never attains this bound, because \(G\) has \(kn\) edges,
whereas \(k\) linear forests on \(n\) vertices together have at most \(k(n-1)\) edges. Hence \(\operatorname{la}(G)\ge\lceil(\Delta(G)+1)/2\rceil\) for every regular graph \(G\) of positive degree. Akiyama,
Exoo and Harary~\cite{AEH} conjectured that this number is an upper bound for every graph.

\Needspace{6\baselineskip}
\begin{conjecture}[Linear Arboricity Conjecture~{\cite{AEH}}]\label{conj:la}
Every graph \(G\) satisfies
\(\operatorname{la}(G)\le\lceil(\Delta(G)+1)/2\rceil\).
\end{conjecture}

If \(\Delta(G)\) is odd, then the upper bound in the conjecture equals the lower bound \(\lceil\Delta(G)/2\rceil\), so the conjecture determines \(\operatorname{la}(G)\). If \(\Delta(G)\) is even, then the two bounds differ by one, and two values are possible. For even \(\Delta(G)\ge4\), it is NP-complete to decide
which value is correct: P\'eroche~\cite{Peroche} proved that, for every fixed integer
\(k\ge2\), it is NP-complete to decide whether the edge set of a graph of maximum degree
\(2k\) has a partition into \(k\) linear forests.

The difficulty in proving the conjecture lies in excluding cycles. Petersen~\cite{Petersen} proved that every regular graph of
even degree has a decomposition into \defn{\(2\)-factors}, that is, spanning subgraphs in which every vertex has degree two. Every graph \(G\) is a subgraph of a regular graph of degree \(2\lceil\Delta(G)/2\rceil\); we recall the reason after Theorem~\ref{thm:main}. Hence the edge set of \(G\) has a partition into
\(\lceil\Delta(G)/2\rceil\) graphs of maximum degree at most two, whose components are paths and
cycles. Conjecture~\ref{conj:la} asserts that one can avoid all cycles with the same number of graphs if \(\Delta(G)\) is odd, and with one additional graph if \(\Delta(G)\) is even.

The following partial results are known. Conjecture~\ref{conj:la} has been verified for \(\Delta(G)\in\{3,4,5,6,8,10\}\); see~\cite{CDGHMM} and the references therein.
Alon~\cite{Alon} proved that it holds asymptotically, that is,
\(\operatorname{la}(G)\le\Delta/2+O(\Delta\log\log\Delta/\log\Delta)\) for every
graph \(G\) with maximum degree \(\Delta\). After improvements of the error term by
Alon and Spencer~\cite{AS} and by Ferber, Fox and Jain~\cite{FFJ}, Lang and Postle~\cite{LP}
proved that, for all sufficiently large \(\Delta\), \(\operatorname{la}(G)\le\Delta/2+3\sqrt\Delta\,\log^4\Delta\),
and they proved the same bound for lists: if every edge has a list of at least this many colors, then every edge can receive a color from its list such that every color class is a linear forest. For graphs on \(n\) vertices,
Christoph, Dragani\'c, Gir\~ao, Hurley, Michel and M\"uyesser~\cite{CDGHMM} proved
that \(\operatorname{la}(G)\le\Delta/2+O(\log n)\). Glock, K\"uhn and Osthus~\cite{GKO} proved the conjecture for all \(d\)-regular graphs on \(n\) vertices such that \(n\) is sufficiently large and \(d\ge\lfloor(n-1)/2\rfloor\). Gao and Shan~\cite{GS} confirmed
it for all sufficiently large robust expanders whose minimum degree is linear in the number of vertices. Roughly speaking, a graph is a robust expander if, for every set \(S\) of vertices that is neither very small nor very large, noticeably more than \(|S|\) vertices have many neighbors in \(S\). In particular, for
every fixed \(\varepsilon\in(0,1)\), their result covers all sufficiently large graphs on \(n\) vertices with
minimum degree at least \((1+\varepsilon)n/2\).

In this paper, we confirm Conjecture~\ref{conj:la} for all graphs of sufficiently large constant maximum degree. We state the result for regular graphs, for which it determines the linear arboricity.

\Needspace{6\baselineskip}
\begin{theorem}\label{thm:main}
There is an integer \(d_0\) such that every \(d\)-regular graph \(G\) with \(d\ge d_0\) satisfies
\[
 \operatorname{la}(G)=\Bigl\lceil\frac{d+1}2\Bigr\rceil .
\]
\end{theorem}

The lower bound holds for every regular graph of positive degree, as shown before Conjecture~\ref{conj:la}. The upper bound implies Conjecture~\ref{conj:la} for all graphs of sufficiently large maximum degree, because every graph \(G\) with \(\Delta(G)\le d\)
is a subgraph of a \(d\)-regular graph. To see this, take two disjoint copies of \(G\), join the two copies of every vertex of degree less than \(d\), and repeat this step
until the graph is \(d\)-regular. Our proof does not give a practical
value of \(d_0\).

We now describe the idea of the proof. We have to color the edges of a \(d\)-regular graph with \(\lceil(d+1)/2\rceil\) colors such that every color class is a linear forest. We first set aside disjoint sets of about \(d\) vertices that induce nearly complete graphs. There is little freedom for the ends of the paths inside such a set, so we treat the edges inside these sets separately and color them at the end. The main part of the proof colors the edges that have an end outside these sets. Here we allow cycles at first. One special color class is a linear forest in which most components are single edges, and every other color class has maximum degree at most two, so its components are paths and cycles. For every cycle we choose a list of edges that can be moved to the special color class. If the lists are long and no vertex lies in too many listed edges, then we can move one edge from every list to the special color class such that all cycles are opened and no new cycle arises.

A long cycle has a long list. In sparse parts of the graph, a suitable random coloring creates only long cycles. In dense parts this is not possible in general; for example, every cycle in a component with \(2d\) vertices has at most \(2d\) edges. In these parts we create only few cycles. Then there are only few lists, and no vertex lies in too many listed edges although the lists are shorter. For this purpose, we first leave out dense bipartite subgraphs. After the other edges have been colored, we use the edges of these subgraphs to join the paths of every color into few cycles.

\subsection{Notation}\label{subsec:notation}

We collect the notation and the conventions that are used throughout the paper. All graphs are finite and simple unless we say otherwise. Let \(G\) be a
graph. We write \(\defq{e(G)}=|E(G)|\), and \(\defq{d_G(v)}\), \(\defq{\delta(G)}\) and
\(\defq{\Delta(G)}\) for the degree of a vertex \(v\), the minimum degree and the
maximum degree. The set of neighbors of \(v\) is \(\defq{N_G(v)}\). For disjoint sets
\(X,Y\subseteq V(G)\), let \(\defq{E_G(X,Y)}\) be the set of edges with one end in
\(X\) and one end in \(Y\), and let \(\defq{e_G(X,Y)}=|E_G(X,Y)|\). For \(v\notin X\), we write
\(\defq{E_G(v,X)}=E_G(\{v\},X)\) and \(\defq{e_G(v,X)}=e_G(\{v\},X)\). For \(X\subseteq V(G)\), let
\(\defq{G[X]}\) be the subgraph induced by \(X\), let
\(\defq{G-X}=G[V(G)\setminus X]\), and let \(\defq{e_G(X)}=e(G[X])\). Let
\(\defq{\cut_G(X)}=E_G(X,V(G)\setminus X)\) be the set of edges with exactly one end in
\(X\), which is called the \defn{edge cut} of \(X\). The \defn{girth} of a graph is the length of a shortest cycle, and it is infinite if the
graph has no cycle. A \defn{trail} is a walk without repeated edges, and it is closed if its first and last vertices are equal.

In a \defn{multigraph} we also allow parallel edges and loops, where a loop counts twice in the degree of its vertex. An \defn{Euler circuit} of a multigraph is a closed trail that contains all edges. A connected multigraph has an Euler circuit if and only if all its degrees are even. An \defn{orientation} of a graph assigns a direction to every edge. An edge with a direction is called an \defn{arc}; it leaves one of its ends, the \defn{tail}, and arrives at the other end, the \defn{head}. The \defn{outdegree} of a vertex is the number of arcs that leave it, and the \defn{indegree} is the number of arcs that arrive at it. A graph is \defn{\(r\)-degenerate} if every nonempty subgraph has a
vertex of degree at most \(r\). Such a graph has an orientation with maximum outdegree
at most \(r\): delete vertices of degree at most \(r\) one after another, and orient every edge away from the end that is deleted first.

An \defn{edge coloring}, or briefly a \defn{coloring}, of a graph assigns a color to every edge. The edges of the color \(c\) form the \defn{color class} of \(c\), which we regard as a spanning subgraph; it may have no edges. A partition of the edge set into \(q\) linear forests is the same as a coloring with \(q\) colors in which every color class is a linear forest, and our aim is always to find such a coloring. During the construction the color classes need not be linear forests yet. For example, some of them may contain cycles, and we say so whenever this is the case. The \defn{degree} of a color at a vertex is the degree of this vertex in the color class, and the paths, cycles and components \defn{in a color} are those of its color class. A color \defn{occurs} \(j\) times on a set \(E'\) of edges if exactly \(j\) edges in \(E'\) have this color. We write
\(\defq{[q]}=\{1,\ldots,q\}\) for a nonnegative integer \(q\), \(\defq{\mathbb Z_r}\) for the integers modulo \(r\), and \(\defq{s^+}=\max\{s,0\}\) for a real number \(s\). For real
numbers \(a\) and \(b\ge0\), we write \(\defq{a\pm b}\) for a quantity in the real interval between \(a-b\) and \(a+b\). Logarithms are natural
unless a base is displayed.

We use the following conventions for constants.
\begin{enumerate}
\item The statement “the assertion holds for \(\alpha_1\ll\alpha_2\ll\cdots\ll\alpha_r\)”
means that there are functions \(f_1,\ldots,f_{r-1}\) with positive values such that the
assertion holds whenever \(0<\alpha_i\le f_i(\alpha_{i+1},\ldots,\alpha_r)\) for every
\(i\in[r-1]\). Thus the constants are chosen from right to left.
\item We have not tried to optimize numerical constants and exponents. They are chosen large or small enough for the estimates in which they are used.
\end{enumerate}

\subsection{Organization of the remainder of the paper}

\begin{figure}[!htbp]
\centering
\begin{tikzpicture}[of diagram]
\node[of set] (main) at (0,0) {Theorem~\ref{thm:main}};
\node[of set] (ext) at (2.4,-1.3) {Theorem~\ref{thm:ext}};
\node[of set] (extend) at (-4.6,-1.3) {Theorem~\ref{thm:extend}};
\node[of set] (lists) at (-1.7,-2.6) {Theorem~\ref{thm:lists}};
\node[of set] (budget) at (4.8,-2.6) {Theorem~\ref{thm:budget}};
\node[of set] (layouts) at (-4.6,-2.6) {Lemma~\ref{lem:layouts}};
\node[of set] (ranks) at (-1.7,-4.1) {Lemma~\ref{lem:ranks}};
\foreach \i/\s in {1/sec:setup,2/sec:step2,3/sec:payments,4/sec:step4,5/sec:opening}{
 \node[of set,align=center] (s\i) at (-1.35+2.05*\i,-4.1) {Step~\i\\Section~\ref{\s}};
}
\node[of set] (dir) at (6.85,-5.7) {Lemma~\ref{lem:directed}};
\draw[of arrow] (ext)--(main);\draw[of arrow] (extend)--(main);
\draw[of arrow] (lists)--(ext);\draw[of arrow] (budget)--(ext);
\draw[of arrow] (layouts)--(extend);\draw[of arrow] (ranks)--(lists);
\foreach \i in {1,...,5}{\draw[of arrow] (s\i.north)--(budget);}
\draw[of arrow,rounded corners=3pt] (ranks.south)--(-1.7,-5)--(6.45,-5)--(6.45,-4.6);
\draw[of arrow] (dir.north)--(6.85,-4.6);
\end{tikzpicture}
\caption{The structure of the proof. An arrow leads from a result to a result whose proof uses it. The preliminary results of Section~\ref{sec:prob} are not shown.}\label{fig:structure}
\end{figure}
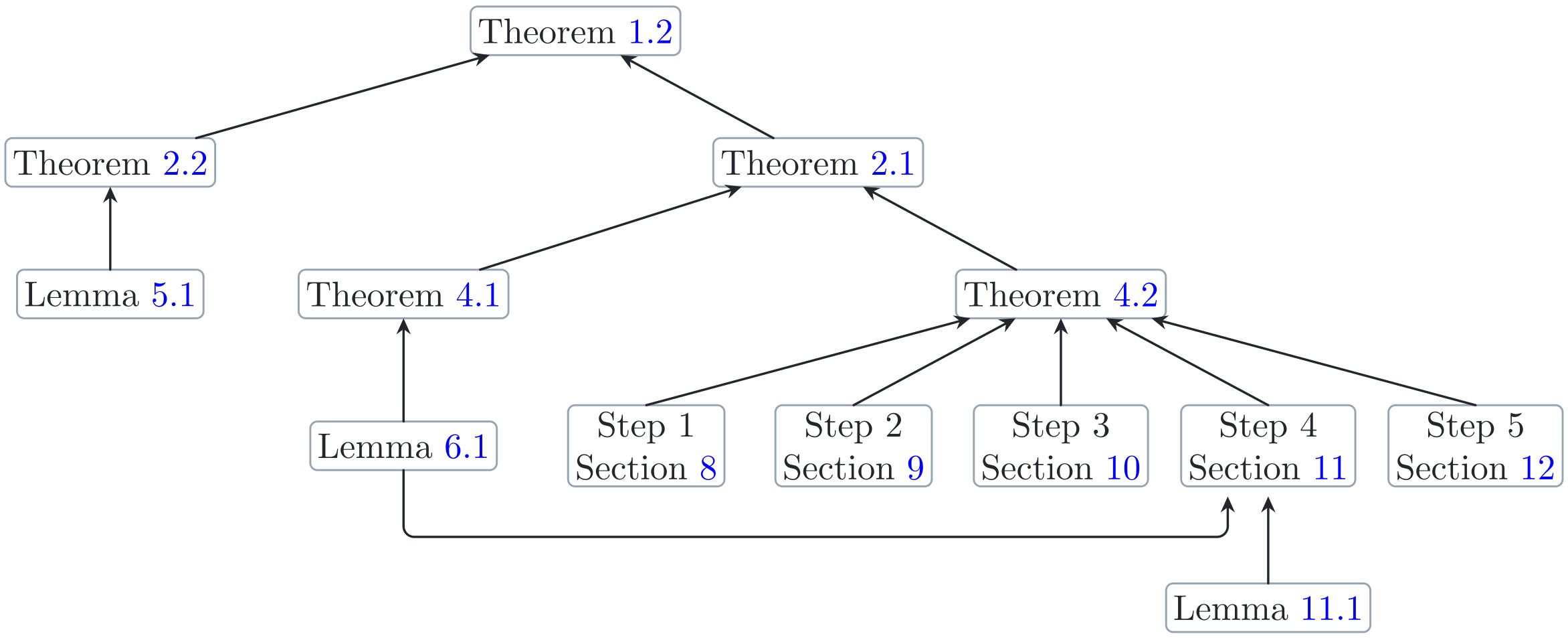

We first deduce each theorem from the results on which its proof is based, and we prove these results afterwards. In Section~\ref{sec:dense} we state Theorem~\ref{thm:ext}, which colors a graph without nearly complete sets, and Theorem~\ref{thm:extend}, which extends a coloring to the edges inside one such set, and we deduce Theorem~\ref{thm:main} from them. Section~\ref{sec:prob} collects inequalities from probability theory and other tools for the later proofs. In Section~\ref{sec:extproof} we state Theorem~\ref{thm:lists}, which chooses one edge from every list, and Theorem~\ref{thm:budget}, which gives a coloring in which every cycle has a suitable list, and we deduce Theorem~\ref{thm:ext} from them. In Section~\ref{sec:layouts} we state Lemma~\ref{lem:layouts}, deduce Theorem~\ref{thm:extend} from it, and then prove the lemma. The other sections prove the two theorems of Section~\ref{sec:extproof}. In Section~\ref{sec:ranks} we state Lemma~\ref{lem:ranks}, deduce Theorem~\ref{thm:lists} from it, and then prove the lemma. Sections~\ref{sec:outline}--\ref{sec:opening} prove Theorem~\ref{thm:budget}: Section~\ref{sec:outline} contains an outline and the setup, and Sections~\ref{sec:setup}--\ref{sec:opening} carry out the five steps of the proof. The fourth step uses Lemma~\ref{lem:ranks} again, and also Lemma~\ref{lem:directed}, which gives a directed Hamilton cycle in a suitable digraph. Figure~\ref{fig:structure} shows how these results depend on each other.

The main results of this paper have been formally verified in Lean 4 (v4.12.0). The complete
formalization is available on GitHub at \url{https://github.com/Altifina-Dev/linear-arboricity}.

\section[Proof of Theorem~\ref*{thm:main}]{Proof of Theorem~\ref{thm:main}}\label{sec:dense}

In this section we deduce Theorem~\ref{thm:main} from two theorems that are proved
later. They refer to clusters, that is, to sets of about \(d\) vertices that induce nearly complete graphs. Theorem~\ref{thm:ext} colors a graph without clusters, and Theorem~\ref{thm:extend} extends a coloring to one cluster. We combine the two theorems as follows. First, we choose disjoint clusters such that the graph induced by the other vertices has no cluster. Next, we color all edges that meet one of these other vertices by means of Theorem~\ref{thm:ext}, change the colors of a few edges near the clusters, and color the edges between different clusters. Finally, we apply Theorem~\ref{thm:extend} to one cluster after another.

Subsection~\ref{subsec:support} states the two theorems. In Subsection~\ref{subsec:clusters} we choose the clusters. In Subsection~\ref{subsec:compression} we show how to move the edges leaving a cluster to few of its vertices, so that every color occurs only rarely on these edges, as Theorem~\ref{thm:extend} requires. Subsection~\ref{subsec:mainproof} contains the proof, which has five steps.

\subsection{Two supporting theorems}\label{subsec:support}

We first explain why sets of about \(d\) vertices need special treatment, and we then state the two theorems. An \defn{incidence} is a pair consisting of a vertex and an edge at this vertex. A linear forest contains at most two incidences at each vertex. We consider odd degrees \(d=2q-1\); in Subsection~\ref{subsec:mainproof} we reduce the case of even degree to this case. Suppose that the edges of a \(d\)-regular graph are colored with \(q\) colors such that every color class is a linear forest. Then the color classes together allow \(2q=d+1\)
incidences at each vertex, but the graph has only \(d\). If a linear forest \(F\) has degree \(d_F(v)<2\) at a vertex \(v\), then we say that it leaves \(2-d_F(v)\) \defn{unused} incidences at \(v\). Hence exactly one incidence is unused at every vertex, so every vertex is an end of
a path in exactly one color. The proof controls how these ends are distributed. A set \(U\) of about \(d\) vertices contains only \(|U|\) path ends, that is, about two for each of the \(q\) colors, and every color whose edges do not leave \(U\) needs at least two of them. Hence if \(U\) induces a nearly \(d\)-regular subgraph, so that only few edges leave \(U\), then there is little
freedom for choosing these path ends. We therefore treat such sets, the clusters, separately. The first theorem colors a graph without clusters; condition~\eqref{eq:density} expresses that there are none. The second theorem extends a coloring of all other edges to the edges inside one cluster. In both theorems every color class is a linear forest.

Besides providing a coloring, the first theorem has two further features. The first feature concerns one particular color class: every member of a prescribed family \(\mathcal S\) of vertex sets contains many vertices of degree at most one in this class. In the application, the members
of \(\mathcal S\) are sets of neighbors of the clusters, and we use these vertices to change colors near the clusters until the second theorem applies to every cluster. The second feature is that we may detach some edges at one of their ends, and in return detached edges that belong to the same prescribed set receive distinct colors. The proof of Theorem~\ref{thm:main} does not need the second feature. We include it because this stronger form of the theorem is useful for decomposition problems in which some vertices are prescribed as ends of paths; the reason is given below. A reader who is interested only in Theorem~\ref{thm:main} may assume that no edge is detachable, that is, that \(E_1=\emptyset\) in the following definitions and results.

To state the second feature precisely, let \(G\) be a graph, and let \(E_1\subseteq E(G)\) be
a set of edges, which we call \defn{detachable}. Suppose that one end of every detachable edge is
\defn{designated}, and that \(E_1\) is partitioned into sets, which we call \defn{classes} of detachable edges. \defn{Detaching} an edge
\(xy\in E_1\) with designated end \(x\) means replacing it by a \defn{new} edge that joins \(x\) to an
additional vertex of degree one. Thus the edge remains attached at its designated end. Suppose that the resulting graph is colored such that every color class is a linear forest. If we delete a new edge \(xz\), then its designated end \(x\) is the end of a path in the color of \(xz\). In this way, detached edges prescribe ends of paths.

\Needspace{8\baselineskip}
\begin{theorem}[Coloring a graph without clusters]\label{thm:ext}
For all \(\rho,\theta\in(0,1/10)\) there is a constant \(\varepsilon>0\) such that the following holds for
every odd integer \(d=2q-1\) that is sufficiently large in terms of \(\rho\) and \(\theta\). Let \(G\)
be a graph with \(\Delta(G)\le d\) such that
\begin{equation}\label{eq:density}
 2e_G(Y)\le(1-\rho)d|Y|\qquad\text{for every \(Y\subseteq V(G)\) with }|Y|\le(1+\theta)d .
\end{equation}
Let \(\mathcal S\) be a family of subsets of \(V(G)\) with \(d^{0.04}\le|S|\le d^3\) for every
\(S\in\mathcal S\), such that every vertex lies in at most \(d^3\) members of \(\mathcal S\). Let
\(E_1\subseteq E(G)\) be a set of detachable edges, each with a designated end, and let \(E_1\) be partitioned into classes. Suppose that every vertex is the designated end of at most
\(\varepsilon d\) edges in \(E_1\), and that every class contains at most \(\varepsilon d\) edges. Then there is a set
\(E_0\subseteq E_1\) such that the edge set of the graph \(G^*\) obtained from \(G\) by detaching the edges in
\(E_1\setminus E_0\) has a partition into \(q\) linear forests \(F_0,F_1,\ldots,F_{q-1}\) with the following properties.
\begin{enumerate}
\item Every \(S\in\mathcal S\) contains at least \(\theta|S|/200\) vertices of degree at most one in \(F_0\).
\item The forest \(F_0\) contains \(E_0\) and no new edge.
\item New edges that replace edges of the same class lie in distinct linear forests.
\end{enumerate}
\end{theorem}

We call \(F_0\) the \defn{receiver}, because we will move edges of other colors into it. The fraction \(\theta/200\) in~(1) does not depend
on \(\rho\). This allows us to choose \(\rho\) small in terms of \(\theta\), so that the
clusters defined below are nearly complete, and still keep a fixed proportion of vertices
of degree at most one in the receiver.

The edges in \(E_0\) are detachable edges that are not detached, because they already belong to the receiver. If \(E_1=\emptyset\), then \(E_0=\emptyset\) and \(G^*=G\), and the theorem gives a partition of \(E(G)\) with
property~(1). We prove Theorem~\ref{thm:ext} in Section~\ref{sec:extproof}, by means of two further theorems.

The second theorem has a hypothesis on parity, which we explain by counting path ends. Let \(U\) be a set of vertices of degree \(d=2q-1\)
in a graph \(G\), and suppose that \(E(G)\) is partitioned into \(q\) linear forests. In
each forest \(F\), the number \(2|U|-\sum_{v\in U}d_F(v)=2|U|-2e_F(U)-|\cut_F(U)|\) of unused
incidences at \(U\) has the parity of \(|\cut_F(U)|\). Every vertex of \(U\) has exactly
one unused incidence in total. A forest with an even number of edges in \(\cut_G(U)\) leaves an even number of unused incidences at \(U\), and this number is zero only if none of its paths has an end in \(U\). We therefore expect at least two. If every forest left two unused incidences at \(U\), then
\(U\) would need \(2q=d+1\) vertices. A forest with an odd number of edges in \(\cut_G(U)\)
may leave only one. If \(h\) forests leave one unused incidence each and the others leave two, then there are \(2q-h=d+1-h\) unused incidences at \(U\) in total, and this number equals \(|U|\) if \(h=d+1-|U|\). Thus it helps to have at least \(d+1-|U|\) forests with an odd number of edges in \(\cut_G(U)\), and the
next theorem shows that this is sufficient when \(U\) is nearly complete.

\Needspace{7\baselineskip}
\begin{theorem}[Extension to one cluster]\label{thm:extend}
There is a constant \(\eta\in(0,1/10)\) such that the following holds for every sufficiently
large odd integer \(d=2q-1\). Let \(G\) be a graph, and let \(U\subseteq V(G)\) be a
set of vertices of degree \(d\) in \(G\) with \(|U|\le(1+\eta)d\) and
\(\delta(G[U])\ge(1-\eta)d\). Suppose that \(E(G)\setminus E(G[U])\) has a partition into
\(q\) linear forests such that each of them contains at most \(\eta d\) edges of \(\cut_G(U)\),
and at least \(d+1-|U|\) of them contain an odd number of edges of \(\cut_G(U)\). Then the edges
of \(G[U]\) can be added to these forests such that the resulting \(q\) graphs are linear forests
that partition \(E(G)\).
\end{theorem}

We prove Theorem~\ref{thm:extend} in Section~\ref{sec:layouts}. In a coloring of
a graph that contains the edges of \(\cut_G(U)\), we say that a color is
\defn{odd at \(U\)} if it occurs an odd number of times on \(\cut_G(U)\), and
\defn{even at \(U\)} otherwise. More generally, a color is odd or even \defn{on} a set of edges if the number of edges of this color in the set is odd or even, respectively.

\subsection{Choosing the clusters}\label{subsec:clusters}

We now choose the clusters such that the graph induced by the vertices outside them satisfies the density
condition~\eqref{eq:density} of Theorem~\ref{thm:ext}. The parameters \(\rho\) and \(\theta\) are those
in~\eqref{eq:density}. The number \(\beta\) bounds the proportion of neighbors that a vertex of a
cluster may have outside its cluster. In every cluster we also single out a subset, its core, whose vertices have even fewer neighbors outside the cluster. When we later change colors at a cluster, we use only vertices of its core. The following lemma also allows us to prescribe some of the clusters in advance; we include this for the same reason as the detachable edges. For Theorem~\ref{thm:main} we need only the case \(\mathcal X=\emptyset\), in which no cluster is prescribed.

\Needspace{14\baselineskip}
\begin{lemma}\label{lem:clusters}
Let \(0<\theta<1/10\), \(0<\beta\le1/10\) and \(0<\rho\le\beta^2/9\). Let \(G\) be
a \(d\)-regular graph with \(d\ge1\), and let \(\mathcal X\) be a family of pairwise disjoint nonempty
subsets of \(V(G)\) such that every \(X\in\mathcal X\) satisfies
\[
 |X|\le(1+\theta)d,\qquad\delta(G[X])>(1-\rho)d\qquad\text{and}\qquad|\cut_G(X)|<(1-\beta)d .
\]
Then there are pairwise disjoint sets \(U\subseteq V(G)\), called
\defn{clusters}, each with a subset \(U^0\subseteq U\), called its
\defn{core}, such that the following hold, where \(W\) is the set of vertices in no cluster.
\begin{enumerate}
\item Every cluster \(U\) satisfies \((1-2\sqrt\rho)d\le|U^0|\le|U|\le(1+\theta+5\sqrt\rho)d\).
\item Every cluster \(U\) satisfies \(\delta(G[U])\ge(1-\beta)d\) and
\(|\cut_G(U)|\le4\sqrt\rho\,d^2\), and every vertex of \(U^0\) has at most
\(3\sqrt\rho\,d\) neighbors outside \(U\).
\item Every vertex of \(W\) has fewer than \((1-\beta)d\) neighbors in every cluster.
\item Every \(Y\subseteq W\) with \(|Y|\le(1+\theta)d\) satisfies \(2e_G(Y)\le(1-\rho)d|Y|\).
\item Every \(X\in\mathcal X\) is a cluster and equals its core.
\end{enumerate}
\end{lemma}

\begin{proof}
We first choose the cores one after another and then enlarge them. Suppose that some cores
have been chosen, and that a nonempty set \(X\) of vertices in no core satisfies
\begin{equation}\label{eq:corecondition}
 |X|\le(1+\theta)d\qquad\text{and}\qquad2e_G(X)>(1-\rho)d|X| .
\end{equation}
Choose the new core
\[
 U^0=\{v\in X:|N_G(v)\cap X|\ge(1-\sqrt\rho)d\}.
\]
Every \(X\in\mathcal X\) satisfies~\eqref{eq:corecondition} and gives \(U^0=X\), because \(\delta(G[X])>(1-\rho)d\). Hence we can first choose the members of \(\mathcal X\)
as cores. Afterwards, continue until no set \(X\) as in~\eqref{eq:corecondition} exists.

\smallskip\noindent\emph{Properties of the cores.} We show that a core \(U^0\) is not much smaller than \(X\) and that its vertices have few neighbors outside \(U^0\). The sum of \(d-|N_G(v)\cap X|\) over
\(v\in X\) is \(d|X|-2e_G(X)<\rho d|X|\). Every vertex of
\(X\setminus U^0\) contributes more than \(\sqrt\rho\,d\) to this sum, so
\(|X\setminus U^0|\le\sqrt\rho\,|X|\). The average degree of \(G[X]\) is greater than
\((1-\rho)d\), so \(|X|>(1-\rho)d\). Hence
\(|U^0|\ge(1-\sqrt\rho)(1-\rho)d\ge(1-2\sqrt\rho)d\). Every vertex of \(U^0\) has at least
\[
 (1-\sqrt\rho)d-|X\setminus U^0|\ge(1-\sqrt\rho)d-\sqrt\rho\,(1+\theta)d\ge(1-3\sqrt\rho)d
\]
neighbors in \(U^0\), and hence at most \(3\sqrt\rho\,d\) neighbors outside \(U^0\). In
particular, \(|\cut_G(U^0)|\le3\sqrt\rho\,d(1+\theta)d\le4\sqrt\rho\,d^2\).

\smallskip\noindent\emph{Enlarging the cores.} Start with \(U=U^0\) for every core. While
some vertex \(w\) in no cluster has at least \((1-\beta)d\) neighbors in a cluster \(U\),
add \(w\) to \(U\). This addition removes at least \((1-\beta)d\) edges from
\(\cut_G(U)\) and adds at most \(\beta d\) edges, so \(|\cut_G(U)|\) decreases by at
least \((1-2\beta)d\ge4d/5\). Hence each cluster receives at most
\(4\sqrt\rho\,d^2/(4d/5)=5\sqrt\rho\,d\) vertices, and the process ends. No vertex is added to a set \(X\in\mathcal X\), because a vertex outside \(X\) has at most
\(|\cut_G(X)|<(1-\beta)d\) neighbors in \(X\). This proves~(5).

Property~(1) and the bound on \(|\cut_G(U)|\) in~(2) follow. Every vertex of \(U^0\) has at
least \((1-3\sqrt\rho)d\ge(1-\beta)d\) neighbors in \(U\), and every added vertex has
at least \((1-\beta)d\) neighbors in \(U\), which completes~(2). Property~(3) holds
because the process has ended. The set \(W\) is disjoint from all cores, and the choice of the
cores ended only when no set \(X\) as in~\eqref{eq:corecondition} existed. Hence~(4) holds.
\end{proof}

\subsection{Compressing neighborhoods}\label{subsec:compression}

Theorem~\ref{thm:extend} requires that no color occurs too often on the edge cut of a
cluster. Every color class is a linear forest and has at most two edges at every vertex, so this requirement is met if only few vertices of the cluster are incident with edges leaving it. We therefore first concentrate these edges on few vertices of the cluster, then color the resulting graph, and finally return to the original graph. We carry this out in the graph formed by the edges that have an end outside all clusters. In this graph every cluster is an independent set.

\begin{figure}[!htbp]
\centering
\begin{tikzpicture}[of diagram]
\foreach \s/\n in {0/1,4.3/2}{
\begin{scope}[xshift=\s cm]
\node[of vertex,label=above:$u$] (u\n) at (.8,1.5) {};\node[of vertex,label=above:$v$] (v\n) at (2.4,1.5) {};
\foreach \i in {1,...,5}{\node[of vertex] (x\n\i) at ({.8*(\i-1)},0) {};}
\end{scope}}
\foreach \i in {1,2,3}{\draw[of edge] (u1)--(x1\i);}\foreach \i in {3,4,5}{\draw[of edge] (v1)--(x1\i);}
\foreach \i in {1,...,5}{\draw[of edge] (u2)--(x2\i);}\draw[of edge] (v2)--(x23);
\node[of panel] at (1.6,-.75) {(a) \(G\)};\node[of panel] at (5.9,-.75) {(b) \(\widetilde G\)};
\begin{scope}[xshift=9.9cm]
\foreach \i in {1,...,5}{\node[of open vertex] (l\i) at ({1.05*(\i-1)},.75) {};}
\draw[of red] (l1)--(l2);\draw[of red] (l3)--(l4);\draw[of blue] (l2)--(l3);\draw[of blue] (l4)--(l5);
\foreach \i/\p/\q in {1/u/v,2/v/u,3/u/v,4/v/u,5/u/v}{\node at ({1.05*(\i-1)},1.25) {$\p$};\node at ({1.05*(\i-1)},.25) {$\q$};}
\node[left] at (-.35,1.25) {before};\node[left] at (-.35,.25) {after};
\node[of panel] at (1.7,-.75) {(c) types of the leaves};
\end{scope}
\end{tikzpicture}
\caption{The compression of \(u\) and \(v\) and its reversal. In~(a) and~(b), the edges at \(u\) and \(v\) are shown before and after the compression. Panel~(c) belongs to the proof of Lemma~\ref{lem:reverse}. There every edge at \(u\) or \(v\) gets a new end, called a leaf, and the end \(u\) or \(v\) that it replaces is the type of the leaf. The panel shows a component of the
multigraph \(\Gamma\) in this proof, whose first leaf is a single leaf and is adjacent to a neighbor of \(v\) in \(G\). Solid red edges are color pairs, and dashed blue edges join the two leaves at a common neighbor of \(u\) and \(v\). Every
edge joins leaves of opposite types. This remains true if all types are exchanged, and then the first leaf has the type \(v\), as required in \(G\).}\label{fig:compression}
\end{figure}
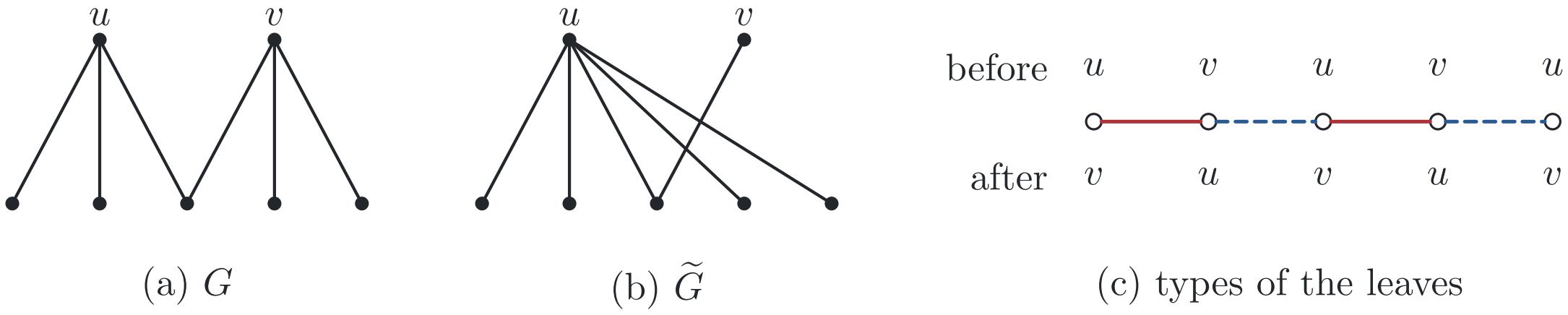

Let \(G\) be a graph and let \(u\) and \(v\) be nonadjacent vertices of \(G\). The
\defn{compression} of \(u\) and \(v\) replaces the neighborhoods \(N_G(u)\) and
\(N_G(v)\) by \(N_G(u)\cup N_G(v)\) and \(N_G(u)\cap N_G(v)\), respectively, and keeps all
other edges. In other words, it replaces every edge \(vw\) with \(uw\notin E(G)\) by the edge \(uw\), so that the edges are concentrated at \(u\). It does not change the degree of any vertex other than \(u\) and \(v\). See Figure~\ref{fig:compression}(a) and~(b).

We also need a term for colorings that differ only at the compressed vertices. Let \(G\) and \(\widetilde G\) be graphs on
the same vertex set, and let \(I\) be an independent set in both graphs with \(G-I=\widetilde G-I\). We say
that a partition of \(E(G)\) into linear forests \(F_1,\ldots,F_q\) \defn{agrees outside \(I\)} with a partition of
\(E(\widetilde G)\) into linear forests \(\widetilde F_1,\ldots,\widetilde F_q\) if, for every \(i\in[q]\),
\[
 F_i-I=\widetilde F_i-I\qquad\text{and}\qquad e_{F_i}(w,I)=e_{\widetilde F_i}(w,I)\ \text{ for every }w\in V(G)\setminus I .
\]
In this case every vertex outside \(I\) has the same degree in \(F_i\) and in \(\widetilde F_i\).

\Needspace{8\baselineskip}
\begin{lemma}\label{lem:reverse}
Let \(\widetilde G\) be obtained from a graph \(G\) by the compression of two nonadjacent
vertices \(u\) and \(v\). Then for every partition of \(E(\widetilde G)\) into \(q\) linear forests there is a
partition of \(E(G)\) into \(q\) linear forests that agrees with it outside \(\{u,v\}\).
\end{lemma}

\begin{proof}
We detach the edges at \(u\) and \(v\), and we then reattach them, exchanging the roles of
\(u\) and \(v\) along certain alternating paths. We regard the given partition of \(E(\widetilde G)\) as an edge coloring in which every color class is a linear forest. In
\(\widetilde G\), replace the end in \(\{u,v\}\) of every edge \(e\) at \(u\) or \(v\) by a
new vertex of degree one. We call this vertex a \defn{leaf}, and we record its \defn{type}, which is the end \(u\) or \(v\) of \(e\) that it replaces. Every vertex of
\(N_G(u)\cap N_G(v)\) is adjacent to two leaves, one of each type. Every vertex that is
adjacent in \(G\) to exactly one of \(u\) and \(v\) is adjacent to exactly one leaf, which has type \(u\); we call this leaf \defn{single}. To obtain \(G\), a single leaf at a neighbor of \(u\) in \(G\) must have type \(u\), and a single leaf at a neighbor of \(v\) in \(G\) must have type~\(v\).

\smallskip\noindent\emph{Pairing leaves of the same color.} Fix a color. After the
detachment, a path of this color joining two leaves of the same type would come from a
cycle through \(u\) or through \(v\) in \(\widetilde G\), and two paths of this color
joining leaves of opposite types would come from a cycle through \(u\) and \(v\).
Hence at most one path of this color joins two leaves, and its two leaves have opposite types. If such a path exists, then pair its two leaves. Next, pair the remaining leaves
of this color, one of type \(u\) with one of type \(v\), until one of the two types has no unpaired leaf left. Suppose that this color has \(i\) leaves of type \(u\) and \(j\) leaves of type \(v\), so \(i,j\le2\). There are \(\min\{i,j\}\) pairs and \(|i-j|\) unpaired
leaves. If the types are changed so that the two leaves of each pair still have opposite types, then this color has at most \(\min\{i,j\}+|i-j|=\max\{i,j\}\le2\) leaves of each type.

\smallskip\noindent\emph{Changing the types of the single leaves.} Let \(\Gamma\) be the multigraph on
the set of all leaves whose edges are the color pairs just chosen and the pairs of leaves
adjacent to a common vertex of \(N_G(u)\cap N_G(v)\). Every leaf lies in at most one pair of each
kind, so every component of \(\Gamma\) is a path or an even cycle whose edges alternate
between the two kinds. Every edge of \(\Gamma\) joins leaves of opposite types. A single leaf lies in no pair of the second kind, so it is an end of its component. If a
component contained two single leaves, then it would be a path that begins and ends with a
color pair. Such a path has an odd number of edges, so its ends would have opposite types, whereas both single leaves have type \(u\). Hence every component of
\(\Gamma\) contains at most one single leaf. In every component containing a single leaf
at a neighbor of \(v\) in \(G\), exchange the types \(u\) and \(v\) of all leaves, as in Figure~\ref{fig:compression}(c). Afterwards, every single leaf has the type required in \(G\), and the two leaves of every pair still have opposite types.

\smallskip\noindent\emph{Reattaching.} Identify the leaves of type \(u\) with \(u\) and those of type \(v\) with \(v\). This gives the graph \(G\), and every edge keeps its
color and its end outside \(\{u,v\}\). Every color has degree at most
two at \(u\) and at \(v\), because it has at most two leaves of each type. It remains to exclude cycles of one color. A cycle that avoids \(u\) and \(v\) would already be a cycle of this color in \(\widetilde G\). A cycle through
exactly one of \(u\) and \(v\) would come from a path of this color joining two leaves that now have the same type. These leaves were paired, so they have opposite types,
a contradiction. A cycle through both \(u\) and \(v\) would come from two paths of this
color joining leaves, but there is at most one such path. Hence every color class is a linear
forest.
\end{proof}

We apply compressions repeatedly inside an independent set. The next lemma records what we
gain and how we transfer a coloring back to the original graph.

\Needspace{12\baselineskip}
\begin{lemma}\label{lem:compress}
Let \(I\) be an independent set in a graph \(G\), let \(a\) be a positive integer with
\(d_G(v)\le a\) for every \(v\in I\), and let \(t\) be the number of edges of \(G\) with an
end in \(I\). Then there is a graph \(\widetilde G\) on \(V(G)\) with the following
properties.
\begin{enumerate}
\item The set \(I\) is independent in \(\widetilde G\), and \(\widetilde G-I=G-I\). Moreover,
\(d_{\widetilde G}(v)\le a\) for every \(v\in I\), and
\(d_{\widetilde G}(w)=d_G(w)\) for every \(w\in V(G)\setminus I\).
\item Every linear forest in \(\widetilde G\) contains at most
\(4t/a+4\lceil\sqrt t\,\rceil\) edges with an end in \(I\).
\item For every partition of \(E(\widetilde G)\) into \(q\) linear forests there is a partition of
\(E(G)\) into \(q\) linear forests that agrees with it outside \(I\).
\end{enumerate}
\end{lemma}

\begin{proof}
We compress pairs of vertices in \(I\) until most neighborhoods form a chain with respect to inclusion, that is, until one of any two of them contains the other. Start with \(G\). As long as there are two vertices in \(I\) whose current neighborhoods are
incomparable with respect to inclusion and have at most \(a/2\) elements each, compress two
such vertices. We first show that this process ends, and we let \(\widetilde G\) be the last
graph.

Suppose that two current neighborhoods \(A\) and \(B\) are compressed. Then
\(|A\cup B|\le a\), so the bound \(a\) on the degrees in \(I\) is preserved. The degrees
outside \(I\) and the edges with no end in \(I\) do not change, and \(I\) remains
independent. Moreover,
\[
 |A\cup B|^2+|A\cap B|^2-|A|^2-|B|^2=2|A\setminus B|\,|B\setminus A|>0 ,
\]
as one checks by writing \(A\) and \(B\) as disjoint unions of \(A\cap B\) with
\(A\setminus B\) and \(B\setminus A\). Hence the sum of the squares of the degrees in \(I\)
strictly increases in every step. This sum is bounded, so the process ends. This
proves~(1).

For~(2), we find a small set of vertices that
meets every edge of \(\widetilde G\) with an end in \(I\). Since
\(\sum_{v\in I}d_{\widetilde G}(v)=t\), at most \(2t/a\) vertices of \(I\) have degree
greater than \(a/2\) in \(\widetilde G\). The neighborhoods of the other vertices of \(I\)
form a chain with respect to inclusion. Let \(I_0\) be a set of \(\lceil\sqrt t\,\rceil\)
of these vertices with the largest neighborhoods in the chain, or the set of all of them if
there are fewer. Suppose that an edge \(vw\) of \(\widetilde G\) with \(v\in I\) meets
neither \(I_0\) nor a vertex of \(I\) of degree greater than \(a/2\). Then
\(|I_0|=\lceil\sqrt t\,\rceil\), and \(w\in N_{\widetilde G}(v)\subseteq N_{\widetilde
G}(v')\) for every \(v'\in I_0\). Hence every such vertex \(w\) is adjacent to all \(\lceil\sqrt t\,\rceil\) vertices in \(I_0\). The sum of the degrees of the vertices in \(I_0\) is at
most \(t\), so there are at most \(t/\lceil\sqrt t\,\rceil\le\lceil\sqrt t\,\rceil\) such vertices \(w\). Thus every edge with an end in \(I\) meets one of the at most \(2t/a\) vertices of degree greater than \(a/2\), one of the at most \(\lceil\sqrt t\,\rceil\) vertices in \(I_0\), or one of the at most \(\lceil\sqrt t\,\rceil\) vertices \(w\). A linear
forest has at most two edges at each of these vertices, which gives the bound.

A partition that agrees with another one outside \(\{u,v\}\), where \(u,v\in I\), also agrees with it outside \(I\). Hence we obtain~(3) by applying Lemma~\ref{lem:reverse} to the compressions in reverse order.
\end{proof}

By~(2) and~(3), every linear forest of the resulting partition of \(E(G)\) also contains at most \(4t/a+4\lceil\sqrt t\,\rceil\) edges with an end in \(I\).

\subsection[Deduction of Theorem~\ref*{thm:main}]{Deduction of Theorem~\ref{thm:main} from Theorems~\ref{thm:ext} and~\ref{thm:extend}}\label{subsec:mainproof}

We first fix the constants, reduce to odd degree and apply Lemma~\ref{lem:clusters}. We then outline the five steps of the proof and carry them out one after another.

Let \(\eta\) be as in Theorem~\ref{thm:extend}, let
\(\theta=\min\{\eta/2,1/20\}\), and choose constants
\[
 \frac1{d_0}\ll\rho\ll\gamma\ll\theta .
\]
Here \(\rho\) controls how close the clusters are to complete graphs, and \(\gamma\) bounds how often a
color may occur on the edges leaving a cluster.

\smallskip\noindent\emph{Reduction to odd degree.} Let \(d\ge d_0\), and let \(G\) be a \(d\)-regular graph. The lower bound was shown in Section~\ref{sec:intro}, so it suffices to partition \(E(G)\) into \(\lceil(d+1)/2\rceil\) linear forests. We may assume that \(d\) is odd. Indeed, if \(d\) is even, then \(G\) is a subgraph of a \((d+1)\)-regular graph, as shown in Section~\ref{sec:intro}, and
\(\lceil(d+1)/2\rceil=\lceil(d+2)/2\rceil\), so we can replace \(G\) by this graph and \(d\) by \(d+1\). Let \(q=(d+1)/2\).

\smallskip\noindent\emph{The clusters.} Apply Lemma~\ref{lem:clusters} with \(\beta=\theta/2\) and \(\mathcal X=\emptyset\), where \(\rho\le\beta^2/9\) because \(\rho\ll\theta\), and let
\(W\) be the set of vertices in no cluster. For a cluster \(U\) let
\[
 h_U=(d+1-|U|)^+,\qquad
 g_U=\bigl(h_U-e_G(U,V(G)\setminus(U\cup W))\bigr)^+ .
\]
Thus \(h_U\) is the number of odd colors that Theorem~\ref{thm:extend} requires at \(U\). Every edge
joining \(U\) to another cluster can supply one of them, and the remaining \(g_U\) odd colors have to come from
the edges joining \(U\) to \(W\).

We use the following consequences of Lemma~\ref{lem:clusters} and of \(\rho\ll\gamma\). For every
cluster \(U\),
\begin{equation}\label{eq:mainsizes}
 |\cut_G(U)|\le\gamma^4d^2,\qquad h_U\le\gamma^2d,\qquad
 e_G(v,V(G)\setminus U)\le\gamma^2d\ \text{ for every }v\in U^0 .
\end{equation}
Indeed, \(|\cut_G(U)|\le4\sqrt\rho\,d^2\), \(h_U\le2\sqrt\rho\,d+1\), and a vertex of \(U^0\) has at most \(3\sqrt\rho\,d\) neighbors outside \(U\). Moreover, every \(v\in U\) satisfies
\begin{equation}\label{eq:gtoW}
 e_G(v,W)\ge g_U ,
\end{equation}
because \(v\) has at least \(d+1-|U|\) neighbors outside \(U\), and at most
\(e_G(U,V(G)\setminus(U\cup W))\) of them lie in other clusters.

\smallskip\noindent\emph{Outline.} The proof has the following five steps.
\begin{enumerate}
\item \emph{Select edges at the clusters.} For every cluster \(U\) with \(g_U>0\) we distinguish two
cases, according to how the edges from \(U\) to \(W\) are distributed, and in one case we
select many of these edges.
\item \emph{Color the edges meeting \(W\).} We compress the neighborhoods of the vertices in every cluster and apply Theorem~\ref{thm:ext} to the
resulting graph.
\item \emph{Use the receiver.} For the clusters with selected edges we move some of these
edges to the receiver, so that at least \(g_U\) colors occur an odd number of times on
\(E_G(U,W)\).
\item \emph{Use colors of degree at most one.} We obtain the same property for the other clusters by changing
colors at vertices of \(W\) at which some color has degree at most one.
\item \emph{Color the remaining edges.} Each edge between two clusters supplies one more odd
color where one is needed. Then Theorem~\ref{thm:extend} applies to every cluster.
\end{enumerate}

\steptitle{Step 1: Selecting edges at the clusters}
In this step we select edges whose colors will be changed in Step~3. We distinguish two cases for every cluster \(U\) with \(g_U>0\). If sufficiently many vertices of \(W\) have many neighbors in \(U\), then we can use them in Step~4, and we select nothing. Otherwise we select many
edges between \(U\) and \(W\). Their ends in \(W\) are then spread out, so Theorem~\ref{thm:ext} will guarantee that many of these ends have degree at most one in the receiver. A selected edge with such an end can be moved to the receiver.

Fix a cluster \(U\) with \(g_U>0\). We choose a set \(V_U\subseteq U^0\) of at least \((1-\theta/4)d\) vertices and a number \(s_U\) such that every vertex of \(V_U\) has at most \(\sqrt d\,s_U\) neighbors in \(W\), and at least \(\theta d/13\) vertices of \(V_U\) have at least \(s_U\) neighbors in \(W\). We will select at most \(s_U\) edges at every vertex of \(V_U\). The two bounds will ensure that no color occurs on a large proportion of the selected edges. Order the
vertices of \(U^0\) so that \(e_G(v,W)\) does not increase, and consider the first two blocks of
\(\lfloor\theta d/12\rfloor\) consecutive vertices. In at least one of them the largest value of \(e_G(v,W)\) is at most \(\sqrt d\)
times the smallest. Otherwise the values would drop by a factor greater than \(\sqrt d\) in each of the two blocks and hence by a factor greater than \(d\) in total,
whereas by~\eqref{eq:gtoW} all of them lie between \(g_U\ge1\) and \(d\). Fix such a block,
let \(s_U\) be the smallest value of \(e_G(v,W)\) in it, and let \(V_U\) consist of the block
and all later vertices. Lemma~\ref{lem:clusters}(1) gives
\(|V_U|\ge(1-2\sqrt\rho)d-\theta d/12\ge(1-\theta/4)d\). Every vertex \(v\in V_U\) satisfies
\(e_G(v,W)\le\sqrt d\,s_U\), and \(|V_U|\le2d\). Thus
\begin{equation}\label{eq:VC}
 1\le g_U\le s_U,\qquad e_G(V_U,W)\le2d^{3/2}s_U .
\end{equation}

We next single out the vertices of \(W\) with many neighbors in \(V_U\). Let \(t_U=\min\{\gamma d,d^{0.9}s_U\}\). This threshold is chosen such that every color will occur at most \(6\gamma t_U\) times on \(E_G(V_U,W)\) after Step~2. For \(w\in W\) with \(e_G(w,V_U)\ge t_U\), we call
\(E_G(w,V_U)\) a \defn{star} at \(U\) with center \(w\). If at least \(g_U\) stars exist
at \(U\), then we make no selection at \(U\), and we treat \(U\) in Step~4. Suppose now that
there are fewer than \(g_U\) stars at \(U\). At every \(v\in V_U\) select
\(\min\{s_U,e_G(v,W)\}\) edges of \(E_G(v,W)\), and then discard all selected edges that
belong to stars. We claim that at least \(\theta ds_U/13\) selected edges remain. Indeed, at least
\(\lfloor\theta d/12\rfloor\ge\theta d/13\) vertices of \(V_U\) supply \(s_U\) edges, and by~\eqref{eq:gtoW} the others supply at
least \(g_U\) edges each. Every star contains fewer than \((1-\theta/2)d\) edges by
Lemma~\ref{lem:clusters}(3). Hence the number of remaining edges is at
least
\begin{align*}
 |V_U|g_U+\frac{\theta d}{13}(s_U-g_U)-\Bigl(1-\frac\theta2\Bigr)dg_U
 &\ge\Bigl(1-\frac\theta4\Bigr)dg_U-\Bigl(1-\frac\theta2\Bigr)dg_U-\frac{\theta d}{13}g_U+\frac{\theta d}{13}s_U\\
 &=\Bigl(\frac\theta4-\frac\theta{13}\Bigr)dg_U+\frac{\theta d}{13}s_U\ge\frac{\theta d}{13}s_U .
\end{align*}

\steptitle{Step 2: Coloring the edges meeting \(W\)}
We now color all edges that meet \(W\). Before we apply Theorem~\ref{thm:ext}, we compress the neighborhoods of the vertices in every cluster, so that no color occurs too often on the edges between a cluster and \(W\). Let \(J\) be the graph on \(V(G)\) whose edges are the edges of \(G\) meeting \(W\). Every cluster is an independent set in \(J\). By Lemma~\ref{lem:clusters}(2), every vertex of a cluster
has degree at most \(\theta d/2\le d/40\) in \(J\). We apply
Lemma~\ref{lem:compress} with \(a=\lfloor d/5\rfloor\) successively to the following
independent sets: to \(V_U\) and \(U\setminus V_U\) for every cluster \(U\) with \(g_U>0\), and
to \(U\) for every cluster \(U\) with \(g_U=0\). We treat \(V_U\) separately, because we need a stronger bound for the occurrences of a color on the edges at \(V_U\); see~\eqref{eq:occ}. By Lemma~\ref{lem:compress}(1), an application
to one of these sets does not change the edges at the others. Let \(\widetilde J\) be the last
graph. The vertices of \(W\) keep their degrees, so \(\Delta(\widetilde J)\le d\), and every vertex outside \(W\) has
degree at most \(d/5\) in \(\widetilde J\).

\smallskip\noindent\emph{The hypotheses of Theorem~\ref{thm:ext}.} We first verify the density condition~\eqref{eq:density} for \(\widetilde J\). Let
\(Y\subseteq V(G)\) with \(|Y|\le(1+\theta)d\). The edges of \(\widetilde J[Y]\) with both
ends in \(W\) are edges of \(G\), and every other edge has an end in \(Y\setminus W\). By
Lemma~\ref{lem:clusters}(4),
\[
 2e_{\widetilde J}(Y)\le(1-\rho)d|Y\cap W|+2\cdot\frac d5|Y\setminus W|\le(1-\rho)d|Y| .
\]
Thus \(\widetilde J\) satisfies~\eqref{eq:density}. We next define the family \(\mathcal S\) such that many selected edges will have an end of degree at most one in the receiver. For every cluster \(U\) with selected
edges and every positive integer \(j\), let \(S_{U,j}\) be the set of vertices of \(W\)
incident with at least \(j\) selected edges at \(U\). Let \(\mathcal S\) consist of all sets
\(S_{U,j}\) with \(|S_{U,j}|\ge d^{0.04}\). At most \(|V_U|\cdot\theta d/2\le d^2\) edges
are selected at \(U\), so \(|S_{U,j}|\le d^2\). A vertex \(w\in W\) that belongs to
\(S_{U,1},\ldots,S_{U,j}\) is incident with \(j\) selected edges at \(U\). Since the selected edges at different clusters are distinct and \(w\) has degree \(d\), it belongs to
at most \(d\) members of \(\mathcal S\).

Apply Theorem~\ref{thm:ext} to \(\widetilde J\) and \(\mathcal S\) with \(E_1=\emptyset\), and then apply
Lemma~\ref{lem:compress}(3) to the same independent sets in reverse order. We obtain a partition of \(E(J)\) into \(q\) linear
forests, which are the color classes of an edge coloring of \(J\). In the following steps we change and extend this coloring such that every color class remains a linear forest. The degree of every color at every vertex of \(W\) is the same as in the coloring of \(\widetilde J\), so every member
\(S\) of \(\mathcal S\) still contains at least \(\theta|S|/200\) vertices of degree at most one in the receiver. We call the
color of the receiver \defn{color \(0\)}.

\smallskip\noindent\emph{Candidates.} A \defn{candidate} at \(U\) is a selected edge at \(U\)
whose end in \(W\) has degree at most one in color \(0\). As for a star, we call this end the \defn{center} of the candidate.
We bound the number of candidates from below. The number of selected edges at \(U\) is
\(\sum_{j\ge1}|S_{U,j}|\), because a vertex of \(W\) that is incident with exactly \(k\) selected edges at \(U\) belongs to the sets \(S_{U,1},\ldots,S_{U,k}\) and to no other set \(S_{U,j}\). Selected edges are not contained in stars, so \(S_{U,j}=\emptyset\)
for \(j\ge t_U\). Hence the sets \(S_{U,j}\) with fewer than \(d^{0.04}\) elements contribute
at most \(d^{0.04}t_U\le d^{0.94}s_U\) to this sum. All other sets contain at least
\(\theta|S_{U,j}|/200\) vertices of degree at most one in color \(0\). In the same way as for the selected edges, we count the candidates at \(U\) by adding, over all \(j\), the numbers of vertices in \(S_{U,j}\) that have degree at most one in color \(0\). By Step~1, the number of candidates at
\(U\) is therefore at least
\begin{equation}\label{eq:candidates}
 \frac{\theta}{200}\Bigl(\frac{\theta d}{13}s_U-d^{0.94}s_U\Bigr)\ge\frac{\theta^2}{3000}ds_U .
\end{equation}

\smallskip\noindent\emph{Occurrences of one color.} In the following steps we need that no color occurs too often at a cluster. We claim that every color occurs at most
\(10\gamma^2d+8\) times on \(E_G(U,W)\) for every cluster \(U\), and at most \(6\gamma t_U\)
times on \(E_G(V_U,W)\) if \(g_U>0\). Indeed, let \(I\) be one of the subsets of \(U\) to which we
applied Lemma~\ref{lem:compress}, and let \(e_I\) be the number of edges of \(J\) with an end in \(I\). Then
\(\sqrt{e_I}\le\sqrt{|\cut_G(U)|}\le\gamma^2d\) by~\eqref{eq:mainsizes}. By Lemma~\ref{lem:compress}(2) and~(3) with \(t=e_I\), a color
occurs at most \(4e_I/\lfloor d/5\rfloor+4\lceil\sqrt{e_I}\,\rceil\le5\sqrt{e_I}+4\) times on these
edges. Since at most two sets \(I\) are used in a cluster, the first bound follows.
For the second bound, let \(I=V_U\). By~\eqref{eq:VC} we have
\(5\sqrt{e_I}+4\le8d^{3/4}s_U+4\le\gamma d^{0.9}s_U\), and we also have
\(5\sqrt{e_I}+4\le6\gamma^2d\). Hence a color occurs at most \(\min\{6\gamma^2d,\gamma d^{0.9}s_U\}\le6\gamma t_U\) times on \(E_G(V_U,W)\).

In Steps~3 and~4 we will change the colors of at most \(2g_U+2\) edges of \(E_G(U,W)\) at every
cluster \(U\) with \(g_U>0\), and of no edge at the other clusters. Indeed, we will treat \(U\) in only one of these steps, and change at most \(\lceil g_U/2\rceil+g_U+1\) edges in Step~3 or at most \(g_U+1\) edges in Step~4, as we verify at the end of each of these steps. By~\eqref{eq:mainsizes}
and~\eqref{eq:VC}, \(2g_U+2\le4g_U\le4\min\{\gamma^2d,s_U\}\le4\gamma t_U\). Hence throughout
these steps every color occurs at most
\begin{equation}\label{eq:occ}
 20\gamma^2d\text{ times on }E_G(U,W),\quad\text{and at most }10\gamma t_U
 \text{ times on }E_G(V_U,W)\text{ if }g_U>0 .
\end{equation}

\steptitle{Step 3: Using the receiver}
After Step~2 the edges between a cluster \(U\) and \(W\) are colored, but it is possible that fewer than \(g_U\) colors occur an odd number of times on them. Let \(f_U\) be the number of colors that currently occur an odd number of times on
\(E_G(U,W)\). In this step we consider the clusters \(U\) with \(g_U>0\) and fewer than
\(g_U\) stars, and we increase \(f_U\) to at least \(g_U\) for each of them. We call such a
cluster \defn{deficient} as long as \(f_U<g_U\). A candidate at a deficient cluster
\(U\) is \defn{useful} if its color is not \(0\) and occurs an even number of times on
\(E_G(U,W)\).

\smallskip\noindent\emph{Exchanging colors.} Before we use the receiver, we exchange colors between candidates at different clusters. When no further exchange is possible, every vertex of \(W\) is the center of only few useful candidates. This will allow us to choose useful candidates with distinct centers and to move them to the receiver.

\begin{figure}[!htbp]
\centering
\begin{tikzpicture}[of diagram]
\foreach \s/\n in {0/1,4/2}{
\begin{scope}[xshift=\s cm]
\draw[of region] (-.1,1.25) rectangle (2.9,2.05);\node at (2.55,1.65) {$W$};
\draw[of region] (-.1,-.4) rectangle (1.2,.4);\node at (.2,0) {$U$};
\draw[of region] (1.6,-.4) rectangle (2.9,.4);\node at (2.6,0) {$U'$};
\node[of vertex,label=above:$w$] (w\n) at (1.4,1.5) {};
\node[of vertex,label=below:$v$] (v\n) at (.8,.1) {};\node[of vertex,label=below:$v'$] (vv\n) at (2,.1) {};
\end{scope}}
\draw[of red] (w1)--(v1);\draw[of blue] (w1)--(vv1);\draw[of blue] (w2)--(v2);\draw[of red] (w2)--(vv2);
\draw[of arrow] (3.1,.8)--(3.7,.8);
\node[of panel] at (3.4,-.85) {(a) Step~3: exchanging colors};
\foreach \s/\n in {9/3,12.9/4}{
\begin{scope}[xshift=\s cm]
\draw[of region] (-.1,1.25) rectangle (2.7,2.05);\node at (2.4,1.65) {$W$};
\draw[of region] (-.1,-.4) rectangle (2.7,.4);\node at (2.4,0) {$U$};
\node[of vertex,label=above:$w$] (w\n) at (.6,1.5) {};\node[of vertex,label=above:$w'$] (ww\n) at (1.6,1.5) {};
\foreach \i in {0,...,4}{\node[of vertex] (p\n\i) at ({.2+.4*\i},.1) {};}
\foreach \i in {0,1,2}{\draw[draw=ofRegionBorder,line width=.5pt] (w\n)--(p\n\i);}\foreach \i in {2,3,4}{\draw[draw=ofRegionBorder,line width=.5pt] (ww\n)--(p\n\i);}
\end{scope}}
\node[below=1pt] at (p31) {$v$};\node[below=1pt] at (p33) {$v'$};\node[below=1pt] at (p41) {$v$};\node[below=1pt] at (p43) {$v'$};
\draw[of blue] (w3)--(p31);\draw[of edge] (ww3)--(p33);
\draw[of red] (w4)--(p41);\draw[of red] (ww4)--(p43);
\draw[of arrow] (11.9,.8)--(12.6,.8);
\node[of panel] at (12.25,-.85) {(b) Step~4: Case~2};
\end{tikzpicture}
\caption{Two of the recolorings in Steps~3 and~4. In~(a), the colors \(c\) (solid red) and \(c'\) (dashed blue) of two candidates with the center \(w\) are exchanged; both colors become odd at each of the
two clusters. In~(b), the color \(c\) (solid red) is odd at \(U\) and has degree at most one at the centers \(w\) and \(w'\) of two stars, and one edge of each star receives this color. The two former colors of these edges become odd at \(U\), and \(c\)
remains odd, because it occurs two more times. Thin gray lines are other edges of the stars.}\label{fig:recolor}
\end{figure}
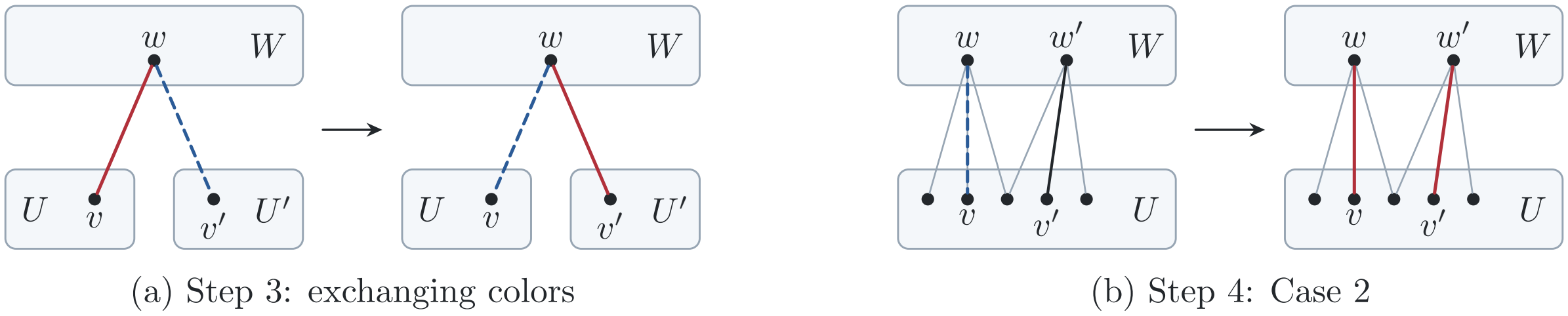

Let \(wv\) and \(wv'\) be useful candidates with
the same center \(w\) at distinct deficient clusters \(U\) and \(U'\), and suppose that their
colors \(c\) and \(c'\) are distinct. Suppose also that color \(c'\) occurs an even number of
times on \(E_G(U,W)\) and does not occur at \(v\), and that color \(c\) occurs an even number
of times on \(E_G(U',W)\) and does not occur at \(v'\). Then we exchange the colors of \(wv\)
and \(wv'\); see Figure~\ref{fig:recolor}(a). In color \(c'\), the vertex \(v\) had degree zero before the exchange, so no
cycle is created, and the same holds for color \(c\) and \(v'\). The degrees of all colors at
\(w\) are unchanged. At \(U\) and at \(U'\), both colors change from even to odd, so each of \(f_U\) and \(f_{U'}\) increases by two. Repeat such exchanges as long as possible. Each exchange in which \(U\) takes part
changes one edge at \(U\) and increases \(f_U\) by two, and \(U\) takes part only as long as \(f_U<g_U\). Hence at most \(\lceil g_U/2\rceil\) edges at \(U\) are changed. Color
\(0\) is not affected.

\smallskip\noindent\emph{The candidates that remain.} Suppose that \(U\) is still deficient when
no further exchange is possible. Discard the candidates at \(U\) that are not useful, and
those whose end in \(V_U\) has positive degree in color \(0\). By~\eqref{eq:occ}, at most
\(10\gamma t_U\) candidates at \(U\) have any given color. A candidate that is not useful has
color \(0\) or one of the fewer than \(g_U\) colors that are odd on \(E_G(U,W)\). Hence at
most \(10\gamma t_Ug_U\le10\gamma^2ds_U\) candidates are not useful. At most
\(10\gamma t_U\le10\gamma^2d\) vertices of \(V_U\) have positive degree in color \(0\), and
each of them is incident with at most \(s_U\) selected edges. Since \(\gamma\ll\theta\), at
least \(\theta^2ds_U/6000\) candidates at \(U\) remain. Here we use~\eqref{eq:candidates}, which is still valid because the exchanges do not affect color \(0\).

We next show that every vertex \(w\in W\) is the center of at most \(7\gamma d\) remaining
candidates, over all deficient clusters. Consider two remaining candidates with center \(w\).
Since they cannot be exchanged, at least one of them, say \(wv\) at the cluster \(U\), has the
property that the other candidate \(wv'\) either belongs to \(U\), or has the same color as
\(wv\), or has a color that is odd on \(E_G(U,W)\) or occurs at \(v\). For a given candidate
\(wv\), there are fewer than \(t_U\le\gamma d\) candidates of the first kind, because \(w\) is
not the center of a star at \(U\). There are at most two candidates at \(w\) of each color.
Hence there are at most \(2+2g_U+2\gamma^2d\) candidates of the other kinds,
by~\eqref{eq:mainsizes}. The total is at most \(3\gamma d\) for every candidate \(wv\), and every pair of remaining candidates with center \(w\) is counted here for at least one of its two members. Hence if \(w\) is the center of \(j\)
remaining candidates, then \(\binom j2\le3\gamma dj\), and therefore
\(j\le6\gamma d+1\le7\gamma d\).

\smallskip\noindent\emph{Moving edges to the receiver.} We choose \(g_U+1\) remaining
candidates at every deficient cluster \(U\) such that all chosen candidates have distinct centers,
and the chosen candidates at the same cluster have distinct colors and distinct ends in
\(V_U\). To do this, partition \((g_U+1)\lfloor\theta^2d/12000\rfloor\) remaining candidates at
\(U\) into \(g_U+1\) sets of size \(\lfloor\theta^2d/12000\rfloor\); there are enough candidates
because \(g_U+1\le2s_U\). Define a graph whose vertices are the candidates in these sets, over all deficient clusters, and in which two candidates in different sets are adjacent if they have
the same center, or if they belong to the same cluster and have the same color or the same end
in \(V_U\). In this graph, a candidate at \(U\) has at most \(7\gamma d\) neighbors with the same center by the previous paragraph, at most \(10\gamma t_U\) neighbors with the same color by~\eqref{eq:occ}, and at most \(\gamma^2d\) neighbors with the same end in \(V_U\) by~\eqref{eq:mainsizes}. Since \(t_U\le\gamma d\), the maximum
degree is at most \(8\gamma d\). Haxell~\cite{Haxell} proved
that if the vertex set of a graph of maximum degree at most \(r\) is partitioned into sets of
size at least \(2r\), then the graph has an independent set containing one vertex of each of
these sets. Since \(\gamma\ll\theta\), we have \(\lfloor\theta^2d/12000\rfloor\ge16\gamma d\), and
the required choice exists.

Change the color of every chosen candidate to \(0\). Before the change, each chosen center has
degree at most one in color \(0\), because the exchanges did not
affect color \(0\). The ends of the chosen candidates in the clusters have degree zero in color
\(0\). Hence the change attaches distinct isolated vertices to distinct centers, and the color class of color
\(0\) remains a linear forest. At a deficient cluster \(U\), the \(g_U+1\) chosen candidates had
distinct colors that were even on \(E_G(U,W)\), and these colors become odd. Only color \(0\)
can change from odd to even. Hence now \(f_U\ge g_U\). At most \(\lceil g_U/2\rceil+g_U+1\) edges at \(U\) have changed their color in this step, as we assumed for~\eqref{eq:occ}.

\steptitle{Step 4: Using colors of degree at most one}
It remains to obtain \(f_U\ge g_U\) for the clusters \(U\) with \(g_U>0\) and at least \(g_U\) stars. We consider these clusters one after another. At
every time during this step, each vertex \(w\in W\) has degree at most \(d=2q-1\) in the
colored graph, and every color has degree at most two at \(w\). Hence some color has degree at
most one at \(w\). We call such a color \defn{available} at \(w\).

Suppose that \(f_U<g_U\). Choose \(g_U\) distinct centers of
stars at \(U\) and one available color at each of them. Either one of the chosen colors is even on
\(E_G(U,W)\), or two centers have the same chosen color, because fewer than \(g_U\) colors are
odd on \(E_G(U,W)\).

\smallskip\noindent\emph{Case 1: a chosen color \(c\), available at the center \(w\), is even on
\(E_G(U,W)\).} Choose an edge \(wv\) of the star with center \(w\) such that its color \(c'\ne c\) is
even on \(E_G(U,W)\) and color \(c\) does not occur at \(v\). Change the color of
\(wv\) to \(c\). Both \(c\) and \(c'\) become odd on \(E_G(U,W)\).

\smallskip\noindent\emph{Case 2: a color \(c\) is odd on \(E_G(U,W)\) and available at two centers
\(w\) and \(w'\).} Choose an edge \(wv\) of the star at \(w\) and an edge \(w'v'\) of the star
at \(w'\) with \(v\ne v'\) such that the colors of these two edges are distinct, different from \(c\) and even on
\(E_G(U,W)\), and color \(c\) occurs neither at \(v\) nor at \(v'\). Change the colors of both edges to \(c\), as in Figure~\ref{fig:recolor}(b). Color \(c\) remains odd, and the two previous colors become odd.

In both cases the required edges exist. Indeed, a star at \(U\) has at least \(t_U\) edges. We
must avoid the edges whose color is \(c\) or odd on \(E_G(U,W)\). Since every color has at most two edges at the center of the star, these are at most
\(2(g_U+1)\le4\gamma t_U\) edges by~\eqref{eq:VC} and~\eqref{eq:mainsizes}. We must also avoid the edges whose
end in \(V_U\) meets color \(c\), which are at most \(10\gamma t_U\) edges by~\eqref{eq:occ}.
In Case~2 we must avoid at most three further edges at \(w'\), namely the edge \(w'v\) and the at most two edges with the color of \(wv\). In total we must avoid fewer than
\(t_U\) edges. Every recolored edge attaches a vertex of degree zero in color \(c\) to a center at
which color \(c\) has degree at most one. Hence the color class of \(c\) remains a linear forest.

Each application of Case~1 or Case~2 increases \(f_U\) by two, changes at most two
edges, and affects no other cluster. After at most \(\lceil g_U/2\rceil\) applications we have \(f_U\ge g_U\), and at most \(g_U+1\) edges at \(U\) have changed their color, as we assumed for~\eqref{eq:occ}.

\steptitle{Step 5: Coloring the remaining edges}
After Steps~3 and~4, every cluster \(U\) satisfies \(f_U\ge g_U\). We now
color the edges between different clusters, one at a time. When we color an edge \(vv'\) with
\(v\in U\) and \(v'\in U'\), we choose a color with the following properties.
\begin{enumerate}
\item It occurs neither at \(v\) nor at \(v'\).
\item It occurs fewer than \(\gamma d\) times on the currently colored edges of \(\cut_G(U)\), and also on those of \(\cut_G(U')\).
\item If at most \(h_U\) colors are odd at \(U\), then it is even at \(U\). If at most \(h_{U'}\) colors are odd at \(U'\), then it is even at \(U'\).
\end{enumerate}
Such a color exists. Indeed, at most
\(\theta d/2\) colors occur at each of \(v\) and \(v'\) by Lemma~\ref{lem:clusters}(2).
By~\eqref{eq:mainsizes}, at most \(|\cut_G(U)|/(\gamma d)\le\gamma^3d\) colors occur at least \(\gamma d\) times on
\(\cut_G(U)\), and at most \(h_U\le\gamma^2d\) colors are excluded by the parity condition at
\(U\); the same bounds hold for \(U'\). Thus at most \(\theta d+4\gamma^2d<d/2<q\) colors
are excluded.

The new edge joins two vertices of degree zero in its color, so its color class remains a linear
forest. If at most \(h_U\) colors are odd at \(U\), then the insertion increases this number by
one. If more than \(h_U\) colors are odd, then at least \(h_U\) remain odd. At the
beginning at least \(g_U\) colors are odd at \(U\), and by the definition of \(g_U\) at least \(h_U-g_U\) edges are
inserted at \(U\). Hence at least \(h_U\) colors are odd at \(U\) at the end.
By~\eqref{eq:occ} and the choice of the colors, every color occurs at most
\(\gamma d+1\le\eta d\) times on \(\cut_G(U)\).

It remains to color the edges inside the clusters. We treat the clusters one after another and
apply Theorem~\ref{thm:extend} to the graph formed by all currently colored edges and the edges
of \(G[U]\). In this graph every vertex of \(U\) has degree \(d\). By Lemma~\ref{lem:clusters}(1) and~(2)
and the choice of \(\theta\) and \(\rho\), we have \(|U|\le(1+2\theta)d\le(1+\eta)d\)
and \(\delta(G[U])\ge(1-\theta/2)d\ge(1-\eta)d\). The colors of the edges in \(\cut_G(U)\)
are not changed when we treat other clusters. Hence the hypotheses of Theorem~\ref{thm:extend}
hold for every cluster, and we obtain a partition of \(E(G)\) into \(q\) linear forests. This
completes the proof of Theorem~\ref{thm:main}.\hfill\(\square\)

\section{Preliminary results}\label{sec:prob}

It remains to prove Theorems~\ref{thm:ext} and~\ref{thm:extend}. This section collects tools for these proofs. The proof of Theorem~\ref{thm:extend} in Section~\ref{sec:layouts} uses only Lemma~\ref{lem:bijection} and Hall's theorem from Subsection~\ref{subsec:basic}. All other results of this section serve the proof of Theorem~\ref{thm:ext} in Sections~\ref{sec:extproof} and~\ref{sec:ranks}--\ref{sec:opening}. A reader may skip the section at first and return to a result when it is used. The results of Subsections~\ref{subsec:conc} and~\ref{subsec:local} are used throughout the proof of Theorem~\ref{thm:ext}, and the other subsections say where their results are needed.

Subsection~\ref{subsec:conc} states inequalities from probability theory, and
Subsection~\ref{subsec:local} proves a form of the Lov\'asz Local Lemma for sums of random
variables. Subsection~\ref{subsec:basic} contains facts about matchings, girth and connected sets. Subsections~\ref{subsec:signlemma} and~\ref{subsec:arcs} contain two balancing results, one for signs on the edges of a
multigraph and one for real numbers on the arcs of a digraph. Subsections~\ref{subsec:cuts} and~\ref{subsec:sampling} show how to control all
edge cuts of a bipartite graph when its vertex set is replaced by a random selection.

\subsection{Concentration}\label{subsec:conc}

We often have to show that a random variable is close to its expectation with very large probability. For this purpose we use the following known results, which are called \defn{concentration inequalities}. The first one applies to functions of independent random variables.

\Needspace{8\baselineskip}
\begin{lemma}[Bounded differences~{\cite{Hoeffding,McDiarmid}}]\label{lem:bdiff}
Let \(Z_1,\ldots,Z_n\) be independent random variables with finite ranges, and let \(X\) be a real function of them. Let \(a_1,\ldots,a_n\) be nonnegative numbers such that, for every \(i\in[n]\), changing only \(Z_i\) changes \(X\) by at most \(a_i\). Assume \(\sum_{i=1}^na_i^2>0\). Then, for every \(t>0\),
\[
 \Pr\bigl(|X-\mathbb EX|\ge t\bigr)\le2\exp\Bigl(-\frac{2t^2}{\sum_{i=1}^na_i^2}\Bigr).
\]
\end{lemma}

We call \(a_i\) the \defn{influence} of \(Z_i\) on \(X\). The lemma is useful if the sum of the squares of the influences is small compared with \(t^2\).

In Subsection~\ref{subsec:initial} we give distinct random labels to the vertices of a set. The labels of different vertices are then not independent, so Lemma~\ref{lem:bdiff} does not apply. We use instead the following analogue for a uniformly random bijection, in which changing one variable is replaced by exchanging two values.

\Needspace{8\baselineskip}
\begin{lemma}[Bounded differences for random bijections~{\cite[Section~3.2]{McDiarmidC}}]\label{lem:bijection}
Let \(S\) and \(S'\) be sets of the same finite size \(n\ge1\), let \(\sigma\) be a uniformly random bijection from \(S\) to \(S'\), and let \(X\) be a real function of \(\sigma\). Let \(a>0\), and suppose that exchanging the values of \(\sigma\) at any two elements of \(S\) changes \(X\) by at most \(a\). Then, for every \(t>0\),
\[
 \Pr\bigl(|X-\mathbb EX|\ge t\bigr)\le2\exp\Bigl(-\frac{2t^2}{na^2}\Bigr).
\]
\end{lemma}

If the independent random variables take only the values \(0\) and \(1\), and each of them is equal to \(1\) only with small probability, then the next inequality is often much stronger than Lemma~\ref{lem:bdiff}. We use it in Subsection~\ref{subsec:ranksproof}.

\Needspace{8\baselineskip}
\begin{lemma}[Bounded differences for \(0\)--\(1\) variables~{\cite[Theorem~3.8]{McDiarmidC}}]\label{lem:rare}
Let \(Z_1,\ldots,Z_n\) be independent random variables with values in \(\{0,1\}\), each of which is equal to \(1\) with probability at most \(p\), and let \(X\) be a real function of them. Let \(a>0\), and suppose that, for every \(i\in[n]\), changing only \(Z_i\) changes \(X\) by at most \(a\). Then, for every \(t>0\),
\[
 \Pr\bigl(|X-\mathbb EX|\ge t\bigr)\le2\exp\Bigl(-\frac{t^2}{2(npa^2+at/3)}\Bigr).
\]
\end{lemma}

Finally, we need the Chernoff bounds for sums of independent random variables and for random subsets.

\Needspace{8\baselineskip}
\begin{lemma}[Chernoff bounds~{\cite{Chernoff,Hoeffding,McDiarmidC}}]\label{lem:chernoff}
Let \(X\) be a sum of independent random variables with values in \([0,1]\), or let \(X=|S\cap S'|\), where \(S\) is a subset of a finite set and \(S'\) is a uniformly random subset of given size of the same finite set. Let \(\mu=\mathbb EX\). Then, for every \(t>0\) and every real number \(s>\mu\),
\[
 \Pr\bigl(|X-\mu|\ge t\bigr)\le2\exp\Bigl(-\frac{t^2}{2\mu+t}\Bigr)\qquad\text{and}\qquad\Pr(X\ge s)\le\Bigl(\frac{\mathrm e\mu}s\Bigr)^s .
\]
\end{lemma}

For sums of independent random variables these bounds follow from~\cite[Theorem~2.3]{McDiarmidC}, and by a theorem of Hoeffding~\cite[Theorem~4]{Hoeffding} they also hold for random subsets.

\subsection{A local lemma for sums}\label{subsec:local}

We often have to satisfy many requirements at once, each depending on only a few of many independent random inputs. In some cases a requirement bounds a sum of many terms that depend on different sets
of random inputs. The next lemma treats the terms of such a sum separately. The \defn{indicator variable} of an event is \(1\) if the event occurs and \(0\) otherwise. If every sum consists of a single indicator variable, then the lemma is the usual Lov\'asz Local Lemma~\cite{EL}, which gives an outcome for which none of the events occurs. We need the more general form only in Subsection~\ref{subsec:flexible}.

\Needspace{10\baselineskip}
\begin{lemma}\label{lem:local}
Let \(X_1,\ldots,X_r\) be nonnegative random variables, each a function of some of finitely many
independent random inputs, and let \([r]\) be partitioned into sets \(I_1,\ldots,I_s\).
Call distinct \(i,j\in[r]\) adjacent if they lie in the same set \(I_k\) or if \(X_i\) and
\(X_j\) depend on a common input. Suppose that there are numbers \(\beta_1,\ldots,\beta_r\in[0,1)\)
such that
\[
 \mathbb EX_j\le\beta_j\prod_{i\text{ adjacent to }j}(1-\beta_i)\qquad\text{for every }j\in[r].
\]
Then some outcome satisfies \(\sum_{j\in I_k}X_j<1\) for every \(k\in[s]\).
\end{lemma}

\begin{proof}
We remove the variables one at a time and use induction on their number.
For \(I\subseteq[r]\), let
\[
 f(I)=\mathbb E\prod_{k=1}^s\Bigl(1-\sum_{j\in I\cap I_k}X_j\Bigr)^+ .
\]
If \(f([r])>0\), then all factors in this product for \(I=[r]\) are positive for some outcome, and this outcome has the required property. Hence it suffices to prove that \(f([r])>0\). We show by induction on \(|I|\) that
\(f(I)\ge(1-\beta_j)f(I\setminus\{j\})\) for every \(j\in I\). Since \(f(\emptyset)=1\), this gives
\(f([r])\ge\prod_{j\in[r]}(1-\beta_j)>0\).

Let \(j\in I\cap I_k\), and let \(I'\) be the set of elements of \(I\setminus\{j\}\) that are not
adjacent to \(j\). The set \(I'\) is disjoint from \(I_k\). Removing \(j\) from \(I\) increases the
\(k\)th factor by at most \(X_j\) and does not change the other factors. All factors lie in
\([0,1]\), and removing the indices adjacent to \(j\) from the other factors does not decrease them.
Since \(X_j\) is independent of \((X_i)_{i\in I'}\), we obtain
\[
 f(I\setminus\{j\})-f(I)\le\mathbb E\Bigl[X_j\prod_{\ell\ne k}\Bigl(1-\sum_{i\in I'\cap I_\ell}X_i\Bigr)^+\Bigr]
 =(\mathbb EX_j)\,f(I').
\]
By the induction hypothesis, adding the elements of \((I\setminus\{j\})\setminus I'\) to \(I'\) one
at a time gives \(f(I\setminus\{j\})\ge f(I')\prod_{i\text{ adjacent to }j}(1-\beta_i)\). Combining this with the hypothesis on \(\mathbb EX_j\), we obtain
\((\mathbb EX_j)f(I')\le\beta_jf(I\setminus\{j\})\), and hence
\(f(I)\ge(1-\beta_j)f(I\setminus\{j\})\).
\end{proof}

We use Lemma~\ref{lem:local} with the following conventions. We call \(\beta_j\) the \defn{weight}
of \(X_j\). If all weights are at most \(1/2\), then
\(\prod_i(1-\beta_i)\ge\exp(-2\sum_i\beta_i)\). In particular, suppose that every \(X_j\) is the indicator variable of
an event with probability at most \(p_j\), where \(0<p_j\le1/4\). If for every \(j\) the sum of \(2p_i\) over all \(i\) adjacent to \(j\) is at
most \(1/4\), then the weights \(2p_j\) satisfy the hypothesis. If the bounds \(p_j\) on the probabilities are very small and an event is adjacent to very many others, then we use the larger weights \(\sqrt{p_j}\) instead. If all weights are at most \(1/2\), then they satisfy the hypothesis for an event of probability at most \(p_j\) as soon as
\begin{equation}\label{eq:rootweights}
 \sum_{i\text{ adjacent to }j}\beta_i\le\frac14\log\frac1{p_j}\qquad\text{and}\qquad\beta_j\ge\sqrt{p_j},
\end{equation}
because then \(\beta_j\prod_i(1-\beta_i)\ge\sqrt{p_j}\exp(-2\sum_i\beta_i)\ge p_j\), where \(i\) runs over the indices adjacent to \(j\). We call an event that we want to avoid
a \defn{bad event}. To bound the sum of the weights of the events adjacent to a given one, we bound
for every random input the sum of the weights of the events that depend on it. When several experiments are carried out one after another, we
condition on all earlier choices.

\subsection{Matchings, girth and connected sets}\label{subsec:basic}

We use two classical theorems in the following forms. By Hall's theorem~\cite{Hall}, a bipartite graph with parts \(A\) and \(B\) of
equal size has a perfect matching if and only if every set \(S\subseteq A\) has at least \(|S|\) neighbors; we refer to this condition as \defn{Hall's condition}. By Vizing's
theorem~\cite{Vizing}, every graph \(G\) has an edge coloring with \(\Delta(G)+1\) colors in which every color class is a matching. Such a coloring is called a \defn{proper edge coloring}; we use it only in Subsection~\ref{subsec:host}.

The next lemma contains three elementary facts. In Sections~\ref{sec:step2} and~\ref{sec:step4} we use~(1) and~(2) to show that a graph with large girth and many edges has many vertices. We use~(3) to count connected sets when we apply Lemma~\ref{lem:local} in Subsections~\ref{subsec:pools}, \ref{subsec:tests}, \ref{subsec:reserve} and~\ref{subsec:triples}. In a multigraph, loops and pairs of parallel edges are cycles of length one and two, respectively. A set of vertices
of a graph is \defn{connected} if it is nonempty and induces a connected subgraph.

\Needspace{9\baselineskip}
\begin{lemma}\label{lem:basic}
Let \(r\) and \(s\) be positive integers.
\begin{enumerate}
\item Every multigraph with \(n\ge1\) vertices and more than \(rn\) edges has a nonempty subgraph with minimum degree at least \(r+1\).
\item Every nonempty multigraph with minimum degree at least \(r+1\) and girth greater than \(2s\) has more than \(r^s\) vertices.
\item If \(r\ge2\), then every vertex of a graph with maximum degree at most \(r\) lies in at most \(r^{2s}\) connected sets with at most \(s\) vertices.
\end{enumerate}
\end{lemma}

\begin{proof}
For~(1), delete vertices of degree at most \(r\) as long as possible. This removes at most \(rn\) edges, so the remaining graph is nonempty.

For~(2), fix a vertex \(v\), and consider the walks of length \(s\) that start at \(v\) and never use the same edge twice in succession. There are at least
\((r+1)r^{s-1}>r^s\) of them. Their last vertices are distinct, because the union of two such walks with the same last vertex would contain a cycle of length at most \(2s\).

For~(3), let \(S\) be a connected set with at most \(s\) vertices that contains the vertex \(v\). If \(|S|\ge2\), then a closed walk from \(v\) around a spanning tree of the subgraph
induced by \(S\) has length \(2(|S|-1)\), and by going back and forth along one edge as often as necessary we obtain a closed walk of length \(2(s-1)\) with vertex set \(S\). Hence there are at most
\(r^{2(s-1)}+1\le r^{2s}\) such sets.
\end{proof}

\subsection{Signs on the edges of a multigraph}\label{subsec:signlemma}

In Section~\ref{sec:step2} we repeatedly divide the edges of a multigraph into two classes such that the division is balanced at every vertex. We describe the division by a sign for every edge. Some vertices are incident with two kinds of edges, which represent the two sides of a bipartite graph, and at these vertices each class should contain equally many edges of both kinds. For this purpose, every end of an edge has a coefficient \(1\) or \(-1\), and the edges of the second kind have the coefficient \(-1\) at such a vertex.

Let \(\Gamma\) be a finite multigraph, possibly with loops, in which each of the two ends of every edge has a
\defn{coefficient} in \(\{1,-1\}\). Some vertices of degree one are called \defn{free leaves}, and all other vertices have even degree and
are called \defn{constrained}. The coefficient at a free leaf has no influence on the results below. If it is not specified, then we let it be opposite to the coefficient at the other end of the edge. For a choice of signs \(s_e\in\{1,-1\}\) for all edges, the \defn{contribution} of an end is its
coefficient multiplied by \(s_e\), and the \defn{sum} at a vertex is the sum of the contributions of all ends at this vertex. We want the
sum to be zero at every constrained vertex. The \defn{factor} of an edge whose ends have coefficients \(a\) and \(a'\) is \(-aa'\). Thus the factor is \(1\) if the two coefficients are opposite, and then the edge contributes opposite numbers at its two ends. The factor is \(-1\) if the two coefficients are equal, and then the edge contributes the same number at both ends. If all
factors equal \(1\), then we call the coefficients \defn{directed}.

The next lemma gives signs for which the sums are zero, with at most one exceptional vertex in every component. Its last part allows us to choose the signs at random: we can reverse the signs along each of the walks independently without disturbing the balance, and every walk affects only few edges at each vertex.

\Needspace{12\baselineskip}
\begin{lemma}\label{lem:signs}
Let \(\Gamma\) be a finite multigraph with coefficients, free leaves and constrained vertices as above, and let \(D\) be a component of \(\Gamma\).
\begin{enumerate}
\item If \(D\) contains a free leaf, or if the product of the factors of all edges of \(D\) is \(1\), then there are signs such that the sum
at every constrained vertex of \(D\) is zero.
\item Otherwise, for every vertex \(u\) of \(D\) there are signs such that the sum at \(u\) is \(2\) or \(-2\), and the sum at every other
vertex of \(D\) is zero.
\end{enumerate}
In both cases \(E(D)\) has a partition into walks, each of which leaves every vertex at most twice, such that the following holds. If we reverse the signs of all edges of some of these walks, then every sum that was zero remains zero, and the sum at \(u\) in~\textup{(2)} is still \(2\) or \(-2\).
\end{lemma}

\begin{proof}
We choose the signs along Euler circuits of \(D\).

Suppose first that \(D\) contains free leaves. Their number is even, because all other vertices of \(D\) have even degree. Identify all free leaves of \(D\) with one new vertex, take an Euler circuit of the resulting
graph, and divide it at the new vertex into trails whose ends are free leaves. Choose the sign of the first edge of each trail arbitrarily and determine the
other signs along the trail such that, at every visit to a constrained vertex, the contributions of the arriving end and of the
departing end cancel.

If \(D\) has no free leaf, then let \(u\) be any vertex of \(D\), take an Euler circuit starting at \(u\), and determine the signs along the circuit in the same way. If a departing end contributes \(\sigma\in\{1,-1\}\), then the arriving end of the same edge contributes \(-\sigma\) times the factor of this edge, and the next departing end contributes
\(\sigma\) times this factor. Hence the contributions also cancel at the final return to \(u\) if and only if the product of the factors is \(1\). If
the product is \(-1\), then the last arriving end at \(u\) and the first departing end contribute the same value, and the sum at \(u\) is \(\pm2\).

We obtain a partition of \(E(D)\) into closed or open walks. Suppose that such a walk leaves some vertex twice with the same contribution. The portion of the walk between
these two departures begins with a contribution \(\sigma\) at this vertex and ends with the contribution \(-\sigma\), so it is a closed walk in which all
contributions cancel. Remove this portion from the walk, let it be a walk of its own in the partition, and let the original walk continue with the second departure. At this visit the contributions still
cancel. Repeat this until every walk leaves every vertex at most once with each of the two possible contributions. If we add the contributions of all edges of a walk at a vertex, then we obtain zero, except that in~(2) we obtain \(2\) or \(-2\) for one of the walks at \(u\). Reversing all signs of a walk changes the signs of these numbers.
\end{proof}

\subsection{Rounding values on arcs}\label{subsec:arcs}

The next lemma concerns real numbers on the arcs of a digraph such that, at every vertex, the difference between the sum on the leaving arcs and the sum on the arriving arcs is an integer. It states that these numbers can be rounded to integers without changing any of these differences. This is well known in the theory of network flows, and we use it in Subsections~\ref{subsec:roundsplit} and~\ref{subsec:remainder}. We derive from it a way to make many choices without choosing elements of the same kind too often, which we use in Subsections~\ref{subsec:rounding} and~\ref{subsec:separate}.

\Needspace{6\baselineskip}
\begin{lemma}\label{lem:rounding}
Let \(f\) be a real function on the arcs of a finite digraph, possibly with loops and parallel arcs, such that at every vertex the sum of the values on the leaving arcs minus the sum of the values on the arriving arcs is an integer. Then there is an integer function \(f'\) on the arcs with the same differences at all vertices such that \(f'(e)\in\{\lfloor f(e)\rfloor,\lceil f(e)\rceil\}\) for every arc \(e\).
\end{lemma}

\begin{proof}
We change the values along cycles until all of them are integers.

Consider the arcs with nonintegral values. If a vertex is incident with an end of such an arc, then it is incident with at least two ends of such arcs, because the difference at this vertex is an integer. Hence if there are such arcs, then some of them form a cycle when we ignore their directions. Add a number \(\alpha\) to the values on
the arcs of the cycle that agree with a fixed traversal, and subtract \(\alpha\) from the values on the other arcs of the cycle. This does not change the differences at the vertices. Increase \(\alpha\) from zero until one more
value on the cycle becomes an integer. Then no value has passed an integer, and fewer values are nonintegral than before. We repeat this until all values are integers. A value that is an integer is not changed again. Hence at the end every value is the floor or the ceiling of the original value.
\end{proof}

\Needspace{8\baselineskip}
\begin{lemma}[Balanced choice]\label{lem:choice}
Let \(S_1,\ldots,S_m\) be disjoint finite sets, each with a probability distribution, and let \(S_1\cup\cdots\cup S_m\) be partitioned into sets
\(Y_1,\ldots,Y_s\). For \(j\in[s]\), let \(\mu_j\) be the sum of the probabilities of the elements of \(Y_j\). Then one can choose one element from
each of the sets \(S_1,\ldots,S_m\) such that at most \(\lceil\mu_j\rceil\) elements of \(Y_j\) are chosen for every \(j\in[s]\).
\end{lemma}

\begin{proof}
We describe the choice by a digraph and round the values on its arcs. The vertices of the digraph are the sets \(S_1,\ldots,S_m\), their elements, the sets \(Y_1,\ldots,Y_s\) and two further vertices \(x\) and \(y\). The arcs and their values are the following.
\begin{enumerate}
\item An arc from \(x\) to every set \(S_i\), with the value \(1\).
\item An arc from every set \(S_i\) to each of its elements, and an arc from this element to the set \(Y_j\) that contains it. Both arcs have the probability of the element as their value.
\item An arc from every set \(Y_j\) to \(y\), with the value \(\mu_j\).
\end{enumerate}
At every vertex other than \(x\) and \(y\), the sum on the leaving arcs equals the sum on the arriving arcs. The sum on the arcs leaving \(x\) and the sum on the arcs arriving at \(y\) are both equal to \(m\). Hence Lemma~\ref{lem:rounding} applies. After the rounding, the arc from \(x\) to \(S_i\) still has the value \(1\), so exactly one of the arcs leaving \(S_i\) has the value \(1\) and the others have the value \(0\). We choose the element to which this arc leads. Then the number of chosen elements of \(Y_j\) is the value on the arc from \(Y_j\) to \(y\), which is at most \(\lceil\mu_j\rceil\).
\end{proof}

\subsection{Edge cuts after a change of the vertex set}\label{subsec:cuts}

In Section~\ref{sec:step4} we join many paths into one cycle by means of a directed Hamilton cycle. Lemma~\ref{lem:directed} provides such a cycle if every edge cut of a certain bipartite graph is large. This graph arises from a given bipartite graph when we select vertices on both sides, and sometimes take two copies of a vertex. We therefore need a lower bound for every edge cut after such a change of the vertex set. There are too many edge
cuts to treat them one by one. Instead, we fix the division of one side. Then every vertex on the
other side can be assigned independently to the part in which it contributes less to the cut. This reduces the
question to linear functions of the selected vertices, and Subsection~\ref{subsec:sampling} shows that
few such functions suffice.

We use weights on vertices and edges, and we call the weight of a vertex its \defn{mass}. Let \(\mathbf W=(W_{uv})\) be a matrix with nonnegative entries whose rows \(u\) and
columns \(v\) are indexed by two finite sets. A \defn{weighted copy} of \(\mathbf W\) is a weighted bipartite
graph in which every left vertex is assigned a row and a positive mass, every right vertex is assigned a
column and a positive mass, and the edge joining a left vertex of mass \(\alpha\) in row \(u\) to a right
vertex of mass \(\beta\) in column \(v\) has weight \(\alpha W_{uv}\beta\). A row or a column may be
assigned to several vertices or to none. Let \(\alpha_u\) and \(\beta_v\) denote the total masses in row
\(u\) and in column \(v\). The weighted degree of a vertex is the sum of the weights of its edges. A \defn{cut} of a weighted bipartite graph is a partition of its vertex set into two nonempty sets, and the weight of the cut is the total weight of the edges joining the two sets. The
\defn{cut ratio} of the graph is the minimum, over all cuts, of the weight of the cut divided by the smaller of the total masses of the two sets. If all masses and all edge weights are equal to one, then this is the usual edge expansion, that is, the least ratio between the number of edges leaving a set of vertices and the number of vertices in the smaller of the two parts.

Fix a set \(S\) of right vertices, and consider all cuts that divide the right vertices into \(S\) and its complement. If we look for the smallest weight of such a cut, then we can decide for every left vertex separately on which side it lies, and this decision depends only on the total weight of its edges to \(S\). The following quantities describe these weights and the resulting minimum. Let \(s_v\) be the total mass of the vertices of \(S\) in column
\(v\), and let
\begin{equation}\label{eq:ydef}
 b_S=\sum_vs_v,\qquad \eta_u=\sum_vW_{uv}s_v,\qquad \varphi(\eta)=\min\{3,\max\{0,2\eta-1\}\}.
\end{equation}
Thus \(\eta_u\) is the total weight of the edges from a left vertex in row \(u\) to \(S\), divided by the mass
of this vertex. The function \(\varphi\) agrees with \((2\eta-1)^+\) for \(0\le \eta\le2\), the only range that
matters in the proof below, and it is bounded. It satisfies \(0\le \varphi(\eta)\le2\eta\) and \(|\varphi(\eta)-\varphi(\eta')|\le2|\eta-\eta'|\) for
\(\eta,\eta'\ge0\).

Suppose that the weighted degree of every vertex is close to its mass. We will see that the smallest weight of a cut that divides the right vertices into \(S\) and its complement is then close to \(b_S-\sum_u\alpha_u\varphi(\eta_u)\). Hence if we change the left vertices, then the cut ratio remains large as long as the sums \(\sum_u\alpha_u\varphi(\eta_u)\) change only little. The next lemma makes this precise.

\Needspace{12\baselineskip}
\begin{lemma}[Changing one side]\label{lem:cut}
Let \(0<\gamma\le1\) and \(\varepsilon_1,\varepsilon_2\ge0\) with \(12\varepsilon_1+\varepsilon_2\le\gamma/2\). Let
\(\Gamma\) and \(\Gamma'\) be weighted copies of the same matrix \(\mathbf W\) that have the same right vertices, with the same columns
and masses, and let \(\alpha_u\) and \(\alpha'_u\) be their total left masses in row \(u\). Suppose
that in both graphs the weighted degree of every vertex lies between \(1-\varepsilon_1\) and \(1+\varepsilon_1\)
times its mass, and that
\begin{equation}\label{eq:cutchange}
 \Bigl|\sum_u(\alpha'_u-\alpha_u)\varphi(\eta_u)\Bigr|\le\varepsilon_2b_S\qquad\text{for every set \(S\) of right vertices,}
\end{equation}
where \(b_S\), \(\eta_u\) and \(\varphi\) are defined as in~\eqref{eq:ydef}. If the cut ratio of \(\Gamma\) is at least \(\gamma\), then the cut ratio of \(\Gamma'\) is at least
\(\gamma/8\).
\end{lemma}

\begin{proof}
For a fixed division of the right vertices, we determine the division of the left vertices that minimizes the
weight of the cut, and we compare the two graphs.

Consider a partition of the vertex set of \(\Gamma'\) into two nonempty parts, and let \(S\) be the set
of right vertices in one part, chosen so that \(b_S\) is at most half the total mass of the right vertices. We
first compute the least possible weight of a cut whose division of the right vertices is \(S\) and its
complement. Let \(d_u=\sum_vW_{uv}\beta_v\), which is the weighted degree of a left vertex in row \(u\) divided
by its mass. A left vertex in row \(u\) of mass \(\alpha\) contributes at least
\(\alpha\min\{\eta_u,d_u-\eta_u\}\) to the cut, and this value is attained if it is placed in the better part. In
\(\Gamma\) the minimum is therefore
\begin{equation}\label{eq:mincut}
 \sum_u\alpha_u\min\{\eta_u,d_u-\eta_u\}=\sum_u\alpha_u\eta_u-\sum_u\alpha_u(2\eta_u-d_u)^+ .
\end{equation}
The first sum on the right-hand side is the total weighted degree of the vertices in \(S\), so it differs from \(b_S\) by at most
\(\varepsilon_1b_S\). In the second sum we replace \(d_u\) by \(1\). In every row with \(\alpha_u>0\) we have
\(\eta_u\le d_u\le1+\varepsilon_1\), so \(2\eta_u-1\le3\) and \((2\eta_u-1)^+=\varphi(\eta_u)\). The two terms
\((2\eta_u-d_u)^+\) and \(\varphi(\eta_u)\) differ by at most \(|d_u-1|\le\varepsilon_1\), and both are zero if \(\eta_u\le1/4\).
Hence the replacement changes the sum by at most
\(\varepsilon_1\sum_{u:\eta_u>1/4}\alpha_u\le4\varepsilon_1\sum_u\alpha_u\eta_u\le5\varepsilon_1b_S\). Thus the quantity
in~\eqref{eq:mincut} equals \(b_S-\sum_u\alpha_u\varphi(\eta_u)\) with an error of at most \(6\varepsilon_1b_S\). The same
computation applies to \(\Gamma'\) with \(\alpha'_u\) in place of \(\alpha_u\).

In \(\Gamma\), both parts of every cut with this division of the right side have mass at least \(b_S\), so
the quantity in~\eqref{eq:mincut} is at least \(\gamma b_S\); this is trivial if \(S=\emptyset\). The two approximations for \(\Gamma\) and for \(\Gamma'\) have an error of at most \(6\varepsilon_1b_S\) each. Hence by
\eqref{eq:cutchange}, every cut of \(\Gamma'\) with this division of the right side has weight at least
\begin{equation}\label{eq:newcut}
 (\gamma-12\varepsilon_1-\varepsilon_2)b_S\ge\gamma b_S/2 .
\end{equation}

Return to the given partition of the vertex set of \(\Gamma'\), and let \(a\) be the total mass of the left
vertices in the part whose set of right vertices is \(S\). If \(a\le3b_S\), then this part has mass at most \(4b_S\),
and~\eqref{eq:newcut} shows that the ratio is at least \(\gamma/8\). Suppose that \(a>3b_S\). The total weighted
degree of the left vertices in this part is at least \((1-\varepsilon_1)a\), and the edges from them to \(S\) have
total weight at most \((1+\varepsilon_1)b_S\). Since \(\varepsilon_1\le1/24\), the weight of the cut is at least
\[
 (1-\varepsilon_1)a-(1+\varepsilon_1)b_S\ge\frac{a+b_S}3 ,
\]
and the ratio is at least \(1/3\ge\gamma/8\).
\end{proof}

To apply Lemma~\ref{lem:cut}, we have to verify condition~\eqref{eq:cutchange}. If \(\xi_u\) are fixed numbers with \(\sum_u|\xi_u|W_{uv}\le\varepsilon\) for every column \(v\), then
\(\varphi(\eta)\le2\eta\) gives
\begin{equation}\label{eq:determ}
 \Bigl|\sum_u\xi_u\varphi(\eta_u)\Bigr|\le2\sum_u|\xi_u|\sum_vW_{uv}s_v\le2\varepsilon b_S
 \qquad\text{for every }S .
\end{equation}
Hence small deterministic changes of the masses are easy to control. For random changes we need the next
subsection.

\subsection{Reducing all edge cuts to few linear tests}\label{subsec:sampling}

The quantities \(\eta_u\) in~\eqref{eq:ydef} depend on \(S\), and there are too many sets \(S\) for a \defn{union bound}, that is, for bounding the probability that some requirement fails by the sum of the probabilities of failure.
We approximate the vector \((\eta_u)\) by a scaled sum of a few random columns of \(\mathbf W\). Then the number of tests
depends only on the number of sampled columns. We use this method in Subsections~\ref{subsec:tests}, \ref{sec:directed} and~\ref{sec:joining}.

\Needspace{8\baselineskip}
\begin{lemma}\label{lem:sample}
Let \(r\) be a sufficiently large number, let \(t\ge r^{100}\), and let \(\mathbf W\) be a matrix with nonnegative entries, at most \(\mathrm e^r\) rows and at most \(\mathrm e^r\) columns, in which every
column sum is at most \(r\) and every entry is at most \(r/t\). Then for every positive integer \(k\) there is a set
\(\mathcal C_k\) of at most \(\exp(2rk)\) vectors \((\gamma_u)\) with entries in \([0,3]\), each of which has at most \(2rk\sqrt t\) nonzero entries,
such that the following holds for every positive integer \(m\) and every vector \((\xi_u)\) with entries in \([-r,r]\). If
\begin{equation}\label{eq:sampletest}
 \Bigl|\sum_u\gamma_u\xi_u\Bigr|\le r^{-6}k\sqrt t\qquad\text{for every \(k\in[m]\) and every }(\gamma_u)\in\mathcal C_k ,
\end{equation}
then, with \(b_S\), \(\eta_u\) and \(\varphi\) defined as in~\eqref{eq:ydef}, all nonnegative numbers \(s_v\) with \(b_S\le m\sqrt t\) satisfy
\[
 \Bigl|\sum_u\xi_u\varphi(\eta_u)\Bigr|\le2r^{-5}b_S .
\]
\end{lemma}

\begin{proof}
We choose \(k\) columns at random with probabilities proportional to the numbers \(s_v\), and we show that the scaled sum
of these columns is close to the vector \((\eta_u)\).

For a sequence of \(k\) columns, in which repetitions and an additional zero column are allowed, let \(X\) be
\(\sqrt t\) times the sum of these columns, and let \(\mathcal C_k\) consist of the vectors \((\varphi(X_u))\) for all
such sequences. There are at most \((1+\mathrm e^r)^k\le\exp(2rk)\) sequences. Since \(\varphi(X_u)>0\) only if
\(X_u>1/2\), and \(\sum_uX_u\le rk\sqrt t\), each vector has at most \(2rk\sqrt t\) nonzero entries.

Now let \(s_v\) be given. If \(b_S<\sqrt t\), then \(\eta_u\le(r/t)b_S<r/\sqrt t<1/2\), so \(\varphi(\eta_u)=0\) for every
\(u\), and there is nothing to prove. Otherwise let \(k\) be the least integer with \(k\sqrt t\ge b_S\).
Then \(k\le m\) and \(k\sqrt t\le b_S+\sqrt t\le2b_S\). Choose \(k\) columns independently, choosing column
\(v\) with probability \(s_v/(k\sqrt t)\) and the zero column with the remaining probability. For the resulting vector
\(X\) we have \(\mathbb EX_u=\sqrt t\cdot k\sum_vW_{uv}s_v/(k\sqrt t)=\eta_u\). The sum of the squares of the entries of one column
is at most \((r/t)\cdot r=r^2/t\). Adding variances, we obtain
\[
 \mathbb E\sum_u(X_u-\eta_u)^2\le t\cdot k\cdot\frac{r^2}t=r^2k .
\]
Fix an outcome for which the sum is at most this value. At most \(2rk\sqrt t\) entries of \((\varphi(X_u))\) and at most
\(2\sum_u\eta_u\le2rk\sqrt t\) entries of \((\varphi(\eta_u))\) are nonzero. By the Cauchy--Schwarz inequality and
\(|\varphi(X_u)-\varphi(\eta_u)|\le2|X_u-\eta_u|\),
\[
 \Bigl|\sum_u\xi_u\bigl(\varphi(X_u)-\varphi(\eta_u)\bigr)\Bigr|\le2r\sqrt{4rk\sqrt t}\,\sqrt{r^2k}
 =4r^{5/2}k\,t^{1/4}\le r^{-6}k\sqrt t ,
\]
because \(t^{1/4}\ge r^{25}\). Together with~\eqref{eq:sampletest} for the vector \((\varphi(X_u))\), this gives
\(\bigl|\sum_u\xi_u\varphi(\eta_u)\bigr|\le2r^{-6}k\sqrt t\le4r^{-6}b_S\le2r^{-5}b_S\).
\end{proof}

\smallskip\noindent\emph{Cut tests.} Let \(\mathbf W\), \(r\) and \(t\) be as in Lemma~\ref{lem:sample}, and let \(m\) be a positive integer. The \defn{cut tests} for \(\mathbf W\) with \defn{range} \(m\), applied to a vector \((\xi_u)\), are the inequalities~\eqref{eq:sampletest} for all \(k\in[m]\). In every application we specify \(r\), \(t\) and the range. If \((\xi_u)\) is a sum of at most
\(r\) vectors with entries in \([-r,r]\) that satisfy the cut tests with range \(m\), then Lemma~\ref{lem:sample} gives
\begin{equation}\label{eq:cutsum}
 \Bigl|\sum_u\xi_u\varphi(\eta_u)\Bigr|\le2r^{-4}b_S\qquad\text{for every \(S\) with }b_S\le m\sqrt t .
\end{equation}

We verify cut tests by means of concentration inequalities. In the applications, \(\xi_u\) is a random change of the total mass in row \(u\). Let \((\xi_u)\) be random with
\(\mathbb E\xi_u=0\) for every \(u\), and suppose that Lemma~\ref{lem:bdiff} applies to every sum
\(\sum_u\gamma_u\xi_u\) with \((\gamma_u)\in\mathcal C_k\), where the sum of the squares of the influences is at most \(r^{10}k\sqrt t\). Such a bound is possible because every vector in \(\mathcal C_k\) has at most \(2rk\sqrt t\) nonzero entries. Then the test
in~\eqref{eq:sampletest} for this vector fails with probability at most \(2\exp(-2k\sqrt t/r^{22})\). Since
\(\sqrt t/r^{22}\ge r^{28}\), even the square roots of these bounds, which will serve as weights in Lemma~\ref{lem:local}, have a small sum over all tests:
\begin{equation}\label{eq:cutfailure}
 \sum_{k\ge1}\exp(2rk)\sqrt2\exp\Bigl(-\frac{k\sqrt t}{r^{22}}\Bigr)
 \le\exp\Bigl(-\frac{\sqrt t}{2r^{22}}\Bigr)\qquad\text{for large \(r\)} .
\end{equation}

\section[Proof of Theorem~\ref*{thm:ext}]{Proof of Theorem~\ref{thm:ext}}\label{sec:extproof}

In this section we state two theorems and deduce Theorem~\ref{thm:ext} from them. The first one is proved in Section~\ref{sec:ranks}, and the second one in Sections~\ref{sec:outline}--\ref{sec:opening}. The coloring that we construct first is not yet the required one, because some of its color classes may contain cycles. More precisely, by Theorem~\ref{thm:budget} we can color the edges such that one color class, the receiver, is a
linear forest, and every other color class has maximum degree at most two, so that its components are paths and cycles. Moreover, every cycle has a long list of edges that can be moved to the receiver. By Theorem~\ref{thm:lists} we can choose one edge from every list
such that all cycles are opened and the receiver remains a linear forest. Then every color class is a linear forest. We state Theorem~\ref{thm:lists} first, because it shows which lists are needed.

Suppose that the receiver is a linear forest and that every other color class has maximum degree at most two. If an edge of a cycle in one of these color classes
joins vertices of two different single-edge components of the receiver, then moving this edge to the receiver opens the cycle, and the two
components become a path with three edges. We have to do this for all cycles simultaneously, and no new cycle may arise in the receiver. The first theorem shows that this is possible if every cycle has a long list of such edges and no vertex lies in too many listed edges compared with the lengths of the lists. In the application, the paths in the theorem
are single-edge components of the receiver.

\Needspace{12\baselineskip}
\begin{theorem}[Choosing from lists]\label{thm:lists}
Let \(\alpha\in(0,1)\), let \(b\) be sufficiently large in terms of \(\alpha\), and let \(\mathcal P\)
be a finite collection of disjoint paths, each with at least one edge. Let \(\mathcal L_1,\ldots,\mathcal L_s\) be pairwise disjoint
sets of pairs of ends of different paths in \(\mathcal P\); we call them \defn{lists}. Suppose that
\begin{enumerate}[label=\textup{(\roman*)}]
\item \((\log b)^{200}\le|\mathcal L_j|\le b^2\) for every \(j\in[s]\);
\item every end of a path in \(\mathcal P\) lies in at most two pairs of each list and in at most \(b^2\) pairs in total;
\item every end \(v\) of a path in \(\mathcal P\) satisfies
\[
 \sum_{j=1}^s\frac{|\{e\in\mathcal L_j:v\in e\}|}{|\mathcal L_j|}\le1-\alpha .
\]
\end{enumerate}
Then one can choose one pair from every list such that adding the chosen pairs as edges to the paths in \(\mathcal P\) gives a linear forest.
\end{theorem}

The sum in~(iii) is the expected number of chosen pairs that contain \(v\) if every list supplies a uniformly random pair. The second theorem provides a coloring with suitable lists. It colors a graph \(\widehat G\) that contains \(G\). In the proof, \(\widehat G\) will be \(d\)-regular, so that every vertex has the same number of edges to be colored. For Theorem~\ref{thm:ext} we will restrict the coloring to \(G\).

\Needspace{14\baselineskip}
\begin{theorem}[A coloring with a list for every cycle]\label{thm:budget}
For all \(\rho,\theta\in(0,1/10)\) there is a constant \(\varepsilon>0\) such that the following holds for every odd integer \(d=2q-1\) that is sufficiently large in terms of
\(\rho\) and \(\theta\). Let \(G\), \(\mathcal S\) and \(E_1\) satisfy the hypotheses of Theorem~\ref{thm:ext} with this constant \(\varepsilon\). Then there are a finite simple graph \(\widehat G\supseteq G\) and a set
\(E_0\subseteq E_1\) such that the following holds for the graph \(\widehat G^*\) obtained from \(\widehat G\) by detaching the edges in \(E_1\setminus E_0\). There are an edge coloring of \(\widehat G^*\) with \(q\) color classes
\(F_0,F_1,\ldots,F_{q-1}\), a set \(M\) of edges of \(F_0\), each of which forms a component of \(F_0\), and sets
\(\mathcal L_C\subseteq E(C)\), one for every cycle \(C\) in \(F_1,\ldots,F_{q-1}\), with the following properties.
\begin{enumerate}
\item The color class \(F_0\) is a linear forest, and \(\Delta(F_i)\le2\) for every \(i\in[q-1]\).
\item Every \(S\in\mathcal S\) has at least \(9|S|/10\) vertices on edges in \(M\).
\item Every cycle \(C\) in \(F_1,\ldots,F_{q-1}\) satisfies \((\log d)^{201}\le|\mathcal L_C|\le d^2\), and every edge in \(\mathcal L_C\) joins ends of
two different edges in \(M\).
\item Every vertex \(v\) of \(\widehat G^*\) satisfies
\begin{equation}\label{eq:budget}
 \sum_C\frac{|\{e\in\mathcal L_C:v\in e\}|}{|\mathcal L_C|}\le1-\frac\theta3 ,
\end{equation}
where the sum is over all cycles \(C\) in \(F_1,\ldots,F_{q-1}\).
\item The color class \(F_0\) contains \(E_0\) and no new edge, and new edges that replace edges of the same class have distinct colors.
\end{enumerate}
\end{theorem}

We call the left-hand side of~\eqref{eq:budget} the \defn{load} at \(v\). The bound on the load restricts how short the cycles may be. For example, suppose that \(F_0\) is a perfect matching. Then every other color class of a \(d\)-regular graph is a
disjoint union of cycles that covers all vertices. Every cycle contributes exactly two to the sum of the loads at all vertices, because every listed edge has two ends. If all cycles had fewer than \(d-1\) edges, then each of the \((d-1)/2\) color classes other than \(F_0\) would have more than \(n/(d-1)\) cycles, where \(n\) is the number of vertices. Then there would be more than \(n/2\) cycles in total, and the average load would exceed one, even
if every cycle listed all of its edges. Thus we have to control how the cycles are formed.

We now deduce Theorem~\ref{thm:ext} from these two theorems. We reserve a small proportion of the edges in \(M\), whose ends keep degree one in the receiver, and use the others to open all cycles. The
slack \(\theta/3\) in~\eqref{eq:budget} makes up for the reserved edges.

\begin{proof}[Proof of Theorem~\ref{thm:ext}]
For given \(\rho\) and \(\theta\), let \(\varepsilon\) be the constant of Theorem~\ref{thm:budget}. Let \(d\), \(G\), \(\mathcal S\) and \(E_1\) be as in Theorem~\ref{thm:ext}, and let \(\widehat G\), \(E_0\), \(\widehat G^*\),
\(F_0,\ldots,F_{q-1}\), \(M\) and the lists \(\mathcal L_C\) be as in Theorem~\ref{thm:budget}.

\smallskip\noindent\emph{Reserving edges.} Reserve every edge in \(M\) independently with probability \(\theta/50\), and let \(\mathcal L'_C\) be the set of the edges in \(\mathcal L_C\) that meet no reserved edge. We require the following.
\begin{equation}\label{eq:markrequirements}
\begin{gathered}
 \text{For every \(S\in\mathcal S\), at least \(\theta|S|/200\) vertices of \(S\) lie on reserved edges.}\\
 \text{For every cycle \(C\) in \(F_1,\ldots,F_{q-1}\), }\ |\mathcal L'_C|\ge\Bigl(1-\frac\theta{20}\Bigr)|\mathcal L_C| .
\end{gathered}
\end{equation}
The number of vertices of \(S\) on reserved edges has expectation at least \(\frac9{10}\cdot\frac\theta{50}|S|\), and the choice for one edge changes this number by at most two. The number \(|\mathcal L'_C|\) has expectation \((1-\theta/50)^2|\mathcal L_C|\ge(1-\theta/25)|\mathcal L_C|\), and the choice for one edge changes it by at most four, because every vertex lies on at most two edges of \(C\). The first number depends on the choices for at most \(|S|\) edges in \(M\), and the second one on the choices for at most \(2|\mathcal L_C|\) edges. Hence by
Lemma~\ref{lem:bdiff}, a requirement fails with probability at most \(2\exp(-\theta^2|S|/10^6)\) or \(2\exp(-\theta^2|\mathcal L_C|/10^6)\), respectively. Every vertex lies in at most \(d^3\) sets of \(\mathcal S\). By~\eqref{eq:budget} and \(|\mathcal L_C|\le d^2\), it lies on at most \(d^2\) listed edges. All the sets \(S\) and \(\mathcal L_C\) have at least \((\log d)^{201}\) and at most \(d^3\) elements. Hence every requirement depends on the choices for at most \(d^3\) edges in \(M\), and the choice for one edge affects at most \(4d^3\) requirements. Thus every requirement is adjacent to at most \(d^7\) others, and it fails with probability at most \(2\exp(-\theta^2(\log d)^{201}/10^6)\). By Lemma~\ref{lem:local} there is a choice that satisfies~\eqref{eq:markrequirements}.

\smallskip\noindent\emph{Opening the cycles.} Apply Theorem~\ref{thm:lists} with \(b=d\) and \(\alpha=\theta/5\), where the paths are the single edges in \(M\) that are not reserved and the lists are the sets \(\mathcal L'_C\). We verify the hypotheses. We have \((\log d)^{200}\le(1-\theta/20)(\log d)^{201}\le|\mathcal L'_C|\le d^2\). Every edge belongs to at most one cycle, a vertex lies on at most two edges of each cycle, and it lies on at most \(d^2\) listed edges in
total. By~\eqref{eq:budget}, the sum in~(iii) of Theorem~\ref{thm:lists} is at most
\[
 \frac{1-\theta/3}{1-\theta/20}\le1-\frac\theta5 .
\]
We obtain one edge of every list such that adding these edges to the edges in \(M\) that are not reserved gives a linear forest. Move these edges to \(F_0\). The other components of \(F_0\) are not affected, so \(F_0\) is still a linear forest, and the reserved edges are still components of \(F_0\). Every other color class has maximum degree at most two and now contains no cycle, so it is a linear forest. By~\eqref{eq:markrequirements}, every \(S\in\mathcal S\) contains at least \(\theta|S|/200\) vertices of degree one in \(F_0\).

\smallskip\noindent\emph{Restricting to \(G^*\).} The edges that we moved lie on cycles, so none of them is a new edge. Hence~(5) of Theorem~\ref{thm:budget} remains true. Finally, restrict all color classes to the graph \(G^*\subseteq\widehat G^*\). The sets in \(\mathcal S\) are contained in \(V(G)\), and the degree of a vertex in \(F_0\)
does not increase. Thus the restricted color classes have the properties~(1)--(3) of Theorem~\ref{thm:ext}.
\end{proof}

\section[Proof of Theorem~\ref*{thm:extend}]{Proof of Theorem~\ref{thm:extend}}\label{sec:layouts}

This section proves Theorem~\ref{thm:extend}, which extends a coloring to one cluster. The edges inside the cluster form a nearly complete graph, and the given coloring of
the other edges determines how the paths may continue at the vertices of the cluster. We therefore show that a nearly complete graph
has a decomposition into linear forests whose path ends are prescribed in advance. This is Lemma~\ref{lem:layouts}. We deduce Theorem~\ref{thm:extend} from it directly after its statement, and we prove the lemma in
Subsections~\ref{subsec:reduce}--\ref{subsec:fourjoins}.

We regard the linear forests of this decomposition as the color classes of an edge coloring. For each color \(c\) we prescribe a set \(M_c\) of pairs of vertices that are to be joined by paths in this color, and a set \(I_c\) of
vertices that are to be isolated in this color. The paths must avoid these vertices and together contain all other vertices. A prescribed pair need not be an edge. Every vertex of a pair in \(M_c\) then has
degree one in color \(c\), every vertex in \(I_c\) has degree zero, and all other vertices have degree two. Summing over all \(q\)
colors, we see that condition~\eqref{eq:wheel} below is necessary.

\Needspace{14\baselineskip}
\begin{lemma}\label{lem:layouts}
There is a constant \(\eta_0>0\) such that the following holds for all sufficiently large integers \(n\) and all positive integers \(q\). Let \(H\) be a graph on \(n\) vertices with \(\delta(H)\ge(1-\eta_0)n\). For every
\(c\in[q]\), let \(M_c\) be a nonempty set of pairwise disjoint pairs of vertices of \(H\), let \(V(M_c)\) be the
set of vertices in these pairs, and let \(I_c\subseteq V(H)\setminus V(M_c)\) be a set with
\(|V(M_c)\cup I_c|\le\eta_0n\). Suppose that
\begin{equation}\label{eq:wheel}
 d_H(v)=2q-\bigl|\{c\in[q]:v\in V(M_c)\}\bigr|-2\bigl|\{c\in[q]:v\in I_c\}\bigr|
 \qquad\text{for every }v\in V(H).
\end{equation}
Then \(E(H)\) has a partition into linear forests \(F_1,\ldots,F_q\) such that, for every \(c\in[q]\), the isolated vertices of
\(F_c\) are the vertices in \(I_c\), and the other components of \(F_c\) are \(|M_c|\) paths that join the pairs in \(M_c\).
\end{lemma}

\begin{proof}[Proof of Theorem~\ref{thm:extend}, assuming Lemma~\ref{lem:layouts}]
We apply Lemma~\ref{lem:layouts} to the graph \(G[U]\). In every color some paths of the given linear forest may end in \(U\), and we choose one to four further vertices of \(U\) as ends of paths. We then prescribe the pairs \(M_c\) such that the paths inside \(U\) and the given linear forest form no cycle.

Let \(\eta_0\) be as in Lemma~\ref{lem:layouts}, let \(\eta=\eta_0/20\), and let \(d\) be sufficiently large.

\smallskip\noindent\emph{The number of path ends.} Every vertex of \(U\) has degree \(d=2q-1\), so it must become an end of a path in exactly one color. Hence we have to distribute \(|U|\) path ends over the \(q\) colors. For every color \(c\) we first choose the number \(r_c\in\{1,2,3,4\}\) of path ends of this color in \(U\), such that \(\sum_cr_c=|U|\), and such that \(r_c\) is odd if and only if \(c\) is odd at \(U\). Start with \(r_c=1\) if \(c\) is odd at \(U\) and \(r_c=2\) otherwise. Since at least \(d+1-|U|\) colors are odd at \(U\), the sum is at most \(2q-(d+1-|U|)=|U|\). Moreover,
\[
 \sum_cr_c\equiv|\cut_G(U)|=d|U|-2e_G(U)\equiv|U|\pmod2 ,
\]
because \(d\) is odd. If we increased all numbers \(r_c\) by two, then the sum would be at least \(3q>(1+\eta)d\ge|U|\). Hence we can increase some of them by two such that the sum equals \(|U|\), and then every \(r_c\) is at most four.

\smallskip\noindent\emph{Assigning the path ends.} We assign the \(|U|\) path ends to the vertices of \(U\) bijectively, such that a path end of color \(c\) is assigned to a vertex \(v\) only if \(c\) does not occur on the edges of
\(\cut_G(U)\) at \(v\). At most \(\eta d\) vertices are excluded for a color \(c\). Every vertex \(v\in U\) is incident with at most \(d-\delta(G[U])\le\eta d\) edges of \(\cut_G(U)\), so it is excluded for at most \(4\eta d\) path
ends. Since \(|U|>5\eta d\), Hall's condition holds: a set of at most \(|U|-\eta d\) path ends has at least \(|U|-\eta d\) admissible vertices, and for a set of more than \(4\eta d\) path ends, every vertex of \(U\) is
admissible for at least one of them.

\smallskip\noindent\emph{Prescribing the pairs.} Fix a color \(c\), and let \(F\) be the given linear forest with this color, whose edges belong to \(E(G)\setminus E(G[U])\). Let \(I_c\) be the set of vertices of degree two in \(F\) that lie in \(U\); these vertices can have no further edge of color \(c\). We call a vertex
of \(U\) a \defn{terminal} if it has degree one in \(F\) or is assigned a path end of color \(c\). The number of vertices of \(U\) of degree one in \(F\) has the parity of the number of edges of color \(c\) in \(\cut_G(U)\) and hence of
\(r_c\), so the number of terminals is even. Two terminals are \defn{matched} if a component of \(F\) joins them. The matched pairs are pairwise disjoint. A terminal with an assigned path end has degree zero in \(F\), so it is not matched. Since \(r_c\ge1\)
and the number of terminals is even, at least two terminals are not matched. Choose two of them, \(u\) and \(v\), and let \(x_1y_1,\ldots,x_ky_k\) be the matched pairs. Let \(M_c\) consist of the pairs
\[
 ux_1,\ y_1x_2,\ \ldots,\ y_{k-1}x_k,\ y_kv
\]
(of the pair \(uv\) if \(k=0\)), and of an arbitrary partition of the remaining unmatched terminals into pairs. If the pairs in \(M_c\) are joined by disjoint paths inside \(U\) that avoid \(I_c\), then no cycle arises in color \(c\):
all matched pairs lie on the single path from \(u\) to \(v\), and no other pair of \(M_c\) contains a matched terminal.

\smallskip\noindent\emph{Applying the lemma.} We check the hypotheses of Lemma~\ref{lem:layouts} for the graph \(G[U]\) with \(n=|U|\). The sets \(M_c\) are not empty, and we have \(\delta(G[U])\ge(1-\eta)d\ge(1-\eta_0)|U|\). For every color
\(c\), we have \(|V(M_c)\cup I_c|\le\eta d+r_c\le\eta_0|U|\), because \(c\) occurs at most \(\eta d\) times on \(\cut_G(U)\). It remains to verify~\eqref{eq:wheel}. Let \(v\in U\). Every edge of \(\cut_G(U)\) at \(v\) contributes one to the left-hand side of the following equation, because \(v\in V(M_c)\) for every color \(c\) that occurs on exactly one of these edges, and \(v\in I_c\) for every color \(c\) that occurs on two of them. The path end assigned to \(v\) contributes one more. Hence
\[
 |\{c:v\in V(M_c)\}|+2|\{c:v\in I_c\}|=\bigl(d-d_{G[U]}(v)\bigr)+1=2q-d_{G[U]}(v),
\]
as required. The lemma gives a partition of \(E(G[U])\) into linear forests, one for each color, whose paths join the pairs in \(M_c\) and avoid \(I_c\). Adding them to the given forests preserves all degree bounds and, as shown above, creates no cycle. This proves Theorem~\ref{thm:extend}.
\end{proof}

It remains to prove Lemma~\ref{lem:layouts}. Let \(H\), \(n\), \(q\) and the sets \(M_c\) and \(I_c\) be as in the lemma. We call the elements \(c\in[q]\) colors; at the end the color class of \(c\) will be the linear forest \(F_c\). We call the set \(S_c=V(M_c)\cup I_c\) the \defn{support} of the color \(c\). The proof has four parts, which are carried out in the next four subsections.
\begin{enumerate}
\item \emph{Reduce to one pair per color, and fix a template (Subsection~\ref{subsec:reduce}).} We divide the vertices into \(22\) layers and construct a decomposition of the complete
graph on the vertices of these layers into Hamilton paths, one for each color. Each Hamilton path consists of parallel paths through
all layers, called strands, joined by matchings in the first and in the last layer.
\item \emph{Fix the edges inside the layers (Subsection~\ref{subsec:initial}).} We compare the template with \(H\) and
color all edges inside the layers and all edges at the few vertices outside the layers.
\item \emph{Correct the degrees (Subsection~\ref{subsec:requests}).} Missing edges and prescribed
ends cause errors in the degrees of the colors. We correct them by interchanging two colors along alternating walks. Small
switches between the colors of a \(4\)-cycle allow us to route these walks.
\item \emph{Join the components (Subsection~\ref{subsec:fourjoins}).} At this point the color classes are not linear forests yet: each of them consists of one path, possibly some
cycles, and isolated vertices. We join the path and the cycles by four switches at a time, which do not change the number of components of any other color class.
\end{enumerate}

Choose constants
\[
 \eta_0\ll\mu\ll\mu_1\ll1 ,
\]
and let \(n\) be sufficiently large in terms of these constants. The constant \(\mu\) bounds the proportion of vertices, edges and colors for which the template cannot be used directly. The constant \(\mu_1\) bounds the proportion of strands, through a vertex or in a color, that we change during the construction. In this section, \(K\) denotes an absolute constant with \(K\ge1\) whose value may change from one occurrence to the next.

\subsection{Reducing to one pair per color and fixing a template}\label{subsec:reduce}

We first reduce the lemma to the case in which every color has only one prescribed pair, and we divide the vertices into layers. We then construct the template.

\steptitle{Reduction to one pair per color}
We join all but one pair of every color by paths with two edges, and then remove a few colors completely. Both
operations preserve~\eqref{eq:wheel}.

\smallskip\noindent\emph{The number of colors.} By~\eqref{eq:wheel} we have \(2q\ge\delta(H)\ge(1-\eta_0)n\). Summing~\eqref{eq:wheel} over all vertices, we obtain
\(2qn\le2e(H)+2q\eta_0n\), so \(2q(1-\eta_0)<n\). Hence \(|q-n/2|\le\eta_0n\).

\smallskip\noindent\emph{Short paths.} By~\eqref{eq:wheel}, every vertex \(v\) belongs to at most \(2q-d_H(v)\le3\eta_0n\) supports. Keep one pair in every set \(M_c\). There are at most \(q\eta_0n\le\eta_0n^2\) other pairs. For each of these
pairs \(xy\in M_c\) in turn, choose a path \(xzy\) in \(H\) whose edges have not been used before, such that \(z\) lies
neither in \(S_c\) nor on an earlier path for the color \(c\), and such that every vertex is the middle vertex of at most
\(\mu^2n\) chosen paths. This is possible. Indeed, at most \(2\eta_0n^2/(\mu^2n)\le\mu^2n\) vertices have been chosen
\(\lfloor\mu^2n\rfloor\) times as middle vertices, at most \(2\eta_0n\) vertices lie in \(S_c\) or on an earlier path for \(c\), and for
each of \(x\) and \(y\) at most \(\eta_0n+3\eta_0n+2\mu^2n\) vertices \(z\) are excluded because the edge joining this vertex to \(z\) is missing or
used. Here we use that each of \(x\) and \(y\) is an end of at most \(3\eta_0n\) chosen paths and the middle vertex of at most \(\mu^2n\) of them. In total fewer than \(n\) vertices are excluded. Delete the edges of all chosen paths from \(H\), and for every
chosen path \(xzy\) of the color \(c\), move \(x\) and \(y\) from \(V(M_c)\) to \(I_c\) and add \(z\) to \(I_c\). At the end of the proof we return the path \(xzy\) to its color; until then \(x\), \(y\) and \(z\) are isolated in color \(c\). In
\eqref{eq:wheel} the degree and the right-hand side decrease by one at \(x\) and \(y\) and by two at \(z\), so
\eqref{eq:wheel} remains true. Now \(M_c\) contains exactly one pair for every color \(c\), every support has at most
\(2\eta_0n\) vertices, every vertex belongs to at most \(2\mu^2n\) supports, and \(\delta(H)\ge2q-4\mu^2n\ge(1-5\mu^2)n\).

\smallskip\noindent\emph{Removing colors.} The template consists of \(22\) layers of the same even size \(m\) and has \(11m\) colors, and its construction requires that \(m/2\) is not divisible by \(2\), \(3\) or \(5\). We therefore choose \(m\) as large as possible and remove the other colors. Let \(m\) be the largest even integer such that \(m/2\) and \(30\) are coprime and
\(22m\le\min\{n,2q\}\). Any six consecutive integers contain an integer coprime to \(30\), so
\(22m\ge\min\{n,2q\}-308\). Since \(|2q-n|\le2\eta_0n\), we have
\(n-22m\le\mu^2n\) and \(q-11m\le\mu^2n\). Choose \(q-11m\) colors and process them one after another. For such a color
\(c\) with \(M_c=\{xy\}\), take a Hamilton path from \(x\) to \(y\) in the current graph induced by \(V(H)\setminus I_c\),
let it be the forest \(F_c\), and delete its edges from \(H\). This path exists: at every time each vertex has at least
\((1-8\mu^2)n\) neighbors in \(V(H)\setminus I_c\), and Ore~\cite{Ore} proved that every graph on \(n'\) vertices with
minimum degree at least \((n'+1)/2\) has a Hamilton path between any two of its vertices. The deletion of \(F_c\) together
with the color \(c\) preserves~\eqref{eq:wheel}.

Exactly \(11m\) colors remain. We partition \(22m\) vertices into \(22\) sets of size \(m\), called \defn{layers} and
indexed by \(\mathbb Z_{22}\), and let \(X\) be the set of the remaining vertices. Since \(m\ge n/23\) and
\(\mu\ll1\), the following bounds hold.
\begin{equation}\label{eq:layoutsmall}
\begin{gathered}
 |X|\le\mu m,\qquad |S_c|\le\mu m\text{ for every color }c,\qquad
 \bigl|\{c:v\in S_c\}\bigr|\le\mu m\text{ for every vertex }v,\\
 \text{every vertex is nonadjacent in \(H\) to at most \(\mu m\) other vertices.}
\end{gathered}
\end{equation}

\smallskip\noindent\emph{Batches and steps.} Divide the \(11m\) colors into \(11\) sets of size \(m\), called
\defn{batches} and indexed by \(j\in\{0,\ldots,10\}\). To batch \(j\) we assign all pairs of distinct layers whose sum is
\(2j\) or \(2j+1\) in \(\mathbb Z_{22}\). These pairs are the pairs of consecutive layers in the sequence
\begin{equation}\label{eq:layerpath}
 j,\ j+1,\ j-1,\ j+2,\ j-2,\ \ldots,\ j+11 .
\end{equation}
Indeed, the sums of consecutive terms alternate between \(2j+1\) and \(2j\), and the \(21\) consecutive pairs
of~\eqref{eq:layerpath} are all \(11\) pairs with sum \(2j+1\) and all \(10\) pairs of distinct layers with sum \(2j\).
Hence every pair of distinct layers is assigned to exactly one batch, and every layer is an end of the
sequence~\eqref{eq:layerpath} for exactly one batch. We call a pair of consecutive layers in~\eqref{eq:layerpath} a
\defn{step} of batch \(j\).

\steptitle{A template of Hamilton paths}
We now decompose the complete graph on the vertices of the \(22\) layers into Hamilton paths, one for each of the \(11m\) colors, so that
the colors of batch \(j\) use the edges on the steps of batch \(j\) and the edges inside its first and last layers. The
construction uses a \defn{Latin square}, that is, a square matrix in which every color occurs exactly once in every row and exactly once in every column. The Latin square below has many small parts in which two colors can be switched.

Fix a batch. Label the \(m\) vertices of every layer and the \(m\) colors of the batch by the elements of
\(\mathbb Z_2\times\mathbb Z_{m/2}\). Since \(m/2\) and \(30\) are coprime, the numbers \(2\), \(3\), \(4\) and \(5\) are invertible modulo \(m/2\). We refer to the labels in the first, third, fifth, \(\ldots\) layer
of~\eqref{eq:layerpath} as \defn{rows} and to those in the other layers as \defn{columns}. A \defn{half} of a layer, or of
the set of rows, columns or colors, consists of the elements whose label has a given first coordinate. On every step,
the edge joining row \(a=(i,\alpha)\) and column \(b=(k,\beta)\) receives the color
\[
 \varphi(a,b)=\bigl(i+k,(-1)^i(\alpha+\beta)\bigr).
\]
For a color \(c=(h,\gamma)\), the unique column \(b\) with \(\varphi(a,b)=c\) is \(f_c(a)=\bigl(i+h,(-1)^i\gamma-\alpha\bigr)\), and \(f_c\) is a bijection
from rows to columns. Thus the matrix with the entries \(\varphi(a,b)\) is a Latin square, and on every step the edges of color \(c\) form a perfect matching between the two layers. Hence the
edges of color \(c\) on all \(21\) steps form \(m\) disjoint paths, one for every row \(a\), whose vertices in the successive
layers have labels \(a,f_c(a),a,f_c(a),\ldots,f_c(a)\). We call these paths the \defn{strands} of color \(c\), and we identify
the strand of row \(a\) with the \defn{entry} \((a,f_c(a),c)\).

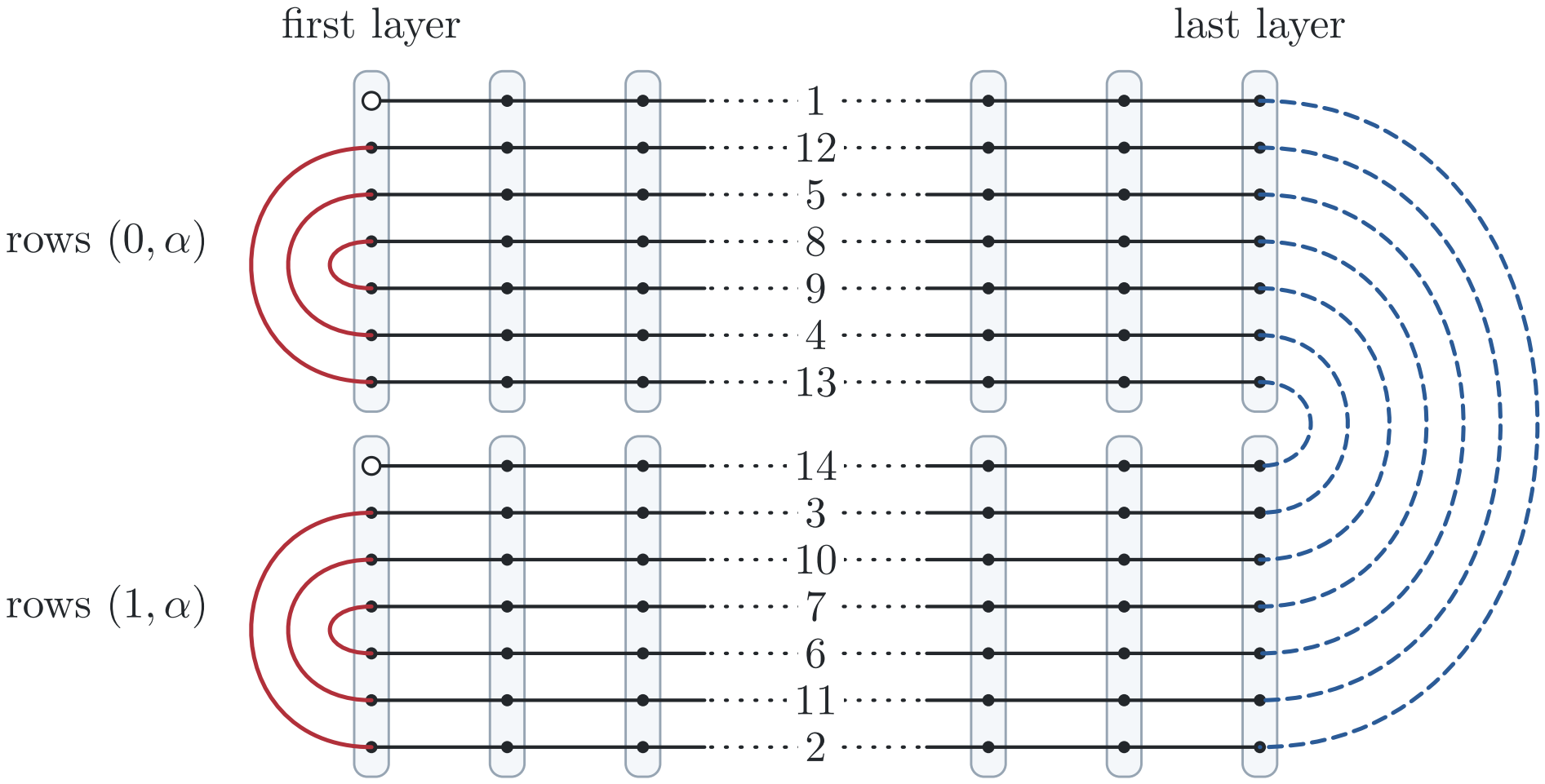
\begin{figure}[!htbp]
\centering
\begin{tikzpicture}[of diagram]
\def\yy#1{-.38*#1-(#1>6.5)*.3}
\foreach \x in {0,1.1,2.2,5,6.1,7.2}{\draw[of region] (\x-.14,.24) rectangle (\x+.14,{\yy{6}-.24});\draw[of region] (\x-.14,{\yy{7}+.24}) rectangle (\x+.14,{\yy{13}-.24});}
\foreach \p/\n in {0/1,1/12,2/5,3/8,4/9,5/4,6/13,7/14,8/3,9/10,10/7,11/6,12/11,13/2}{
 \draw[of edge] (0,{\yy{\p}})--(2.7,{\yy{\p}});\draw[of edge] (4.5,{\yy{\p}})--(7.2,{\yy{\p}});
 \draw[of edge,dash pattern=on .4pt off 3pt] (2.75,{\yy{\p}})--(4.45,{\yy{\p}});
 \node[fill=white,inner sep=1.5pt] at (3.6,{\yy{\p}}) {\n};
 \foreach \x in {1.1,2.2,5,6.1,7.2}{\node[of vertex,minimum size=2.8pt] at (\x,{\yy{\p}}) {};}
}
\foreach \p in {1,...,6,8,9,10,11,12,13}{\node[of vertex,minimum size=2.8pt] at (0,{\yy{\p}}) {};}
\foreach \p in {0,7}{\node[of open vertex] at (0,{\yy{\p}}) {};}
\foreach \p/\q/\b in {1/6/1.3,2/5/.9,3/4/.45,8/13/1.3,9/12/.9,10/11/.45}{\draw[of red] (0,{\yy{\p}}) .. controls +(-\b,0) and +(-\b,0) .. (0,{\yy{\q}});}
\foreach \p/\q/\b in {0/13/3,1/12/2.6,2/11/2.2,3/10/1.8,4/9/1.4,5/8/.95,6/7/.55}{\draw[of blue] (7.2,{\yy{\p}}) .. controls +(\b,0) and +(\b,0) .. (7.2,{\yy{\q}});}
\node at (0,.6) {first layer};\node at (7.2,.6) {last layer};
\node[left] at (-1.25,{\yy{3}}) {rows \((0,\alpha)\)};\node[left] at (-1.25,{\yy{10}}) {rows \((1,\alpha)\)};
\end{tikzpicture}
\caption{The Hamilton path of the color \(c=(0,0)\) in the template for \(m=14\). The layers are the vertical strips in the order of~\eqref{eq:layerpath}, each divided into its two halves; only six of the \(22\) layers are shown. The
horizontal lines are the strands, ordered by their rows \((i,\alpha)\) with \(\alpha=0,\ldots,6\) in each half. The end matching in the first layer (solid red) preserves the halves and has two fixed points, the open circles, which are the ends of the path. The end
matching in the last layer (dashed blue) exchanges the halves. The numbers give the order in which the path traverses the strands.}\label{fig:template}
\end{figure}

The edges inside the first and the last layer have two tasks: they have to join the strands of every color into a single path, and each of them must be used by exactly one color. In color \(c=(h,\gamma)\) we use the edges inside the first layer that join row \(a\) to row \(\rho_c(a)\), and the edges inside
the last layer that join column \(b\) to column \(\sigma_c(b)\), where
\[
 \rho_c(i,\alpha)=(i+h,3\gamma-\alpha),\qquad \sigma_c(k,\beta)=(k+1-h,1-3\gamma-\beta),
\]
and where fixed points of \(\rho_c\) and \(\sigma_c\) give no edge. Both maps are \defn{involutions}, that is, applying one of them twice gives the identity, so they indeed define matchings. We call these edges the \defn{end matchings} of
\(c\). Figure~\ref{fig:template} shows all edges of one color for \(m=14\).

\begin{localclaim}\label{cl:template}
For each of the \(11m\) colors, the edges of this color form a Hamilton path of the complete graph on the vertices of the \(22\) layers, and every edge of this graph has exactly one color. For every color \(c\), one of the two involutions \(\rho_c\) and \(\sigma_c\) exchanges the two halves of its layer, and the
other one preserves both halves and has exactly two fixed points.
\end{localclaim}

\begin{proof}
We first show that every edge has exactly one color, and we then follow the edges of one color to see that they form a Hamilton path.

Every edge between two layers has exactly one color, because every pair of layers is a step of exactly one batch. Let
\((i,\alpha)\ne(i',\alpha')\) be two rows of the first layer. Then \(\rho_c(i,\alpha)=(i',\alpha')\) for \(c=(h,\gamma)\) if and only if \(h=i+i'\) and
\(3\gamma=\alpha+\alpha'\), and this determines \(c\) because \(3\) is invertible modulo \(m/2\). The same holds for \(\sigma_c\) in the last layer.
Since every layer is an end of the sequence~\eqref{eq:layerpath} for exactly one batch, every edge inside a layer has exactly one
color.

If \(h=1\), then \(\rho_c\) exchanges the halves and \(\sigma_c\) preserves them; if \(h=0\), then it is the other way around. An
involution that preserves the halves is a reflection \(\alpha\mapsto3\gamma-\alpha\) or \(\beta\mapsto1-3\gamma-\beta\) in each half. Since \(m/2\) is odd, it
has one fixed point in each half.

It remains to show that the strands of color \(c=(h,\gamma)\) and its end matchings form a Hamilton path. Every vertex has degree at
most two in color \(c\), and exactly two vertices have degree one, namely the fixed points above. Follow the end matching in the
first layer, then a strand, then the end matching in the last layer, and then a strand back. Starting from the row \((i,\alpha)\), we reach successively the row \((i+h,3\gamma-\alpha)\), the column \((i,(-1)^{i+h}\gamma-3\gamma+\alpha)\), the column \((i+1-h,1-(-1)^{i+h}\gamma-\alpha)\) and the row
\[
 f_c^{-1}\sigma_cf_c\rho_c(i,\alpha)=\bigl(i+1,\ \alpha-1+2h(-1)^{i+h}\gamma\bigr),
\]
where the factor \(h\) is read as the integer \(0\) or \(1\).
Applying this map twice gives \((i,\alpha)\mapsto(i,\alpha-2)\), because the terms \((-1)^{i+h}\) and \((-1)^{i+1+h}\) cancel. Since \(m/2\) is odd, we reach all rows with first coordinate \(i\) in this way, and one more application of the map leads to the other half. Hence all strands belong to the same component, and this component is a path.
\end{proof}

\smallskip\noindent\emph{Switches.} We now describe the small parts of the template in which two colors can be exchanged. Let \(a=(i,\alpha)\) and \(a'=(1-i,\alpha')\) be rows in different halves, let \(c=(h,\gamma)\) be a color,
and let \(b=f_c(a)\) and \(b'=f_c(a')\), that is, \(b=(i+h,(-1)^i\gamma-\alpha)\) and \(b'=(1-i+h,-(-1)^i\gamma-\alpha')\). Inserting these columns into the definition of \(\varphi\), we obtain
\[
 \varphi(a,b')=\varphi(a',b)=c^*,\qquad\text{where }c^*=\bigl(1-h,(-1)^i(\alpha-\alpha')-\gamma\bigr).
\]
Thus on every step the four edges joining \(\{a,a'\}\) to \(\{b,b'\}\) have the two colors \(c\) and \(c^*\), as in
\begin{equation}\label{eq:switch}
 \begin{array}{c|cc}
     & b&b'\\ \hline
   a & c&c^*\\
   a' & c^*&c
 \end{array}
 \qquad\longrightarrow\qquad
 \begin{array}{c|cc}
     & b&b'\\ \hline
   a & c^*&c\\
   a' & c&c^*
 \end{array}
\end{equation}
The \defn{switch} on \(a,a'\) in color \(c\) on this step exchanges the colors \(c\) and \(c^*\) on the four edges, as shown. We call \(c^*\) the \defn{auxiliary color} of the switch. The switch does
not change the degree of any color at any vertex. Subsquares of this form, called intercalates, are used in a similar way by Bartlett~\cite[Section~2]{Bartlett}. We say that the entry \((a,b,c)\) is the \defn{center} of the switch. For a fixed center there are \(m/2\)
choices of \(a'\). We say that a row, a column, a color or a vertex \defn{varies injectively} with a choice if different choices give different values. As \(a'\) varies, the column and the color of the entry \((a,b',c^*)\) in the fixed row \(a\) vary injectively. The same holds for the row and the color of the entry \((a',b,c^*)\) in the fixed column \(b\), and for the row and the column of the entry \((a',b',c)\) in the fixed color \(c\). Without the sign \((-1)^i\) in the definition of \(\varphi\), there would be only one choice of \(a'\) for a given center. The large number of choices allows us to avoid all parts of the template that have been changed before.

\subsection{Fixing the edges inside the layers}\label{subsec:initial}

We now color the edges of \(H\) that meet \(X\) or lie inside a layer. For every color \(c\), let \(M_c=\{x_cy_c\}\), and add a
\defn{formal edge} \(x_cy_c\) of color \(c\), which we keep until the end of Subsection~\ref{subsec:requests}. With this edge counted, every vertex outside
\(I_c\) must have degree two in color \(c\), and every vertex of \(I_c\) must have degree zero. Throughout, for every color, the edges colored in this
subsection and the formal edge will form a forest of maximum degree at most two, that is, a linear forest.

\smallskip\noindent\emph{Edges meeting \(X\).} Color the edges of \(H[X]\) one after another so that the edges of every color form a matching and
avoid the support of this color. For every edge at most \(2\mu m+2|X|\le4\mu m\) colors are excluded, because by~\eqref{eq:layoutsmall} each of its two ends belongs to at most \(\mu m\) supports, and fewer than \(|X|\) edges at this end have been colored before. Now process the vertices
\(x\in X\) one after another. In every color \(c\), the vertex \(x\) still needs \(0\), \(1\) or \(2\) incidences.
By~\eqref{eq:wheel}, the total number of these incidences is the number of neighbors of \(x\) in the layers. We match the incidences to these
neighbors, where an incidence of color \(c\) may be matched neither to a vertex of \(S_c\) nor to a vertex that already has an edge of color \(c\) to
\(X\). Every color occurs at most \(2|X|\) times on the edges between \(X\) and the layers, so every incidence is excluded for at most \(3\mu m\) neighbors. Every
neighbor is excluded for at most \(\mu m+|X|\) colors and hence for at most \(2(\mu m+|X|)\le4\mu m\) incidences. Both sides have the same number of elements, and this number is greater than \(20m\). Hall's condition holds: a set of at most \(4\mu m\) incidences has more than \(20m-3\mu m\ge4\mu m\) admissible neighbors, and for a set of more than \(4\mu m\) incidences, every neighbor is admissible for at least one of them. Hence a perfect matching exists. Color the edges at \(x\) accordingly. In every color, each new edge attaches a
new vertex of degree one, so the edges of every color still form a forest, also together with the formal edge. In the end every vertex of \(X\) has its required
degree in every color.

\smallskip\noindent\emph{Comparison with the template.} We now determine where the coloring given by the template is not compatible with \(H\) or with the edges colored so far. In this subsection we change only the end matchings; the edges between two layers are treated in Subsection~\ref{subsec:requests}. Let \(v\) be a vertex in a layer and let \(c\) be a color. Then \(v\) lies on
exactly one strand of color \(c\). We call the pair \((v,c)\) \defn{special} if \(v\in S_c\) or if \(v\) has an edge of color
\(c\) to \(X\). By~\eqref{eq:layoutsmall}, every vertex belongs to at most \(2\mu m\) special pairs and every color to at most \(3\mu m\).
Assign the labels of Subsection~\ref{subsec:reduce} to the vertices of the layers and to the colors by independent uniform permutations,
using separate labels of a layer for different batches. These random labels will distribute the edges that are missing in \(H\) and the special pairs evenly over the rows, columns and colors. In every end matching, delete the edges that are not in \(H\) and the edges \(vw\) of
color \(c\) for which \((v,c)\) or \((w,c)\) is special. We call these edges \defn{erased}. The erased edges that belong to \(H\) will receive other colors below.

We now \defn{mark} the strands at which the coloring given by the template has to be corrected. A marked strand is not used in any later choice unless we say so. For every color \(c\), mark every strand of color \(c\) that satisfies at least one of the following conditions.
\begin{enumerate}
\item It contains a vertex \(v\) for which \((v,c)\) is special.
\item It has an edge that is not in \(H\).
\item It meets an erased edge of color \(c\).
\item It contains a fixed point of \(\rho_c\) or \(\sigma_c\).
\end{enumerate}
The next claim shows that the marked strands are few and evenly spread if the labels are chosen suitably. Its second part will allow us to connect two portions of a walk in Subsection~\ref{subsec:requests}.

\begin{localclaim}\label{cl:sparse}
The labels can be chosen such that the following hold for an absolute constant \(K\).
\begin{enumerate}
\item In every batch, every row, every column and every color lies in at most \(K\mu m\) marked entries.
\item If \(A\) and \(A'\) are halves of the same layer with respect to the labels of two different batches, then \(|A\cap A'|\ge m/5\).
\end{enumerate}
\end{localclaim}

\begin{proof}
We show that all expected numbers in~(1) are at most \(K\mu m\), and then use concentration. Consider the \(m\) entries in a fixed row \(a\),
in a fixed column \(b\), or of a fixed color \(c\).

\smallskip\noindent\emph{Missing edges on steps.} Consider one step. For a fixed row or column, the \(m\) entries correspond to the \(m\) edges
at one vertex, and at most \(\mu m\) of them are missing in \(H\). For a fixed color, the entries form a uniform random perfect matching
between the two layers, and the expected number of missing edges is at most \(\mu m\).

\smallskip\noindent\emph{Special pairs.} For a fixed color \(c\), at most \(3\mu m\) strands contain a vertex \(v\) for which \((v,c)\) is special. For a fixed row or column and a
fixed layer, condition on the labels of the vertices. The color varies over all \(m\) labels of the batch. Since the colors are labeled by an independent random
permutation, each of the \(m\) pairs consisting of a color and the vertex of the corresponding strand in this layer is special with probability at most \(2\mu m/m\). The expected number of special pairs is at most
\(2\mu m\). The same bounds hold for the vertices at the other ends of the edges in the end matchings. For a fixed color these vertices are distinct, because \(\rho_c\) and \(\sigma_c\) are bijections, and for a fixed row or column the bound for the probability holds for every pair of a vertex and a color.

\smallskip\noindent\emph{Missing edges in the end matchings.} For a fixed color, the edges in question form a matching with random labels, and the
expected number of missing edges is at most \(2\mu m\). For a fixed row or a fixed column, fix also the first coordinate \(h\) of the color
\((h,\gamma)\) and let \(\gamma\) vary. Row \((i,\alpha)\) and column \((k,\beta)\) of an entry of color \((h,\gamma)\) satisfy \(\alpha+\beta=(-1)^i\gamma\). The row matched to
\((i,\alpha)\) has second coordinate \(3\gamma-\alpha\), which equals \((3-(-1)^i)\gamma+\beta\). The column matched to \((k,\beta)\) has second coordinate \(1-3\gamma-\beta\),
which equals \(1-(3+(-1)^i)\gamma+\alpha\). Since \(2\), \(3\) and \(4\) are invertible modulo \(m/2\), the matched vertex varies injectively with \(\gamma\), whether
\(\alpha\) or \(\beta\) is fixed. The other end of the edge is the end of the strand itself, which is either fixed or also varies injectively. If it is fixed, then at most \(\mu m\) edges are missing. Otherwise the two ends of each of these edges form a uniform random pair of distinct vertices of their layer, so the expected number of missing edges is at most
\(2\mu m\).

\smallskip\noindent\emph{Fixed points.} A fixed point of \(\rho_c\) satisfies \(2\alpha=3\gamma\), and a fixed point of \(\sigma_c\) satisfies \(2\beta=1-3\gamma\). If \(\alpha\) or \(\beta\)
is fixed, then each equation determines \(\gamma\): after substituting \(\alpha+\beta=(-1)^i\gamma\), the coefficient of \(\gamma\) is, up to sign, \(1\), \(3\) or
\(5\), and these numbers are invertible modulo \(m/2\). Hence at most four entries in a row or column are marked for this reason, and at
most two entries of a color.

\smallskip\noindent\emph{Concentration.} The bounds above for the fixed points hold for every choice of the labels, and so do the bounds for the missing edges on a step in a fixed row or column, for the special pairs of a fixed color, and for the missing edges in the end matchings at a fixed vertex. The other bounds hold only for the expected values of the respective counts, and we now show that these counts are close to their expected values. We first fix some of the labels: for a fixed color its own label, and for a fixed row or column
the vertices that have this label in the \(22\) layers. The remaining labels are still given by independent uniform permutations, and the bounds for the expectations remain valid up to an additive constant. Every count depends on at most \(23\) of these permutations, one for every layer and one for the colors of the batch, and exchanging two values of one of them changes the count by at most \(K\).

We apply Lemma~\ref{lem:bijection} to these permutations one after another. For a given count, let \(s_j\) be its expected value if the first \(j\) permutations are fixed and the others are random. When the \(j\)th permutation is chosen, the expected value of \(s_j\) is \(s_{j-1}\), and exchanging two values of this permutation changes \(s_j\) by at most \(K\). By Lemma~\ref{lem:bijection}, \(s_j\) differs from \(s_{j-1}\) by more than \(m^{2/3}/23\) with probability at most \(2\exp(-m^{1/3}/K)\). Hence the count exceeds its expectation by more than \(m^{2/3}\) with probability at most \(K\exp(-m^{1/3}/K)\). Conditional on the
half \(A\), the size of \(A\cap A'\) has expectation \(m/4\) and depends on one random permutation, so the same argument applies. There are at most \(Km\) counts, so with positive probability
all of them satisfy the required bounds.
\end{proof}

Fix such labels. We will mark further strands, and we always have to find strands that are not yet marked. Therefore, the marked strands must not accumulate in a row, a column or a color. We ensure this by the following rule for all choices of strands from now on until the end of Subsection~\ref{subsec:fourjoins}.

\smallskip\noindent\emph{The counting rule.} The total number of marked strands will always be at most \(K\mu m^2\). Whenever we choose a strand
whose row, column or color varies injectively with the choice, we avoid the values of this label that already lie in at least \(\mu_1m\) marked entries of the batch.
Since \(\mu\ll\mu_1\), at most \(K\mu m^2/(\mu_1m)\le\mu_1m\) values are excluded for each of these labels. The other labels of the strand are fixed during the choice. We will make several kinds of such choices, and for each of them we will verify that every row, column and color is a fixed label in at most \(K\mu_1m\) choices. Since a choice marks at most \(K\) strands, every row, column and color of every batch then lies in at
most \(K\mu_1m\) marked entries at any time. Consequently, whenever a strand varies injectively along a fixed row, column or color, at most \(K\mu_1m\)
choices are excluded, either because the strand is marked or because of this rule. The next paragraph gives a first example.

\smallskip\noindent\emph{Recoloring the erased edges.} Consider an erased edge \(vw\) that belongs to \(H\). It lies inside a layer that is an end
of~\eqref{eq:layerpath} for exactly one batch. Give \(vw\) a color \(c\) in a different batch such that the strands of \(c\) through \(v\) and through \(w\) are
unmarked, and then mark both strands. The fixed labels are the rows or columns of \(v\) and \(w\) in the new batch, and the strands vary injectively with
\(c\). By Claim~\ref{cl:sparse}(1), every vertex meets at most \(K\mu m\) erased edges, and there are at most \(K\mu m^2\) of them in total. Hence the choice is
possible and satisfies the counting rule. In the new batch the layer is not an end of the sequence~\eqref{eq:layerpath}, and \((v,c)\) and \((w,c)\) are not
special, so \(vw\) is a component of the forest of color \(c\) constructed so far.

Let \(\mathcal P\) be the set of strands marked so far, and let the \defn{initial forest} of a color consist of the edges colored in this subsection, including the edges of
its end matchings that are not erased, and its formal edge. The construction gives the following statement. It says that a strand outside \(\mathcal P\) meets the initial forest only in the edges of the end matchings at its two end vertices, and that everything else in the initial forest meets the layers only in vertices of strands in \(\mathcal P\).
\begin{equation}\label{eq:initial}
\begin{minipage}{.86\linewidth}
If a strand of color \(c\) is not in \(\mathcal P\), then in the initial forest of \(c\) its two end vertices are incident with exactly one edge each, namely the edge of the end
matching, and its other vertices are incident with no edge. If a component of the initial forest of \(c\) is not a single edge of an end matching, then every vertex of
this component that is in a layer and has positive degree lies on a strand of color \(c\) in \(\mathcal P\).
\end{minipage}
\end{equation}

\subsection{Correcting the degrees}\label{subsec:requests}

The edges colored so far need not give every vertex its required degree in every color. We first describe the errors by requests and arrange these in pairs. We then satisfy every pair of requests by interchanging two colors along an alternating walk.

\steptitle{Requests for changes of colors}
Every edge of \(H\) between two layers now has its template color, and every other edge of \(H\) has been colored in Subsection~\ref{subsec:initial}. We compare the
resulting degrees of the colors with the required ones. For a vertex \(v\) in a layer and a color \(c\), let \(s(v,c)\) be the number of edges of \(H\) of template color \(c\) that join \(v\) to other
layers. Let \(r(v,c)\) be the number of edges between layers that \(v\) still needs in color \(c\), that is, the required degree of \(v\) in color \(c\) minus its degree
in the initial forest. Both numbers lie in \(\{0,1,2\}\). For every vertex \(v\) in a layer and every color \(c\),
\begin{equation}\label{eq:requestbalance}
 \sum_{c'}\bigl(s(v,c')-r(v,c')\bigr)=0,\qquad\sum_{v'}\bigl(s(v',c)-r(v',c)\bigr)\equiv0\pmod2 .
\end{equation}
In the first sum, both \(\sum_{c'}s(v,c')\) and \(\sum_{c'}r(v,c')\) equal the number of neighbors of \(v\) in other layers, by~\eqref{eq:wheel}. In the second sum,
\(\sum_{v'}s(v',c)\) is even, because it counts every edge of color \(c\) between layers twice. The sum \(\sum_{v'}r(v',c)\) is also even, because all required degrees are even once the formal edge is counted, every edge of the
initial forest contributes two to the sum of the degrees over all vertices, and the vertices of \(X\) already have their required degrees. By~\eqref{eq:initial}, \(s(v,c)=r(v,c)\) if the strand of \(c\) through \(v\) is not in \(\mathcal P\).

By the first equation in~\eqref{eq:requestbalance}, the numbers \((s(v,c)-r(v,c))^+\) and the numbers \((r(v,c)-s(v,c))^+\) have the same sum over all colors \(c\), for every vertex \(v\). Hence we can pair the excesses at \(v\) with the deficits at \(v\): every pair consists of a color \(c\) that has an edge too many at \(v\) and a color \(c'\) that has an edge too few. For every pair we introduce a \defn{request} \(c\to c'\) at \(v\). It asks that the degree of \(c\) at \(v\) decreases by one and that the degree of \(c'\) at \(v\) increases by one. For every request \(c\to c'\) at \(v\) we also choose an edge of color \(c\) at \(v\) between layers, the \defn{requested edge}, at which the change will start.
Different requests with the same vertex \(v\) and the same color \(c\) have different requested edges. There are at most
\(K|\mathcal P|\le K\mu m^2\) requests. At most \(K\mu m\) of them are at any given vertex \(v\). Indeed, if \(s(v,c)\ne r(v,c)\), then the strand of \(c\) through \(v\) satisfies one of the conditions~(1)--(4) in Subsection~\ref{subsec:initial}, or \(v\) is an end of an erased edge that has been recolored with the color \(c\). By Claim~\ref{cl:sparse}(1), both cases together occur for at most \(K\mu m\) colors \(c\). By the counting rule, at most \(K\mu_1m\) requests involve any given color.

We want to satisfy the requests by interchanging two colors along walks. Such an interchange changes the degrees only at the two ends of the walk. Therefore, we first arrange the
requests in pairs that involve the same two colors.

\begin{figure}[!htbp]
\centering
\begin{tikzpicture}[of diagram]
\coordinate (c1) at (-2.1,2);\coordinate (c2) at (2.1,2);\coordinate (c3) at (2.1,-2);\coordinate (c4) at (-2.1,-2);
\coordinate (d1) at (0,1.3);\coordinate (d2) at (1.3,0);\coordinate (d3) at (0,-1.3);\coordinate (d4) at (-1.3,0);
\foreach \a/\b/\c in {d4/c1/d1,d1/c2/d2,d2/c3/d3,d3/c4/d4,d1/d2/d3,d1/d3/d4}{\fill[ofRegionFill] (\a)--(\b)--(\c)--cycle;}
\foreach \a/\b in {c1/c2,c2/c3,c3/c4,c4/c1}{\draw[of blue] (\a)--(\b);}
\foreach \a/\b in {c1/d1,d1/c2,c2/d2,d2/c3,c3/d3,d3/c4,c4/d4,d4/c1,d1/d2,d2/d3,d3/d4,d4/d1,d1/d3}{\draw[of edge] (\a)--(\b);}
\foreach \i in {1,...,4}{\node[of vertex] at (c\i) {};\node[of open vertex] at (d\i) {};}
\node[above left=1pt] at (c1) {$c_1$};\node[above right=1pt] at (c2) {$c_2$};\node[below right=1pt] at (c3) {$c_3$};\node[below left=1pt] at (c4) {$c_4$};
\node[above=2pt] at (d1) {$c_1'$};\node[right=2pt] at (d2) {$c_2'$};\node[below=2pt] at (d3) {$c_3'$};\node[left=2pt] at (d4) {$c_4'$};
\node[above=2pt] at (0,2) {request at \(v_1\)};\node[right=2pt] at (2.1,0) {request at \(v_2\)};\node[below=2pt] at (0,-2) {request at \(v_3\)};\node[left=2pt] at (-2.1,0) {request at \(v_4\)};
\end{tikzpicture}
\caption{The replacement of a cycle of four requests. The vertices are colors. The dashed blue edges are the original requests. The request at \(v_i\) is replaced by two requests at \(v_i\) along the solid edges
\(c_ic_i'\) and \(c_i'c_{i+1}\). Every shaded triangle stands for three requests at an additional vertex, whose total effect is zero. Every solid edge now belongs to exactly two requests.}\label{fig:requests}
\end{figure}
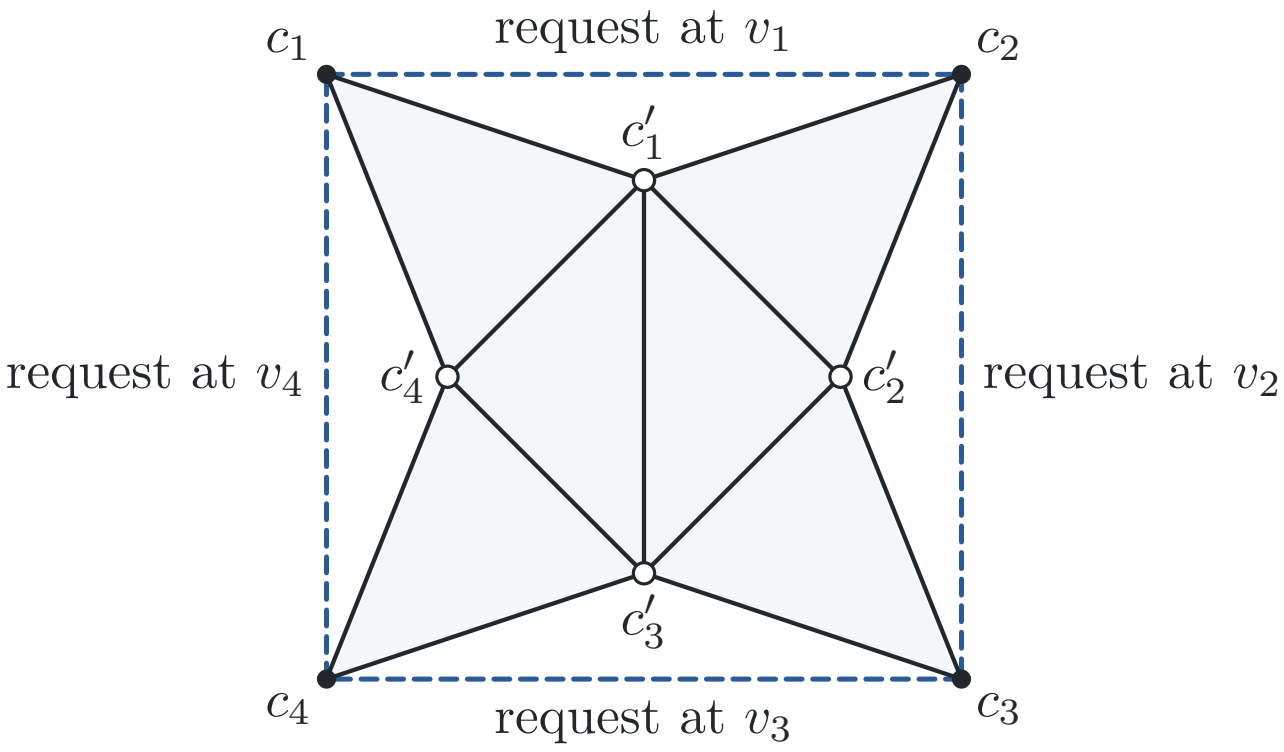

\smallskip\noindent\emph{Dividing the requests into cycles.} We replace the requests by other requests with the same total effect, and we divide the new requests into pairs such that the two requests of a pair involve the same two colors. Figure~\ref{fig:requests} shows an example. Let \(\Gamma\) be the multigraph whose vertices are the colors, with one edge \(cc'\) for every request
\(c\to c'\). The degree of a color \(c\) in \(\Gamma\) is \(\sum_v|s(v,c)-r(v,c)|\), and this number is even by the second part of~\eqref{eq:requestbalance}. Hence \(E(\Gamma)\) has a partition into cycles, where a pair of
parallel edges is also a cycle. Consider one of these cycles with colors \(c_1,\ldots,c_h\) in order, where \(h\ge2\), and let the edge joining \(c_i\) and \(c_{i+1}\)
come from a request at the vertex \(v_i\), with indices modulo \(h\).

We first replace each of these requests by two requests. The colors \(c_i\) and \(c_{i+1}\) may belong to the same batch, but the construction of the walks below requires two different batches. We therefore choose additional colors \(c_1',\ldots,c_h'\) as described below, and replace the request at \(v_i\) by two
requests through \(c_i'\): a request \(c_i\to c_{i+1}\) by \(c_i\to c_i'\) and \(c_i'\to c_{i+1}\), and a request \(c_{i+1}\to c_i\) by \(c_{i+1}\to c_i'\) and
\(c_i'\to c_i\). Together they have the same effect as the original request.

We then add further requests whose total effect is zero. For every \(i\in[h]\), add three requests \(c_{i-1}'\to c_i\), \(c_i\to c_i'\) and
\(c_i'\to c_{i-1}'\) at an additional vertex, which is a vertex of some layer that we choose later. Their total effect on the degrees at this vertex is zero. Now the pairs of colors \(\{c_{i-1}',c_i\}\) and \(\{c_i,c_i'\}\) occur in exactly
two requests each, one at \(v_{i-1}\) or \(v_i\) and one at the additional vertex. The pairs \(\{c_{i-1}',c_i'\}\) with \(i\in[h]\) remain. If \(h=2\), then this is the same pair
twice. If \(h\ge3\), then \defn{triangulate} the polygon with corners \(c_1',\ldots,c_h'\), that is, divide it into triangles by diagonals that do not cross, such that every corner lies on at most two diagonals; for example, cut off corners alternately
at the two ends of the sequence. For every triangle, add three requests around the triangle at a further additional vertex, again with total effect zero. Then each side and each diagonal
occurs in exactly two requests, as in Figure~\ref{fig:requests} for \(h=4\). Thus all requests are divided into pairs, and the two requests of a pair involve the same two colors. Their directions may agree or differ.

\smallskip\noindent\emph{Choosing the additional colors and vertices.} We make the choices such that the two colors of every pair belong to different batches. Then the walks constructed below can reach every layer, and their two portions can meet. Of the two requests that replace an original request, the one with the same first color keeps the requested edge of the original request. For every other new request we still have to specify the requested edge. For such a request \(c\to c'\) at \(v\) we require that the strand of \(c\) through \(v\) is unmarked, mark it, and choose one of its edges at \(v\) as the requested edge. At an additional vertex, this applies to the three colors of the corresponding triple. It may happen that an edge is the requested edge of requests at both of its ends. Then it was the requested edge of two original requests, that is, of requests that were present before the replacement, because every other requested edge lies on a strand that was unmarked and is used only once. In this case, each of the two original requests has been replaced by two requests through an additional color, and we require that these two additional colors belong to different batches. This is needed because the walks that begin at the two ends of this edge will start with the same switch.

Choose \(c_1',\ldots,c_h'\) in this order. For \(c_i'\) we avoid the batches of \(c_i\) and \(c_{i+1}\). If \(h\ge3\), then we also avoid the batches of the colors \(c_k'\) with \(k<i\) that are joined to \(c_i'\) by a side or a diagonal of the triangulated polygon; there are at most four of them. If \(h=2\) and \(i=2\), then we also avoid the batch of \(c_1'\). Finally, the last requirement of the previous paragraph excludes at most one further batch. Hence at most seven of the \(11\) batches are excluded; this is one reason for the number of batches. In an
allowed batch, the strand of \(c_i'\) through \(v_i\) varies injectively with \(c_i'\), so at most \(K\mu_1m\) choices are excluded. Next, choose each additional vertex in an arbitrary layer. For each of its three colors, which lie in distinct batches, the strand through the vertex varies injectively, so at most \(K\mu_1m\) choices are
excluded. There are two kinds of fixed labels in these choices. The rows or columns of the vertices \(v_i\) occur at most \(K\mu m\) times, by the bound on the number of requests at a
vertex. The colors of the triples occur at most \(K\mu_1m\) times, by the bound on the number of requests of a color and by the counting rule for the varying colors
\(c_i'\). Hence the counting rule is satisfied.

\begin{figure}[!htbp]
\centering
\begin{tikzpicture}[of diagram]
\foreach \x in {0,...,6}{\draw[of region] ({1.9*\x-.16},-1.1) rectangle ({1.9*\x+.16},1.1);}
\foreach \x/\y in {0/.2,1/.8,2/-.4,3/.3,4/-.8,5/.6,6/-.2}{\coordinate (p\x) at (1.9*\x,\y);}
\draw[of red] (p0)--(p1);\draw[of blue] (p1)--(p2);\draw[of red] (p2)--(p3);\draw[of blue] (p3)--(p4);\draw[of red] (p4)--(p5);\draw[of blue] (p5)--(p6);
\foreach \x in {0,...,6}{\node[of vertex] at (p\x) {};}
\foreach \x/\l in {0/j,1/{j'},2/j,3/{j'},4/j,5/{j'}}{\node at ({1.9*\x+.95},1.4) {batch $\l$};}
\node[left] at (-.25,.2) {$v$};\node[right] at (11.65,-.2) {$v'$};\node[above=4pt] at (p3) {$u$};
\draw[of arrow] (.2,-1.45)--(5.4,-1.45);\draw[of arrow] (11.2,-1.45)--(6,-1.45);
\node[below=1pt] at (2.8,-1.5) {first portion};\node[below=1pt] at (8.6,-1.5) {second portion};
\end{tikzpicture}
\caption{A walk for a pair of requests at the vertices \(v\) and \(v'\) that involve the colors \(c\) (solid red) and \(c'\) (dashed blue), shown before the interchange. The strips are layers, and the batch of every step is written above it. The two portions start at \(v\) and \(v'\) and meet at the vertex \(u\).
Interchanging \(c\) and \(c'\) on the walk changes the degrees of these colors only at \(v\) and \(v'\), because every other vertex of the walk is incident with one edge of each color.}\label{fig:walk}
\end{figure}
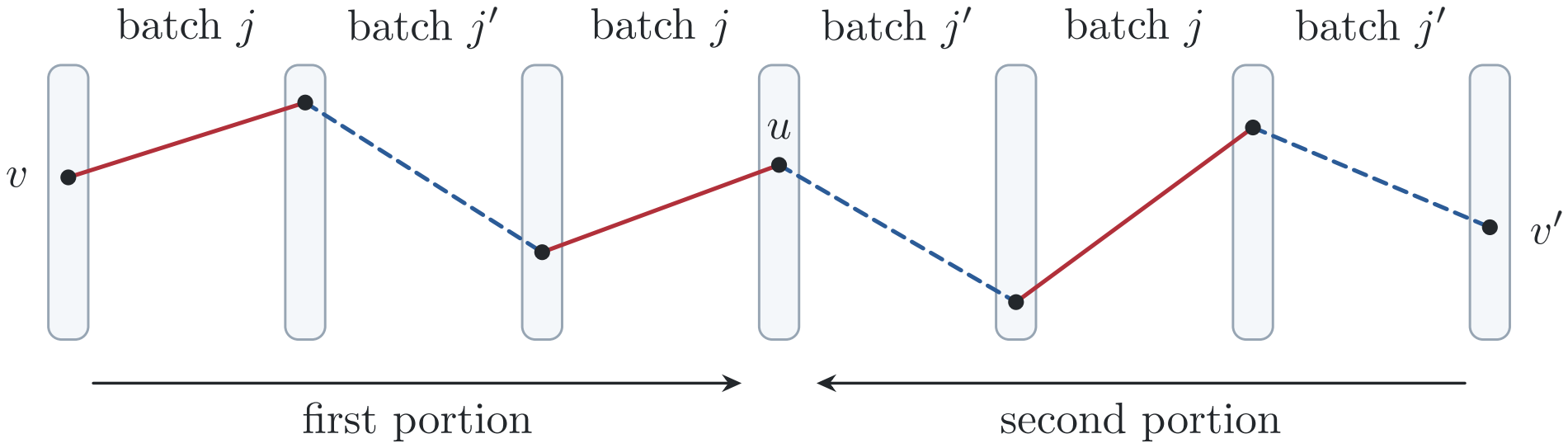

\steptitle{Alternating walks}
We now satisfy every pair of requests. Let the two requests of a pair involve the colors \(c\) and \(c'\) in the batches \(j\) and \(j'\), where \(j\ne j'\). We construct a walk
whose edges alternate between \(c\) and \(c'\) and whose first and last edges are the two requested edges, or edges that take their places after a switch. Interchanging \(c\) and \(c'\) on such a walk changes the degrees of \(c\) and \(c'\) at each of its two ends by one, as the two requests demand, and it does not change the degree of any color at the internal vertices. We construct the walk from its two ends, and we make the two portions meet at a common vertex; see Figure~\ref{fig:walk}.

\smallskip\noindent\emph{The sequence of layers.} We first fix the layers through which the walk passes, and we choose its vertices later. The first and the last step of the walk are the steps that contain the two requested edges. We show that their inner ends can be
joined by a sequence of layers of bounded length whose steps alternate between batch \(j\) and batch \(j'\), where we can prescribe the batch of the first step and the parity of the number of
steps. From a layer \(\ell\), the step of batch \(j\) with sum \(2j+1\) followed by the step of batch \(j'\) with sum \(2j'+1\) leads to the layer \(\ell+2(j'-j)\). Steps with odd sums exist
at every layer. Since \(11\) is prime, repeating this pair of steps reaches every layer of the same parity as \(\ell\). At a layer \(\ell\notin\{j,j+11\}\) the step with sum \(2j\) exists, and
followed by the step with sum \(2j'+1\) it leads to \(\ell+2(j'-j)+1\), which has the other parity. Hence every layer can be reached by an even number of steps starting with
either batch. For an odd number of steps, add at the end the step of the required batch that has an odd sum. We choose the parity for which the last requested edge continues the alternation. Eleven repetitions of the pair of steps with the sums \(2j+1\) and \(2j'+1\) lead back to the layer \(\ell\). By inserting such repetitions we may assume that every walk has at least six steps, so that both portions of the walk have several steps before they meet. All walks have at most \(K\) steps.

\smallskip\noindent\emph{Rules for the switches.} We build the walks by means of switches~\eqref{eq:switch}. Recall that a marked strand cannot be used by later choices. In Subsection~\ref{subsec:fourjoins} we need that every component of every color contains four consecutive steps of a strand that has not been changed on these steps. We ensure this by two rules. Two strands of color \(c\) are \defn{partners} if an edge of an end matching of \(c\) joins them. When we \defn{protect} a
strand, we require that it is unmarked, mark it, and do not change it on any step.
\begin{enumerate}[label=\textup{(R\arabic*)}]
\item At every switch with center \((a,b,c)\) and second row \(a'\), we require that the strands \((a,b',c^*)\), \((a',b,c^*)\) and \((a',b',c)\) are unmarked. We mark them and protect both partners
of \((a',b',c)\).
\item When a walk with colors \(c\) and \(c'\) arrives at a new internal vertex \(v\) on an edge of color \(c\), we require that the strand of color \(c'\) through \(v\) is unmarked. We mark it,
keep its edge at \(v\) on the next step for the continuation of the walk, and protect both of its partners. This rule is not applied at the vertex where the two portions of a walk
meet.
\end{enumerate}
An unmarked strand has two partners, because strands at erased edges and at fixed points have been marked. The two partners are distinct, since exactly one of \(\rho_c\) and \(\sigma_c\)
preserves the halves. The rules have the following purpose. An edge whose color has been changed meets a strand of its new color that has been changed on one step only. Such a strand is either unchanged on many consecutive steps itself, or it leads through an end matching to a protected partner. This will be used in the proof of Claim~\ref{cl:intact}.

\smallskip\noindent\emph{Starting the walks.} Process every strand of \(\mathcal P\) on each of its \(21\) steps on which its
edge belongs to \(H\), and process every additional strand marked for a new requested edge on the step containing this edge. To process an entry \((a,b,c)\) on a step, apply a
switch~\eqref{eq:switch} with center \((a,b,c)\) for a row \(a'\) in the half opposite to \(a\) such that the two rules are satisfied. If the edge \(ab\) is the requested edge of a request \(c\to c_a\) at \(a\), then the
walk of this request starts at \(a\) with the edge \(ab'\), which now has color \(c\). If \(ab\) is the requested edge of a request \(c\to c_b\) at \(b\), then the walk of this request starts at
\(b\) with the edge \(a'b\). Thus the choice of \(a'\) determines the second vertex of the walk, and we have many choices for it. If both cases occur, then we start both walks. The following tables show the colors on the four edges in this case, before the switch, after the
switch, and after the interchanges along the two walks.
\[
 \begin{array}{c|cc}
     & b&b'\\ \hline
   a & c&c^*\\
   a' & c^*&c
 \end{array}
 \quad\longrightarrow\quad
 \begin{array}{c|cc}
     & b&b'\\ \hline
   a & c^*&c\\
   a' & c&c^*
 \end{array}
 \quad\longrightarrow\quad
 \begin{array}{c|cc}
     & b&b'\\ \hline
   a & c^*&c_a\\
   a' & c_b&c^*
 \end{array}
\]
We also process the edges that are not requested edges, so that every edge of \(H\) on a strand of \(\mathcal P\) changes its color. At the end of the proof of Claim~\ref{cl:intact} we use this to exclude components without changed edges.

\smallskip\noindent\emph{Continuing the walks and meeting.} After all walks have been started, extend the two portions of each walk from its two ends. Suppose that a portion has arrived
at \(v\), and that the strand \((a,b,c')\) through \(v\) is kept for the next step. Apply a switch with center \((a,b,c')\) on this step, as at a start with one requested edge at \(v\), and continue
along the edge at \(v\) that has color \(c'\) after the switch. This is the edge \(ab'\) if \(v\) lies in row \(a\), and the edge \(a'b\) if \(v\) lies in column \(b\). Continue until two steps remain between the two portions. For these two steps, the two switches must lead to a
common vertex \(u\) of the layer between them. Each portion can reach the vertices in one half of this layer with respect to the labels of its batch. The two batches are different, so by
Claim~\ref{cl:sparse}(2) there are at least \(m/5\) common vertices.

\smallskip\noindent\emph{The choices exist.} At a switch with a given center there are \(m/2\) choices of \(a'\), and at least \(m/5\) choices at a meeting vertex. The strands in color \(c\)
that must be unmarked by~(R1), namely \((a',b',c)\) and its partners, vary injectively in a fixed color. The strands \((a,b',c^*)\) and \((a',b,c^*)\) vary injectively along the fixed row \(a\)
and the fixed column \(b\). The strands in~(R2) vary injectively in the fixed color of the walk. Hence at most \(K\mu_1m<m/10\) choices are excluded in each case. If two walks start at the same
switch, then the colors \(c_a\) and \(c_b\) and the center color \(c\) lie in three distinct batches, so the strands required for them do not coincide.

We verify the counting rule. A walk color is fixed at most \(K\) times for each request. The row, column and color of a center are fixed when the center is processed. A strand of \(\mathcal P\) is a
center at most \(21\) times. Every other strand is a center at most once, and it was marked in an earlier choice in which its varying labels satisfied the counting rule and its fixed
labels were counted. Hence every label is fixed at most \(K\mu_1m\) times. Each walk uses at most \(K\) switches, so the total number of marked strands is at most \(K(|\mathcal P|+1)\le K\mu m^2\).

\smallskip\noindent\emph{The interchanges.} On every step, different switches use disjoint sets of entries, because all entries of a switch other than its center are unmarked before the switch, and
every center is used at most once on a step. The edges of all walks are therefore distinct edges of \(H\). Now interchange the two colors along every walk. The switches do not change the degree of any color at any vertex, and
the interchanges satisfy all requests, where the additional requests have total effect zero. Thus every vertex has its required degree in every color. In other words, if the formal edge is counted, then in every color \(c\) the vertices outside \(I_c\) have degree two and lie on cycles, and the vertices in \(I_c\) are isolated. Delete the formal edges. Then in every color \(c\), one
component is a path that joins \(x_c\) and \(y_c\), and all other components with at least one edge are cycles. Together they contain exactly the vertices outside \(I_c\). Hence the color class of \(c\) is a linear forest if and only if there is no such cycle.

\subsection{Joining the components}\label{subsec:fourjoins}

It remains to join, in every color, all components with at least one edge into a single path. Then every color class is a linear forest. We say that a strand of color \(c\) is \defn{intact} on a step if its edge on this step belongs to \(H\) and still has the color \(c\). The following claim provides a place for four switches in every component. The strand in this claim is marked, so no later choice for another component uses it.

\begin{localclaim}\label{cl:intact}
For every color \(c\), every component in color \(c\) with at least one edge contains four consecutive steps of a marked strand of \(c\) that is intact on these steps.
\end{localclaim}

\begin{proof}
We first consider components containing an edge whose color was changed. There are three kinds of such edges.

\smallskip\noindent\emph{Edges of a walk.} Suppose that an edge received its color \(c\) in an interchange along a walk. Let \(v\) be the end of this edge at which the portion of the walk that contains the edge arrives. Then \(v\) is an internal vertex of the walk, and the other edge of the walk at \(v\) had the color \(c\) before the interchange. It belonged to a switch in which the strand \(P\) of color \(c\) through \(v\) was changed, and \(P\) was marked by~(R2), or by~(R1) if \(v\) is the vertex where the two portions meet. This strand was changed on one step only. The
part of \(P\) on the other side of \(v\) is intact and leads to an end matching and then to a protected partner of \(P\), which is intact on all \(21\) steps. If \(v\) is an end vertex of \(P\), then the end
matching is incident with \(v\). In both cases the partner belongs to the same component and supplies the four steps.

\smallskip\noindent\emph{Edges in the center color of a switch.} Suppose that an edge received its color \(c\) in a switch with center color \(c\) and is not on a walk. It has an end on the strand
\((a',b',c)\) of~(R1), which was changed on one step only, and the same argument applies.

\smallskip\noindent\emph{Edges in the other color of a switch.} Suppose that an edge received its color \(c^*\) in a switch as in~\eqref{eq:switch} on the \(i\)th step of the batch. The edge joins a vertex of
one of the strands \((a,b',c^*)\) and \((a',b,c^*)\) to a vertex of the other one, and each of these strands was changed on the \(i\)th step only. Following the first strand in one direction and the second
strand in the other direction, we obtain \(i-1\) and \(21-i\) intact steps. One of these two numbers is at least \(10\).

Now suppose that a component contains no changed edge; we derive a contradiction. Every edge of \(H\) on a strand of \(\mathcal P\) was changed, so no edge of the component between two layers
lies on a strand of \(\mathcal P\). If the component contains no edge between two layers, then it is contained in the initial forest without its formal edge. Otherwise, let \(f\) be an edge of the initial forest in the component. Since the component is connected, the component of the initial forest that contains \(f\) has a vertex that is incident with an edge between two layers in our component. This vertex lies on a strand of color \(c\) that is not in \(\mathcal P\), so by~\eqref{eq:initial} the edge \(f\) is an edge of an end matching. Hence our component is contained in the Hamilton path of color \(c\) in the template. Recall that every component with at least one edge is a cycle or a path joining \(x_c\) and \(y_c\). In the first case, in which our component has no edge between two layers, it is neither
a cycle nor a path joining \(x_c\) and \(y_c\), because the initial forest is acyclic even with the formal edge, a contradiction. In the second case our component is contained in a Hamilton path and hence not a cycle, so it is the path joining
\(x_c\) and \(y_c\). Then \(x_c\notin X\). Since \(x_c\in S_c\), the pair \((x_c,c)\) is special, so the edges of the end matchings at \(x_c\) were erased and the strand of \(c\) through \(x_c\) is in
\(\mathcal P\). Thus the edge of the component at \(x_c\) joins two layers and lies on a strand of \(\mathcal P\), a contradiction.
\end{proof}

For every component with at least one edge, fix one interval of four consecutive steps as in Claim~\ref{cl:intact}, and call it \defn{reserved}. Two reserved intervals of
the same color are disjoint, because they belong to different components.

\smallskip\noindent\emph{Choosing three strands.} Suppose that the color class of some color \(c\) has at least two components with edges. There are \(m\) strands of color \(c\), so one of these components contains at most \(m/2\) unmarked strands. Let \(D\) be such a component, and let \(a\) be the row
of the strand containing its reserved interval. We want to join \(D\) to other components by means of two further strands, and the proof of Claim~\ref{cl:threecycle} requires that these are traversed in opposite directions. Orient every other component along a traversal. We claim that in the half of rows opposite to \(a\), at least \(m/9\) unmarked strands outside \(D\) are traversed in
each of the two directions. At least \(m/2-K\mu_1m\) unmarked strands lie outside \(D\). At most \(K\mu_1m\) unmarked strands have a marked partner. One of the two end matchings of \(c\) joins strands in different
halves, so each half contains at least \(m/4-K\mu_1m\) unmarked strands outside \(D\). The other end matching joins strands in the same half. Two strands joined by an edge of an end matching are traversed in opposite
directions, one towards the layer of this matching and one away from it. Hence in each half, at least \(m/8-K\mu_1m\ge m/9\) unmarked strands outside \(D\) are traversed in each direction.

Choose two such strands in rows \(a_1\) and \(a_2\) of the half opposite to \(a\) that are traversed in opposite directions. When we choose each of them, we also require that the two strands of the auxiliary color in the
switch on \(a,a_1\) or on \(a,a_2\), respectively, are unmarked. These strands vary injectively along row \(a\) and column \(f_c(a)\), so at most \(K\mu_1m\) choices are excluded. Mark the six new strands, two of color \(c\) and four of
auxiliary colors; the two auxiliary colors are distinct because their entries lie in the same row \(a\).

\begin{figure}[!htbp]
\centering
\begin{tikzpicture}[of diagram]
\foreach \x in {0,...,4}{\draw[of region] ({2*\x-.16},-1.25) rectangle ({2*\x+.16},1.25);}
\draw[of edge] (0,0)--(2,.9)--(4,.9)--(6,0)--(8,-.9);
\draw[of blue,preaction={draw=white,line width=3.4pt,solid}] (0,-.9)--(2,-.9)--(4,0)--(6,.9)--(8,.9);
\draw[of red,of gap] (0,.9)--(2,0)--(4,-.9)--(6,-.9)--(8,0);
\foreach \x in {0,...,4}{\foreach \y in {-.9,0,.9}{\node[of vertex] at (2*\x,\y) {};}}
\foreach \x/\l in {1/{\{a,a_1\}},3/{\{a,a_2\}},5/{\{a,a_1\}},7/{\{a,a_2\}}}{\node at (\x,1.6) {$\l$};}
\node[left] at (-.25,.9) {$a_1^-$};\node[left] at (-.25,0) {$a^-$};\node[left] at (-.25,-.9) {$a_2^-$};
\node[right] at (8.25,.9) {$a_1^+$};\node[right] at (8.25,0) {$a^+$};\node[right] at (8.25,-.9) {$a_2^+$};
\end{tikzpicture}
\caption{The three strands of color \(c\) in the rows \(a_1,a,a_2\) after the four switches. The strips are the five layers on the four steps, and the rows of each switch are written above its step. The strand that starts in row \(a_1\) (solid red) ends in row \(a\), the one that
starts in row \(a\) (dark) ends in row \(a_2\), and the one that starts in row \(a_2\) (dashed blue) ends in row \(a_1\).}\label{fig:threestrands}
\end{figure}
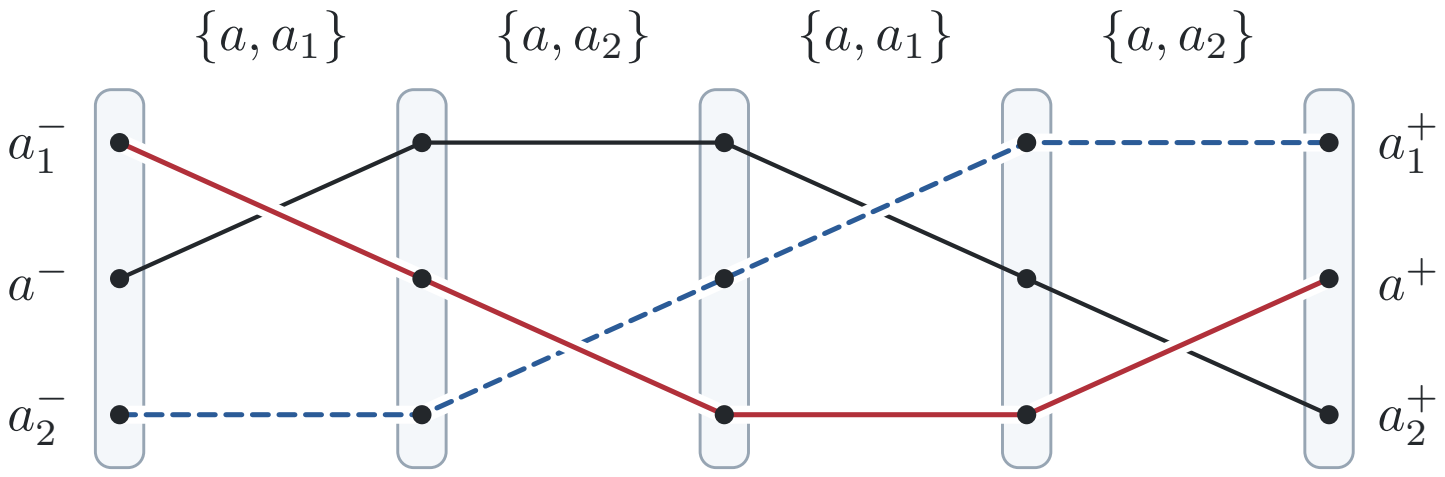

\smallskip\noindent\emph{The four switches.} On the four steps of the reserved interval of \(D\), in this order, apply the switches in color \(c\) on the rows
\[
 \{a,a_1\},\qquad\{a,a_2\},\qquad\{a,a_1\},\qquad\{a,a_2\} .
\]
A switch on \(\{a,a_1\}\) exchanges the continuations of the two strands in rows \(a\) and \(a_1\), both in color \(c\) and in its auxiliary color. In each auxiliary color the same exchange is made twice, so after the four
steps every strand of this color continues as before. The components of this color change only in that the two strands exchange their parts between the two switches. In particular, the number of components does not change. Since both strands were unmarked, no reserved interval lies on them, so every
component still contains its reserved interval. In color \(c\), the following table shows the row that is reached after each of the four switches from a given initial row.
\[
 \begin{array}{c|cccc}
    \text{initial row}& \{a,a_1\}&\{a,a_2\}&\{a,a_1\}&\{a,a_2\}\\ \hline
    a_1 & a & a_2 & a_2 & a \\
    a & a_1 & a_1 & a & a_2 \\
    a_2 & a_2 & a & a_1 & a_1
 \end{array}
\]
Hence the four switches change the connections of the three strands by the cyclic permutation \(a_1\mapsto a\mapsto a_2\mapsto a_1\); see Figure~\ref{fig:threestrands}.

\begin{localclaim}\label{cl:threecycle}
After the four switches, the vertices of \(D\) and of the components of color \(c\) that contained the strands in rows \(a_1\) and \(a_2\) form a single component of color \(c\).
\end{localclaim}

\begin{proof}
Let \(a^-\) and \(a^+\) be the ends of the strand in row \(a\) on the two sides of the four steps, and define \(a_1^-,a_1^+\) and \(a_2^-,a_2^+\) in the same way. After the switches, the connections across the four steps are \(a_1^-a^+\), \(a^-a_2^+\) and
\(a_2^-a_1^+\). The parts of the components outside the four steps do not change. The end \(a^+\) is connected to \(a^-\) outside the four steps, if we regard the path in color \(c\) as closed by its formal edge.

If \(a_1\) and \(a_2\) lie in different components, then \(a_1^+\) is connected to \(a_1^-\) and \(a_2^+\) to \(a_2^-\) outside the four steps. Then \(a_1^-,a^+,a^-,a_2^+,a_2^-,a_1^+,a_1^-\) are successively connected. If \(a_1\) and \(a_2\) lie in the
same component, then this component traverses the two strands in opposite directions, so outside the four steps \(a_1^+\) is connected to \(a_2^+\) and \(a_1^-\) to \(a_2^-\). Then \(a_1^-,a^+,a^-,a_2^+,a_1^+,a_2^-,a_1^-\) are
successively connected. In both cases all three strands belong to one cycle, and removing the formal edge, if it is present, leaves a path.
\end{proof}

Thus the number of components of color \(c\) decreases, and the number of components of every other color does not change. The reserved intervals of the other components of color \(c\) that were merged remain intact, because all entries of the
switches other than those of row \(a\) were unmarked. We keep one of them as the reserved interval of the merged component. Each reserved interval is used at most once, and the number of reserved intervals is at most \(21\) times the
number of strands marked before this subsection. The labels \(a\), \(f_c(a)\) and \(c\) are fixed at most \(K\) times for each reserved interval on the strand \((a,f_c(a),c)\). Hence the counting rule holds, and at most \(K\mu m^2\)
strands are marked at any time. The switches in different batches use different edges, and those in the same batch use different entries. We repeat this operation until, for every color \(c\), the color class of \(c\) consists of a single path with at least one edge
and of the isolated vertices in \(I_c\). Then every color class is a linear forest with the required properties. Adding the paths and the colors removed in Subsection~\ref{subsec:reduce} completes the proof of Lemma~\ref{lem:layouts}, and hence also the proof of Theorem~\ref{thm:extend}.\hfill\(\square\)

\section[Proof of Theorem~\ref*{thm:lists}]{Proof of Theorem~\ref{thm:lists}}\label{sec:ranks}

We now prove the two theorems from which we deduced Theorem~\ref{thm:ext} in Section~\ref{sec:extproof}. We begin with Theorem~\ref{thm:lists}, in which we have to join many paths at the same time by adding edges between their ends. Each join uses two path ends and one further object that can be used only once, namely a list. The same situation occurs in
Subsection~\ref{sec:joining}, where the further object is an edge of a bipartite graph. We regard every possible join as a triple that consists of two path ends and one further object. A set of pairwise disjoint triples respects these restrictions, but it
might join some paths into a cycle. In Subsection~\ref{subsec:rankmatching} we state Lemma~\ref{lem:ranks}, which gives a set of pairwise disjoint triples that creates no cycle and misses only few elements of prescribed sets of path ends and lists. For the lists that are missed we use a few paths that we reserve in advance. In this way we deduce Theorem~\ref{thm:lists} from the lemma. We prove the lemma in Subsection~\ref{subsec:ranksproof}.

\subsection[Deduction of Theorem~\ref*{thm:lists}]{Deduction of Theorem~\ref{thm:lists} from a matching lemma}\label{subsec:rankmatching}

We first describe the possible joins by a hypergraph, whose edges are the triples mentioned above. We then define the sets in which a collection of disjoint triples may miss only few elements. Finally, we state the lemma and deduce Theorem~\ref{thm:lists} from it.

Let \(\mathcal P\) be a finite collection of disjoint paths. For a path with one vertex we distinguish two ends, so that
every path has exactly two \defn{path ends}. A \defn{\(3\)-uniform hypergraph} consists of a set of vertices and a set of edges, each of which is a set of three vertices. A \defn{matching} in a hypergraph is a set of pairwise disjoint edges. Let \(\mathcal H\) be a finite \(3\)-uniform hypergraph whose vertices are some
path ends of \(\mathcal P\) and further elements, called \defn{labels}, and in which every edge is a \defn{triple}
consisting of one label and two path ends of different paths. Joining the two path ends of a triple means adding an edge
between the corresponding vertices. Suppose that every
triple has a weight in \([0,1]\). The \defn{degree} of a vertex of \(\mathcal H\) is the number of triples that contain it, its
\defn{weighted degree} is the sum of their weights, and the \defn{codegree} of two vertices is the number of triples that
contain both.

A \defn{control set} is a set \(S\) of vertices of \(\mathcal H\) together with a number \(m_S\), called its \defn{scale}. We call a
vertex of \(\mathcal H\) \defn{controlled} if it lies in at least one control set. The number of vertices of a control set that are missed by a
matching will be small compared with its scale. In the following lemma, \(\mu\) is the typical weighted degree in
\(\mathcal H\), and \(h\) measures the precision.

\Needspace{12\baselineskip}
\begin{lemma}\label{lem:ranks}
Let \(h\) be a sufficiently large number, and let \(h^{50}\le \mu\le\mathrm e^h\).
Let \(\mathcal P\) be a finite collection of disjoint paths, let \(\mathcal H\) be a weighted hypergraph of triples as above, and let a finite family of control sets be given. Suppose that
\begin{enumerate}[label=\textup{(\roman*)}]
\item all codegrees in \(\mathcal H\) are at most two;
\item every weighted degree is at most \((1+h^{-8})\mu\), and the weighted degree of every controlled vertex is at least
\((1-h^{-8})\mu\);
\item every control set \(S\) satisfies \(m_S\ge \mu\) and \(|S|\le10m_S\);
\item every vertex of \(\mathcal H\) has degree at most \(\mathrm e^h\) and lies in at most \(\mathrm e^h\) control sets, and every
control set has at most \(\mathrm e^h\) vertices.
\end{enumerate}
Then \(\mathcal H\) has a matching that covers all but at most \(2m_S/h\) vertices of every control set \(S\), such that joining the two path ends of every triple of the matching transforms \(\mathcal P\) into a collection of disjoint paths.
\end{lemma}

We first deduce Theorem~\ref{thm:lists} from this lemma. The labels are the lists, and we need a choice for every label, not only for most of them. We therefore reserve
some paths for the labels missed by the matching of Lemma~\ref{lem:ranks}. Since the lists may have very different lengths, we use control sets of different scales for the missed labels.

\begin{proof}[Proof of Theorem~\ref{thm:lists}]
We reserve a small random set of paths, apply Lemma~\ref{lem:ranks} to the other paths, and use the reserved paths for the lists that are
missed.

\smallskip\noindent\emph{Reserving paths.} Reserve every path independently with probability \(\alpha/20\). A pair is
\defn{primary} if neither of its paths is reserved, and \defn{spare} if both are. Let \(a_j\) be the number of primary
pairs in \(\mathcal L_j\). We require
\begin{equation}\label{eq:reserve}
 a_j\ge\Bigl(1-\frac\alpha3\Bigr)|\mathcal L_j|,\qquad\text{and that \(\mathcal L_j\) contains at least }\frac{\alpha^2}{800}|\mathcal L_j|\text{ spare pairs.}
\end{equation}
The expected numbers of primary and of spare pairs are at least \((1-\alpha/10)|\mathcal L_j|\) and \(\alpha^2|\mathcal L_j|/400\), respectively. By~(ii) of Theorem~\ref{thm:lists}, the choice for one path affects at
most four pairs of a list, two at each of its ends, and a list involves at most \(2|\mathcal L_j|\) paths. By Lemma~\ref{lem:bdiff}, a requirement fails with probability
at most \(2\exp(-\alpha^4|\mathcal L_j|/10^8)\). The ends of every path lie in pairs of at most \(2b^2\) lists, and every list involves at most \(2b^2\) paths. Since
\(|\mathcal L_j|\ge(\log b)^{200}\), Lemma~\ref{lem:local} gives an outcome satisfying~\eqref{eq:reserve} for all \(j\).

\smallskip\noindent\emph{Applying Lemma~\ref{lem:ranks}.} Let \(h=(\log b)^2\) and \(\mu=\lceil h^{50}\rceil\). Let the vertices of \(\mathcal H\) be the labels
\(1,\ldots,s\) and the ends of the paths that are not reserved, and let \(\mathcal H\) have one triple \(\{j\}\cup e\) of weight \(\mu/a_j\) for every primary pair
\(e\in\mathcal L_j\). In this paragraph and the next one, (i)--(iii) are the hypotheses of Theorem~\ref{thm:lists}. By~\eqref{eq:reserve} and~(i), the weights are at most one. Every label has weighted degree exactly \(\mu\). By~(iii)
and~\eqref{eq:reserve}, every path end has weighted degree at most \(\mu(1-\alpha)/(1-\alpha/3)\le \mu\). All codegrees are at most two by~(ii), because the lists are pairwise disjoint.

We introduce control sets that contain only labels. For every reserved path \(P\) and every power of two \(m\), let \(S_{P,m}\) be the set of labels \(j\)
such that \(m\le|\mathcal L_j|<2m\) and some spare pair in \(\mathcal L_j\) contains an end of \(P\). If \(S_{P,m}\) is not empty, then it is a control set
of scale \(m\). Every label in \(S_{P,m}\) contributes at least \(1/(2m)\) to the sum in~(iii) for one of the two ends of \(P\), so
\(|S_{P,m}|\le4m\). Moreover, \(m\ge(\log b)^{200}/2\ge \mu\). All degrees, the sizes of the control sets, and the numbers of control sets containing a given label are
at most \(4b^4\le\mathrm e^h\). Hence Lemma~\ref{lem:ranks} gives a matching that joins the paths that are not reserved into a collection of disjoint
paths and misses at most \(2m/h\) labels of every control set \(S_{P,m}\).

\smallskip\noindent\emph{The missed labels.} For every missed label \(j\), choose independently and uniformly a spare pair of \(\mathcal L_j\). Fix a
reserved path \(P\). A missed label \(j\in S_{P,m}\) has at most four spare pairs containing an end of \(P\), so by~\eqref{eq:reserve} it chooses one of
them with probability at most \(3200/(\alpha^2m)\). There are at most \(4\log b\) possible values of \(m\). The expected number of chosen pairs that contain
an end of \(P\) is therefore at most
\[
 4\log b\cdot\frac{2m}h\cdot\frac{3200}{\alpha^2m}=\frac{25600\log b}{\alpha^2h}=\frac{25600}{\alpha^2\log b} .
\]
For two missed labels \(i\) and \(j\), a pair \(e\in\mathcal L_i\) and a pair \(e'\in\mathcal L_j\) that involve a common path, consider the event that
\(i\) chooses \(e\) and \(j\) chooses \(e'\). Fix \(i\) and \(e\), and consider, for every other missed label \(j\), the probability that \(j\) chooses a pair involving one of the two
paths of \(e\). The sum of these probabilities is at most \(51200/(\alpha^2\log b)\). Averaging over \(e\), we see that the total probability of the events involving the label \(i\) is at most
\(51200/(\alpha^2\log b)\). Every event depends on two choices. For large \(b\) Lemma~\ref{lem:local}, with weights equal to twice the probabilities, gives an outcome in which
none of these events occurs. Then the pairs chosen by the missed labels involve distinct reserved paths, so they join these paths in disjoint pairs. Together with the paths
obtained from the matching this gives a linear forest.
\end{proof}

\subsection[Proof of Lemma~\ref*{lem:ranks}]{Proof of Lemma~\ref{lem:ranks}}\label{subsec:ranksproof}

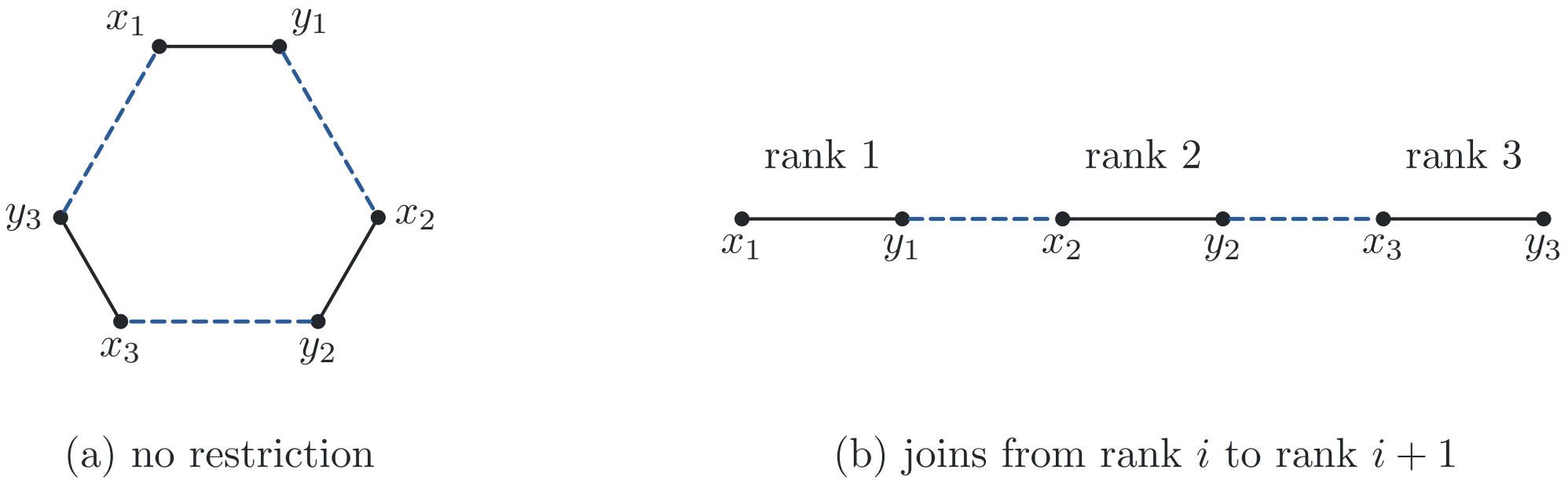
\begin{figure}[!htbp]
\centering
\begin{tikzpicture}[of diagram]
\begin{scope}
\foreach \i/\an in {1/90,2/330,3/210}{
 \node[of vertex] (a\i) at ({1.35*cos(\an+22)},{1.35*sin(\an+22)}) {};
 \node[of vertex] (b\i) at ({1.35*cos(\an-22)},{1.35*sin(\an-22)}) {};
 \draw[of edge] (a\i)--(b\i);
}
\node[above left=1pt] at (a1) {$x_1$};\node[above right=1pt] at (b1) {$y_1$};
\node[right=2pt] at (a2) {$x_2$};\node[below=2pt] at (b2) {$y_2$};
\node[below=2pt] at (a3) {$x_3$};\node[left=2pt] at (b3) {$y_3$};
\draw[of blue] (b1)--(a2);\draw[of blue] (b2)--(a3);\draw[of blue] (b3)--(a1);
\node[of panel] at (0,-2.2) {(a) no restriction};
\end{scope}
\begin{scope}[xshift=4.4cm]
\foreach \i/\x in {1/0,2/2.7,3/5.4}{
 \node[of vertex,label=below:$x_\i$] (a\i) at (\x,-.2) {};
 \node[of vertex,label=below:$y_\i$] (b\i) at (\x+1.35,-.2) {};
 \draw[of edge] (a\i)--(b\i);
 \node at (\x+.68,.35) {rank \i};
}
\draw[of blue] (b1)--(a2);\draw[of blue] (b2)--(a3);
\node[of panel] at (3.4,-2.2) {(b) joins from rank \(i\) to rank \(i+1\)};
\end{scope}
\end{tikzpicture}
\caption{Three paths \(x_iy_i\), drawn as solid edges, and possible joins, drawn as dashed blue edges. In~(a) the three
joins use every path end once and create a cycle. In~(b) only joins to the next rank are allowed, and the join \(y_3x_1\) is
excluded.}\label{fig:ranks}
\end{figure}

In this subsection, \(h\), \(\mu\), \(\mathcal P\), \(\mathcal H\) and the control sets are as in Lemma~\ref{lem:ranks}. The matching must not join paths into a cycle. To ensure this, we orient every path and give it a rank, and we only allow joins from
the last end of a path to the first end of a path of the next rank; see Figure~\ref{fig:ranks}.

The proof has two steps.
\begin{enumerate}
\item \emph{Restrict the triples.} We give the paths random ranks and keep only triples that lead to the next rank. Then every
matching creates only paths, and at most \(m_S/h\) vertices of each control set \(S\) lie in no remaining triple.
\item \emph{Construct the matching in rounds.} This matching misses at most \(m_S/h\) further vertices of each control set \(S\).
\end{enumerate}
In both steps we use the concentration inequalities of Subsection~\ref{subsec:conc} and Lemma~\ref{lem:local}. In this subsection, \(K\) denotes an absolute constant with \(K\ge1\) whose value may change from one occurrence to the next. In every application, each bad event
depends on at most \(\exp(Kh)\) random inputs, each input affects at most \(\exp(Kh)\) bad events, and each bad event has
probability at most \(\exp(-h^2)\). Since \(h\) is
large, Lemma~\ref{lem:local} applies with weights equal to twice the probabilities.

\steptitle{Step 1: Restricting the triples}
We first replace the weighted hypergraph by an unweighted one, and we then keep only the triples that lead from the last end of a path to the first end of a path of the next rank. After each of these two changes we verify that all degrees satisfy the bounds that we need.

\smallskip\noindent\emph{Removing the weights.} Keep every triple independently with probability equal to its weight. We
require that the degree of every vertex differs from its former weighted degree by at most \(h^{-8}\mu\). By
Lemma~\ref{lem:chernoff}, this fails for a given vertex with probability at most \(2\exp(-h^{-16}\mu/4)\le\exp(-h^2)\). Each
degree depends on at most \(\mathrm e^h\) choices, and each choice affects three degrees. By Lemma~\ref{lem:local}, some outcome satisfies all requirements. Now every degree is at most \((1+2h^{-8})\mu\), and the degree of every controlled vertex is at least
\((1-2h^{-8})\mu\).

\smallskip\noindent\emph{Orientations and ranks.} Let \(r=\lceil h^{12}\rceil\) and \(\mu_0=\mu/(2r)\). For every path in
\(\mathcal P\) choose independently a uniform random orientation and a uniform random \defn{rank} in \([r]\). For a path with
one vertex, the orientation orders its two path ends. Thus every path has a first and a last end. Keep a triple only if its
two path ends are the last end of a path of some rank \(i\) and the first end of a path of rank \(i+1\).

Every matching of the remaining triples creates only paths. Indeed, contract every path of \(\mathcal P\) to a vertex, and
represent every triple of the matching by an arc from the path of rank \(i\) to the path of rank \(i+1\). In a matching every
path end is used at most once, so every vertex of the resulting digraph has indegree and outdegree at most one. The ranks
increase along every arc, so the digraph has no directed cycle, and its components are directed paths. Hence the joins transform
\(\mathcal P\) into a collection of disjoint paths.

First ends of paths of rank \(1\) and last ends of paths of rank \(r\) lie in no remaining triple. We remove them from
\(\mathcal H\) and from the control sets and keep the scales of the control sets. A given path end is removed with probability \(\frac12\cdot\frac1r+\frac12\cdot\frac1r=\frac1r\), because it is the first or the last end of its path with probability \(\frac12\) each. Hence
the expected number of vertices removed from a control set \(S\) is at most \(10m_S/r\le m_S/(2h)\). A path contributes at most two
path ends, so by Lemma~\ref{lem:bdiff}, more than \(m_S/h\) vertices are removed with probability at most
\(2\exp(-m_S/(80h^2))\le\exp(-h^2)\).

\smallskip\noindent\emph{Degrees after the restriction.} We require that the degree of every remaining vertex is at most
\((1+h^{-6})\mu_0\), and that the degree of every remaining controlled vertex is at least \((1-h^{-6})\mu_0\). Consider a label.
Each of its triples remains with probability \(2\cdot\frac14\cdot\frac{r-1}{r^2}=\frac1{2r}(1-\frac1r)\). Indeed, either of the two
path ends can be the last end, both paths must then have one prescribed orientation, and \(r-1\) of the \(r^2\) possible pairs of ranks are allowed. Now consider a path end, and condition on the orientation and the rank of its own path. If the path
end is not removed, then the other path of a triple must have one prescribed orientation and one prescribed rank, so the
triple remains with probability \(1/(2r)\). Hence the expected degrees are within a factor \(1\pm3h^{-8}\) of \(\mu_0\) at
controlled vertices, and at most \((1+3h^{-8})\mu_0\) otherwise. By~(i), the choice for one path affects at most four triples at a
given vertex, and at most \(4\mu\) paths affect its degree. By Lemma~\ref{lem:bdiff}, a deviation of more than \(h^{-7}\mu_0\)
has probability at most \(2\exp(-h^{-14}\mu_0^2/(32\mu))\le\exp(-h^2)\), since \(\mu_0^2/\mu=\mu/(4r^2)\ge h^{25}\). Lemma~\ref{lem:local} gives an outcome that satisfies all requirements of this and the previous paragraph. Since \(\mu_0=\mu/(2r)\) and \(r=\lceil h^{12}\rceil\), we also have
\begin{equation}\label{eq:rankscales}
 \mu_0\ge h^{20}\qquad\text{and}\qquad m_S\ge \mu\ge h^{10}\mu_0\text{ for every control set }S .
\end{equation}

\steptitle{Step 2: Constructing the matching}
Every matching of the remaining triples creates only paths, so it remains to find a matching that misses few vertices of every control set. We proceed in many rounds, and in each round we select only a small proportion of the triples that are left. Then most of the selected triples intersect no other selected triple, and all
degrees decrease by almost the same factor. Hence the next round can be carried out in the same way.

\smallskip\noindent\emph{One round of the matching.} We use \(s=\lceil3h^2\log h\rceil\) rounds. In every
round we delete the vertices of all selected triples, including those that we do not add to the matching. Vertices of small degree would survive too often, so we also select some vertices alone.

For \(0\le j\le s\) let
\[
 \mu_j=\mu_0\mathrm e^{-2j/h^2},\qquad\varepsilon_j=(j+1)h^{-6},\qquad k_j=\lceil(1+\varepsilon_j)\mu_j\rceil .
\]
Then \(\mu_j\ge h^{-7}\mu_0\ge h^{13}\), \(\varepsilon_j\le h^{-3}\) and \(k_j\le2\mu_j\). Before the round with index \(j\) we have
\begin{equation}\label{eq:rounddegree}
 d(v)\le(1+\varepsilon_j)\mu_j\text{ for every vertex }v,\qquad d(v)\ge(1-\varepsilon_j)\mu_j\text{ for every controlled vertex }v ,
\end{equation}
where \(d(v)\) is the current degree of \(v\). For \(j=0\) this has been shown. The \defn{trials} of the round are all current
triples and, for every vertex \(v\), further \(k_j-d(v)\) \defn{private} trials that consist of \(v\) alone. Thus every vertex lies
in exactly \(k_j\) trials. Mark every trial independently with probability \(p_j=1-\exp(-1/(h^2k_j))\le1/(h^2k_j)\). Add to the
matching every marked triple that intersects no other marked trial. Next, delete every vertex that lies in a marked trial, and discard the private trials.

\smallskip\noindent\emph{Degrees after the round.} We show that~\eqref{eq:rounddegree} also holds for \(j+1\). Every vertex survives the round with probability
\((1-p_j)^{k_j}=\mathrm e^{-1/h^2}\). For a vertex \(v\), let \(X_v\) be the number of current triples at \(v\) whose other two
vertices survive. If \(v\) survives, then \(X_v\) is its new degree. The other two vertices of a triple lie together in one or two
trials, so the number of trials that contain at least one of them is \(2k_j-1\) or \(2k_j-2\). Both vertices survive if and only if none of these trials is marked. Hence
\[
 \mathrm e^{-2/h^2}d(v)\le\mathbb EX_v\le\mathrm e^{-2/h^2+2/(h^2k_j)}d(v)\le\mathrm e^{-2/h^2}d(v)+5h^{-2} .
\]
We require \(|X_v-\mathbb EX_v|\le h^{-6}\mu_j/2\). Since \(\mu_{j+1}=\mathrm e^{-2/h^2}\mu_j\) and \(h^{-6}\mu_j\ge h^7\), it follows that
\(|X_v-\mathrm e^{-2/h^2}d(v)|\le h^{-6}\mu_{j+1}\). Because \(\varepsilon_{j+1}-\varepsilon_j=h^{-6}\), this gives~\eqref{eq:rounddegree}
for \(j+1\).

\smallskip\noindent\emph{Losses in the control sets.} We call a vertex \defn{lost} in a round if it is deleted in this round and is not
covered by the matching. For a controlled vertex \(v\), there are at most \(2\varepsilon_j\mu_j+1\) private trials at \(v\). If \(v\) is lost, then a
private trial at \(v\) is marked, or a triple at \(v\) and another trial intersecting this triple are marked. There are at most \(k_j\) triples at \(v\), and each of them intersects at most \(3k_j\) other trials. Hence \(v\) is lost with
probability at most
\[
 (2\varepsilon_j\mu_j+1)p_j+k_j\cdot3k_j\cdot p_j^2\le2\varepsilon_jh^{-2}+\frac1{h^2k_j}+3h^{-4}\le4h^{-4} .
\]
Let \(S\) be a control set, and let \(b\) be the number of its vertices before the round. We require that at most
\(\mathrm e^{-1/h^2}b+h^{-4}m_S\) vertices of \(S\) survive the round and at most \(41h^{-4}m_S\) vertices of \(S\) are lost. The expected
numbers are at most \(\mathrm e^{-1/h^2}b\) and \(4h^{-4}b\le40h^{-4}m_S\).

\smallskip\noindent\emph{All requirements hold simultaneously.} The variable \(X_v\) depends on at most \(Kk_j^2\) trials, namely those
that contain one of the other vertices of the triples at \(v\). Changing the mark of one trial changes the survival of at most three
vertices other than \(v\), and each of them lies in at most two triples with \(v\), so \(X_v\) changes by at most six. The number of
surviving vertices and the number of lost vertices of \(S\) depend on at most \(Km_Sk_j^2\) trials. Marking one more trial affects the
survival of at most three vertices. It can also remove from the matching at most three triples that intersect this trial, since the triples
of the matching are disjoint. Hence both numbers change by at most \(K\). By Lemma~\ref{lem:rare} and \(p_j\le1/(h^2k_j)\), the
requirements fail with probabilities at most
\[
 2\exp\Bigl(-\frac{h^{-12}\mu_j^2}{K(h^{-2}k_j+h^{-6}\mu_j)}\Bigr)\le\exp(-h^2)
 \qquad\text{and}\qquad
 2\exp\Bigl(-\frac{h^{-8}m_S^2}{K(h^{-2}m_Sk_j+h^{-4}m_S)}\Bigr)\le\exp(-h^2),
\]
respectively. Indeed, by~\eqref{eq:rankscales} the first exponent is at least \(h^{-10}\mu_j/K\ge h^3/K\), and the second one is at least
\(h^{-6}m_S/(Kk_j)\ge h^4/K\). By~(iv), every event depends on at most \(\exp(Kh)\) trials, and every trial affects at most \(\exp(Kh)\)
events. Hence Lemma~\ref{lem:local} applies, conditional on all previous rounds.

\smallskip\noindent\emph{Conclusion.} After \(s\) rounds, at most \(\mathrm e^{-s/h^2}\cdot10m_S+sh^{-4}m_S\) vertices of a control set \(S\)
survive, and at most \(41sh^{-4}m_S\) vertices have been lost. Since \(\mathrm e^{-s/h^2}\le h^{-3}\) and \(s\le4h^2\log h\), the sum of these
numbers is at most \(m_S/h\). Together with the vertices removed by the restriction to ranks, at most \(2m_S/h\) vertices of \(S\) are missed.
This proves Lemma~\ref{lem:ranks}, and hence also Theorem~\ref{thm:lists}.\hfill\(\square\)

\section[Proof of Theorem~\ref*{thm:budget}: outline and setup]{Proof of Theorem~\ref{thm:budget}: outline and setup}\label{sec:outline}

Theorem~\ref{thm:lists} was proved in the preceding section. It remains to prove Theorem~\ref{thm:budget}, and we do this in Sections~\ref{sec:outline}--\ref{sec:opening}. In this section we outline the proof and fix the assumptions and the regular graph in which we work. Sections~\ref{sec:setup}--\ref{sec:opening} carry out the five steps of the proof.

\subsection{Outline of the proof}\label{subsec:outline}

We first describe the main idea and then list the steps of the proof.

\smallskip\noindent\emph{The main idea.} In the coloring of Theorem~\ref{thm:budget} the color classes other than the receiver may contain cycles, and every cycle has to offer a list of edges such that the load at every vertex is less than one. Long cycles are easy to handle: every vertex lies on at most \(d\) edges, so if every cycle has many more than \(d\) edges and offers a fixed proportion of its edges, then all loads are small. If the graph is \defn{locally sparse}, that is, if small sets of vertices induce only few edges, then we can achieve this by dividing its edges at random into colors such that no short cycle survives. In a dense part of the graph this may be impossible. For example, if \(G\) has a component that is a complete bipartite graph with \(d\) vertices on each side,
then every cycle in this component has at most \(2d\) edges. In this example, however, each color class could consist of a single cycle through all \(2d\) vertices. If this cycle offers all its edges, then the load at a vertex is less than \(\frac d2\cdot\frac2{2d}=\frac12\), because there are fewer than \(d/2\) colors other than the receiver. Hence in the
dense parts we need few cycles rather than very long ones.

\begin{figure}[!htbp]
\centering
\begin{tikzpicture}[of diagram]
\foreach \s/\n in {0/1,8.45/2}{
\begin{scope}[xshift=\s cm]
\foreach \x/\l in {0/J,4.4/J'}{\draw[of region] (\x-.85,-1) rectangle (\x+.85,1);\node at (\x-.5,1.27) {$A_{\l}$};\node at (\x+.5,1.27) {$B_{\l}$};}
\draw[of edge] (-.5,.55) .. controls +(-1.5,.3) and +(-1.5,-.3) .. (-.5,-.55);
\draw[of edge] (4.9,.55) .. controls +(1.5,.3) and +(1.5,-.3) .. (4.9,-.55);
\draw[of edge] (.5,.55) .. controls +(1,.75) and +(-1,.75) .. (3.9,.55);
\draw[of edge] (.5,-.55) .. controls +(1,-.75) and +(-1,-.75) .. (3.9,-.55);
\ifnum\n=2 \foreach \x in {0,4.4}{\draw[of blue] (\x-.5,.55)--(\x+.5,.55);\draw[of blue] (\x-.5,-.55)--(\x+.5,-.55);}\fi
\foreach \x in {-.5,.5,3.9,4.9}{\foreach \y in {-.55,.55}{\ifnum\n=1 \node[of open vertex] at (\x,\y) {};\else\node[of vertex] at (\x,\y) {};\fi}}
\end{scope}}
\node[of panel] at (2.2,-1.75) {(a) paths that end at tags};\node[of panel] at (10.65,-1.75) {(b) the paths joined to one cycle};
\draw[of arrow] (6.15,0)--(6.65,0);
\end{tikzpicture}
\caption{One color class before and after the joins of a stage, drawn schematically. Shaded boxes are two bipartite expanders \(J\) and \(J'\); the sides of \(J\) are \(A_J\) and \(B_J\), and those of \(J'\) are \(A_{J'}\) and \(B_{J'}\). Dark curves are paths in the sparse graph; in~(a) they end at vertices where an edge of \(J\) or \(J'\) is missing (open
circles). In~(b) these edges have been chosen (dashed blue), and all paths lie on one cycle.}\label{fig:joins}
\end{figure}
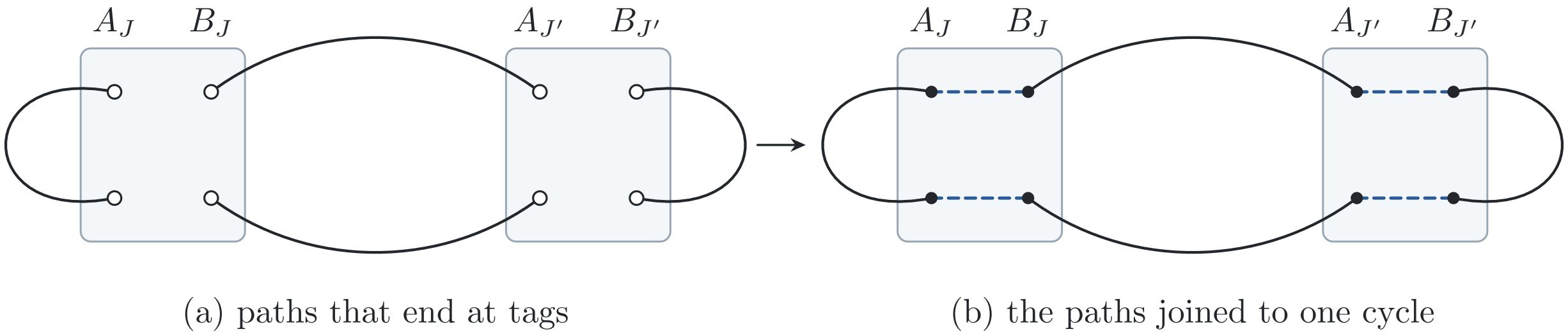

We therefore proceed as follows. We first remove dense bipartite graphs \(J\), the bipartite expanders, and color only the remaining sparse graph. In every color this leaves paths that end at vertices at which an edge of some \(J\) is missing; see Figure~\ref{fig:joins}(a). Only then do we choose the missing edges in the graphs \(J\). We choose most of them such that no cycle arises. We choose the last ones such that the following holds for every color. If a cycle in this color contains one of the last edges of a bipartite expander \(J\), then it contains all last edges of \(J\) in this color, as in Figure~\ref{fig:joins}(b). Consider such a cycle, and let \(\mathcal U\) be the family of the bipartite expanders whose last edges lie on it. If \(\mathcal U\) is large, then the cycle contains many edges of its members, and these edges form a sufficiently long list. If \(\mathcal U\) is small, then the density
condition~\eqref{eq:density} implies that many edges at the vertices of the members of \(\mathcal U\) do not belong to these members. Hence many paths of the sparse graph start at members of \(\mathcal U\) and do not return to \(\mathcal U\) after a few edges. Consider such a path for which last edges are chosen at both ends. It lies on the cycle, and its other end also belongs to a member of \(\mathcal U\), so it has many edges. These long paths supply the list in this case.

\smallskip\noindent\emph{The steps.} In the setup we embed the graph in a \(d\)-regular graph. The proof then has the following five steps.
\begin{enumerate}[leftmargin=*,itemsep=4pt]
\item \emph{Choose the receiver and the bipartite expanders (Section~\ref{sec:setup}).} We choose a receiver in which almost all components are single edges. Every other color class will have maximum degree at most two. We then remove edge-disjoint bipartite expanders, that is, dense bipartite subgraphs without sparse edge cuts, and keep a placeholder, called a tag, at each end of each removed edge. The remaining graph is locally sparse; the precise statement is Lemma~\ref{lem:bodies}(3). We then describe how its edges and the tags are divided into groups, and we reserve some edges of the bipartite expanders for every group. We process the groups one after another, each in one stage, because every stage uses edges of the bipartite expanders, and we have to know how many of them are left at every vertex. At the end of a stage these numbers are determined, whichever edges have been used.
\item \emph{Split a group into colors (Section~\ref{sec:step2}).} In every stage we divide one group into colors by repeated halving. At the end every cycle
formed by edges of the sparse graph is longer than \(d\log^{10}d\). In the same splits we separate the edges that must receive distinct colors by Theorem~\ref{thm:budget}(5). This step has three parts.
\begin{enumerate}[label=\textup{(\alph*)}]
\item We prepare the tools for the splits (Subsection~\ref{sec:balance}).
\item We form the groups of all stages, and in every stage we split its group into small groups without short cycles (Subsection~\ref{sec:splits}).
\item We split the small groups into colors (Subsection~\ref{sec:terminal}).
\end{enumerate}
\item \emph{Balance the two sides of every bipartite expander (Section~\ref{sec:payments}).} In every color of the stage we need the same number of tags on both sides. We correct
the differences by moving a few further edges to the receiver; we call these moves payments.
\item \emph{Join the paths (Section~\ref{sec:step4}).} We replace the remaining tags of the stage by edges of the bipartite expanders, such that
every cycle that arises has the property described above. This step has two parts.
\begin{enumerate}[label=\textup{(\alph*)}]
\item We prove a lemma on directed Hamilton cycles, Lemma~\ref{lem:directed}, which allows us to join many paths into one cycle (Subsection~\ref{sec:directed}).
\item We replace the tags (Subsection~\ref{sec:joining}). A first matching, directed by ranks as in Section~\ref{sec:ranks}, replaces most of them and creates no cycle. The others are replaced by means of the lemma in~(a).
\end{enumerate}
\item \emph{Define the lists (Section~\ref{sec:opening}).} After the last stage we color the edges that are left. We then define the list of every cycle and bound the load at every vertex.
\end{enumerate}
The splits in Step~2, the balancing and the joins are repeated in every stage.

\subsection{Setup}\label{subsec:setup}

We first simplify the hypotheses on the detachable edges, then fix the notation, and finally embed the graph in a regular graph. If \(E_1=\emptyset\), then the next paragraph is not needed, and we may take \(\omega(d)=\log d\) below.

\smallskip\noindent\emph{Replacing the constant \(\varepsilon\) by a function.} We replace the constant \(\varepsilon\) in the hypotheses on \(E_1\) by a quantity that tends to zero as \(d\) tends to infinity. Then we can choose all further parameters as functions of \(d\). Let \(\rho,\theta\in(0,1/10)\), and let \(\defq\omega=\omega(d)\) be a function that tends to infinity
with \(d\) and satisfies \(3\le\omega(d)\le\log d\) for all large \(d\). We will show that the assertion of Theorem~\ref{thm:budget} holds for every odd integer \(d\) that is sufficiently large in terms of
\(\rho\), \(\theta\) and the function \(\omega\), if the two bounds \(\varepsilon d\) in the hypotheses on \(E_1\) are replaced by \(d/\omega\). This suffices. Indeed, suppose that for some \(\rho\) and \(\theta\) no constant \(\varepsilon\) has the required property. Then for every integer \(j\ge3\) there are arbitrarily large odd integers \(d\) for which the assertion fails with \(\varepsilon=1/j\). Hence we can choose such integers
\(d_3<d_4<\cdots\) with \(d_j\ge\mathrm e^j\) for every \(j\). Let \(\omega(d)=j\) for \(d_j\le d<d_{j+1}\), and let \(\omega(d)=3\) for \(d<d_3\). Then \(\omega\) tends to infinity, \(3\le\omega(d)\le\log d\) for every \(d\ge d_3\), and for every \(d_j\) the
assertion fails with the bounds \(d_j/\omega(d_j)=d_j/j\), a contradiction.

\smallskip\noindent\emph{Standing assumptions.} Throughout Sections~\ref{sec:outline}--\ref{sec:opening}, the numbers \(\rho\) and \(\theta\) and the function \(\omega\) are fixed as above, \(d=2q-1\) is odd and sufficiently large
in terms of them, and \(G\), \(\mathcal S\) and \(E_1\) satisfy the hypotheses of Theorem~\ref{thm:ext} with \(d/\omega\) in place of \(\varepsilon d\). Thus \(G\) is a graph with \(\Delta(G)\le d\) and~\eqref{eq:density}. The members of \(\mathcal S\) are sets of at least \(d^{0.04}\) and at most \(d^3\) vertices, and every vertex lies in at most \(d^3\) of them. Every vertex is the designated end of at most \(d/\omega\) edges in \(E_1\), and every class contains at most \(d/\omega\) of these edges. We write \(\defq{\lambda}=\log d\). From now on, \(K\) denotes a constant with \(K\ge1\) that depends only on \(\rho\) and \(\theta\) and whose value may change from one occurrence to the next. When we say that an estimate holds for large \(d\), the
lower bound on \(d\) depends only on \(\rho\), \(\theta\) and the function \(\omega\).

\smallskip\noindent\emph{The regular graph \(\widehat G\).} As in Section~\ref{sec:intro}, take two disjoint copies of \(G\), join the two copies of every vertex of degree less than \(d\), and repeat this step until the graph is \(d\)-regular.
Let \(\defq{\widehat G}\) be the resulting graph. Its vertex set is a union of disjoint sets that induce copies of \(G\), and we identify \(G\) with one of these copies. The additional edges create no dense sets: we claim that for large \(d\)
\begin{equation}\label{eq:regular}
 2e_{\widehat G}(Y)\le\Bigl(1-\frac\rho2\Bigr)d|Y|\qquad\text{for every \(Y\subseteq V(\widehat G)\) with }|Y|\le(1+\theta)d .
\end{equation}
By~\eqref{eq:density}, the edges inside the copies of \(G\) contribute at most \((1-\rho)d|Y|\) to the left-hand side. Every other edge joins two copies of the same vertex of \(G\), and
the edges between the copies of one vertex form a subgraph of a hypercube. Here the \defn{hypercube} of dimension \(k\) is the graph with vertex set \(\{0,1\}^k\) in which two vertices are adjacent if they differ in exactly one coordinate. Every step of the construction adds one coordinate, which records in which of the two copies a vertex lies.

A nonempty subgraph of a hypercube with minimum degree at least \(s\) has at least \(2^s\) vertices. This is clear for \(s=0\). For \(s\ge1\) the coordinate that changes along some edge divides the vertices into two nonempty parts. Every vertex has at most one neighbor in the other part, so each part induces a subgraph with minimum degree at least \(s-1\), and the claim follows by induction. Hence every subgraph of a hypercube with \(m\ge1\) vertices has a vertex of degree
at most \(\log_2m\), and by deleting such vertices one after another we see that it has at most \(m\log_2m\) edges. Therefore, \(Y\) contains both ends of at most \(|Y|\log_2|Y|\) of the other edges, and these contribute at most
\(2|Y|\log_2(2d)\le\frac\rho2d|Y|\) for large \(d\).

In the rest of the proof we work in \(\widehat G\). The sets in \(\mathcal S\) are subsets of \(V(G)\subseteq V(\widehat G)\).

\section[Proof of Theorem~\ref*{thm:budget}, Step~1]{Proof of Theorem~\ref{thm:budget}, Step~1}\label{sec:setup}

This section carries out Step~1 of the proof of Theorem~\ref{thm:budget}. We choose the receiver in Subsection~\ref{subsec:host} and remove the bipartite expanders in Subsection~\ref{subsec:bodies}. In Subsection~\ref{subsec:schedule} we describe how the remaining edges and the tags are divided into groups and stages, and in Subsection~\ref{subsec:pools} we reserve edges of the bipartite expanders for every stage. In Subsection~\ref{subsec:onestage} we describe the parts of a stage and list the statements that hold at its beginning.

\subsection{The receiver}\label{subsec:host}

We first choose the initial receiver. Later we move edges of other colors to the receiver, and every such edge has to join two components that are single edges. We therefore need a spanning linear forest of \(\widehat G\) in which almost all components are single edges. The vertices on the other
components must be spread evenly.

\Needspace{8\baselineskip}
\begin{lemma}\label{lem:cover}
The graph \(\widehat G\) has a spanning linear forest whose components have one or two edges, such that every member \(S\) of \(\mathcal S\) and every neighborhood \(S\) of a vertex contains at most \((1+|S|/d)\lambda^8\) vertices on components with two edges.
\end{lemma}

\begin{proof}
We construct a matching that misses few vertices of every set \(S\) in question, and we then attach the missed vertices to edges of the matching. We call the
sets in \(\mathcal S\) and the neighborhoods of vertices \defn{given sets}. Every given set has at most \(d^3\) vertices, and every vertex lies in at most
\(2d^3\) given sets.

\smallskip\noindent\emph{The matching.} By Vizing's theorem, \(\widehat G\) has a proper edge coloring with \(d+1\) color classes. Since \(\widehat G\) is \(d\)-regular, every vertex misses exactly one of them, that is, exactly one color class contains no edge at this vertex. We repeatedly merge two color classes \(M,M'\) into one. The components of \(M\cup M'\) are paths and even cycles. Exchange \(M\) and \(M'\) on every
path independently with probability \(1/2\), and then keep only \(M\). At any time every vertex misses at most one of the remaining classes, and a vertex that
misses \(M\) or \(M'\) before the merger is an end of a path and misses the new class with probability \(1/2\). In the first round we merge as many pairs of classes as
necessary to leave a power of two, and in every later round we merge all remaining classes in pairs, until one class is left.

Consider a round in which all classes are merged, and suppose that \(b\) vertices of a given set \(S\) miss a remaining class before the round. The expected number of such vertices
after the round is \(b/2\). The number itself depends on at most \(b\) of the independent exchanges, and each of them changes it by at most two. By
Lemma~\ref{lem:bdiff}, it exceeds \(b/2+K\sqrt{b\lambda}\) with probability at most \(2\exp(-K^2\lambda/2)\). Every exchange affects the vertices at the two ends of one path,
which lie in at most \(4d^3\) given sets, and every such number depends on at most \(d^3\) exchanges. For a sufficiently large constant \(K\), Lemma~\ref{lem:local} gives an
outcome in which the new number \(b'\) satisfies \(\sqrt{b'}\le\sqrt{b/2}+K\sqrt\lambda\) for all given sets. There are at least \((d+1)/2\) classes after the first round.
Iterating the inequality, where the errors form a geometric series because of the factor \(1/\sqrt2\), we see that the last matching \(M\) misses at most \(K(|S|/d+\lambda)\) vertices of every given set \(S\).

\smallskip\noindent\emph{Attaching the missed vertices.} Every vertex \(u\) missed by \(M\) chooses independently and uniformly one of its neighbors covered by \(M\). There are
at least \(d-K\lambda\ge d/2\) such neighbors, because \(N_{\widehat G}(u)\) is a given set. We want these choices to satisfy two requirements. First, no two missed vertices choose
vertices of the same edge of \(M\). Fix \(u\), and suppose that it chooses the vertex \(x\) on the edge \(xx'\) of \(M\). At most \(2K\lambda\) other missed vertices are adjacent to \(x\) or
\(x'\). Hence the total probability of the events that violate this requirement and involve \(u\) is at most \(K\lambda/d\).

Second, for every given set \(S\), at most \((1+|S|/d)\lambda^8/2\) vertices of \(S\) lie on edges of \(M\) that contain a chosen vertex. A vertex of \(S\) covered by \(M\) lies on such
an edge with probability at most \(K\lambda/d\), so the expected number is at most \(K\lambda|S|/d\). The number is at most the sum, over the missed vertices \(u\), of the number of vertices of \(S\) on the edge of \(M\) that contains the vertex chosen by \(u\). These contributions are independent and at most two, and the expected value of the sum is also at most \(K\lambda|S|/d\). By
Lemma~\ref{lem:chernoff}, applied to half of this sum, the second requirement fails for \(S\) with probability at most
\(\exp(-(1+|S|/d)\lambda^7)\). This event depends on at most \(K\lambda|S|\) choices, since every vertex of \(S\) and its partner in \(M\) have at most \(K\lambda\) missed neighbors.

The weight of the event for \(S\) is the square root \(\exp(-(1+|S|/d)\lambda^7/2)\) of this bound, and the weight of every event for the first requirement is twice its probability. The event for \(S\) is adjacent to
events of the first kind of total weight at most \(K\lambda|S|\cdot K\lambda/d\le K\lambda^2|S|/d\), and to events of the second kind of total weight at most
\(d^{K}\exp(-\lambda^7/2)\). Both are less than \((1+|S|/d)\lambda^7/8\), so~\eqref{eq:rootweights} holds for the event for \(S\). The events adjacent to an event for the first requirement have total weight at most \(K\lambda/d+d^K\exp(-\lambda^7/2)\le1/4\). Hence Lemma~\ref{lem:local} gives choices that satisfy both requirements. Adding the edge from every
missed vertex to its choice, we obtain the required forest: every edge of \(M\) receives at most one additional edge. A given set \(S\) contains at most
\(K(|S|/d+\lambda)+(1+|S|/d)\lambda^8/2\le(1+|S|/d)\lambda^8\) vertices on components with two edges.
\end{proof}

Let the initial receiver be the forest of Lemma~\ref{lem:cover}. We call its components \defn{units}. In the course of the proof we move edges of other colors to the
receiver. Whenever we do this, the edge joins vertices of two different units, each of which has only one edge and has not been used before. We then
\defn{block} these two units, which means that they are not used again. Units with two edges are blocked from the beginning. A vertex is blocked if its unit is blocked, and
\(\defq{V_{\rm b}}\) denotes the current set of blocked vertices. Thus the receiver remains a linear forest, and every vertex outside \(V_{\rm b}\) has degree one in it. An
edge outside the receiver is \defn{clean} if neither of its ends is blocked. A clean edge joins vertices of two different units, because \(\widehat G\) is simple. By
Lemma~\ref{lem:cover}, at the beginning
\begin{equation}\label{eq:initialblocked}
 |S\cap V_{\rm b}|\le(1+|S|/d)\lambda^8\qquad\text{for every \(S\in\mathcal S\) and every neighborhood \(S\) in }\widehat G .
\end{equation}

\smallskip\noindent\emph{The detachable edges.} Now we can define the set \(E_0\). Let \(E_0\) consist of the edges in \(E_1\) that belong to the initial receiver. These edges stay in the receiver. We delete all edges in
\(E_1\setminus E_0\) and do not color them. Instead, we keep a free position at the designated end of each of them for the new edge that replaces it, as described in Subsection~\ref{subsec:schedule}, and we add the new edges at the end of the construction, in Subsection~\ref{subsec:load}. The graph \(\widehat G\) itself is not changed; we use it for distances, for neighborhoods, and for the bound~\eqref{eq:regular}.

\subsection{Extracting the bipartite expanders}\label{subsec:bodies}

We now remove bipartite expanders until the remaining graph is locally sparse. For this we need several scales. The numbers \(\Lambda_2,\Lambda_3,\Lambda_4\) below grow faster than every power of
\(\lambda\) but slower than every power of \(d\). The index of \(\Lambda_j\) records the exponent of \(\log\lambda\), so that \(\Lambda_1\) would be \(\lambda\) itself. Let
\begin{equation*}
\begin{gathered}
 \defq{\Lambda_2}=\exp((\log\lambda)^2),\qquad\defq{\Lambda_3}=\lceil\exp((\log\lambda)^3)\rceil,\qquad\defq{\Lambda_4}=\lceil\exp((\log\lambda)^4)\rceil,\\
 \defq{\ell}=\lceil\Lambda_2^{500}\rceil,\qquad\defq g=\lceil\Lambda_2^{1000}\rceil,\qquad\defq{n_0}=\lceil\exp(\Lambda_2^{2000})\rceil .
\end{gathered}
\end{equation*}
For all fixed positive numbers \(\alpha\) and \(\beta\) and for large \(d\), we have \(\lambda^\alpha\le\Lambda_2^\beta\), \(\Lambda_2^\alpha\le\Lambda_3^\beta\), \(\Lambda_3^\alpha\le\Lambda_4^\beta\) and
\(\Lambda_4^\alpha\le d^\beta\). We use these inequalities without further comment, for finitely many pairs \((\alpha,\beta)\). The number \(g\) will be a lower bound for the girth of certain graphs, \(\ell\) is the length of the paths that supply edges for the lists, and no bipartite expander has more than \(n_0\) vertices. In contrast to the other numbers, \(n_0\) exceeds every fixed power of \(d\) for large \(d\), so a bipartite expander may be large. We will lose powers of \(\Lambda_2\) because of the number of bipartite expanders and
because of their expansion. With the three scales \(\Lambda_2,\Lambda_3,\Lambda_4\) we can afford this, because the errors are measured in negative powers of \(\Lambda_3\) or \(\Lambda_4\).

Start with \(\widehat G\) without the edges of the initial receiver and without the edges in \(E_1\setminus E_0\), and repeat the following step as long as possible. Let \(H\) be the current graph. If \(H\) has a subgraph with at most
\(n_0\) vertices and minimum degree at least \(\Lambda_2^{-11}d\), then choose such a subgraph, and let \(D\) be a spanning bipartite subgraph of it with the maximum number of edges. Choose a
nonempty set \(U\subseteq V(D)\) that maximizes
\begin{equation*}
 \frac{e_D(U)}{|U|^{1+1/\log n_0}} .
\end{equation*}
Let \(J=D[U]\), and remove the edges of \(J\) from \(H\). We call each of the removed subgraphs \(J\) a \defn{bipartite expander}, and we use this term only for them; their expansion, that is, a lower bound for the size of every edge cut, is stated in Lemma~\ref{lem:bodies}(2). The expansion comes from the exponent \(1+1/\log n_0\), which is slightly larger than one. If \(J\) had a sparse edge cut, then one of the two parts of \(U\) would give a larger quotient than \(U\). The process ends, because every step removes edges. The bipartite expanders are pairwise edge-disjoint but may share vertices. Let
\(A_J\) and \(B_J\) be the parts of \(J\), which we call its \defn{sides}, and let
\begin{equation*}
 \defq{p_v(J)}=\frac{d_J(v)}{d-1},\qquad\defq{w_J}=\sum_{v\in V(J)}p_v(J)=\frac{2e(J)}{d-1} ,
\end{equation*}
where \(p_v(J)=0\) for \(v\notin V(J)\). Every vertex \(v\) has at most \(d-1\) edges outside the initial receiver, and \(p_v(J)\) measures the proportion of these edges that belong to \(J\). We call \(w_J\) the \defn{weight} of \(J\); each side contributes \(w_J/2\) to it. From now on \(\defq H\) denotes the final graph, which we call the \defn{sparse graph}.

\Needspace{10\baselineskip}
\begin{lemma}\label{lem:bodies}
For large \(d\) the following hold.
\begin{enumerate}
\item Every bipartite expander \(J\) satisfies \(|V(J)|\le n_0\) and \(p_v(J)\ge\Lambda_2^{-12}\) for every \(v\in V(J)\). Consequently,
\[
 |V(J)|\ge\frac d{\Lambda_2^{12}},\qquad w_J\ge\frac{|V(J)|}{\Lambda_2^{12}}\ge\frac d{\Lambda_2^{24}},\qquad\sum_Jp_v(J)\le1,
\]
and every vertex belongs to at most \(\Lambda_2^{12}\) bipartite expanders.
\item Give every vertex \(v\) of a bipartite expander \(J\) the mass \(p_v(J)\) and every edge of \(J\) the weight \(1/(d-1)\). Then the cut ratio of \(J\), as defined in Subsection~\ref{subsec:cuts}, is at least \(\Lambda_2^{-2100}\).
\item Every subgraph of the sparse graph \(H\) with at most \(n_0\) vertices is \(\Lambda_2^{-11}d\)-degenerate. In particular, this holds for the subgraph of \(H\) induced by the
vertices at distance at most \(\lceil\lambda^{32}\rceil\) in \(\widehat G\) from a given vertex.
\end{enumerate}
\end{lemma}

\begin{proof}
Assertions~(1) and~(2) follow from the choice of \(U\) by comparing \(U\) with smaller sets, and~(3) follows from the condition under which the process ends.

Consider one step of the process. Since \(D\) has the maximum number of edges, every vertex has at least half of its edges in \(D\). Otherwise we could move it to the other part of \(D\) and increase the number of edges. Hence
\(\delta(D)\ge\Lambda_2^{-11}d/2\) and \(e(D)/|V(D)|\ge\Lambda_2^{-11}d/4\). By the choice of \(U\), and since \(|V(D)|^{1/\log n_0}\le\mathrm e\), we have
\(e(J)/|U|\ge\Lambda_2^{-11}d/(4\mathrm e)\). Let \(v\in U\). By the choice of \(U\), the quotient for \(U\setminus\{v\}\) is at most the quotient for \(U\), that is, \(e(J)-d_J(v)\le e(J)(1-1/|U|)^{1+1/\log n_0}\). Hence
\[
 d_J(v)\ge e(J)\Bigl(1-\Bigl(1-\frac1{|U|}\Bigr)^{1+1/\log n_0}\Bigr)\ge\frac{e(J)}{|U|}\ge\frac{\Lambda_2^{-11}d}{4\mathrm e}\ge\Lambda_2^{-12}d .
\]
Hence \(p_v(J)\ge\Lambda_2^{-12}\). The other bounds in~(1) follow. Indeed, \(|V(J)|>d_J(v)\) because \(J\) is simple. Moreover, \(\sum_Jd_J(v)\le d-1\), because the bipartite expanders are edge-disjoint and contain no edge of the initial receiver, which has an edge at every vertex.

For~(2), let \(X\subseteq U\) with \(|X|=\alpha|U|\) and \(0<\alpha\le1/2\). By the choice of \(U\), at most \(e(J)\alpha^{1+1/\log n_0}\) edges of \(J\) have both ends in \(X\), and at most \(e(J)(1-\alpha)^{1+1/\log n_0}\) edges have both ends in \(U\setminus X\). All other edges belong to \(\cut_J(X)\), so
\[
 |\cut_J(X)|\ge e(J)\bigl(1-\alpha^{1+1/\log n_0}-(1-\alpha)^{1+1/\log n_0}\bigr)\ge e(J)\alpha\bigl(1-\alpha^{1/\log n_0}\bigr)\ge\frac{e(J)\alpha}{3\log n_0} .
\]
In the last step we used \(1-2^{-s}\ge s/3\) for \(0<s\le1\). The mass of \(X\) is at most \(d\alpha|U|/(d-1)\), and the smaller of the masses of the two parts is at most the mass of \(X\). Therefore, the cut ratio is
at least \(e(J)/(3d|U|\log n_0)\ge\Lambda_2^{-11}/(12\mathrm e\log n_0)\ge\Lambda_2^{-2100}\).

Assertion~(3) holds because the process has ended. The subgraph in the last statement of~(3) has at most \(2d^{\lceil\lambda^{32}\rceil}\le\exp(2\lambda^{33})\le n_0\) vertices.
\end{proof}

We finally record how the density condition~\eqref{eq:regular} enters the proof. For a nonempty set \(\mathcal U\) of bipartite expanders let
\begin{equation}\label{eq:familydef}
 \defq{w(\mathcal U)}=\sum_{J\in\mathcal U}w_J,\qquad f_v=\sum_{J\in\mathcal U}p_v(J)\in[0,1],\qquad\text{so that }\sum_vf_v=w(\mathcal U).
\end{equation}
We call \(\mathcal U\) \defn{small} if \(w(\mathcal U)\le(1+\theta/2)d\). By Lemma~\ref{lem:bodies}(1), a small family has at most \(2\Lambda_2^{24}\) members, and
\(\sum_{J\in\mathcal U}|V(J)|\le\Lambda_2^{12}w(\mathcal U)\le2\Lambda_2^{12}d\).

The number \(f_v\) measures which proportion of the edges at \(v\) belongs to members of \(\mathcal U\). If \(f_v\) is positive but not close to one, then \(v\) is incident with edges of members of \(\mathcal U\) and also with many other edges. The next lemma implies that there are many such vertices if \(\mathcal U\) is small.

\Needspace{8\baselineskip}
\begin{lemma}\label{lem:escape}
There is a constant \(\eta>0\), depending only on \(\rho\) and \(\theta\), such that every small family \(\mathcal U\) of bipartite expanders satisfies
\begin{equation}\label{eq:escape}
 \sum_vf_v(1-f_v)\ge \eta w(\mathcal U),\qquad\text{where }f_v=\sum_{J\in\mathcal U}p_v(J).
\end{equation}
\end{lemma}

\begin{proof}
We show that otherwise the vertices with \(f_v\) close to one form a set that violates~\eqref{eq:regular}.

Let \(\varepsilon=\min\{\rho/2,\theta\}/20\) and \(\eta=\varepsilon^2\), and suppose to the contrary that the sum is less than \(\varepsilon^2w(\mathcal U)\). Let \(Y=\{v:f_v\ge1-\varepsilon\}\). Then
\(|Y|\le w(\mathcal U)/(1-\varepsilon)\le(1+\theta)d\). Every \(v\notin Y\) satisfies \(f_v\le f_v(1-f_v)/\varepsilon\), so \(\sum_{v\notin Y}f_v<\varepsilon w(\mathcal U)\). The degree sum of the graph \(\bigcup_{J\in\mathcal U}J\) is \((d-1)w(\mathcal U)\), and at most \((d-1)\sum_{v\notin Y}f_v<\varepsilon(d-1)w(\mathcal U)\) of its edges have an end outside \(Y\). Hence
\[
 2e_{\widehat G}(Y)\ge(d-1)w(\mathcal U)(1-2\varepsilon)\ge(d-1)(1-2\varepsilon)(1-\varepsilon)|Y|>\Bigl(1-\frac\rho2\Bigr)d|Y| ,
\]
because \(w(\mathcal U)\ge\sum_{v\in Y}f_v\ge(1-\varepsilon)|Y|\) and \(\rho/2\ge20\varepsilon\). In particular, \(Y\ne\emptyset\), since otherwise \(w(\mathcal U)<\varepsilon w(\mathcal U)\). This contradicts~\eqref{eq:regular}.
\end{proof}

Later we use~\eqref{eq:escape} to find many paths that leave a small family. The constant \(\eta\) depends on \(\rho\) and \(\theta\). The factor \(1+\theta/2\) in the definition of a small family, in contrast, depends only on \(\theta\), and it gives the slack in~\eqref{eq:budget}.

\subsection{Positions, groups and stages}\label{subsec:schedule}

The initial receiver, the bipartite expanders and the sparse graph are now fixed. We next describe the objects that are divided into colors and the order in which this is done, and we fix the parameters of the splits.

\smallskip\noindent\emph{Positions.} There are \(q-1=(d-1)/2\) color classes other than the receiver, and each of them will have at most two edges at every vertex. We therefore provide \(d-1\) \defn{positions} at every vertex of \(\widehat G\), and we will divide them among the colors such that every color receives two positions at every vertex. Let \(v\) be a vertex of \(\widehat G\). Each edge of the sparse graph \(H\) at \(v\) gives one position. We call this position \defn{real}, because it is occupied by an edge that has to be colored, and we call the edge a real edge. (In Subsection~\ref{subsec:remainder}, unused edges of the bipartite expanders will take the positions of the tags in the last group; from then on, these edges and positions are real as well.) Each edge of a bipartite expander \(J\) at \(v\)
gives one position, called a \defn{tag} of \(J\). The other positions have no edge, and we call them \defn{vacancies}. There are two reasons for a vacancy: the middle vertex of a unit with two edges has one vacancy, and
every deleted edge \(xy\in E_1\setminus E_0\) gives one vacancy at \(x\) and one vacancy at \(y\). Since \(\widehat G\) is \(d\)-regular and the receiver has degree one or two at \(v\), there are exactly \(d-1\) positions at \(v\).
When a real edge is moved to the receiver, its two positions become vacancies.

\smallskip\noindent\emph{Sockets.} Let \(xy\in E_1\setminus E_0\) be a deleted edge with designated end \(x\). We call the vacancy that \(xy\) gives at \(x\) a \defn{socket}, and we assign it to the class of \(xy\). When all positions have been
divided into colors, the new edge that replaces \(xy\) will be added to the color that contains this socket. Hence we have to divide the positions such that sockets of the same class get different colors. By the assumptions on \(E_1\), there are at
most \(d/\omega\) sockets at every vertex and at most \(d/\omega\) sockets of every class.

\smallskip\noindent\emph{Groups and colors.} A \defn{group} of \defn{cost} \(k\) consists of \(2k\) positions at every vertex, such that for every real edge it contains either both positions of this edge or neither of them. For a bipartite expander \(J\) and
a group \(\mathcal G\) let \(\defq{m_v(J,\mathcal G)}\) be the number of tags of \(J\) at \(v\) in \(\mathcal G\), and let
\[
 \defq{a_v(J,\mathcal G)}=\frac{m_v(J,\mathcal G)}{2k} .
\]
Thus \(a_v(J,\mathcal G)\) is the proportion of the positions of \(\mathcal G\) at \(v\) that are tags of \(J\). We repeatedly split a group into two groups, its \defn{children}, whose costs add up to the cost of the original group, its \defn{parent}. A group of cost one has two positions at every vertex, and we call it a \defn{color}. Its color class consists of the real edges of the group and of the edges that we add to it later. At every vertex of \(\widehat G\), every edge of the color class uses one of the two positions, so the color class has maximum degree at most two. A tag of \(J\) in a color \(c\) represents an obligation: we have to add an edge of \(J\) at this
vertex to the color \(c\), unless we cancel the tag. In Section~\ref{sec:payments} we cancel a few tags in pairs, in order to make the numbers of tags on the two sides of \(J\) equal. A \defn{token} is a tag in a color that is not cancelled and has not been replaced by an edge.

The components of the real edges in a color are paths and cycles, where a vertex without a real edge in this color is a path. The last vertex of a path has a position in this color that is not real, and we also call this position an \defn{end} of the path. (If the path has only one vertex, then both positions of this vertex are ends.) Hence every end of a path is a tag or a vacancy. A vacancy, or a cancelled tag, is a \defn{permanent} end, because no paths will be joined there. In all counts \(m_v(J,\mathcal G)\)
we include cancelled tags. In a color \(c\), the numbers of tokens on the two sides of \(J\) must finally be equal, because every added edge of \(J\) uses one token on each side.

\smallskip\noindent\emph{Stages.} We first split the positions into groups of large costs, namely several \defn{coarse groups} and one last group, the \defn{remainder}. We do this such that the two tags that represent the same edge of a bipartite expander always belong to the same one of these groups. We then process the coarse groups one after another, each in one
\defn{stage}. Thus we know which edges of the bipartite expanders are still unused when a stage begins. Let
\begin{equation}\label{eq:tauxi}
 \defq\tau=\Lambda_3^{-8},\qquad\defq{k_{\min}}=\text{ the least power of two with }k_{\min}\ge\Lambda_4^{10}.
\end{equation}
The number \(k_{\min}\) is the least possible cost of a stage. The number \(\tau\) has the following meaning. In every stage we replace the tokens by edges of the bipartite expanders in two steps, described in Subsection~\ref{sec:joining}: the \defn{first joins} replace most tokens, and the \defn{last joins} replace the others. We keep a proportion of about \(\tau\) of the tokens for the last joins.

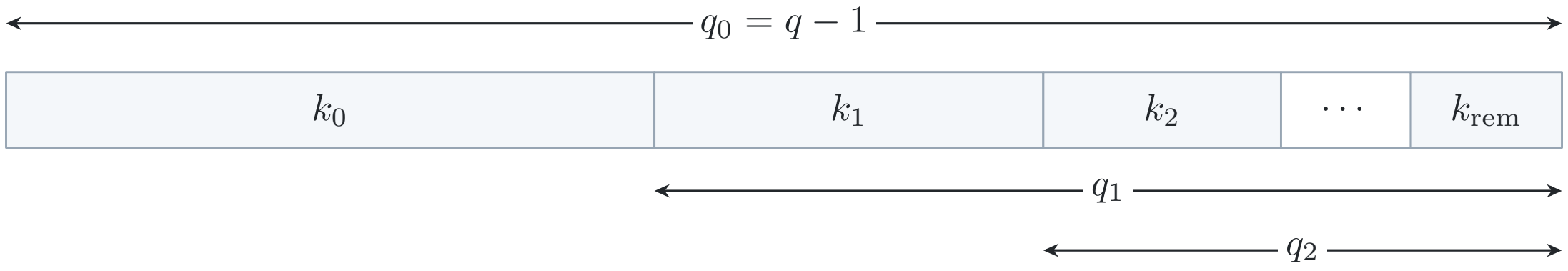
\begin{figure}[!htbp]
\centering
\begin{tikzpicture}[of diagram]
\foreach \a/\b/\l in {0/6/{k_0},6/9.6/{k_1},9.6/11.8/{k_2},13/14.4/{k_{\rm rem}}}{\draw[of region,rounded corners=0pt] (\a,0) rectangle (\b,.7);\node at ({(\a+\b)/2},.35) {$\l$};}
\draw[of region,rounded corners=0pt,fill=white] (11.8,0) rectangle (13,.7);\node at (12.4,.35) {$\cdots$};
\foreach \a/\y/\l in {0/1.15/{q_0=q-1},6/-.4/{q_1},9.6/-.95/{q_2}}{\draw[draw=ofInk,line width=.6pt,{Stealth[length=4pt,width=3.5pt]}-{Stealth[length=4pt,width=3.5pt]}] (\a,\y)--(14.4,\y);\node[fill=white] at ({(\a+14.4)/2},\y) {$\l$};}
\end{tikzpicture}
\caption{The division of all positions into the coarse groups of the stages \(0,1,2,\ldots\) and the remainder, drawn by their costs. The cost \(k_i\) is a power of two and lies between \(q_i/4\) and \(q_i/2\).}\label{fig:stages}
\end{figure}

Start with the group of all positions, which has cost \(q-1\). While the remaining group has cost at least \(3k_{\min}\), split off a group whose cost is the largest power of two that is at most half of the
remaining cost. The groups split off are the coarse groups of the stages \(0,1,2,\ldots\), and the last remaining group is the remainder. Let \(\defq{q_i}\) be the remaining cost before the group of stage \(i\) is split off, and let \(\defq{k_i}\) be the cost of this group. Thus \(q_i\) colors other than the receiver are still to be completed when stage \(i\) begins, and stage \(i\) completes \(k_i\) of them; see Figure~\ref{fig:stages}. We have \(q_0=q-1\) and
\begin{equation}\label{eq:stagecosts}
 q_{i+1}=q_i-k_i,\qquad\frac{q_i}4<k_i\le\frac{q_i}2,\qquad\frac{q_i}2\le q_{i+1}\le\frac{3q_i}4,\qquad k_i\ge k_{\min} .
\end{equation}
In particular, in every split of this kind both children receive a fraction of the cost in \([1/4,3/4]\), and there are at most \(4\lambda\) stages. The remainder has cost \(\defq{k_{\rm rem}}\) with \(2k_{\min}\le k_{\rm rem}<3k_{\min}\). Indeed, a remaining cost in \([3k_{\min},4k_{\min})\) gives
a stage of cost \(k_{\min}\), and from a remaining cost of at least \(4k_{\min}\) at least half, that is, at least \(2k_{\min}\), is kept. The number of colors is \(1+\sum_ik_i+k_{\rm rem}=1+q_0=q\), including the receiver.

The cost of the coarse group of a stage is a power of two, and we split this group by repeated halving. The remainder is processed at the end, in Subsection~\ref{subsec:remainder}. A sequence of groups in which every group is a child of the preceding one is called a \defn{branch}. A branch from the group of all positions to a color has at most
\(K\lambda\) splits. In a stage we split all groups of the same cost at the same time, and we call such a simultaneous split a \defn{level}. Each of the splits that form the coarse groups also counts as a level. Since there are at most \(4\lambda\) stages, there are at most \(K\lambda^2\) levels before the remainder is split.

\smallskip\noindent\emph{Parameters of the splits.} Besides cycles, we have to control the blocked vertices on every path. We call a path with \(\ell\) real edges in a group or in a color a \defn{window}. We will keep a positive proportion of clean edges on every window. When the costs are small, two edges at the same vertex that lie on short cycles or lead to blocked vertices have to go to different groups, and so do two sockets of the same class. We achieve this by special splits that begin at a cost \(k_{\rm sep}\). For the final splits, which begin at a cost \(k_{\rm fin}<k_{\rm sep}\), we use another method. We choose both costs in terms of the function \(\omega\).
A group of cost \(k\) will contain about \(k/\omega\) sockets of one class, and this number has to be small when \(k=k_{\rm sep}\). Up to a constant factor, the following number is an upper bound that we maintain for the proportion of blocked vertices:
\[
 \defq\iota=(\log\omega)^{-1/4} ,
\]
which is smaller than any given positive constant if \(d\) is large. Moreover, \(\iota\ge(\log\lambda)^{-1/4}\). For \(s\ge1\), let \(\lfloor s\rfloor_2\) denote the largest power of two that is at most \(s\). In stage \(i\) let
\begin{equation}\label{eq:k0k1}
 k_{{\rm sep},i}=\bigl\lfloor\omega^{\frac14+\frac1{i+4}}\bigr\rfloor_2,\qquad k_{\rm fin}=\lfloor\log\omega\rfloor_2 .
\end{equation}
We write \(k_{\rm sep}\) for \(k_{{\rm sep},i}\) if the stage is clear. The exponent decreases with \(i\), because more vertices are blocked in later stages; the calculation behind this choice is in Subsection~\ref{subsec:payschedule}. Finally, let \(\defq{k_{\rm cyc}}\) be the largest power of two that is at most \(\Lambda_2^2\). In the splits down to this cost we destroy most of the short cycles; see Figure~\ref{fig:costs}.

\subsection{The pools}\label{subsec:pools}

At the end of every stage we will join the last paths by edges of the bipartite expanders, and for this the available edges have to form a graph with large cut ratio. We do not control which edges are used in the earlier stages. We therefore reserve suitable edges for every stage in advance, and we draw them after the coarse groups have been formed.

For every bipartite expander \(J\) we reserve, for every stage \(i\), a random spanning subgraph \(\defq{Q_i(J)}\) of \(J\), called a \defn{pool}. The following numbers \(t_i\) determine the sizes of the pools. They are chosen such that at the beginning of stage \(i\), the unused edges that belong to no pool \(Q_j(J)\) with \(j\ge i\) suffice to replace about a proportion \(1-\tau\) of the tags of this stage; see~\eqref{eq:poolsum} and~\eqref{eq:waiting} below. Let
\[
 t_i=\begin{cases}2\tau k_i+2k_{\rm rem}&\text{if stage \(i\) is the last stage},\\2\tau k_i+2(1-\tau)k_{i+1}&\text{otherwise}.\end{cases}
\]
Since \(k_{j+1}=q_{j+1}-q_{j+2}\) for every stage \(j\) that is not the last one, and \(q_{j+1}=k_{\rm rem}\) for the last stage \(j\), summing gives
\begin{equation}\label{eq:poolsum}
 \sum_{j\ge i}t_j=2q_{i+1}+2\tau k_i .
\end{equation}
The term \(2q_{i+1}\) allows for the tags in later groups, and the term \(2\tau k_i\) is the reserve for the last joins of stage \(i\). Every edge of \(J\) belongs to at most one pool, and it belongs to \(Q_i(J)\) with probability \(t_i/(d-1)\), independently for different edges. This is possible, since
\(\sum_{j\ge0}t_j\le2q_1+2k_0=2q_0=d-1\). By~\eqref{eq:stagecosts}, we have \(k_i>q_i/4\), and \(k_{i+1}>q_{i+1}/4\ge q_i/8\) if stage \(i\) is not the last one. Hence
\[
 \frac{q_i}4\le t_i\le2q_i,\qquad t_i\ge\frac {k_{\min}}2 .
\]

The next lemma states the properties of the pools that we need. We will use~(2) for the last joins in Subsection~\ref{sec:joining}, (3) for the bounds on blocked vertices, and~(4) for the remainder in Subsection~\ref{subsec:remainder}.

\Needspace{9\baselineskip}
\begin{lemma}\label{lem:pools}
The pools can be chosen such that the following hold for every bipartite expander \(J\), every stage \(i\) and every \(v\in V(J)\), where \(V_{\rm b}\) is the set of vertices that are blocked when the pools are drawn.
\begin{enumerate}
\item The number of edges of \(Q_i(J)\) at \(v\) is \(t_i(p_v(J)\pm\Lambda_4^{-1})\).
\item Give every vertex \(v\) of \(J\) the mass \(p_v(J)\) and every edge of \(Q_i(J)\) the weight \(1/t_i\). Then the cut ratio of \(Q_i(J)\), as defined in Subsection~\ref{subsec:cuts}, is at least \(\Lambda_2^{-2100}/2\).
\item The number of edges in \(Q_i(J)\) joining \(v\) to \(V_{\rm b}\) is at most \(\frac{t_i}{d-1}|N_J(v)\cap V_{\rm b}|+t_i/\Lambda_4\).
\item If \(i\) is the last stage, then every subgraph of \(\bigcup_JQ_i(J)\) with at most \(d^{0.01}\) vertices is \(2\lceil\Lambda_2^{3000}\rceil\)-degenerate.
\end{enumerate}
\end{lemma}

\begin{proof}
We bound the failure probabilities and apply Lemma~\ref{lem:local}. The numbers in~(1) and~(3) are sums of independent indicator variables with expectations \(t_ip_v(J)\) and \(\frac{t_i}{d-1}|N_J(v)\cap V_{\rm b}|\), both at most \(t_i\). By Lemma~\ref{lem:chernoff}, a deviation of
\(t_i/\Lambda_4\) has probability at most \(2\exp(-t_i/(3\Lambda_4^2))\le2\exp(-\Lambda_4^{7})\).

For~(2), consider a partition of \(V(J)\) into two parts, and let \(s\) be the number of vertices in the smaller part. Both parts have mass at least \(\Lambda_2^{-12}s\) by Lemma~\ref{lem:bodies}(1). By Lemma~\ref{lem:bodies}(2), at least \(\Lambda_2^{-2112}(d-1)s\) edges of \(J\) join the parts. The expected
number of these edges in \(Q_i(J)\) is \(t_i/(d-1)\) times their total number. By Lemma~\ref{lem:chernoff}, the actual number is at least half of its expectation, except with probability at most \(2\exp(-\Lambda_2^{-2112}t_is/12)\). There are at most \(|V(J)|^s\) sets of \(s\) vertices. Since \(t_i\ge\Lambda_4^{10}/2\) and
\(\log|V(J)|\le\log n_0\le2\Lambda_2^{2000}\), the sum of these probabilities over all \(s\) is at most \(\exp(-\Lambda_4)\). If none of these events occurs, then the edges of \(Q_i(J)\) between the two parts have total weight at least \(\frac1{2(d-1)}\) times the number of edges of \(J\) between the parts. By Lemma~\ref{lem:bodies}(2) this is at least \(\Lambda_2^{-2100}/2\) times the smaller of the two masses, as required in~(2).

For~(4), suppose that a subgraph with at most \(d^{0.01}\) vertices is not \(2\lceil\Lambda_2^{3000}\rceil\)-degenerate. Then it contains a connected subgraph in which all degrees are greater than \(2\lceil\Lambda_2^{3000}\rceil\). Let \(s\le d^{0.01}\) be the number of vertices of this subgraph. These vertices induce a connected subgraph of \(\widehat G\), and more than \(s\Lambda_2^{3000}\) edges of the pools of the last stage join two of them. Every edge belongs to these pools
with probability at most \(t_i/(d-1)\le 8k_{\min}/(d-1)\le d^{-0.99}\), so for a given set of \(s\) vertices this happens with probability at most
\[
 \Bigl(\frac{\mathrm es^2d^{-0.99}}{s\Lambda_2^{3000}}\Bigr)^{s\Lambda_2^{3000}}\le d^{-s\Lambda_2^{3000}/2} .
\]
By Lemma~\ref{lem:basic}(3), a given vertex lies in at most \(d^{2s}\) connected sets with \(s\) vertices.

Every event in~(1)--(3) depends on the edges of one bipartite expander \(J\), that is, on at most \(n_0^2\) edges, and for fixed \(J\) the total probability of these events is at most \(\exp(-\Lambda_4/2)\). An event in~(4) depends on at most \(d^{0.02}\) edges, and the total probability of the events in~(4) that depend on a given edge is at
most \(\exp(-\Lambda_2^{3000})\). Hence the events adjacent to an event in~(1)--(3) have total probability at most \(\exp(-\Lambda_4/2)+n_0^2\exp(-\Lambda_2^{3000})\), and those adjacent to an event in~(4) have total probability at most \(d\exp(-\Lambda_4/2)+d\exp(-\Lambda_2^{3000})\). Both numbers are less than \(1/8\) for large \(d\), so Lemma~\ref{lem:local} applies with twice the probabilities as weights.
\end{proof}

\subsection{One stage}\label{subsec:onestage}

We now describe what is done in a stage, and we then list the statements that hold at its beginning.

\smallskip\noindent\emph{The parts of a stage.} At the beginning of stage \(i\) let \(\defq{R_i(J)}\) be the spanning subgraph of \(J\) formed by the unused edges that belong to no pool \(Q_j(J)\) with \(j\ge i\). Stage \(i\) has three parts, which are Steps~2 to~4 of the outline in Subsection~\ref{subsec:outline}.
\begin{enumerate}
\item \emph{Splitting.} We split the coarse group into \(k_i\) colors. The splits control the numbers of tags at the vertices of all neighborhoods in \(R_i(J)\) and \(Q_i(J)\) for every bipartite expander \(J\), and they leave no short cycle of real edges. This is done in Section~\ref{sec:step2}.
\item \emph{Payments.} For every bipartite expander \(J\) and every color, the numbers of tags on the two sides of \(J\) may differ slightly. We make them equal by cancelling tags: we move an edge \(uv\) of \(Q_i(J)\) to the receiver and cancel one tag of \(J\) at \(u\) in one color and one tag of \(J\) at \(v\) in another color. This is done in Section~\ref{sec:payments}.
\item \emph{Joining.} We replace most tokens by edges of the graphs \(R_i(J)\), and the others by edges of the pools \(Q_i(J)\). This is done in Subsection~\ref{sec:joining}.
\end{enumerate}
Edges of \(R_i(J)\) and \(Q_i(J)\) that are not used in stage \(i\) remain unused and belong to \(R_{i+1}(J)\). Table~\ref{tab:split} summarizes the order of the choices in a stage.

\smallskip\noindent\emph{The state at the beginning of a stage.} We construct the stages one after another. In the construction of stage \(i\) we assume that the following statements hold at its beginning. We will verify them for \(i=0\) when the coarse groups are formed, in
Subsections~\ref{sec:balance} and~\ref{sec:splits}, and we will show in Subsections~\ref{subsec:payschedule} and~\ref{subsec:joined} that every stage preserves them. Statements~(S1) and~(S2) concern the unused edges and the tags of the bipartite expanders, (S3) and~(S5) control the blocked vertices, (S4) describes the receiver, and~(S6) concerns the sockets. We refer to the groups of the stages \(j\ge i\) and to the remainder as \defn{waiting} groups. The \defn{kernel} is the subgraph that remains when we start with the sparse graph \(H\) and repeatedly delete vertices whose current degree is less than \(d/\Lambda_2\). We use it in Subsection~\ref{sec:splits}, where we destroy the short cycles.
\begin{enumerate}[label=\textup{(S\arabic*)}]
\item For every bipartite expander \(J\) and every vertex \(v\), the number of unused edges of \(J\) at \(v\) equals the number of tags of \(J\) at \(v\) in the waiting groups, and all edges of the pools \(Q_j(J)\) with \(j\ge i\) are unused.
\item For every waiting group \(\mathcal G\) of cost \(k\), every bipartite expander \(J\) and every vertex \(v\), we have \(|m_v(J,\mathcal G)-2kp_v(J)|\le8\), and \(\sum_{v\in A_J}m_v(J,\mathcal G)=\sum_{v\in B_J}m_v(J,\mathcal G)\).
\item For every waiting group \(\mathcal G\) of cost \(k\), every vertex has at most \(\iota k\) blocked neighbors along real edges of \(\mathcal G\), and for the group of stage \(i\) at most \(\iota k/k_{{\rm sep},i}\). If a vertex is incident with \(r>0\) edges of \(\mathcal G\) that belong to the kernel, then at most \(\iota r\) of these edges lead to blocked vertices.
\item The receiver is a linear forest, and every unblocked vertex lies in a component of the receiver that is a unit with one edge.
\item For every waiting group \(\mathcal G\) of cost \(k\) and every bipartite expander \(J\), we have \(\sum_{v\in V_{\rm b}}m_v(J,\mathcal G)\le\iota kw_J\).
\item Every waiting group of cost \(k\) contains at most \(K(k/\omega+1)\) sockets at every vertex, and at most \(K(k/\omega+1)\) sockets of every class.
\end{enumerate}
Statements~(S2) and~(S6) have to be verified only for \(i=0\), because the tags and the sockets in a waiting group do not change.

The stages are useful because~(S1) holds again after every stage, whichever edges have been used. Indeed, a payment uses one edge \(uv\) of \(J\), and it cancels one tag of \(J\) at each of \(u\) and \(v\). A join uses one edge \(uv\) of \(J\), and it replaces one token at each of \(u\) and \(v\). At the end of stage \(i\) every tag of \(J\) in the
group of this stage has been cancelled or replaced, so~(S1) holds for the later groups. In particular, we know the number of unused edges at every vertex. By~(S2), the number of tags of \(J\) at \(v\) in all waiting groups is \(2q_ip_v(J)\) with an error of at most eight for each group, and hence of at most \(16q_i/k_{\min}\) in total. Subtracting the degrees in the pools \(Q_j(J)\) with \(j\ge i\), we obtain from Lemma~\ref{lem:pools}(1), \eqref{eq:poolsum} and \(2q_i-(2q_{i+1}+2\tau k_i)=2(1-\tau)k_i\) that the number of edges in \(R_i(J)\) at \(v\) is
\begin{equation}\label{eq:waiting}
 2(1-\tau)k_ip_v(J)\pm2\Lambda_4^{-3/4}q_i .
\end{equation}

\begin{table}[!htb]
\centering\small
\renewcommand{\arraystretch}{1.18}
\begin{tabularx}{\linewidth}{@{}>{\raggedright\arraybackslash}p{.15\linewidth}
 >{\raggedright\arraybackslash}X >{\raggedright\arraybackslash}X@{}}
\toprule
Point reached & Fixed from this point on & Still to be chosen\\
\midrule
Coarse groups
& The two tags that represent the same edge of a bipartite expander belong to the same group.
& Within this group the two tags may get different colors.\\
Start of stage \(i\)
& The graphs \(R_i(J)\) and the pools \(Q_i(J)\).
& The splits of the group, which are tested on the neighborhoods in \(R_i(J)\) and \(Q_i(J)\).\\
Groups of cost two
& The graph of real edges has girth greater than \(g\), and every window has many clean edges.
& How the four positions at every vertex are divided into two colors.\\
Colors
& The paths and cycles of real edges, and the numbers of tags of every bipartite expander on its two sides.
& The payments, which cancel tags on the larger side.\\
After the payments
& Every bipartite expander has the same number of tokens on both sides in every color.
& The edges that replace the tokens, and later one edge of every cycle.\\
\bottomrule
\end{tabularx}
\caption{The order of the choices in one stage. A move of an edge to the receiver and the blocking of a unit are never undone.}\label{tab:split}
\end{table}

\section[Proof of Theorem~\ref*{thm:budget}, Step~2]{Proof of Theorem~\ref{thm:budget}, Step~2}\label{sec:step2}

\begin{figure}[!htb]
\centering
\begin{tikzpicture}[of diagram]
\draw[of arrow] (0,0)--(15.6,0);
\foreach \x/\l in {.2/{k_i},4.2/{k_{\rm cyc}},7.4/{k_{\rm sep}},10.6/{k_{\rm fin}},13/{2},15/{1}}{\draw[of edge] (\x,-.09)--(\x,.09);\node[above=3pt] at (\x,0) {$\l$};}
\foreach \x/\w/\t/\r in {2.2/3.5/{random assignment, corrected by flexible edges}/{\ref{subsec:potential}--\ref{subsec:roundsplit}},5.8/2.9/{directed signs with bins}/{\ref{subsec:separate}},9/2.9/{three rounds of signs, then directed signs}/{\ref{subsec:separate}},11.8/2.1/{signs that halve the parts}/{\ref{subsec:halveparts}},14/1.7/{pairs and links}/{\ref{subsec:parity}--\ref{subsec:trace}}}{
 \node[below=6pt,align=center,text width=\w cm] at (\x,0) {\t\\(\r)};}
\end{tikzpicture}
\caption{The splits in stage \(i\). The cost of the groups decreases from the left to the right, from the coarse group of cost \(k_i\) to the colors of cost one. Here \(k_{\rm sep}=k_{{\rm sep},i}\) and \(k_{\rm fin}\) are as in~\eqref{eq:k0k1}, and \(k_{\rm cyc}\) is the largest power of two that is at most \(\Lambda_2^2\). Below the line are the methods used between two costs and the subsections that describe them.}\label{fig:costs}
\end{figure}
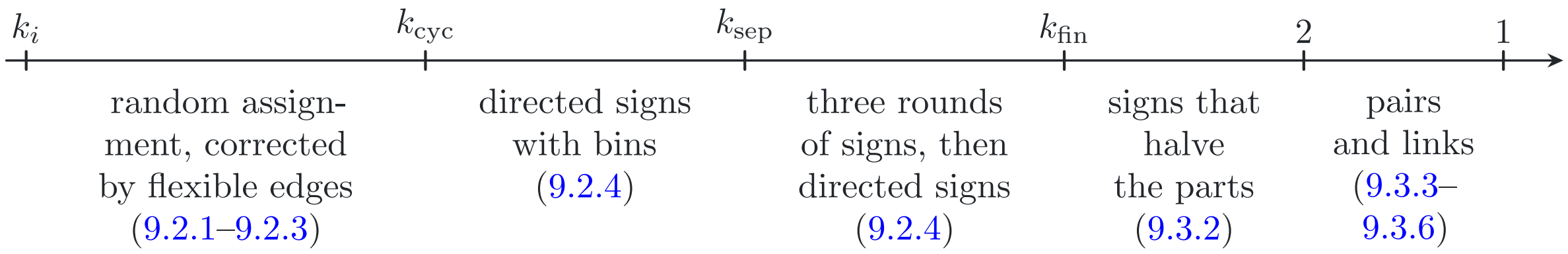

This section carries out Step~2 of the proof of Theorem~\ref{thm:budget}: we split the group of a stage into colors such that every cycle of real edges is long. Subsection~\ref{sec:balance} prepares the tools for the splits. In Subsection~\ref{sec:splits} we form the groups of all stages, and in every stage we split its group into small groups without short cycles. In Subsection~\ref{sec:terminal} we split the small groups into colors. The method of splitting changes with the cost of the groups; Figure~\ref{fig:costs} gives an overview.

\subsection{Preparing the splits}\label{sec:balance}

In every stage we divide a coarse group into colors by repeated halving, and we now prepare the tools for these splits. Recall that \(m_v(J,\mathcal G)\) is the number of tags of the bipartite expander \(J\) at \(v\) in the group \(\mathcal G\), and \(a_v(J,\mathcal G)=m_v(J,\mathcal G)/(2k)\) if \(\mathcal G\) has
cost \(k\). There are two different requirements. First, on average over suitable sets of vertices, \(a_v(J,\mathcal G)\) has to stay close to \(p_v(J)\),
even in the colors, where there are only two positions at every vertex. Second, the numbers of tags on the two sides of \(J\) must
be almost equal. For a bipartite expander \(J\) and a group \(\mathcal G\), we call
\[
 \defq{\operatorname{diff}(J,\mathcal G)}=\sum_{v\in A_J}m_v(J,\mathcal G)-\sum_{v\in B_J}m_v(J,\mathcal G)
\]
the \defn{side difference} of \(J\) in \(\mathcal G\).

In Subsection~\ref{subsec:signs} we describe a split by signs. In Subsection~\ref{subsec:rounding} we limit the influence of a single sign and bound the resulting differences between the two sides of every bipartite expander. In
Subsection~\ref{subsec:tests} we list the properties of the tags that every split has to preserve and show that random signs
preserve them. Subsection~\ref{subsec:blocking} gives a rule for moving edges to the receiver without blocking too many
vertices. The splits themselves are carried out in Subsections~\ref{sec:splits} and~\ref{sec:terminal}.

\subsubsection{Splitting a group by signs}\label{subsec:signs}

We represent a split into two children by signs on the edges of an auxiliary multigraph \(\Gamma\) as in Subsection~\ref{subsec:signlemma}. The sign of an edge decides which child receives the positions represented by its ends.

\smallskip\noindent\emph{The incidence graph of a group.} We now define the multigraph \(\Gamma\) to which we apply Lemma~\ref{lem:signs} for a group \(\mathcal G\) of cost \(k\ge2\). Every vertex \(v\) of
\(\widehat G\) is a constrained vertex with \(2k\) edge ends of coefficient \(1\), one for each position. The two positions of a real edge are the
two ends of one edge of \(\Gamma\). For every bipartite expander \(J\) we introduce a constrained vertex, called the \defn{hub} of \(J\). A tag of \(J\) at \(v\) is an
edge joining \(v\) to the hub, with coefficient \(1\) at \(v\), and with coefficient \(1\) at the hub if \(v\in A_J\) and \(-1\) if \(v\in B_J\). Every
vacancy is an edge from \(v\) to a new free leaf. We call the multigraph \(\Gamma\) obtained in this way the \defn{incidence graph} of \(\mathcal G\). If the numbers of tags of \(J\) on its two sides differ, then we first \defn{set aside} the
excess, so that the hub has even degree: we choose as many tags on the larger side as the side difference requires, and let them end in new free leaves instead of the hub.
The other tags are called \defn{active}.

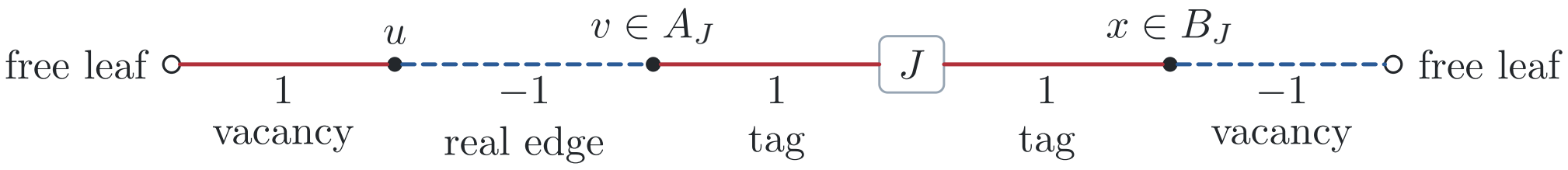
\begin{figure}[!htbp]
\centering
\begin{tikzpicture}[of diagram]
\foreach \x/\n in {1.9/a,4.1/b,8.5/c}{\node[of vertex] (\n) at (\x,0) {};}
\node[of open vertex] (l) at (0,0) {};\node[of open vertex] (r) at (10.4,0) {};
\node[of set,minimum width=.55cm] (h) at (6.3,0) {$J$};
\draw[of red] (l)--(a);\draw[of blue] (a)--(b);\draw[of red] (b)--(h);\draw[of red] (h)--(c);\draw[of blue] (c)--(r);
\node[above=3pt] at (a) {$u$};\node[above=3pt] at (b) {$v\in A_J$};\node[above=3pt] at (c) {$x\in B_J$};
\foreach \x/\s/\t in {.95/1/vacancy,3/-1/real edge,5.15/1/tag,7.45/1/tag,9.45/-1/vacancy}{\node[below=1pt] at (\x,0) {$\s$};\node[below=13pt] at (\x,0) {\t};}
\node[left=4pt] at (l) {free leaf};\node[right=4pt] at (r) {free leaf};
\end{tikzpicture}
\caption{A walk in the incidence graph of a group. The number below an edge is its sign: solid red edges have sign \(1\), and dashed blue edges have sign \(-1\). The box is the hub of \(J\), and the open circles are free leaves. The coefficients are not shown. They are all \(1\) except for the coefficient \(-1\) at the hub on the edge
to \(x\in B_J\). Every vertex has one position of each sign on the walk, and the two tags belong to the same child, one on each side of \(J\).}\label{fig:incidence}
\end{figure}

The positions with sign \(1\) go to one child, and those with sign \(-1\) to the other child. If all
sums are zero, then every vertex has exactly \(k\) positions in each child. Figure~\ref{fig:incidence} shows a walk with such signs. At the hub of \(J\), let \(\alpha_+\) and \(\alpha_-\) be the numbers of active tags on the
side \(A_J\) with sign \(1\) and \(-1\), and define \(\beta_+\) and \(\beta_-\) in the same way for \(B_J\). Then \(\alpha_++\alpha_-=\beta_++\beta_-\), and the
sum at the hub is \((\alpha_+-\alpha_-)-(\beta_+-\beta_-)=2(\alpha_+-\beta_+)\). We conclude the following.
\begin{equation}\label{eq:hubdefect}
\begin{minipage}{.86\linewidth}
If the sum at the hub of \(J\) is zero, then the active tags contribute zero to the side difference of \(J\) in both children. If it is \(\pm2\), then they
contribute \(\pm1\) to one child and \(\mp1\) to the other one. All tags that were set aside lie on the same side of \(J\), so their contributions to the side differences of \(J\) in the two children have the same sign. These two contributions add up to the side difference in \(\mathcal G\).
\end{minipage}
\end{equation}
We say that a hub with sum \(\pm2\) has a \defn{defect}. Lemma~\ref{lem:signs}(2) allows us to choose the exceptional vertex of a component, and we always choose a hub. Claims~\ref{cl:component} and~\ref{cl:permit} will show that this is possible in the splits in which exceptional vertices are needed.

\smallskip\noindent\emph{The directed incidence graph.} In many splits we can avoid defects completely. The idea is to give opposite coefficients to the two ends of every edge. Then all factors are \(1\), and Lemma~\ref{lem:signs}(1) applies to every component. For this purpose we orient all edges and replace every vertex by two copies, one for the leaving and one for the arriving edges.

We first choose the orientation. Pair the active tags of every bipartite expander \(J\) arbitrarily, each tag on the side \(A_J\) with a tag on
the side \(B_J\), and regard every pair as an edge, called a \defn{virtual edge}, that joins the two vertices. Connect all vacancies and all tags that were set aside to a common additional vertex.
The resulting multigraph has even degrees. Pair the edge ends at every vertex, follow the pairs to divide the edges into closed trails, and orient every trail. Then one edge end of every pair
arrives and the other one leaves, so every vertex of \(\widehat G\) has \(k\) positions at which an edge leaves and \(k\) positions at
which an edge arrives. We may choose the pairs as follows, so that the two copies of a vertex will receive about equally many positions of each of several kinds. If the positions at a vertex are divided into a bounded number of prescribed categories, then pair the positions within each category until at most one position
of the category is left, and pair the remaining positions arbitrarily. In this way every category is divided equally between arriving and leaving positions, up to an error of one.

\begin{figure}[!htbp]
\centering
\begin{tikzpicture}[of diagram]
\foreach \x/\n/\l in {0/u/{u},3.4/v/{v\in A_J},9.6/x/{x\in B_J}}{
 \draw[of region] (\x-.55,-1.5) rectangle (\x+.55,1.5);
 \node[of vertex] (t\n) at (\x,.95) {};\node[of vertex] (h\n) at (\x,-.95) {};
 \node at (\x,1.85) {$\l$};
}
\node[of set,minimum width=.55cm] (hub) at (6.5,0) {$J$};
\node[of open vertex] (l1) at (-1.9,-.95) {};\node[of open vertex] (l2) at (11.5,.95) {};
\draw[of red] (tu)--(hv);\draw[of red] (tv)--(hub);\draw[of blue] (hub)--(hx);
\draw[of blue] (l1)--(hu);\draw[of edge] (tx)--(l2);
\node[above=2pt] at (.75,.62) {\footnotesize $1$};\node[above=2pt] at (2.45,-1.02) {\footnotesize $-1$};
\node[above=2pt] at (4.25,.68) {\footnotesize $1$};\node[above=2pt] at (5.85,.1) {\footnotesize $-1$};
\node[above=2pt] at (7.1,-.1) {\footnotesize $1$};\node[above=2pt] at (8.75,-.72) {\footnotesize $-1$};
\node[above=2pt] at (-.8,-1) {\footnotesize $-1$};\node[above=2pt] at (10.4,.9) {\footnotesize $1$};
\node[left=20pt] at (tu) {tail copies};\node[below=9pt] at (-1.35,-.95) {vacancy};\node[below=9pt] at (10.95,.95) {vacancy};
\node[right=20pt] at (hx) {head copies};
\node at (1.2,-.7) {real edge};\node at (6.5,-.62) {hub};
\end{tikzpicture}
\caption{A part of the directed incidence graph. Every vertex is replaced by a tail copy (above) and a head copy (below). The numbers are the coefficients at the ends of the edges: they are \(1\) at tail copies and \(-1\) at head copies, and the two coefficients of every edge are opposite. The real edge is oriented from \(u\) to \(v\). The virtual edge from \(v\) to \(x\) is replaced by two halves that end at a hub of \(J\). The colors show possible signs: edges with sign \(1\) are solid red, edges with sign \(-1\) are dashed blue, and edges whose sign is not specified are black.}\label{fig:directedincidence}
\end{figure}
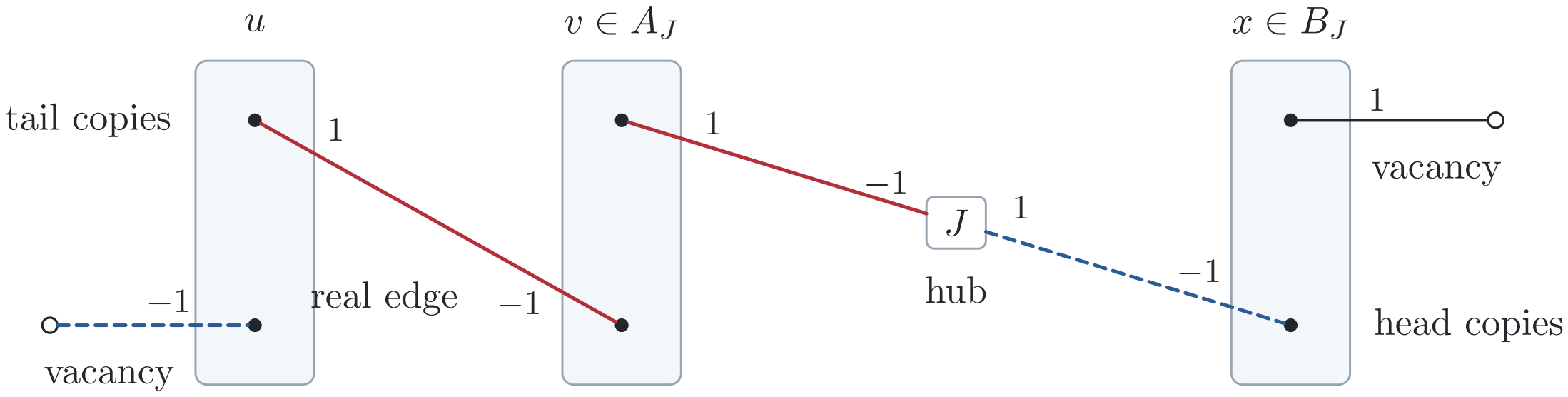

We now define the multigraph. Replace every vertex \(v\) by a \defn{tail copy}, which receives the \(k\) leaving positions with coefficient \(1\), and a \defn{head copy}, which receives the \(k\) arriving positions
with coefficient \(-1\). Replace the additional vertex by free leaves. For every bipartite expander \(J\) use two hubs, called \defn{directed hubs}, one for the virtual edges oriented from \(A_J\) to \(B_J\) and one for those oriented from \(B_J\) to
\(A_J\). Replace every virtual edge by two edges, one from each of its ends to the corresponding hub, and call them its \defn{halves}. At the hub, each half has the coefficient opposite to the coefficient at its other end; see Figure~\ref{fig:directedincidence}. Thus at each of these hubs all tags on the side \(A_J\) have the same coefficient, and the equally many tags on the side \(B_J\) have the opposite one. Hence if the sum at the hub is zero, then each child receives equally many of its tags on the two sides. Now all coefficients are directed, and we call the resulting multigraph a \defn{directed incidence graph} of \(\mathcal G\). If \(k\) is even, then every copy has even degree, and every hub has
equally many ends with each coefficient. The two halves of a virtual edge need not have the same sign. By Lemma~\ref{lem:signs}(1) there are signs for which all sums are zero, and then no hub contributes to the side differences of the children. We call such signs \defn{directed signs}.

In Subsection~\ref{subsec:separate} we use two variants of this construction. First, we
may divide the positions at a copy into several \defn{bins} of even size and require that the sum of every bin is zero, by replacing the copy by one constrained vertex for each bin. Then every bin is halved in the split. We use this to halve the number of certain special positions at a copy. Second, we may keep the orientation for several consecutive splits, so that these numbers are halved at the same copy in every split. In each of these splits, we assign every tag of a bipartite expander \(J\), including the tags that were set aside before, to one of the two hubs of \(J\) according to its side and its direction: the leaving tags on \(A_J\) and the arriving tags on \(B_J\) belong to the first hub, and the others to the second one. At each of these hubs, the numbers of tags on the two sides of \(J\) may differ, because of the tags that were set aside before and because of the cuts at hubs that we introduce in Subsection~\ref{subsec:rounding}. We therefore set aside the excess separately for each hub. Since every tag belongs to exactly one hub, the sum of the absolute values of the two differences is an upper bound for the absolute value of the side difference of \(J\).

\subsubsection{Cutting the walks at hubs}\label{subsec:rounding}

We choose the signs of the walks in Lemma~\ref{lem:signs} independently and uniformly at random. We say that a sign \defn{decides} a position if it determines the child that receives this position. Each sign then decides all positions represented by the edges of one walk. A sign that decides very many tags has too much influence for a concentration inequality. Therefore, we cut the walks at some
visits to hubs. Each cut may cause a small side difference, so we distribute the cuts evenly among the bipartite expanders by means of Lemma~\ref{lem:choice}.

\smallskip\noindent\emph{Marks on walks.} Let a collection of walks be given, and consider for each walk the sequence of its visits to hubs. Let \(s\) be a positive integer. We \defn{mark} some of these visits such that every interval of
\(3s\) consecutive distinct visits on a walk contains a marked visit. For a closed walk we choose a starting point. Divide the sequence of visits of every walk into blocks of \(s\) consecutive
visits, and ignore the last block if it is incomplete. Apply Lemma~\ref{lem:choice} to the complete blocks with uniform distributions, where the visits are partitioned according to the bipartite expanders. Thus we can mark one visit in every complete block such that every bipartite expander with \(n\) visits in total receives at most \(\lceil n/s\rceil\) marks. Every interval of \(3s\) consecutive distinct visits contains a complete block, even if it contains the starting point of a closed walk. Indeed, at most \(s-1\) visits at its beginning, at most \(s-1\) visits at its end and
at most \(s-1\) visits before the starting point lie outside the complete blocks contained in the interval.

\smallskip\noindent\emph{Bounding the influence of a sign.} Recall that in a stage, a level is the simultaneous split of all groups of the same cost. Here we consider a level in which the groups have cost greater than two; the last level is treated in Subsection~\ref{sec:terminal}. Mark the visits of the walks to
the hubs with \(s=d^3\), for all groups of the level together. A bipartite expander \(J\) has at most \(d|V(J)|\) tags in these groups, so the number of marks at \(J\) is at most
\begin{equation}\label{eq:marks}
 1+\frac{|V(J)|}{d^2}\le2\bar w_J,\qquad\text{where }\defq{\bar w_J}=\max\Bigl\{1,\frac{w_J}d\Bigr\},
\end{equation}
because \(|V(J)|\le\Lambda_2^{12} w_J\) and \(\Lambda_2^{12}\le d\). Cut the walks at the marked visits, call the resulting parts \defn{fragments}, and choose the signs of the fragments independently and uniformly. If a closed walk has a defect, then we also cut it at the hub with the defect. The two contributions at a visit to a hub cancel, but if the visit is cut, then they may add up to \(\pm2\). By~\eqref{eq:hubdefect}, each cut changes the side difference contributed by
the active tags in each child by at most one. Every sign now decides at most \(Kd^3\) tags in total, at most \(K\) tags of any given bipartite expander, and at most \(K\) tags at any
given vertex of \(\widehat G\), provided that only a bounded number of bins at this vertex contain tags. The last two bounds hold because every walk of Lemma~\ref{lem:signs} leaves every constrained vertex at most twice and has at most two
free leaves. A fragment may contain arbitrarily many real edges between two consecutive visits to hubs. This causes no difficulty here, because the tests of Subsection~\ref{subsec:tests} depend only on the tags.

In the split of a group of cost two we use another construction, given in Subsection~\ref{sec:terminal}. We will show there that every sign decides at most \(d^K\) positions, at most \(\Lambda_2^{600}\) tags of every bipartite expander \(J\) with \(|V(J)|\le d^3\), and at most two tags of larger bipartite expanders in total.

\smallskip\noindent\emph{Side differences on a branch.} A coarse group has side difference zero for every bipartite expander, by~(S2). Consider a branch of splits from a coarse group to a group of cost at least \(k_{\rm fin}\). By~\eqref{eq:hubdefect}, the absolute value of a side difference in a child is at
most the absolute value in the parent plus the errors caused by defects and marks in this split. If an orientation is kept, then the same holds for the sum of the absolute values of the differences at the two hubs of a bipartite expander, and we use this sum as an upper bound for the absolute value of the side difference. In Subsection~\ref{sec:splits} we will choose the signs such that every split of a group creates at most two defects of \(J\), and by~\eqref{eq:marks} it creates at most \(2\bar w_J\) marks at \(J\). Since there are
at most \(K\lambda\) splits, every group \(\mathcal G\) of cost \(k\ge k_{\rm fin}\) in a stage has
\begin{equation}\label{eq:branch}
 |\operatorname{diff}(J,\mathcal G)|\le K\lambda\bar w_J\le d^{-1/2}w_J .
\end{equation}
The last inequality holds for large \(d\), because \(w_J\ge d/\Lambda_2^{24}\) and hence \(\bar w_J\le\Lambda_2^{24}w_J/d\).

\subsubsection{Tests for the tags}\label{subsec:tests}

We now list four kinds of quantities that every split in a stage has to preserve. The first kind controls the number of tags in the neighborhoods of vertices. The second kind concerns the tags at two vertices \(u\) and \(v\) in the same color; we use it to bound the
expected number of payments at a vertex and to count the triples for the first joins. The third kind transfers the inequality~\eqref{eq:escape} to the groups. The fourth kind preserves the expansion of the pools on the vertices with tokens in one color.

We consider one level of a stage in which groups of cost \(k\) are split into groups of cost \(k/2\). We assume that the signs are independent and uniform and that all sums at the vertices of \(\widehat G\) are zero. We also assume that every sign decides at most \(b\) tags of any given bipartite expander,
where \(b=\Lambda_2^{600}\) if \(k=2\) and \(b\) is an absolute constant if \(k>2\). For bipartite expanders \(J\) with \(|V(J)|>d^3\) and \(k=2\) we may take \(b=2\). For \(k>2\) this assumption holds by Subsection~\ref{subsec:rounding}, and for \(k=2\) we verify it in Subsection~\ref{subsec:terminalend}. We condition on everything that has been chosen before the signs. For a bipartite expander \(J\), a group \(\mathcal G\) of the level and a child \(\mathcal G'\) of \(\mathcal G\), let
\[
 \xi_v=a_v(J,\mathcal G')-a_v(J,\mathcal G).
\]
A tag of \(J\) at \(v\) contributes \(\pm1/(2k)\) to \(\xi_v\), according to its sign, so \(\mathbb E\xi_v=0\).

In the following we list requirements for the signs of one level, and we bound the probabilities that they fail. In Subsections~\ref{sec:splits} and~\ref{sec:terminal} we choose the signs such that all requirements hold in every split. The bounds that we derive for a group \(\mathcal G\) of a stage use only the requirements for the splits on the branch from the coarse group to \(\mathcal G\).

\smallskip\noindent\emph{Linear tests.} We first bound an arbitrary linear combination of the increments \(\xi_v\), and we then state the tests. Let \((\gamma_v)\) be a vector of real numbers. Reversing one sign changes \(\sum_v\gamma_v\xi_v\) by at most \(\frac1k\sum|\gamma_v|\), summed over the at most \(b\) tags of \(J\) that it decides. By the Cauchy--Schwarz inequality, the square of this number is at most \(\frac b{k^2}\sum\gamma_v^2\), summed over the same tags. There are at most \(2k\) tags at every vertex, so the sum of the squares of
these changes over all signs is at most \(\frac b{k^2}\sum_v2k\gamma_v^2=\frac{2b}k\sum_v\gamma_v^2\). Lemma~\ref{lem:bdiff} gives
\begin{equation}\label{eq:linear}
 \Pr\Bigl(\Bigl|\sum_v\gamma_v\xi_v\Bigr|>s\Bigr)\le2\exp\Bigl(-\frac{ks^2}{b\sum_v\gamma_v^2}\Bigr)\qquad\text{for every }s>0 .
\end{equation}
Let \(Y\) be one of the sides of \(J\), or the set of neighbors of a vertex in \(J\), \(R_i(J)\) or \(Q_i(J)\), and let the \defn{scale} \(s_Y\) be \(|V(J)|\), \(d-1\), \(2q_i\) or \(t_i\), respectively. Then \(|Y|\le2s_Y\) and \(s_Y\ge k_{\min}/2\). We require
\begin{equation*}
 \Bigl|\sum_{v\in Y}\gamma_v\xi_v\Bigr|\le\Lambda_2^{12}\Lambda_4^{-1}s_Y\qquad\text{for }\gamma_v=1\text{ and for }\gamma_v=\frac1{p_v(J)},
\end{equation*}
and also the same inequalities for the sums over \(v\in Y\cap V_{\rm b}\), where \(V_{\rm b}\) is the current set of blocked vertices. By~\eqref{eq:linear}, a given one of these requirements fails with probability at most \(2\exp(-s_Y/(2b\Lambda_4^2))\), since \(1/p_v(J)\le\Lambda_2^{12}\). At the beginning of a stage,
\(a_v(J,\mathcal G)=p_v(J)\pm4/k_{\min}\) by~(S2). There are at most \(K\lambda\) splits on a branch. Hence every group \(\mathcal G\) of a stage satisfies
\begin{equation}\label{eq:scalar}
 \Bigl|\sum_{v\in Y}\gamma_v\bigl(a_v(J,\mathcal G)-p_v(J)\bigr)\Bigr|\le\Lambda_4^{-3/4}s_Y\qquad\text{for }\gamma_v=1\text{ and for }\gamma_v=\frac1{p_v(J)} .
\end{equation}

\smallskip\noindent\emph{Tags at two vertices in the same color.} We now show that the number of pairs consisting of a tag at \(u\) and a tag at \(v\) in the same color is close to its expected value. For this purpose, we follow a weighted version of this number through the splits of the stage. Let \(J\) be a bipartite expander and let \(u,v\) be two vertices of \(J\) such that \(uv\in E(J)\), or such that \(u\ne v\) are arbitrary and \(|V(J)|\le d^3\). At any time during stage \(i\), let
\[
 \zeta_{uv}=\sum_{\mathcal G}\frac{m_u(J,\mathcal G)m_v(J,\mathcal G)}{4k_{\mathcal G}} ,
\]
where the sum is over the current groups \(\mathcal G\) of the stage and \(k_{\mathcal G}\) is the cost of \(\mathcal G\). At the end of the stage \(4\zeta_{uv}\) is the number of pairs consisting of a tag of \(J\) at \(u\) and a tag of \(J\) at \(v\) in the same color. Let \(\mathcal G_1\) and \(\mathcal G_2\) be the children of a group \(\mathcal G\) of cost \(k\), and let \(X_v=m_v(J,\mathcal G_1)-m_v(J,\mathcal G_2)\) for every vertex \(v\). Since \(m_v(J,\mathcal G_1)+m_v(J,\mathcal G_2)=m_v(J,\mathcal G)\) and the children have cost \(k/2\), the split of \(\mathcal G\) replaces the term of \(\mathcal G\) in \(\zeta_{uv}\) by
\[
 \frac{m_u(J,\mathcal G_1)\,m_v(J,\mathcal G_1)+m_u(J,\mathcal G_2)\,m_v(J,\mathcal G_2)}{2k}=\frac{m_u(J,\mathcal G)\,m_v(J,\mathcal G)+X_uX_v}{4k} .
\]
Hence the split increases \(\zeta_{uv}\) by exactly \(X_uX_v/(4k)\).

We write \(X_uX_v\) as a sum over all pairs of a tag at \(u\) and a tag at \(v\). A pair whose two tags are decided by different signs contributes zero to the conditional expectation, because these signs are independent. Hence the absolute value of the conditional expectation of \(X_uX_v\) is at most the number of pairs of a tag at \(u\) and a tag at \(v\) that are decided by the same sign. For fixed \(u\), each of the at most \(2k\) tags of \(J\) at \(u\) shares its sign with at most \(b\) tags of \(J\). Hence the absolute values of the conditional
expectations of \(X_uX_v/(4k)\) add up to at most \(b/2\) over all \(v\). Let \(\delta_{uv}\) be the sum of the absolute values of these conditional expectations over all splits of the stage. A level of cost \(k\) contains \(k_i/k\) groups. Summing over all levels, we obtain
\begin{equation}\label{eq:drift}
 \sum_{v\ne u}\delta_{uv}\le Kk_i\Lambda_2^{600}\qquad\text{for every }u\in V(J).
\end{equation}
Reversing one sign changes the increase of \(\zeta_{uv}\) in a level by at most \(2b\), and this increase depends on at most \(4k_i\) signs. We require that it deviates from its conditional expectation by at most \(k_i/\Lambda_4\). By Lemma~\ref{lem:bdiff} this fails with probability at most \(2\exp(-k_i/(8b^2\Lambda_4^2))\).

At the beginning of the stage \(\zeta_{uv}=k_i(p_u(J)\pm4/k_{\min})(p_v(J)\pm4/k_{\min})\). Summing over the levels, we get for the colors \(c\) of the stage
\begin{equation}\label{eq:product}
 \Bigl|\frac14\sum_cm_u(J,c)m_v(J,c)-k_ip_u(J)p_v(J)\Bigr|\le\frac{\lambda^2k_i}{\Lambda_4}+\delta_{uv} .
\end{equation}
The last term is small for almost all pairs. Indeed, by~\eqref{eq:drift},
\begin{equation}\label{eq:fewlarge}
 \text{for every }u\in V(J)\text{ at most }\Lambda_4\text{ vertices }v\ne u\text{ satisfy }\delta_{uv}>\Lambda_4^{-1/2}k_i .
\end{equation}

\smallskip\noindent\emph{Families of bipartite expanders.} We next compare the tags of a whole family of bipartite expanders in a group with the numbers \(f_v\) in~\eqref{eq:familydef}. In this subsection we call a nonempty family of bipartite expanders \defn{connected} if we obtain a connected graph on the family by joining two members whenever they share a vertex. Let \(\mathcal U\) be a connected family of at most \(2\Lambda_2^{24}\) bipartite expanders, and consider a level with \(k\ge4\). For a
group \(\mathcal G\) let \(a_v(\mathcal U,\mathcal G)=\sum_{J\in\mathcal U}a_v(J,\mathcal G)\), let \(f_v\) and \(w(\mathcal U)\) be as in~\eqref{eq:familydef}, and, in this paragraph and the next one, let \(\xi_v\) be the increment of \(a_v(\mathcal U,\mathcal G)\) in the split of \(\mathcal G\). By~\eqref{eq:scalar} for the sides of the bipartite expanders and by
\(|V(J)|\le\Lambda_2^{12} w_J\), we have \(|\sum_va_v(\mathcal U,\mathcal G)-w(\mathcal U)|\le\Lambda_4^{-1/2}w(\mathcal U)\). There are \(2ka_v(\mathcal U,\mathcal G)\) tags of \(\mathcal U\) at \(v\), each of them contributes \(\pm1/(2k)\) to \(\xi_v\), and a sign decides at most \(K\) of them. Hence the variance of \(\xi_v\) is at most \(Ka_v(\mathcal U,\mathcal G)/k\), and
\(\mathbb E\sum_v\xi_v^2\le Kw(\mathcal U)/k\). Reversing one sign changes \(\sum_v\xi_v^2\) by at most \(K/k\) for every tag of \(\mathcal U\) that it decides, hence by at most \(K|\mathcal U|/k\), and the sum of these bounds over all signs is at most \(Kw(\mathcal U)\). Hence the sum of their squares is at most \(Kw(\mathcal U)|\mathcal U|/k\). By
Lemma~\ref{lem:bdiff},
\begin{equation}\label{eq:familytest}
 \Pr\Bigl(\sum_v\xi_v^2>Kw(\mathcal U)k^{-3/4}\Bigr)\le2\exp\Bigl(-\frac{w(\mathcal U)}{K|\mathcal U|\sqrt k}\Bigr).
\end{equation}

We require that this event does not occur. Then the vector of the increments \(\xi_v\) in the split of a group of cost \(k'\) has Euclidean norm at most \(K\sqrt{w(\mathcal U)}\,k'^{-3/8}\). Consider a group \(\mathcal G\) of cost \(k\). The sum of these bounds over the costs \(k'>k\) on its branch is a geometric series, so it is at most \(K\sqrt{w(\mathcal U)}\,k^{-3/8}\). At the beginning of the stage, (S2) gives \(|a_v(\mathcal U,\mathcal G_0)-f_v|\le4|\mathcal U|/k_{\min}\) for the coarse group \(\mathcal G_0\) and every vertex \(v\), and at most \(\Lambda_2^{12} w(\mathcal U)\) of these numbers are not zero. Since \(k_{\min}\ge\Lambda_4^{10}\), the triangle inequality gives
\[
 \Bigl(\sum_v\bigl(a_v(\mathcal U,\mathcal G)-f_v\bigr)^2\Bigr)^{1/2}\le\bigl(Kk^{-3/8}+\Lambda_4^{-1}\bigr)\sqrt{w(\mathcal U)} .
\]
If \(w(\mathcal U)\le2d\), then \(|\mathcal U|\le2\Lambda_2^{24}\) by Lemma~\ref{lem:bodies}(1). The components of a disconnected family have disjoint vertex sets, so their squared errors add up. Hence if \(\mathcal U\) is any family with \(w(\mathcal U)\le2d\), and
\(\mathcal G\) is a group of a stage whose cost is at least \(k_{\rm fin}\), then for large \(d\)
\begin{equation}\label{eq:variance}
 \Bigl|\sum_va_v(\mathcal U,\mathcal G)-w(\mathcal U)\Bigr|\le\Lambda_4^{-1/2}w(\mathcal U),\qquad\sum_v\bigl(a_v(\mathcal U,\mathcal G)-f_v\bigr)^2\le\iota^2w(\mathcal U),
\end{equation}
because \(k_{\rm fin}\ge(\log\omega)/2\) and \(\iota=(\log\omega)^{-1/4}\).

\smallskip\noindent\emph{Cut tests.} For a bipartite expander \(J\) we use the cut tests of Subsection~\ref{subsec:sampling} for the matrix
\begin{equation}\label{eq:poolarray}
 W_{uv}=\begin{cases}\dfrac1{t_ip_u(J)p_v(J)}&\text{if }uv\in E(Q_i(J)),\\0&\text{otherwise},\end{cases}
 \qquad u\in A_J,\ v\in B_J,
\end{equation}
and for its transpose, with \(t=t_i\) and \(r=\Lambda_3^9\). In the weighted copy of this matrix in which every vertex \(v\) of \(J\) has mass \(p_v(J)\), every edge of \(Q_i(J)\) has weight \(1/t_i\). This is the weighted graph in Lemma~\ref{lem:pools}(2), and the cut tests will allow us to replace the masses \(p_v(J)\) by the numbers of tokens in one color. The hypotheses of Lemma~\ref{lem:sample} hold: \(t_i\ge\Lambda_4^{10}/2\ge r^{100}\), \(\log |V(J)|\le r\), the entries are at most \(\Lambda_2^{24}/t_i\le r/t_i\), and by Lemma~\ref{lem:pools}(1) all row and column sums are at most \(2\Lambda_2^{12}\le r\). Since \(k\) is the cost of the groups here, we write \(j\) for the index \(k\) in Lemma~\ref{lem:sample}. The range of the tests is \(\lceil2|V(J)|/(\tau\sqrt t)\rceil\). This suffices, because the mass at every vertex of \(J\) will be at most \(2/\tau\) in Subsection~\ref{subsec:rep2}, where we use the tests. We apply the tests to the vectors \((\xi_v)\) of the increments of \(a_v(J,\mathcal G)\) on the corresponding side of \(J\). Every test vector in \(\mathcal C_j\) has at most \(2rj\sqrt t\) nonzero entries, all at most \(3\). By~\eqref{eq:linear}, the sum of the squares of the influences is at most \(br^2j\sqrt t\le r^{10}j\sqrt t\).
By~\eqref{eq:cutfailure}, even the sum of the square roots of the failure probabilities of all these tests is at most \(\exp(-\sqrt{t_i}/(2r^{22}))\).

\smallskip\noindent\emph{All tests hold simultaneously.} We verify the hypothesis of Lemma~\ref{lem:local} for one level. The order of a bipartite expander is bounded only by \(n_0\), which exceeds every fixed power of \(d\) for large \(d\), so the tests can depend on very many signs. As weights we use the square roots of the bounds on the failure probabilities, and we verify~\eqref{eq:rootweights}. Every sign decides at most
\(d^K\) tags. Consider the tests that depend on a given sign.
\begin{enumerate}
\item There are at most \((n_0d)^K\) linear tests and tests for pairs of vertices. Their failure probabilities are at most \(\exp(-\Lambda_2^{4000})\), since \(k_i,s_Y\ge k_{\min}/2\ge\Lambda_4^{10}/2\). Since \(\log n_0\le2\Lambda_2^{2000}\), their total weight is at most \(\exp(-\Lambda_2^{3000})\).
\item There are at most \(d^K(\Lambda_2^{12} n_0)^{4\Lambda_2^{24}}\le\exp(d^{0.01})\) tests for families, by Lemma~\ref{lem:basic}(3), because the graph on the bipartite expanders in the definition of a connected family has maximum degree at most \(\Lambda_2^{12}n_0\). Since \(w(\mathcal U)/|\mathcal U|\ge d/\Lambda_2^{24}\) and
\(k\le d\), their failure probabilities are at most \(\exp(-d^{0.4})\) by~\eqref{eq:familytest}.
\item The cut tests have total weight at most \(d^K\exp(-\Lambda_4)\).
\item In the split of groups of cost two we will use further tests. We allow any additional tests such that each of them depends on at most \(d^K\) signs and the total weight of those that depend on a given sign is
at most \(\exp(-\lambda^3/2)\).
\end{enumerate}
Every test depends on at most \((n_0d)^K\) signs, so it is adjacent to tests of kinds~(1)--(3) of total weight at most \((n_0d)^K\exp(-\Lambda_2^{3000}/2)\le1/8\). A test of kind~(4) and a test for a pair of vertices depend on at most \(d^K\) signs, so they are adjacent to tests of kind~(4) of total weight at most \(d^K\exp(-\lambda^3/2)\le1/8\). It remains to compare the other tests of kinds~(1)--(3) with those of kind~(4). A linear test of scale \(s_Y\) depends on at most \(s_Yd^K\) signs, so it is adjacent to tests of
kind~(4) of total weight at most \(s_Yd^K\exp(-\lambda^3/2)\le s_Y\exp(-\lambda^3/3)\). The logarithm of the reciprocal of the bound on its failure probability is at least \(s_Y/(4b\Lambda_4^2)\), which is larger by a factor of at least \(\exp(\lambda^3/4)\). The same comparison applies to the cut tests, for which this logarithm is at least \(j\sqrt t/r^{22}\) and the number of signs is at most
\(j\sqrt t\,d^K\), and to the tests for families. Hence Lemma~\ref{lem:local} applies.

\subsubsection{Moving edges to the receiver}\label{subsec:blocking}

During the splits we move some real edges to the receiver. The two positions of such an edge become vacancies, and we use them for two purposes. First, every vacancy gives an edge to a free leaf of the incidence graph, and there we can absorb errors that would otherwise cause defects or wrong degrees. Second, in the splits of the groups of cost two, long trails end at such free leaves, and thus no random sign decides too many positions. Whenever we move an edge, the two units meeting it become blocked. We therefore choose the edges to be moved far apart from each other, such that every prescribed long walk loses an edge while few vertices of any prescribed
set become blocked.

\smallskip\noindent\emph{Protected measures.} A \defn{measure} is a function \(\mu\) from the vertices of \(\widehat G\) to \([0,1]\), and \(\mu(Y)=\sum_{v\in Y}\mu(v)\). From certain times on we \defn{protect} certain measures. The aim is that all vertices that become blocked after this time together have only a small proportion of the measure; see~\eqref{eq:transfertotal} and~\eqref{eq:totalblocked}. More precisely, protecting a measure means that whenever we move edges to the receiver after this time, only few vertices of each of the intervals defined below may become blocked. The exact bounds are given in Lemma~\ref{lem:separation}(3) for the splits and in Lemma~\ref{lem:payments}(2) for the payments, and the protected measures are listed at the end of this subsection. They will satisfy two conditions. First, for every vertex \(v\) at most \(d^K\) protected measures are positive at \(v\). Second, every protected measure \(\mu\) has an assigned number \(\bar\mu\ge\mu(V(\widehat G))\) with \(\bar\mu\ge\lambda^{12}\). Usually \(\bar\mu\) is the total mass \(\mu(V(\widehat G))\). A proportion of a protected measure \(\mu\) always means a proportion of \(\bar\mu\).

For every measure \(\mu\), order the vertices with \(\mu(v)>0\) by decreasing values, and divide this sequence into \defn{intervals} of \(\lceil\lambda^6\rceil\) consecutive vertices; ignore a last incomplete interval. If \(\mu\) is protected and at most \(\nu\lceil\lambda^6\rceil\) vertices of every interval become blocked, then the mass of the newly blocked vertices is at most
\begin{equation}\label{eq:partloss}
 \nu\bar\mu+2\lceil\lambda^6\rceil .
\end{equation}
Indeed, the values in every interval after the first one are at most the average value in the preceding interval, and the first interval and the ignored vertices have mass at most \(2\lceil\lambda^6\rceil\).

In the next lemma, every function \(\psi\) stands for a structure that has to lose an edge, for example for a long trail, and its values are weights on the clean edges of this structure. Assertion~(2) implies that every such structure loses an edge. Let \(\defq{r_0}=10^5\). The distance of two edges is the least distance of their ends in \(\widehat G\).

\Needspace{12\baselineskip}
\begin{lemma}\label{lem:separation}
Let \(E'\) be a set of clean real edges, and let \(\mathcal W\) be a family of functions
\(\psi\colon E'\to[0,d^{-10r_0}]\) such that
\begin{enumerate}[label=\textup{(\roman*)}]
\item \(1/10\le\sum_{e\in E'}\psi(e)\le1\) for every \(\psi\in\mathcal W\);
\item every \(\psi\in\mathcal W\) is positive on at most \(\exp(3\lambda^2/\log\lambda)\) edges, and for every edge \(e\) at most \(\exp(3\lambda^2/\log\lambda)\)
functions \(\psi\in\mathcal W\) satisfy \(\psi(e)>0\).
\end{enumerate}
Let a family of measures be given such that at most \(d^K\) of them are positive at every vertex. Then for large \(d\) there is a set \(E''\subseteq E'\) with the following properties.
\begin{enumerate}
\item Any two edges in \(E''\) have distance greater than \(r_0\).
\item Every \(\psi\in\mathcal W\) satisfies \(\sum_{e\in E''}\psi(e)\ge d^{-3r_0}\).
\item If all edges in \(E''\) are moved to the receiver, then at most \(\lceil\lambda^6\rceil/\lambda^3\) vertices of every interval of every measure in the family
become blocked.
\end{enumerate}
\end{lemma}

\begin{proof}
We select edges at random and keep the selected edges that are far from all other selected edges.

Select every edge of \(E'\) independently with probability \(d^{-2r_0}\), and let \(E''\) be the set of selected edges that have distance greater than \(r_0\) from every other selected edge. Then~(1) holds.

For~(2), every edge has distance at most \(r_0\) from at most \(d^{r_0+3}\) edges of \(\widehat G\). Hence every edge of \(E'\) belongs to \(E''\) with probability at least \((1-d^{-r_0+3})d^{-2r_0}\), and the expected value of \(\sum_{e\in E''}\psi(e)\) is at least
\(d^{-2r_0}/11\). The choice for one edge changes this sum by at most \(d^{r_0+3}d^{-10r_0}\), and the sum of these influences over all edges is at most \(d^{r_0+3}\sum_e\psi(e)\le d^{r_0+3}\). Thus the sum of the squares of the influences is at most \(d^{-8r_0+6}\), and by
Lemma~\ref{lem:bdiff}, (2) fails for \(\psi\) with probability at most \(2\exp(-d^{4r_0-7})\).

For~(3), a vertex becomes blocked only if a selected edge meets its unit. If more than \(\lceil\lambda^6\rceil/\lambda^3\) vertices of an interval become blocked, then more than \(\lambda^3/4\) selected edges meet the units of its \(\lceil\lambda^6\rceil\) vertices. There are at most \(\lambda^7d\) such edges in \(\widehat G\), so by Lemma~\ref{lem:chernoff} this happens with probability at
most \((4\mathrm e\lambda^4d^{1-2r_0})^{\lambda^3/4}\le\exp(-\lambda^3)\).

We apply Lemma~\ref{lem:local} with twice the probabilities as weights. The event for \(\psi\in\mathcal W\) depends on at most \(\exp(3\lambda^2/\log\lambda)d^{r_0+3}\) edges, and an event in~(3) depends on at most \(\lambda^7d\) edges. Every edge affects at most \(\exp(3\lambda^2/\log\lambda)d^{r_0+3}\) events of the first kind and at most \(d^K\)
events of the second kind. Since \(\lambda^3\) is larger than \(10\lambda^2/\log\lambda+K\lambda\), the events adjacent to any given event have total weight at most \(1/4\) for large \(d\).
\end{proof}

We call one application of Lemma~\ref{lem:separation} a \defn{transfer round}. By~\eqref{eq:partloss}, one transfer round blocks at most a proportion \(2\lambda^{-3}\) of every protected measure. We will apply at most one transfer round in every level of Subsection~\ref{sec:splits}, and two in the level of the groups of cost two in Subsection~\ref{sec:terminal}. By Subsection~\ref{subsec:schedule} there are at most \(K\lambda^2\) levels. Hence there are at most \(K\lambda^2\) transfer rounds in total, and
\begin{equation}\label{eq:transfertotal}
 \text{all transfer rounds together block at most a proportion }\frac K\lambda\text{ of every protected measure.}
\end{equation}
Here we do not count the transfer rounds in the splits of the remainder, which are treated separately in Subsections~\ref{sec:splits} and~\ref{sec:terminal}.

\smallskip\noindent\emph{Which measures are protected.} We protect the following measures, from the time when they are defined. For a set \(Y\), the measure of \(Y\) has value one on \(Y\) and zero elsewhere.
\begin{enumerate}
\item The sets in \(\mathcal S\), the neighborhoods of vertices in \(\widehat G\), the neighborhoods of vertices in each bipartite expander \(J\), and the neighborhoods of vertices in the pools.
\item For every waiting group, the set of neighbors of a vertex along real edges of this group. If this set has fewer elements than the cost \(k\) of the group, then we let \(\bar\mu=k\). For every vertex of the kernel, we also protect the set of its neighbors along the real edges of this group that belong to the kernel.
\item For every bipartite expander \(J\), every side \(Y\in\{A_J,B_J\}\), and every group \(\mathcal G\) that is a waiting group or belongs to the current stage, the measure with the values \(a_v(J,\mathcal G)\) for \(v\in Y\).
\item The vertex sets of all windows in the colors of the stages; see Subsection~\ref{subsec:terminalend}. Moreover, for certain cycles \(C\) that arise in Section~\ref{sec:step4} in a stage \(i\), and for every bipartite expander \(J\) with edges of \(Q_i(J)\) on \(C\), the set of the ends of these edges; see Subsection~\ref{subsec:lists13}.
\end{enumerate}
These measures satisfy the two conditions. Except for the case \(\bar\mu=k\ge k_{\min}\) in~(2), all of them have total mass at least \(\lambda^{12}\). Every vertex has positive value in at most \(d^K\) of them. For the windows this holds because every vertex belongs to at most \(\ell+1\) windows on a given path or cycle in one color.

\smallskip\noindent\emph{Blocked tags.} We now verify~(S5) for \(i=0\). Let \(J\) be a bipartite expander. Every vertex \(u\) of \(J\) has at least \(d/\Lambda_2^{12}\) neighbors in \(J\). By~\eqref{eq:initialblocked} and the protection of the neighborhoods in \(J\), at most \(Kd_J(u)/\lambda\) of them are blocked when the coarse groups are formed, and hence
\[
 \sum_{v\in A_J\cap V_{\rm b}}p_v(J)=\frac1{d-1}\sum_{u\in B_J}|N_J(u)\cap V_{\rm b}|\le\frac{Kw_J}\lambda .
\]
The same holds for \(B_J\). By~(S2), \(\sum_{v\in V_{\rm b}}m_v(J,\mathcal G)\le Kkw_J/\lambda\) if \(\mathcal G\) is a coarse group or the remainder and has cost \(k\). In every later split we apply the linear tests to \(Y\cap V_{\rm b}\), and in every transfer round the measures in~(3) lose a proportion of at most \(2\lambda^{-3}\). Since \(K/\lambda\le\iota\) for large \(d\), (S5) holds for \(i=0\). If~(S5) holds at the beginning of
stage \(i\) and the splits of this stage satisfy the linear tests, then before the payments of stage \(i\), and for every color \(c\) of this stage,
\begin{equation}\label{eq:blockedmass}
 \sum_{v\in V_{\rm b}}m_v(J,c)\le2\iota w_J.
\end{equation}
We consider the effect of the payments in Section~\ref{sec:payments}.

\subsection{Removing short cycles}\label{sec:splits}

We now carry out the splits from the group of all positions to the coarse groups, and in every stage from the coarse group to
groups of cost \(k_{\rm fin}\). Besides the properties of Subsection~\ref{sec:balance}, we need three properties of the resulting groups: their real edges contain no short
cycles, every window contains many clean edges, and no group contains two sockets of the same class.

A short cycle survives in a child only if all its edges belong to this child. We estimate the number of short cycles by a \defn{potential
function}, that is, by a weighted sum over certain subgraphs, and we keep this sum small in every split. For this purpose, we decide for almost every edge independently at random to which child it
belongs. This disturbs the degrees, so we leave a small random set of edges flexible and use them to correct the degrees. When the
cost has decreased to about \(\Lambda_2^2\), very few edges at every vertex lie on short cycles, and we can separate them directly. At this point there
are also few sockets of every class in a group, and we separate them in the same splits.

\Needspace{7\baselineskip}
\begin{proposition}\label{prop:splits}
The group of all positions can be split into the coarse groups and the remainder, and in every stage \(i\) at whose beginning~(S1)--(S6) hold, the
coarse group can be split into groups of cost \(k_{\rm fin}\), such that the following hold.
\begin{enumerate}
\item Every coarse group and the remainder satisfy~(S2) and~(S6). When all these groups have been formed, every vertex has at most \(Kk/\lambda\) blocked
neighbors along real edges of each of them, where \(k\) is the cost of the group.
\item For every vertex \(x\), the subgraph of \(\widehat G\) induced by the vertices at distance at most \(\lceil\lambda^{32}\rceil\) from \(x\) has an orientation such
that, in the remainder and in every coarse group, every vertex has at most \(k\Lambda_2^{-1/5}\) leaving real edges, where \(k\) is the cost of the group.
\item In every group of cost \(k_{\rm fin}\), the real edges form a graph of girth greater than \(g\), every path with \(\ell\) real edges has at least \(\ell/5\) clean edges, and
there is at most one socket of every class.
\item In every stage, all tests of Subsection~\ref{subsec:tests} are satisfied. Defects occur only in the splits of the groups
of cost \(k_{\rm sep}\), \(k_{\rm sep}/2\) and \(k_{\rm sep}/4\). In the splits of all groups of one of these costs \(k\) in stage \(i\), every bipartite expander \(J\) has at most
\(K\bigl(k_iw_J/(dk)+1\bigr)\) defects, and at most one in each group.
\end{enumerate}
\end{proposition}

Assertion~(2) is needed only for the remainder, namely for hypothesis~(i) of Proposition~\ref{prop:splitsprimed} below. Assertion~(4) bounds the errors in the side differences, which determine the number of payments in Section~\ref{sec:payments}.

At the end of the construction, in Subsection~\ref{subsec:remainder}, we split the remainder in the same way. Before we do this, we replace its tags by unused edges of the bipartite expanders. From then on these edges are real edges, and there are no tags and no bipartite expanders in the splits. For these splits we use the
\defn{primed parameters}
\begin{equation}\label{eq:primed}
\begin{gathered}
 d'=2k_{\rm rem}+1,\qquad\lambda'=\log d',\qquad\Lambda_2'=\exp((\log\lambda')^2),\\
 \ell'=\lceil(\lambda')^{22}\rceil,\quad g'=\lceil(\lambda')^{30}\rceil,\quad k_{\rm fin}'=2 ,\quad k_{\rm sep}'=\lfloor\iota^{-1/2}\rfloor_2 ,
\end{gathered}
\end{equation}
and we let \(k_{\rm cyc}'\) be the largest power of two that is at most \((\Lambda_2')^2\). The exponents in the definitions of \(\ell'\) and \(g'\) are chosen such that these numbers satisfy the inequalities that we need for \(\ell\) and \(g\) in the proofs below.
By~\eqref{eq:tauxi}, \(\lambda'\) lies between \((\log\lambda)^4\) and \(20(\log\lambda)^4\) for large \(d\). Hence \(\iota\ge(\lambda')^{-1/16}\) and \(k_{\rm sep}'\le(\lambda')^{1/32}\). We need the following variant of Proposition~\ref{prop:splits}.

\Needspace{12\baselineskip}
\begin{proposition}[Splits without bipartite expanders]\label{prop:splitsprimed}
Let \(\widehat G'\) be a graph on \(V(\widehat G)\) with \(\Delta(\widehat G')\le d'\) that has no edge in common with the receiver, and measure distances in the graph formed by
\(\widehat G'\) and the units. Let \(\mathcal G\) be a group whose cost is a power of two between \(d'/8\) and \(d'\), whose real edges belong to \(\widehat G'\), and whose
other positions are vacancies. Suppose that
\begin{enumerate}[label=\textup{(\roman*)}]
\item for every vertex \(x\), the subgraph of \(\widehat G'\) induced by the vertices at distance at most \(\lceil(\lambda')^{32}\rceil\) from \(x\) has an orientation with
maximum outdegree at most \(d'/(\Lambda_2')^{10}\);
\item every vertex has at most \(\iota^{3/4}d'\) blocked neighbors along real edges of \(\mathcal G\);
\item \(\mathcal G\) contains at most \(K(d'/\omega+1)\) sockets at every vertex and at most \(K(d'/\omega+1)\) sockets of every class.
\end{enumerate}
Then \(\mathcal G\) can be split into groups of cost \(k_{\rm fin}'\) such that, in each of them, the real edges form a graph of girth greater than \(g'\), every path with \(\ell'\) real
edges has at least \(\ell'/5\) clean edges, and there is at most one socket of every class.
\end{proposition}

We prove the two propositions together. We refer to Proposition~\ref{prop:splits} as the \defn{main case} and to Proposition~\ref{prop:splitsprimed} as the
\defn{primed case}. In the primed case the symbols \(d,\lambda,\Lambda_2,g,\ell,k_{\rm cyc},k_{\rm sep},k_{\rm fin}\) stand for \(d',\lambda',\Lambda_2',g',\ell',k_{\rm cyc}',k_{\rm sep}',k_{\rm fin}'\), there are no bipartite expanders, and distances are measured in the graph formed by
\(\widehat G'\) and the units; in the main case they are measured in \(\widehat G\). Moreover, in the primed case the splits of the group \(\mathcal G\) take the place of a stage, and a level is again the simultaneous split of all groups of the same cost. Wherever the two cases differ, we say so, and a reader may ignore the statements about the primed case at first.

\smallskip\noindent\emph{Outline.} We split the groups repeatedly. The \defn{first group} is the group of all positions in the main case and the group \(\mathcal G\) in the primed case. Down to the cost \(k_{\rm cyc}\) we use induction along every branch that begins with the first group: we assume that a group satisfies~\eqref{eq:potential} and~\eqref{eq:copybounds} below, and we split it such that its children satisfy the same bounds. The proof has four parts.
\begin{enumerate}
\item \emph{Define the potential function (Subsection~\ref{subsec:potential}).} It bounds the number of certain unions of short cycles through every
vertex, and it implies that in groups of cost \(k_{\rm cyc}\) every vertex has few edges on short cycles.
\item \emph{Correct the degrees (Subsection~\ref{subsec:flexible}).} After a random assignment of most edges, we find a fractional assignment of the flexible
edges, that is, we give each of them a value between \(0\) and \(1\), such that all degrees are exactly as required.
\item \emph{Round the assignment (Subsection~\ref{subsec:roundsplit}).} We obtain the split and verify that the children satisfy the bounds of the induction.
\item \emph{Separate the remaining critical pairs and the sockets (Subsection~\ref{subsec:separate}).} From the cost \(k_{\rm cyc}\) on, we consider the edges at a vertex that may still lie on a short cycle or that lead to a blocked vertex, and we send any two of them to different groups. We also separate the sockets of the same class.
\end{enumerate}

\smallskip\noindent\emph{Transfer rounds in the primed case.} In the primed case we apply Lemma~\ref{lem:separation} with \(d'\) and \(\lambda'\) in place of \(d\) and \(\lambda\) in the graph formed by \(\widehat G'\) and the units, whose maximum degree is at most \(d'+2\). The measures that are defined during these splits are protected with \(\lambda'\) in place of \(\lambda\): their intervals have \(\lceil(\lambda')^6\rceil\) vertices, and \(\bar\mu\ge(\lambda')^{12}\). We still protect the measures defined earlier with the same intervals as before, now with the bound \(\lceil\lambda^6\rceil/(\lambda')^3\) in assertion~(3) of the lemma. The proof of the lemma remains valid, because \(\exp(-\lambda^6/(\lambda')^2)\) is smaller than every inverse power of \(d\). At most \(K(\lambda')^2\) transfer rounds are used in the primed case, and
\begin{equation}\label{eq:transferprimed}
 \text{all of them together block at most a proportion }\frac K{\lambda'}\text{ of every protected measure.}
\end{equation}

\subsubsection{A potential for short cycles}\label{subsec:potential}

We destroy short cycles in two ways. A cycle through a vertex of small degree is destroyed by separating two of its edges at one vertex. All other cycles lie in the kernel, whose vertices have large degree, and we control them by a potential function.

\smallskip\noindent\emph{The kernel.} Recall that in the main case we obtain the kernel from the sparse graph \(H\) by repeatedly deleting vertices whose current degree is less than \(d/\Lambda_2\). Order the vertices of \(H\) such that the deleted vertices come first, in the order of their deletion, and the vertices of the kernel
follow in an arbitrary order. An edge of \(H\) that is not in the kernel is called \defn{forward} at its end that comes first in this order. Every vertex is incident with fewer than
\(d/\Lambda_2\) edges that are forward at this vertex. If a cycle of \(H\) contains a deleted vertex, then its first vertex in the order is incident with two edges of the cycle that are forward at
this vertex. We will separate any two edges that are forward at a common vertex. This destroys all cycles that are not contained in the kernel. Therefore, only the edges of the kernel have to be considered in the potential function; we call them the \defn{kernel edges}. In the primed case the kernel is \(\widehat G'\), and no edge is forward.

In the following we count walks and subgraphs near a given vertex. For this we use that small subgraphs have orientations with small maximum outdegree, so that there are only few choices for every step of a walk that follows the orientation. For every vertex \(v\), let the \defn{ball} at \(v\) be the subgraph formed by the kernel edges with both ends at distance at most \(\lceil\lambda^{32}\rceil\) from \(v\), and fix an orientation of this ball with
maximum outdegree at most \(d/\Lambda_2^{10}\). Such an orientation exists by Lemma~\ref{lem:bodies}(3) in the main case and by hypothesis in the primed case. The orientations for different vertices need not agree. In the main case there is also such an orientation for
the edges with both ends at distance at most \(2g\) from \(v\), because at most \(2d^{2g}\le n_0\) vertices have such a distance from \(v\). In the primed case we use the orientation of the ball for these edges, since \(2g\le\lambda^{32}\). We need the orientation for distance \(2g\) in order to count witnesses in Claim~\ref{cl:countwitness}.

\smallskip\noindent\emph{Witnesses.} We cannot require that no short cycle of kernel edges is left in the groups of cost \(k_{\rm cyc}\). The expected number of such cycles through a given vertex is small, but it need not be smaller than every inverse power of \(d\). This is not enough for an application of Lemma~\ref{lem:local}, because other requirements in the same splits depend on a number of edges that is not bounded by a power of \(d\). We therefore require less, namely that
every vertex has only few edges on short cycles. If this fails at a vertex, then many short cycles meet at this vertex. Their union contains a connected graph in which the number of edges exceeds the number of vertices by a large amount, and such a graph is much less likely to be left. This leads to the following definition.

Let \(s=\lceil\lambda^{75}\rceil\). A \defn{cut-edge} of a graph is an edge that lies on no cycle. A \defn{witness} is a connected graph \(R\) without cut-edges whose edges are kernel edges, such that \(e(R)-|V(R)|+1=s\), \(e(R)\le sg\), and some vertex
of \(R\) has distance at most \(g\) in \(R\) from every vertex of \(R\).

\begin{localclaim}\label{cl:witness}
Let \(E'\) be a set of kernel edges, and suppose that at least \(2s\) edges of \(E'\) at a vertex \(v\) lie on cycles of length at most \(g\) in \(E'\) that contain \(v\). Then \(E'\) contains a witness \(R\) with
\(v\in V(R)\).
\end{localclaim}

\begin{proof}
We construct \(R\) by adding ears, where an \defn{ear} of \(R\) is a path with at least one edge that meets \(R\) exactly in its two ends, or a cycle that meets \(R\) exactly in one vertex. Start with \(R=\{v\}\). As long as fewer than \(s\) ears have been added, at least one of the given edges at \(v\) is not in \(R\), because every ear uses at most two edges at \(v\). Choose a cycle
of length at most \(g\) in \(E'\) that contains this edge. Follow it from \(v\) along the edge to the next vertex of \(R\), which may be \(v\), and add this path or cycle to \(R\). The number \(e(R)-|V(R)|+1\) increases by one with every ear. After \(s\) steps
\(R\) has the required properties. In particular, it has no cut-edge, because every ear lies on a cycle in the new graph.
\end{proof}

To bound the expected number of witnesses that are left, we count all witnesses that contain a given vertex.

\begin{localclaim}\label{cl:countwitness}
For every vertex \(v\) and every positive integer \(m\), there are at most \((m+1)^{3s}(d/\Lambda_2^4)^m\) witnesses with \(m\) edges that contain \(v\).
\end{localclaim}

\begin{proof}
We build the witnesses from \(v\) by adding ears, and we count the choices for every ear. Every witness \(R\) containing \(v\) can be built from \(\{v\}\) by adding \(s\) ears: as long as some edge of \(R\) is missing, choose a missing edge at a vertex that has been reached, and follow a cycle of \(R\) containing this edge to the next
vertex that has been reached. The cycle exists because \(R\) has no cut-edge. All vertices of \(R\) have distance at most \(2g\) from \(v\). There are at most \((m+1)^{3s}\) choices for the lengths of the ears and for the positions of their two ends in the order in which vertices are
reached.

It remains to bound the number of walks of length \(t\) between two given vertices that use only kernel edges. Fix the orientation for distance \(2g\) from \(v\), and specify for every step whether it follows the orientation. If at least \(t/2\) steps follow it, then count the
walks from the first vertex, and otherwise from the last vertex. In both cases there are at most \(d/\Lambda_2^{10}\) choices in at least \(t/2\) steps and at most \(d\) choices in the others. Hence the number of walks is at most
\(2^td^t\Lambda_2^{-5t}\le(d/\Lambda_2^4)^t\). Multiplying over all ears gives the claim.
\end{proof}

\smallskip\noindent\emph{The potential.} We give every witness with \(m\) edges in a group of cost \(k\) a weight close to \((k_{\rm cyc}/k)^m\). This weight is approximately the probability that all its edges go to a given group of cost \(k_{\rm cyc}\). Throughout Subsection~\ref{sec:splits} let \(p=\lambda^{-500}\); this will be the probability that an edge
is flexible. For a group of cost \(k\), let \(j\) be the number of splits on the branch from the first
group to this group, and let \(\sigma=2(1+4p)^{-j}k_{\rm cyc}/k\). We require that for every vertex \(v\)
\begin{equation}\label{eq:potential}
 \Phi_v=\sum_{R\ni v}\sigma^{e(R)}\le\beta_j,\qquad\text{where }\beta_j=\exp\Bigl(-\frac s3\log\Lambda_2+2j\lambda^3\Bigr)
\end{equation}
and the sum is over all witnesses \(R\) that contain \(v\) and whose edges all belong to the group.

For the first group, \(j=0\) and \(k\ge d/\Lambda_2\), so \(\sigma\le2\Lambda_2^3/d\). A witness has at least \(s\) edges, and Claim~\ref{cl:countwitness} gives
\[
 \Phi_v\le\sum_{m\ge s}(m+1)^{3s}\Bigl(\frac2{\Lambda_2}\Bigr)^m\le\exp\Bigl(-\frac s3\log\Lambda_2\Bigr)=\beta_0 ,
\]
because \(s\log(m+1)/m\le\log(s+1)\le80\log\lambda\) for \(m\ge s\), and \(\log\Lambda_2=(\log\lambda)^2\) is larger than \(1000\log\lambda\) for large \(d\). For a group of cost \(k_{\rm cyc}\), the bound \(j\le K\lambda\) gives \(\sigma\ge1\) and \(\beta_j<1\), so such a group contains no witness.

\smallskip\noindent\emph{One split.} We now describe how a group is split such that~\eqref{eq:potential} also holds for its children. Consider a group \(\mathcal G\) of cost \(k>k_{\rm cyc}\) that is split into a first child of cost \(\alpha k\) and a second child of cost \((1-\alpha)k\), where \(\alpha\in[1/4,3/4]\). For either child, let \(\alpha'\in\{\alpha,1-\alpha\}\) be its proportion of the cost, that is, \(\alpha'k\) is the cost of the child, and let \(\sigma'\) be the value of \(\sigma\) for this child. Then \(\sigma'=\sigma/((1+4p)\alpha')\), and \(1+p/\alpha'\le1+4p\), so
\begin{equation}\label{eq:sigmastep}
 (\alpha'+p)\sigma'\le\sigma .
\end{equation}
We make two random experiments. In the first one, every kernel edge of \(\mathcal G\) becomes \defn{flexible} independently with probability \(p\). In the second one, every kernel edge that is not flexible is \defn{assigned} to the first child with probability \(\alpha\) and to the second child otherwise, independently. Between the experiments we move some flexible
edges to the receiver. For a given child, let \(\alpha_e\) be the following value of a kernel edge \(e\) of \(\mathcal G\). After the first experiment, \(\alpha_e=1\) if \(e\) is flexible and \(\alpha_e=\alpha'\) otherwise. After the second experiment, \(\alpha_e=0\) if \(e\) has been moved to the receiver or is assigned to the other child, and \(\alpha_e=1\) otherwise. We require for each
vertex \(v\) and each child that after experiment \(\nu\in\{1,2\}\)
\begin{equation}\label{eq:potstep}
 \sum_{R\ni v}\frac{(\sigma')^{e(R)}}{\beta_j\exp(\nu\lambda^3)}\prod_{e\in E(R)}\alpha_e<1,
\end{equation}
where the sum is over the witnesses in \(\mathcal G\) that contain \(v\). In the first experiment \(\mathbb E\alpha_e\le\alpha'+p\) and the values \(\alpha_e\) are independent, so by~\eqref{eq:sigmastep} and~\eqref{eq:potential} the expected value of the sum in~\eqref{eq:potstep} is at most \(\exp(-\lambda^3)\). In the second experiment, conditional on the first one and on the edges moved to
the receiver, the expected value of every \(\alpha_e\) is at most its previous value, so the expected value of the sum is again at most \(\exp(-\lambda^3)\). No matter how we complete the split after the second experiment, every kernel edge \(e\) in the child satisfies \(\alpha_e=1\). Hence~\eqref{eq:potstep} for \(\nu=2\) implies~\eqref{eq:potential} for the child, since
\(\beta_{j+1}=\beta_j\exp(2\lambda^3)\).

\subsubsection{Correcting the degrees with flexible edges}\label{subsec:flexible}

We continue with the split of the group \(\mathcal G\) of cost \(k\) into children of costs \(\alpha k\) and \((1-\alpha)k\). We have to complete the random assignment such that every vertex has exactly the required number of positions in each child. We first describe the kernel edges by a bipartite graph \(D\) and state our goal in terms of values on its edges. Then we carry out the two experiments, and between them we move some flexible edges to the receiver; these moves create edges to new vertices of degree one, at which errors disappear, and hence the errors in the degrees will tend to zero. Finally, we remove the errors in the degrees by changing the values of the flexible edges in many small steps.

\smallskip\noindent\emph{The graph \(D\).} Orient the edges of \(\mathcal G\) and form tail and head copies as in the directed incidence graph of Subsection~\ref{subsec:signs}, where a real edge joins the tail copy of one end to the head copy of the other end. When we pair the positions at a vertex, we use the following categories: positions of kernel edges, positions of edges that are forward at
this vertex, and positions of other real edges, each divided according to whether the other end is blocked. Before the coarse groups are formed, the two tags representing the same edge of a bipartite expander form one virtual edge without a hub, so that they will belong to the same child. In a stage we use the directed hubs.

Let \(D\) be the bipartite graph on the tail and head copies of the vertices of the kernel whose edges are the kernel edges of \(\mathcal G\). In the primed case, all vertices belong to the kernel, and every vacancy that is not a socket gives an additional edge of \(D\), which joins the copy with this vacancy to a new vertex of degree one, called a \defn{stub}. Thus the degree \(d_D(v)\) of a copy \(v\) counts the edges to stubs. Let \(b_v\) be the number of neighbors of \(v\) in \(D\) that are copies of blocked vertices. Let \(b_{\rm out}\) be the maximum number of edges of \(\mathcal G\) leaving a vertex in the orientation of any ball fixed in Subsection~\ref{subsec:potential}. The second part of the induction hypothesis is the following assumption, which we will verify for the children in Subsection~\ref{subsec:roundsplit}:
\begin{equation}\label{eq:copybounds}
 d_D(v)\ge\Lambda_2^{1/2},\qquad b_{\rm out}\le\Lambda_2^{-1/2}d_D(v),\qquad b_v\le\iota^{1/2}d_D(v)\qquad\text{for every copy }v .
\end{equation}
If \(D\) is empty, then nothing has to be done here.

\begin{figure}[!htbp]
\centering
\begin{tikzpicture}[of diagram]
\foreach \s/\n in {0/1,7/2}{\begin{scope}[xshift=\s cm]
\node[of vertex] (v\n) at (0,0) {};\foreach \i/\y in {1/1.05,2/.35,3/-.35}{\node[of vertex] (y\n\i) at (3,\y) {};}
\node[of open vertex] (s\n) at (3,-1.05) {};
\end{scope}}
\foreach \i in {y11,y12,y13,s1}{\draw[of edge] (v1)--(\i);}
\foreach \i in {y21,y22,y23,s2}{\draw[of red] (v2)--(\i);}
\node[left=4pt] at (v1) {error \(4\varepsilon_v\)};\node[left=4pt] at (v2) {error \(0\)};
\foreach \i in {1,2,3}{\node[right=4pt] at (y1\i) {error \(0\)};\node[right=4pt] at (y2\i) {error \(-\varepsilon_v\)};}
\node[right=4pt] at (s1) {stub};\node[right=4pt] at (s2) {stub, no error};
\node[of panel] at (1.5,-1.75) {(a) before};\node[of panel] at (8.5,-1.75) {(b) after};
\end{tikzpicture}
\caption{The correction of an error of \(4\varepsilon_v\) at a copy \(v\) with four flexible edges, where all other errors are zero. The value of every red edge in~(b) has been decreased by \(\varepsilon_v\). This removes the error at \(v\) and creates an error of \(-\varepsilon_v\) at each of the three neighbors of \(v\) that are copies.
An edge to a stub (open circle) creates no new error, so the total error becomes smaller. In the main case there are no stubs at the beginning; the edges that we move to the receiver between the two experiments will create them.}\label{fig:errors}
\end{figure}
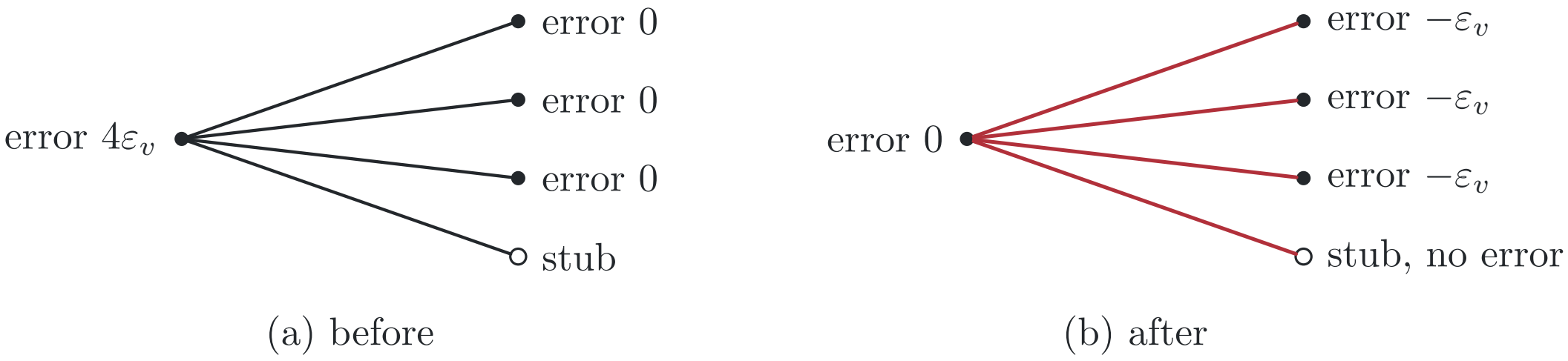

Our goal is an assignment of values in \([0,1]\) to the edges of \(D\), including the edges to stubs, such that the sum at every copy \(v\) is exactly \(\alpha d_D(v)\). The value of an edge is the proportion that belongs to the first child. Hence we also require that every edge assigned to the first child has value \(1\) and every edge assigned to the second child has value \(0\). Start with the value \(\alpha\) on all edges. When we change the
values of the assigned edges to \(1\) or \(0\), the sum at a copy \(v\) may no longer be \(\alpha d_D(v)\). We call the sum at \(v\) minus \(\alpha d_D(v)\) the \defn{error} at \(v\). We correct it by distributing it equally among the flexible edges at this copy. This creates new errors at the neighbors; see Figure~\ref{fig:errors}. The errors after several rounds are described by a random walk on the flexible edges, and we show that they decrease quickly.

\smallskip\noindent\emph{The first experiment.} All edges to stubs are flexible. Let \(h_v\) be the number of flexible edges at the copy \(v\). In addition to~\eqref{eq:potstep}, we require that, for every copy \(v\),
\begin{equation}\label{eq:flexdeg}
 \begin{gathered}
 h_v\ge\frac p2d_D(v),\\
 \text{at most }p\Bigl(b_v+\frac{d_D(v)}{\lambda^2}\Bigr)\text{ flexible edges join \(v\) to copies of blocked vertices},
\end{gathered}
\end{equation}
and that the following holds for every vertex and each of the fixed orientations of balls: if \(n\) kernel edges of \(\mathcal G\) leave the vertex in this orientation, then at most \(n/\lambda^2+\lambda^{199}/2\) of them are flexible. We need the last condition in order to verify the second bound in~\eqref{eq:copybounds} for the children. By Lemma~\ref{lem:bdiff}, the conditions in~\eqref{eq:flexdeg} fail with probability at most \(4\exp(-p^2d_D(v)/(2\lambda^4))\) for one copy. For one vertex and one orientation, the last condition fails with probability at most
\(\exp(-\lambda^{197})\), since \((n/\lambda^2+\lambda^{199}/2-pn)^2/n\ge\lambda^{197}\) for every \(n\ge1\).

\smallskip\noindent\emph{The random walk.} Consider the random walk that moves from a copy \(v\) along a uniformly random flexible edge at \(v\) and stops when it reaches a stub. For copies \(v\) and \(y\) let \(\mathbf T_0(v,y)\) be the probability that the walk moves from \(v\) to \(y\) in one step. We regard \(\mathbf T_0\) as a matrix and use its powers. The next claim shows that after a moderate number of steps the walk is spread over many copies.

\begin{localclaim}\label{cl:walkspread}
Let \(t=\lfloor\lambda/\log\lambda\rfloor\). Then \(\mathbf T_0^t(v,y)\le d^{-20r_0}\) for all copies \(v\) and \(y\).
\end{localclaim}

\begin{proof}
We bound the probability of a walk in two ways, from its beginning and from its end, and we use that few flexible edges leave a vertex in the orientation of a ball. Every walk of \(t\) steps from \(v\) stays in the ball at the vertex represented by \(v\). Fix the orientation of this ball, and specify which of the \(t\) steps follow it. If \(j\) steps follow the orientation, then the probability of moving from \(v\) to \(y\) with this pattern is at most \((2\lambda^{500}\Lambda_2^{-1/2})^j\), because in each of these steps at most
\(b_{\rm out}\) of the at least \(pd_D(u)/2\) flexible edges at the current copy \(u\) can be used, and \(b_{\rm out}\le\Lambda_2^{-1/2}d_D(u)\) by~\eqref{eq:copybounds}. The probability of a walk is the product of the numbers \(1/h_u\) over all copies \(u\) that it visits, except for the last one, where a copy is counted as often as it is visited. Hence it equals the probability of the reversed walk from \(y\) to \(v\) multiplied by \(h_y/h_v\le d\). Therefore, the probability for this pattern is also at most \(d(2\lambda^{500}\Lambda_2^{-1/2})^{t-j}\). Summing the smaller of the two bounds over all
\(2^t\) patterns gives at most \(2^td(2\lambda^{500}\Lambda_2^{-1/2})^{t/2}\le\exp(\lambda-\frac t8(\log\lambda)^2)\le d^{-20r_0}\).
\end{proof}

\smallskip\noindent\emph{Making the walk lose mass.} To ensure that the errors tend to zero, we want the walk to reach a stub, where it stops, with a probability that is not too small. At the beginning there may be no stubs. We now move some flexible edges to the receiver, and this creates stubs. When an edge \(uv\) of \(D\) is moved, its two positions become vacancies, and we replace \(uv\) by one edge from each of \(u\) and \(v\) to a new stub. Hence the numbers \(h_v\) do not change. Let \(\mathbf T\) be the matrix of one-step probabilities after this change. Then \(\mathbf T\le \mathbf T_0\) in every entry.

\begin{localclaim}\label{cl:walkloss}
One transfer round, applied to all groups that are split at the same time, can be chosen such that \(\sum_y\mathbf T^{t+1}(v,y)\le1-d^{-3r_0}\) for every copy \(v\).
\end{localclaim}

\begin{proof}
We move edges that the walk is likely to use in its last step, by means of Lemma~\ref{lem:separation}. Fix a copy \(v\), and let \(\mu_0(u)=\mathbf T_0^t(v,u)\). Since \(\mathbf T\le \mathbf T_0\), it suffices to show that a walk that is at \(u\) with probability \(\mu_0(u)\) is at a copy after one further step of \(\mathbf T\) with probability at most \(1-d^{-3r_0}\). This is clear if \(\sum_u\mu_0(u)<1/2\), or if the further step leads to a stub with probability at least \(1/4\) already for \(\mathbf T_0\). Otherwise, give every flexible
edge \(uy\) of \(D\) between two copies the weight \(\psi(uy)=\mu_0(u)/h_u+\mu_0(y)/h_y\). The total weight of these edges is the probability that the walk is at a copy after \(t\) steps and that the next step of \(\mathbf T_0\) leads to a copy again. It is at most \(1\), and in the present case it is at least \(\frac12-\frac14=\frac14\). By~\eqref{eq:flexdeg} and~\eqref{eq:copybounds}, from every copy the walk moves to a copy of a blocked vertex with probability at most \(2(b_u+d_D(u)/\lambda^2)/d_D(u)\le3\iota^{1/2}\). Hence the weight of the edges with a blocked end is at most
\(6\iota^{1/2}\le1/8\): the walk is at a blocked vertex after \(t\) steps with probability at most \(3\iota^{1/2}\), and it moves to one in the next step with probability at most \(3\iota^{1/2}\). Thus the clean flexible edges have total weight between \(1/8\) and \(1\).

By Claim~\ref{cl:walkspread}, all weights are at most \(2d^{-20r_0}\). Edges of positive weight have distance at most \(t+1\) from \(v\), so there are at most \(d^{t+2}\le\exp(2\lambda^2/\log\lambda)\) of them, and every edge has positive weight for at most \(\exp(2\lambda^2/\log\lambda)\) copies \(v\) in all groups that are split at the same time. Apply Lemma~\ref{lem:separation} to all these weight functions. The edges that are moved have total weight at
least \(d^{-3r_0}\) for every \(v\), and each of them now leads to stubs. This proves the claim.
\end{proof}

\smallskip\noindent\emph{The second experiment.} Now assign the kernel edges that are not flexible to the two children as described above. For a copy \(v\) let the \defn{normalized error} \(\varepsilon_v\) be the sum of the values at \(v\) minus \(\alpha d_D(v)\), divided by \(h_v\); here assigned edges have value \(1\) or \(0\), and flexible edges have value \(\alpha\). Besides~\eqref{eq:potstep}, we require the following for each child, where \(\alpha'\) is its proportion of the cost as above.
\begin{enumerate}
\item At every copy \(v\), at most \(\alpha' b_v+d_D(v)/(2\lambda^2)\) edges to blocked vertices are assigned to the child. If \(n\) kernel edges of \(\mathcal G\) leave a vertex in one of the fixed orientations of balls, then at most \(\alpha' n+n/\lambda^2+\lambda^{199}/2\) of them are assigned to the child.
\item For every copy \(v\) we have \(|\varepsilon_v|\le\lambda^{-4}\) and \(\bigl|\sum_y\mathbf T^t(v,y)\varepsilon_y\bigr|\le d^{-4r_0}\).
\end{enumerate}
The failure probabilities in~(1) are bounded as in the first experiment. The number \(h_v\varepsilon_v\) is a sum of at most \(d_D(v)\) independent variables with expectation zero and range one, so by~\eqref{eq:flexdeg} the first inequality in~(2) fails with probability at most \(2\exp(-p^2d_D(v)/(2\lambda^8))\). To the sum in the second inequality, an assigned edge \(uy\) contributes the difference between its value and \(\alpha\), multiplied by
\(\mathbf T^t(v,u)/h_u+\mathbf T^t(v,y)/h_y\le2d^{-20r_0}\), and the sum of these factors over all assigned edges is at most \(\sum_u\mathbf T^t(v,u)d_D(u)/h_u\le2/p\le d\). By Lemma~\ref{lem:bdiff}, the second inequality fails with probability at most \(2\exp(-d^{12r_0-1})\le2\exp(-d^{10r_0})\).

\smallskip\noindent\emph{Both experiments succeed.} We apply Lemma~\ref{lem:local} to each experiment separately, for all groups of the level. The requirements that involve the random walk depend on edges at distance at most \(t+3\), so they depend on at most \(\exp(3\lambda^2/\log\lambda)\) edges, and every edge affects at most \(\exp(3\lambda^2/\log\lambda)\) of them. Every edge lies in at most \(d^{3\lambda^{32}}\)
balls, so at most \(d^{3\lambda^{32}}\) of the conditions on orientations depend on it, and each of these conditions depends on at most \(d\) edges. As the weights of all these requirements we use the square roots of the bounds on their failure probabilities. Since all numbers \(d_D(v)\) are at least \(\Lambda_2^{1/2}\) and thus exceed every fixed power of \(\lambda\), the weights of the requirements that depend on a given edge have sum at most \(\exp(-\lambda^{80})\). For the sums in~\eqref{eq:potstep}, let every term be one variable \(X_j\) in Lemma~\ref{lem:local}, let the indices of the terms of one sum form one set \(I_k\), and let the weights be twice the expected values. The total weight of the terms of one sum is at most \(2\exp(-\lambda^3)\). A given witness occurs in the sums for its at most \(sg+1\) vertices, with the same term. Summing over the witnesses that contain an end of a given edge, we see that the terms depending on this edge have total weight at most
\(4(sg+1)\exp(-\lambda^3)\) for the two children. A witness has at most \(sg\le\exp(\lambda)\) edges, and every other requirement depends on at most \(\exp(3\lambda^2/\log\lambda)\) edges. Since \(\exp(3\lambda^2/\log\lambda+K\lambda-\lambda^3)\) is small for large \(d\), the total weight adjacent to every term and to every other requirement is at most \(1/8\), where we also count the other terms of the same sum. Hence the hypothesis of Lemma~\ref{lem:local} holds; for the requirements whose weights are square roots, this follows from~\eqref{eq:rootweights}. Thus there are outcomes with all required properties.

\smallskip\noindent\emph{Distributing the errors.} We correct the errors in rounds. In each round, let \(\varepsilon_v\) be the current normalized error at the copy \(v\), that is, the current error divided by \(h_v\), and subtract simultaneously, for every copy \(v\), the number \(\varepsilon_v\) from the value of every flexible edge at \(v\). Thus the value of a flexible edge \(vy\) between copies decreases by \(\varepsilon_v+\varepsilon_y\), and that of an edge from
\(v\) to a stub by \(\varepsilon_v\). The \(h_v\) subtractions of \(\varepsilon_v\) remove the error at \(v\), and the subtractions made by its neighbors create a new error. The new normalized error at \(v\) is \(-\sum_y\mathbf T(v,y)\varepsilon_y\).

Every row sum of \(\mathbf T\) is at most one, so all normalized errors remain at most \(\lambda^{-4}\) in absolute value. Hence in the first \(t\) rounds every value changes by at most \(2t\lambda^{-4}\) in total. By~(2) of the second experiment, the normalized errors after these \(t\) rounds are at most \(d^{-4r_0}\) in absolute value, and by Claim~\ref{cl:walkloss} every further \(t+1\) rounds multiply their maximum by at most \(1-d^{-3r_0}\). Hence the changes in all later
rounds add up to at most \(2(t+1)d^{-4r_0}d^{3r_0}\). Since the values of the flexible edges start at \(\alpha\in[1/4,3/4]\), they converge to values in \([0,1]\), and the limits have the required sums \(\alpha d_D(v)\).

\subsubsection{Rounding the split}\label{subsec:roundsplit}

We now transform the fractional assignment into a split, and we verify that~\eqref{eq:copybounds} holds for the children. This completes the induction, because~\eqref{eq:potential} for the children follows from~\eqref{eq:potstep}.

Give the value \(\alpha\) to every edge of the directed incidence graph outside \(D\), including the sockets. Before the coarse groups are formed, these edges also include the virtual edges, and in a stage they include the edges at the directed hubs. Identify all free leaves with one additional vertex. We regard every edge as an arc that leads away from the tail copies and towards the head copies, so that Lemma~\ref{lem:rounding} applies to the values on these arcs. The sum on the leaving arcs minus the sum on the arriving arcs is \(\alpha k\) at every tail
copy and \(-\alpha k\) at every head copy, which are integers, and it is zero at every hub and hence at the additional vertex. We also have to control the sums over certain sets of edges, for example the number of sockets of one class. For this purpose, we represent the sum over such a set by the value of one additional arc. At every copy, collect the positions of \(D\) in one arc, by inserting a new vertex between the copy and these edges, and do the same for every category of the other real positions and for the sockets at the copy. At the additional vertex, collect for every class the sockets at tail copies in one arc and the sockets at head copies in another arc.
Before the coarse groups are formed, collect also the virtual edges of every bipartite expander separately at every copy. By Lemma~\ref{lem:rounding} all values can be rounded such that the total of every collected set changes by less than one.

\smallskip\noindent\emph{Before the coarse groups are formed.} Round all values to integers. The edges with value one go to the first child. Every copy has exactly \(\alpha k\) positions there, and every assigned edge goes to its child. The two tags that represent the same edge of a bipartite expander \(J\) belong to the same child, so the side difference of \(J\) is zero in both children. The number \(m_v(J,\mathcal G)\) changes to
\(\alpha' m_v(J,\mathcal G)\) with an error of at most one at each of the two copies of \(v\). Since \(\alpha'\le3/4\), the errors on a branch add up to at most \(2\sum_{j\ge0}(3/4)^j=8\). This proves~(S2) for the coarse groups and the remainder. When all coarse groups have been formed, we discard the virtual edges. The edges of the bipartite expanders are still unused, and we draw the pools as in Lemma~\ref{lem:pools}.

\smallskip\noindent\emph{In a stage.} Here \(\alpha=1/2\). The tests of Subsection~\ref{subsec:tests} require that the tags are divided by independent random signs. We therefore round in two steps: we first round all values to multiples of \(1/2\), so that all tags keep the value \(1/2\), and then we round the values \(1/2\) at random. Apply Lemma~\ref{lem:rounding} to the doubled values. Then all values are multiples of \(1/2\), the value of every edge that represents a position is \(0\), \(1/2\) or \(1\), and the totals of the collected sets have changed by less than \(1/2\). All values of tags stay equal to \(1/2\). We call an edge or a collected arc \defn{fractional} if its value is not an integer. The difference of the sums on the leaving and on the arriving arcs is an integer at every vertex, since \(k\) is even. Hence every vertex is incident with an even number of ends of fractional edges and arcs, so these can be partitioned into cycles if we ignore the directions.

Cut these cycles at every visit to the
additional vertex and at the visits to hubs that are marked according to Subsection~\ref{subsec:rounding}. Choose for every fragment independently and uniformly one of its two directions, increase the values by \(1/2\) on the edges and arcs that agree with this direction, and decrease them by \(1/2\) on the others. Thus the direction of a fragment plays the role of a sign in Subsection~\ref{sec:balance}: it decides all tags in the fragment. The changes of the values along the fragments preserve all differences at the copies and at the vertices inserted for the collected sets, and every cut causes an error of at most one at a hub. Now every position has the value \(0\) or \(1\), and every collected total is an integer that differs from its original value by less than one. As in Subsection~\ref{subsec:rounding}, every sign decides at most \(K\) tags of a given bipartite expander, at most \(K\) tags at a given vertex, and at most \(d^K\) tags in total. Therefore, the tests of Subsection~\ref{subsec:tests} hold for suitable directions. No hub has a defect, and the side differences change only because of the marks. In the primed case there are no
tags, and we round directly to integers.

\smallskip\noindent\emph{The numbers of sockets.} We now verify the bounds for the sockets in~(S6). The sockets at a vertex are divided into two collected sets, one for each copy of the vertex, and the same holds for the sockets of a class. Hence in every split, the number of sockets at a vertex and the number of sockets of a class are multiplied by the proportion
\(\alpha'\le3/4\) of the child, with an error of at most two, and the errors on a branch add up to at most eight as above. In the group of all positions, which has cost \(q-1\), these numbers are at most \(d/\omega\). Therefore, every group of cost \(k\ge k_{\rm cyc}\) contains at most
\(3k/\omega+8\) sockets at every vertex and at most \(3k/\omega+8\) sockets of every class. In particular, the coarse groups and the remainder satisfy~(S6). In the primed case the first group has cost at least \(d'/8\), and by hypothesis it contains at most \(K(d'/\omega+1)\) sockets at every
vertex and of every class, so we obtain the bound \(K(k/\omega+1)\) in the same way.

\smallskip\noindent\emph{Verification of~\eqref{eq:copybounds}.} We follow a branch of splits. By the rounding of the collected arcs, the number of kernel edges at a vertex is multiplied in every split by the proportion \(\alpha'\in[1/4,3/4]\) of the child, with an error of at most \(K\). The transfer round changes this number by at most one, because the edges that are moved have large distance from each other. The same holds for the number of edges
that are forward at a vertex. The errors on a branch add up to at most \(K\), and the positions of every category are divided equally between the two copies, with an error of at most \(K\). A vertex of the kernel has degree at least \(d/\Lambda_2\) in the kernel. Hence in the main case, every copy in a group of cost \(k\ge k_{\rm cyc}>\Lambda_2^2/2\) satisfies \(d_D(v)\ge k/(K\Lambda_2)-K\ge\Lambda_2^{1/2}\), and
every vertex has at most \(Kk/\Lambda_2+K\) forward edges. In the primed case every copy has \(k\) positions, and at most \(K(k/\omega+1)\le k/10\) of them are sockets, so \(d_D(v)\ge9k/10\).

Consider the edges that leave a vertex in the orientation of a ball, and let \(n\) be their number in the parent. By the conditions in the two experiments, at most \(n/\lambda^2+\lambda^{199}/2\) of them are flexible and at most \(\alpha'n+n/\lambda^2+\lambda^{199}/2\) of the others are assigned to the child. Hence their number in the child is at most \((\alpha'+2/\lambda^2)n+\lambda^{199}\). In the first group it is at most \(d/\Lambda_2^{10}\). Following the branch, we obtain
\begin{equation*}
 b_{\rm out}\le(1+8\lambda^{-2})^{K\lambda}\frac{Kk}{\Lambda_2^{10}}+K\lambda^{199}\le\frac k{\Lambda_2^8}+\Lambda_2^{1/4} .
\end{equation*}
For \(k\ge k_{\rm cyc}\) this is at most \(\Lambda_2^{-1/2}d_D(v)\) for every copy \(v\). For a coarse group and for the remainder, we also orient the real edges outside the kernel, each of them away from the end at which it is forward. Then the number of edges leaving a vertex is at most \(k/\Lambda_2^8+\Lambda_2^{1/4}+Kk/\Lambda_2+K\le k\Lambda_2^{-1/5}\), and the orientations are the same for all groups. This proves Proposition~\ref{prop:splits}(2).

At the beginning, the proportion of blocked neighbors at every vertex is at most \(K/\lambda\) by~\eqref{eq:initialblocked}. This holds both for the neighbors along real edges, where we compare with \(k\), and for those along kernel edges, where we compare with \(d_D(v)\). In the primed case it is at most \(8\iota^{3/4}\) by hypothesis, since \(k\ge d'/8\). In a split, the number of neighbors that were blocked before is controlled by the conditions of the two experiments for kernel edges and by the collected
arcs for the others, so the proportion increases by at most \(K\lambda^{-2}\). In one transfer round at most four neighbors of a given vertex become blocked, because every moved edge blocks at most four vertices, and different moved edges have distance greater than \(r_0\). Since \(k\ge k_{\rm cyc}\) and \(d_D(v)\ge\Lambda_2^{1/2}\), this increases the proportion by at most \(\lambda^{-3}\). Since there are at most \(K\lambda\) splits on a branch and at most \(K\lambda^2\) transfer rounds in total, the proportion increases by at most \(K/\lambda\) from the first group to the coarse groups, by at most \(K/\lambda\) in each stage, and by at most \(K/\lambda'\) in the primed case.
Together with~(S3) at the beginning of every stage, and since \(K/\lambda\le\iota\) and \(K/\lambda'\le\iota\) for large \(d\), this proves~\eqref{eq:copybounds} and the statements about blocked neighbors in Proposition~\ref{prop:splits}(1).

\smallskip\noindent\emph{The state at the beginning of the first stage.} We can now verify statements (S1)--(S6) of Subsection~\ref{subsec:onestage} for \(i=0\). No edge of a bipartite expander has been used when the first stage begins, which gives~(S1). Statement (S2) has been shown above, (S3) follows from \(K/\lambda\le\iota/k_{{\rm sep},0}\) for large \(d\), (S4) holds because every edge that was moved to the receiver joins vertices of two units that had not been used before, (S5) was shown in Subsection~\ref{subsec:blocking}, and~(S6) was shown above.

\smallskip\noindent\emph{Blocked neighbors at cost \(k_{\rm cyc}\).} For Subsection~\ref{subsec:separate} we also record how many blocked neighbors a vertex can have along real edges of a group of cost \(k_{\rm cyc}\). In stage \(i\) this number is at most
\[
 \Bigl(\frac\iota{k_{{\rm sep},i}}+\frac K\lambda\Bigr)k_{\rm cyc}\le\frac{2\iota k_{\rm cyc}}{k_{{\rm sep},i}} ,
\]
because \(k_{{\rm sep},i}\le\omega^{1/2}\le\lambda^{1/2}\). In the primed case it is at most \((8\iota^{3/4}+\iota)k_{\rm cyc}\le9\iota^{1/4}k_{\rm cyc}/k_{\rm sep}\), because \(k_{\rm sep}\le\iota^{-1/2}\) in this case. Hence in both cases
\begin{equation}\label{eq:blockedboth}
 \text{every vertex has at most }\frac{9\iota^{1/4}k_{\rm cyc}}{k_{\rm sep}}\text{ blocked neighbors along real edges of a group of cost }k_{\rm cyc} .
\end{equation}

\subsubsection{Separating critical pairs and sockets}\label{subsec:separate}

We now consider the groups of cost \(k_{\rm cyc}\), and we continue the splits to groups of cost \(k_{\rm fin}\). Let \(V_{\rm b}^0\) be the set of blocked vertices at the time when the groups of cost \(k_{\rm cyc}\) of the present stage have been formed. For a vertex \(v\) and a real edge \(e\) at \(v\) in one of these groups, we call the pair \((v,e)\) \defn{critical} if one of the
following holds.
\begin{enumerate}
\item The edge \(e\) is forward at \(v\).
\item The edge \(e\) lies on a cycle of length at most \(g\) that consists of kernel edges of the group.
\item The other end of \(e\) belongs to \(V_{\rm b}^0\).
\end{enumerate}
In case~(2) both pairs formed by \(e\) and its ends are critical. We also call the pair \((v,e)\) critical in every group that is obtained from this group by further splits and still contains the real edge \(e\). Our goal is that in every group of cost \(k_{\rm fin}\) every vertex belongs to at most one critical pair, and that every such group contains at most one socket of every class. The following claim shows
that the first property is sufficient for the assertions about short cycles and clean edges.

\begin{localclaim}\label{cl:criticalenough}
Suppose that every vertex belongs to at most one critical pair in a group obtained from a group of cost \(k_{\rm cyc}\). Then the real edges of this group form a graph of girth greater than \(g\). Moreover, no path of real edges contains two vertices of \(V_{\rm b}^0\) at distance two on the path, and among any four consecutive edges of such a path at least one has no end in \(V_{\rm b}^0\).
\end{localclaim}

\begin{proof}
Let \(C\) be a cycle of length at most \(g\) in the group. If \(C\) contains a vertex outside the kernel, then the two edges of \(C\) at its first vertex in the order of Subsection~\ref{subsec:potential} are forward at this vertex. Otherwise all edges of \(C\) are kernel edges, and every vertex of \(C\) belongs to two critical pairs. Both cases are impossible. If a path contains two vertices of \(V_{\rm b}^0\) at
distance two, then the vertex between them belongs to two critical pairs of the third kind, which is impossible.

Let \(v_0v_1v_2v_3v_4\) be a path. If \(v_2\in V_{\rm b}^0\), then \(v_0,v_4\notin V_{\rm b}^0\), and one of \(v_1\) and \(v_3\) is not in \(V_{\rm b}^0\), so \(v_0v_1\) or \(v_3v_4\) has the required property. If \(v_2\notin V_{\rm b}^0\), then one of \(v_1\) and \(v_3\) is not in \(V_{\rm b}^0\), and one of the edges \(v_1v_2\) and \(v_2v_3\) has the required property.
\end{proof}

\noindent\emph{From cost \(k_{\rm cyc}\) to cost \(k_{\rm sep}\).} In these splits we reduce the number of critical pairs at every vertex to at most two, and we also reduce the numbers of sockets. In a group of cost \(k_{\rm cyc}\), every vertex belongs to at most \(Kk_{\rm cyc}/\Lambda_2+K\) critical pairs of the first kind, as shown in Subsection~\ref{subsec:roundsplit}. Since the group contains no witness, every vertex belongs to at most \(2s\) critical pairs of the second kind by Claim~\ref{cl:witness}. By~\eqref{eq:blockedboth}, it belongs to at most \(9\iota^{1/4}k_{\rm cyc}/k_{\rm sep}\) critical pairs of the third kind. Since \(k_{\rm sep}\le\lambda^{1/2}\), \(s=\lceil\lambda^{75}\rceil\) and
\(k_{\rm cyc}>\Lambda_2^2/2\), the total number is at most \(10\iota^{1/4}k_{\rm cyc}/k_{\rm sep}\) for large \(d\).

Choose a directed incidence graph as in Subsection~\ref{subsec:signs} and keep it for all splits until the cost is \(k_{\rm sep}\). At every copy, the positions of the critical pairs form a separate bin of even size, and so do the sockets; if one of these numbers is odd, then one of the positions in question remains with the other positions. In every split, use directed signs with zero sum for all bins. If a copy belongs to \(h\) critical pairs, then in each child it belongs to at most
\(\lceil h/2\rceil\). Hence in groups of cost \(k_{\rm sep}\) every copy belongs to at most \(\lceil hk_{\rm sep}/k_{\rm cyc}\rceil\le1\) critical pairs, and every vertex to at most two.

We reduce the numbers of sockets in the same splits. So far every socket is an edge to a free leaf. For every class, identify the free leaves of its sockets at tail copies with one new constrained vertex, and do the same for its sockets at head copies; if one of these two numbers is odd, then
one of the sockets keeps its free leaf. All ends at such a vertex have the same coefficient, opposite to the coefficient at the copies. Hence if the sum at this vertex is zero, then half of its sockets go to each child. As for the critical pairs, it follows that if a group of cost \(k_{\rm cyc}\) contains \(h\) sockets of a class at tail copies, then every group of cost \(k_{\rm sep}\) obtained from it contains at most
\(\lceil hk_{\rm sep}/k_{\rm cyc}\rceil\) of these sockets. The same holds for head copies and for the sockets at one copy of a vertex. By the bounds of Subsection~\ref{subsec:roundsplit}, all these numbers \(h\) are at most \(K(k_{\rm cyc}/\omega+1)\), and
\[
 K\Bigl(\frac{k_{\rm cyc}}\omega+1\Bigr)\frac{k_{\rm sep}}{k_{\rm cyc}}=K\Bigl(\frac{k_{\rm sep}}\omega+\frac{k_{\rm sep}}{k_{\rm cyc}}\Bigr)<1
\]
for large \(d\), because \(k_{\rm sep}\le\omega^{1/2}\). This bound for \(k_{\rm sep}\) follows from~\eqref{eq:k0k1} in the main case, and from \(k_{\rm sep}\le\iota^{-1/2}=(\log\omega)^{1/8}\) in the primed case. Hence every group of cost \(k_{\rm sep}\) contains at most two sockets at every vertex and at most two sockets of every class.

The new vertices are not hubs, so the bounds of Subsection~\ref{subsec:rounding} for the influence of a sign remain valid, and the tests of Subsection~\ref{subsec:tests} hold as before. No real edge is moved to the receiver in these splits.

\smallskip\noindent\emph{Conflicts.} Consider the groups of cost \(k_{\rm sep}\). If a vertex \(v\) belongs to two critical pairs \((v,e)\) and \((v,e')\), then we want \(e\) and \(e'\) to go to different children in one of the next three levels, in which groups of cost \(k_{\rm sep}\), \(k_{\rm sep}/2\) and \(k_{\rm sep}/4\) are split. We call these two critical pairs the \defn{conflict} of \(v\), and we call the other ends of \(e\) and \(e'\) its
\defn{targets}. In every single split, a fixed proportion of the positions at every vertex must not belong to conflicts; see~(P1) below. We therefore distribute the conflicts over the three levels, which we call round~1, round~2 and round~3. When the round of the conflict begins, \(e\) and \(e'\) may no longer be real edges of the same group, because one of them has been moved to the receiver or because they belong to different groups. In this case nothing has to be done, and we drop the conflict. By the next claim, we can distribute the conflicts such that not too many edges at a vertex belong to conflicts of the same round.

\begin{localclaim}\label{cl:requests}
The conflicts can be distributed over the three rounds such that no edge belongs to two conflicts of the same round, and for every vertex \(u\) in a group of cost \(k_{\rm sep}\), at most \(k_{\rm sep}+K\), \(\frac34k_{\rm sep}+K\) and \(\frac14k_{\rm sep}+K\) edges at \(u\) belong to conflicts of other vertices in rounds 1, 2 and 3, respectively.
\end{localclaim}

\begin{proof}
We assign the conflicts to rounds along paths and cycles. By means of Lemma~\ref{lem:signs} we balance, at every vertex, the numbers of edges that belong to conflicts of other vertices in the different rounds.

Consider the graph whose vertices are the conflicts in the group, in which two conflicts are adjacent if they have a common edge. A conflict has two edges, and an edge belongs to at most two conflicts, so every component of this graph is a path or a cycle. A cycle has at least three vertices, because \(\widehat G\) is simple. Assign the conflicts of every cycle to the three rounds
such that adjacent conflicts get different rounds; three rounds suffice for a cycle. On every path, assign the conflicts alternately to round~1 and to the \emph{later} rounds. There are two ways to do this, and we choose one of them below. In either case, two conflicts on a path that have a common edge are neither both in round~1 nor both later.

An edge \(uv\) that belongs to the conflicts of both \(u\) and \(v\) is one of the at most two edges in the conflict of \(u\). Hence at every vertex \(u\) at most two edges belong both to the conflict of \(u\) and to a conflict of another vertex, and it suffices to consider the edges that belong to exactly one conflict. There are none on the cycles, and there are exactly two on every path, one in its first and one in its last
conflict. If such an edge \(uv\) belongs to the conflict of \(v\), then \(u\) is a target of this conflict, and we call the edge \(uv\) an \defn{arrival} at \(u\). There are at most \(2k_{\rm sep}\) arrivals at \(u\). Let \(\Gamma\) be the multigraph with one edge for every path, joining the targets of its two arrivals; loops are allowed. Give the two ends of this edge equal coefficients if, in every alternating assignment, the first and the last conflict of the path are both in round~1 or both later, and opposite coefficients
otherwise. At every vertex of odd degree add an edge to a new free leaf. By Lemma~\ref{lem:signs} there are signs for which every sum is at most two in absolute value. Let a positive contribution mean that the arrival belongs to round~1. Then at every vertex at most \(k_{\rm sep}+2\) arrivals belong to round~1 and at most \(k_{\rm sep}+2\) to the later rounds.

Two later conflicts have no common edge, unless they belong to a cycle, where they are already in different rounds. Represent every later conflict on a path by an edge joining its two targets, with coefficient \(1\) at both ends, and apply Lemma~\ref{lem:signs} twice in the same way. In this way we divide these conflicts into two parts and then divide one part again, such that at every vertex, up to an error of \(K\), one quarter of the arrivals of later conflicts
belong to round~3 and three quarters belong to round~2. Since at most \(k_{\rm sep}+2\) arrivals at a vertex belong to the later rounds, this gives the claimed bounds.
\end{proof}

\noindent\emph{The three rounds.} Consider one of the three levels, in which groups of cost \(k\in\{k_{\rm sep},k_{\rm sep}/2,k_{\rm sep}/4\}\) are split. A position of a real edge at a vertex \(u\) is called \defn{prescribed} if the edge belongs to a conflict of this round. In the proof of Claim~\ref{cl:component} we use two properties of a group \(\mathcal G\) of this level.
\begin{enumerate}[label=\textup{(P\arabic*)}]
\item At every vertex at most \(3k/2+K\) positions are prescribed. This follows from Claim~\ref{cl:requests}, since \(k_{\rm sep}+K\), \(\frac34k_{\rm sep}+K\) and \(\frac14k_{\rm sep}+K\) are at most \(\frac32k+K\) for \(k=k_{\rm sep}\), \(k_{\rm sep}/2\) and \(k_{\rm sep}/4\), respectively, and since at most two prescribed positions belong to the conflict of the vertex itself. Moreover, every vertex has at most \(K\) blocked neighbors in \(\mathcal G\): at most two in
\(V_{\rm b}^0\), and at most four that became blocked in each earlier round, because the edges moved in one transfer round have distance greater than \(r_0\).
\item Every set \(U\) of fewer than \(d^{14r_0}\) vertices induces at most \(4|U|\) real edges of \(\mathcal G\). Indeed, every vertex belongs to at most two critical pairs. A cycle of length at most \(g\) in \(\mathcal G\) has an edge that is forward at one of its ends, or it consists of kernel edges, and then all its edges belong to critical pairs. Hence after deletion of the edges in critical pairs, the remaining graph has no cycle of length at most \(g\). If more than \(2|U|\) of these edges had both ends in \(U\), then by Lemma~\ref{lem:basic}(1) and~(2) they would contain a subgraph with minimum degree at least three and girth greater than \(g\), which has more than \(2^{\lfloor g/2\rfloor}>d^{14r_0}\) vertices, a contradiction.
\end{enumerate}

We use the incidence graph of Subsection~\ref{subsec:signs} with one hub for each bipartite expander, and we set aside the excess tags. For every conflict of this round, detach the two edge ends at its vertex \(v\) from \(v\) and attach them to a new constrained vertex of degree two. If its sum is zero, then the two edges go to different children. In round~1 we also separate the sockets. If a class has two sockets in the same group, at vertices \(x\) and \(y\), then we replace their two edges to free leaves by one edge joining \(x\) and \(y\) with coefficients \(1\) and \(-1\), where \(x=y\) is allowed. We call it a
\defn{socket edge}. A position at a vertex of \(\widehat G\) goes to the child that is determined by the contribution of its end at this vertex. The two ends of a socket edge have opposite contributions for every choice of signs, so the two sockets go to different children. If the sums at all vertices of \(\widehat G\) and at all new vertices are zero, then every
vertex of \(\widehat G\) still has exactly \(k\) positions in each child. We must ensure that no defect occurs at a vertex of \(\widehat G\) or at one of the new vertices. Therefore, every component without free leaves on which the product of the factors is \(-1\) needs a hub that can take the defect, and these defects must not accumulate at small bipartite expanders. In the proof of the following claim we need that \(k_{\rm sep}\) is large.

\begin{localclaim}\label{cl:component}
Let \(\mathcal G\) be a group in one of the three rounds, and let \(D\) be a component of its incidence graph that has at least one edge and no free leaf. Then \(D\) contains at least \(d^{12r_0}\) clean real edges with no prescribed position, or the bipartite expanders whose hubs lie in \(D\) have total weight at least \(d/100\).
\end{localclaim}

\begin{proof}
We count the positions at the vertices of \(D\) that are neither prescribed nor sockets. They belong to real edges inside \(D\) or to tags of the bipartite expanders in \(D\). If both assertions were false, then almost all of these positions would be tags of bipartite expanders of small total weight. The set of the vertices in \(D\) would then be small and contain both ends of almost all edges of these bipartite expanders, but a small set contains both ends of only few edges.

Let \(U\) be the set of vertices of \(\widehat G\) in \(D\) and let \(\mathcal U\) be the family of bipartite expanders whose hubs lie in \(D\). The two edges at a new vertex of a conflict have their other ends at vertices of \(\widehat G\), because no edge belongs to two conflicts of the same round. Moreover, every tag and every socket edge has an end at a vertex of \(\widehat G\). Hence \(U\ne\emptyset\). Suppose that \(w(\mathcal U)<d/100\).

By~(P1), at least \(2k-(3k/2+K)\) positions at every vertex of \(U\) are not prescribed, and at most two of them are sockets. Since \(k\ge k_{\rm sep}/4\) is large, at least \(0.49k\) positions at every vertex of \(U\) are neither prescribed nor sockets. Since \(D\) has no free leaf, each of them is an active tag of a bipartite expander in \(\mathcal U\), or it belongs to a real edge with both ends in \(U\). By~\eqref{eq:variance}, the bipartite expanders in \(\mathcal U\) have at most \(2.01kw(\mathcal U)\) tags in \(\mathcal G\).

If \(|U|\ge d^{14r_0}\), then at least \(0.49k|U|-kd\ge0.48k|U|\) positions at \(U\) belong to real edges without prescribed positions. They belong to at least \(0.24k|U|\) edges, and by~(P1) at most \(K|U|\) of these edges have a blocked end. Hence at least \(k|U|/5\ge d^{12r_0}\) of them are clean.

Suppose that \(|U|<d^{14r_0}\). By~(P2), at most \(8|U|\) positions at \(U\) belong to real edges with both ends in \(U\). Hence at least \(0.49k|U|-8|U|\ge0.48k|U|\) positions at \(U\) are active tags of bipartite expanders in \(\mathcal U\). In particular, \(w(\mathcal U)>0\), and \(|U|\le2.01w(\mathcal U)/0.48\le5w(\mathcal U)\). All active tags of the bipartite expanders in \(\mathcal U\) are at vertices of \(U\), and by~\eqref{eq:branch} the
number of tags that were set aside is at most \(d^{-1/2}w(\mathcal U)\). With \(a_v(\mathcal U,\mathcal G)\) and \(f_v\) as in~\eqref{eq:variance}, we get \(\sum_{v\in U}a_v(\mathcal U,\mathcal G)\ge(1-\iota)w(\mathcal U)\). By~\eqref{eq:variance} and the Cauchy--Schwarz inequality, replacing \(a_v(\mathcal U,\mathcal G)\) by \(f_v\) changes this sum by at most \(\sqrt{|U|}\cdot\iota\sqrt{w(\mathcal U)}\le3\iota w(\mathcal U)\). Therefore,
\begin{equation}\label{eq:halfweight}
 (1-4\iota)w(\mathcal U)\le\sum_{v\in U}f_v=\frac1{d-1}\sum_{J\in\mathcal U}\sum_{v\in U}d_J(v)\le\frac{w(\mathcal U)}2+\frac{|U|^2}{2(d-1)} .
\end{equation}
In the last step we counted every edge of the members of \(\mathcal U\) once, which gives \(\frac1{d-1}\sum_{J\in\mathcal U}e(J)=w(\mathcal U)/2\), and the edges with both ends in \(U\) a second time; there are at most \(|U|^2/2\) of these, because the bipartite expanders are edge-disjoint and simple. Since \(|U|\le5w(\mathcal U)\) and \(w(\mathcal U)<d/100\), the right-hand side
of~\eqref{eq:halfweight} is at most \(\frac{w(\mathcal U)}2+\frac{5w(\mathcal U)}{2(d-1)}\cdot\frac d{20}<0.7\,w(\mathcal U)\), a contradiction for \(\iota<1/20\).
\end{proof}

For every component of the incidence graphs that contains no free leaf and at least \(d^{12r_0}\) clean real edges without prescribed positions, choose \(d^{12r_0}\) such edges and give each of them the weight \(d^{-12r_0}\). These weight functions satisfy the hypotheses of Lemma~\ref{lem:separation}, and they are positive on disjoint sets of edges. Apply one transfer round to all groups of the level. Then every such component loses at least one edge, and
the two positions of a moved edge become vacancies, that is, edges to free leaves. Hence every component of the remaining graph that arises from it contains a free leaf. In the primed case there are no bipartite expanders, so by Claim~\ref{cl:component} every component now contains a free leaf.

Let \(D\) be a remaining component without free leaves on which the product of the factors is \(-1\). By Claim~\ref{cl:component}, the bipartite expanders whose hubs lie in \(D\) have total weight at least \(d/100\). We choose one of these hubs for the defect. Give the hubs in \(D\) probabilities proportional to \(w_J\). Then the hub of a bipartite expander \(J\) has probability at most \(100w_J/d\), and the hubs of \(J\) lie in at most \(k_i/k\) such components of the level, one in each group. By Lemma~\ref{lem:choice} we can choose the hubs such that every bipartite expander \(J\) receives at most \(100k_iw_J/(dk)+1\) defects. This gives the bound in Proposition~\ref{prop:splits}(4).

Now apply Lemma~\ref{lem:signs}, with \(u\) equal to the chosen hub in~(2), cut the walks at marked visits to hubs as in Subsection~\ref{subsec:rounding}, and choose the signs of the fragments at random. The new vertices of the conflicts are not incident with tags, and socket edges do not end at hubs, so every sign still decides at most \(K\) tags of every bipartite expander and at every vertex. Hence all tests of Subsection~\ref{subsec:tests} hold for suitable signs.

\smallskip\noindent\emph{Completion of the proofs of Propositions~\ref{prop:splits} and~\ref{prop:splitsprimed}.} After the three rounds, every vertex belongs to at most one critical pair in every group, and every group contains at most one socket of every class. By Claim~\ref{cl:criticalenough}, the real edges of every group form a graph of girth greater than \(g\), and every path with \(\ell\) real edges has at least \(\lfloor \ell/4\rfloor\) edges without an end in \(V_{\rm b}^0\). In each of the three transfer rounds, every
moved edge blocks at most four vertices, and vertices blocked by different edges have distance greater than \(r_0-2\). Hence at most \(8(1+\ell/(r_0-3))\) edges of a path with \(\ell\) edges have an end that became blocked in one round. In Subsection~\ref{sec:terminal} we will use two further transfer rounds. Even after all five rounds, at least
\begin{equation}\label{eq:windowloss}
 \Bigl\lfloor\frac \ell4\Bigr\rfloor-40\Bigl(1+\frac \ell{r_0-3}\Bigr)\ge\frac \ell5
\end{equation}
edges are clean. The cost of the groups is now \(k_{\rm sep}/8\ge k_{\rm fin}\). If it is greater than \(k_{\rm fin}\), then we continue with directed signs until the cost is \(k_{\rm fin}\). These splits use no transfer round and cause no defects.

This completes the proofs of both propositions. In Proposition~\ref{prop:splits}, assertions~(1) and~(2) were shown in Subsection~\ref{subsec:roundsplit}, and assertion~(3) has been shown in the previous paragraph. Assertion~(4) follows from the choice of the directions in Subsection~\ref{subsec:roundsplit}, from the choice of the signs in the present subsection, and from the bound for the number of defects in the three rounds.\hfill\(\square\)

\subsection{Splitting into colors}\label{sec:terminal}

We now split the groups of cost \(k_{\rm fin}\) of a stage into colors. The graph of real edges in each of these groups has girth greater than \(g\), but in a
color we need more: every cycle of real edges must be longer than \(d\lambda^{10}\). Moreover, for every small family of bipartite expanders, every color must contain many paths that
start at this family and do not return to it soon, because the lists for small families are taken from such paths.

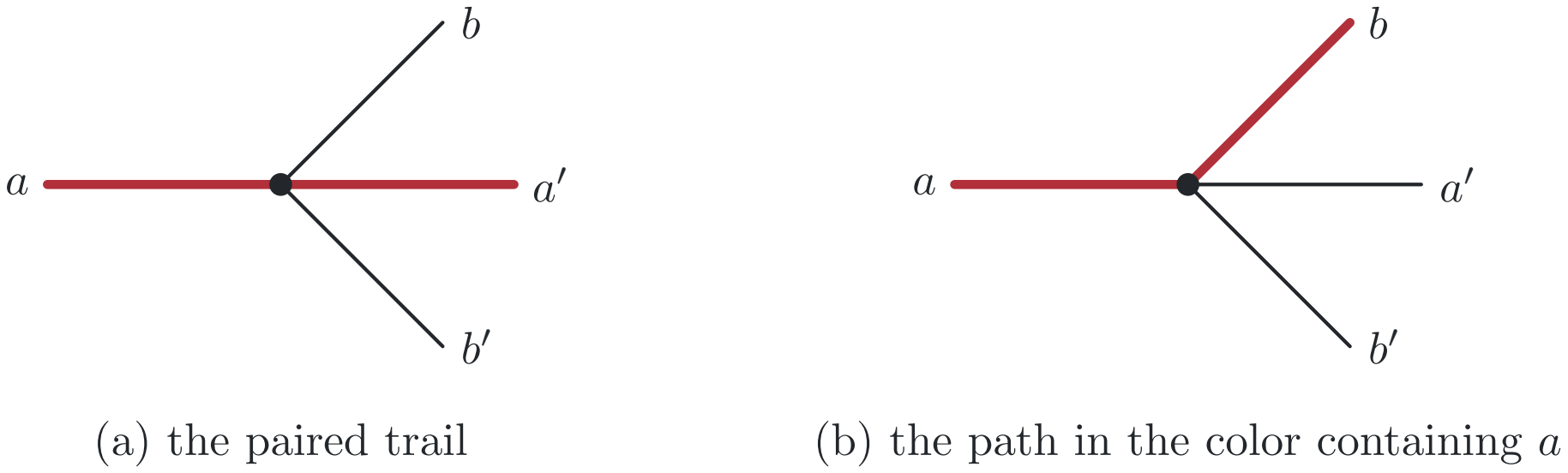
\begin{figure}[!htbp]
\centering
\begin{tikzpicture}[of diagram]
\foreach \s in {0,7}{
\begin{scope}[xshift=\s cm]
\draw[of edge] (0,0)--(1.8,0);
\draw[of edge] (-1.8,0)--(0,0);
\draw[of edge] (0,0)--(1.25,1.25);
\draw[of edge] (0,0)--(1.25,-1.25);
\node[left=2pt] at (-1.8,0) {$a$};\node[right=2pt] at (1.8,0) {$a'$};
\node[right=2pt] at (1.25,1.25) {$b$};\node[right=2pt] at (1.25,-1.25) {$b'$};
\end{scope}}
\draw[of red,line width=2pt] (-1.8,0)--(1.8,0);
\draw[of red,line width=2pt] (5.2,0)--(7,0)--(8.25,1.25);
\node[of vertex,minimum size=5pt] at (0,0) {};\node[of vertex,minimum size=5pt] at (7,0) {};
\node[of panel] at (0,-2) {(a) the paired trail};
\node[of panel] at (7,-2) {(b) the path in the color containing \(a\)};
\end{tikzpicture}
\caption{The four positions \(a,a',b,b'\) at a vertex, paired as \(\{a,a'\}\) and \(\{b,b'\}\). Thick red edges show the two ways of continuing from \(a\): in~(a)
along the pair, and in~(b) in the color that contains \(a\), here with \(b\) in the same color as \(a\).}\label{fig:two}
\end{figure}

The difficulty is the split of groups of cost two. In such a group every vertex has four positions. Suppose that the positions at a vertex are paired as \(\{a,a'\}\) and \(\{b,b'\}\) such that the two positions of each pair go to different colors. A trail that follows the pairs and arrives at \(a\) leaves at \(a'\). In contrast, the color that contains \(a\) contains exactly one of \(b\) and \(b'\), and the path in this color continues there; see Figure~\ref{fig:two}. We arrange the split
such that a long path in a color meets many different paired trails with independent signs. If we trace a path in a color, then many
independent choices must agree for the path to return to its starting point, so short cycles are very unlikely.

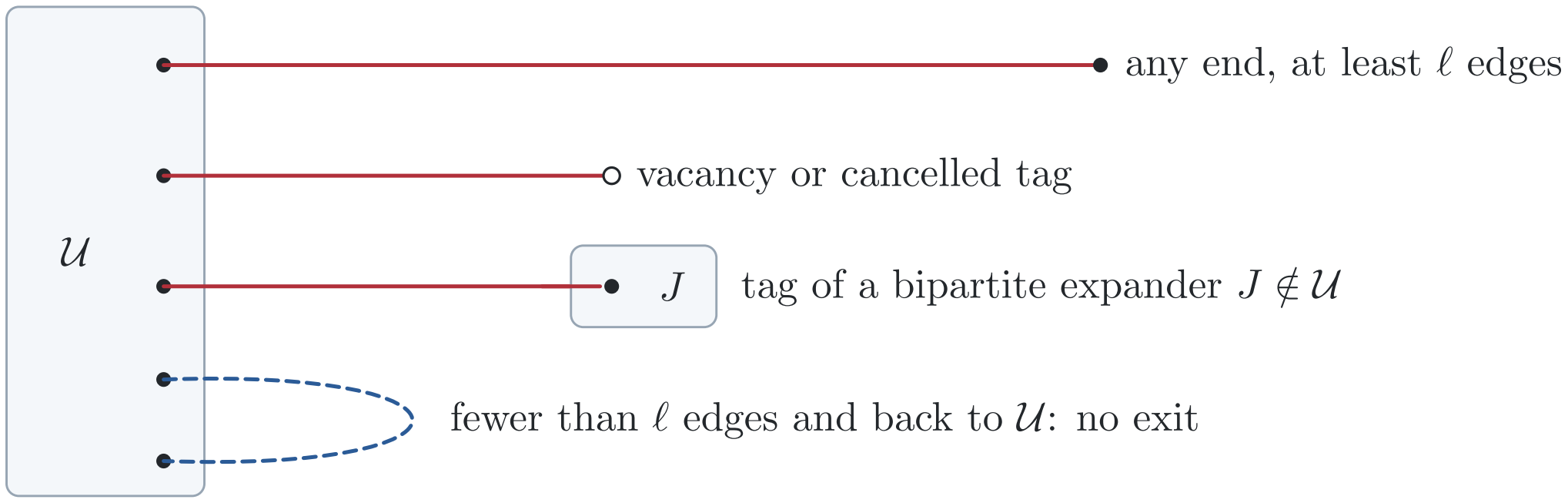
\begin{figure}[!htbp]
\centering
\begin{tikzpicture}[of diagram]
\draw[of region] (0,-2.1) rectangle (1.7,2.1);\node at (.6,0) {$\mathcal U$};
\foreach \y in {1.6,.65,-.3,-1.1,-1.8}{\node[of vertex] at (1.35,\y) {};}
\draw[of red] (1.35,1.6)--(9.4,1.6);\node[of vertex] at (9.4,1.6) {};\node[right=4pt] at (9.4,1.6) {any end, at least \(\ell\) edges};
\draw[of red] (1.35,.65)--(5.2,.65);\node[of open vertex] at (5.2,.65) {};\node[right=4pt] at (5.2,.65) {vacancy or cancelled tag};
\draw[of red] (1.35,-.3)--(5.2,-.3);\draw[of region] (4.85,-.65) rectangle (6.1,.05);\node[of vertex] at (5.2,-.3) {};\node at (5.72,-.3) {$J$};\draw[of red] (4.6,-.3)--(5.1,-.3);\node[right=4pt] at (6.1,-.3) {tag of a bipartite expander \(J\notin\mathcal U\)};
\draw[of blue] (1.35,-1.1) .. controls (4.2,-1) and (4.2,-1.9) .. (1.35,-1.8);\node[right=4pt] at (3.6,-1.45) {fewer than \(\ell\) edges and back to \(\mathcal U\): no exit};
\end{tikzpicture}
\caption{The three kinds of exits (solid red) of a family \(\mathcal U\) in a color, and a path that is not an exit (dashed blue). Each path consists of real edges and begins at a vertex with a tag of a member of \(\mathcal U\).}\label{fig:exits}
\end{figure}

\smallskip\noindent\emph{Exits.} We first define the paths that lead out of a family of bipartite expanders. Let \(c\) be a color and let \(\mathcal U\) be a small family of bipartite expanders.
Consider the components of the graph of real edges of \(c\) that are paths, and recall that the ends of a path are positions. Such a path is an
\defn{exit} of \(\mathcal U\) in \(c\) if one of its ends is a tag of a member of \(\mathcal U\) that is not cancelled, and at least one of the following holds; see Figure~\ref{fig:exits}.
\begin{enumerate}[label=\textup{(\alph*)}]
\item The path has at least \(\ell\) edges.
\item The other end is a vacancy or a cancelled tag.
\item The other end is a tag of a bipartite expander outside \(\mathcal U\).
\end{enumerate}

The next proposition states what we need from the last splits. Assertion~(1) will supply the lists of long cycles, and assertion~(2) the lists of the cycles that belong to small families. Assertion~(4) bounds the side differences in the colors, and these determine the number of payments in Section~\ref{sec:payments}. We treat bipartite expanders with more than \(d^3\) vertices separately in~(4). For them we need no hubs, because random signs alone make their side differences sufficiently small.

\Needspace{8\baselineskip}
\begin{proposition}\label{prop:terminal}
In stage \(i\), the groups of cost \(k_{\rm fin}\) of Proposition~\ref{prop:splits} can be split into colors such that the following hold before the payments.
\begin{enumerate}
\item In every color, every cycle of real edges has more than \(d\lambda^{10}\) edges, and every path with \(\ell\) real edges has at least \(\ell/10\) clean edges.
\item Every small family \(\mathcal U\) of bipartite expanders has at least \(d\Lambda_2^{-230}\) exits in every color \(c\). This remains true if
at most \(d^{0.2}\) tags of every bipartite expander in \(\mathcal U\) are cancelled in \(c\).
\item All tests of Subsection~\ref{subsec:tests} are satisfied, and the splits block at most a proportion \(4\lambda^{-3}\) of every protected measure.
\item Every bipartite expander \(J\) satisfies
\[
 \sum_c|\operatorname{diff}(J,c)|\le\sum_{\mathcal G}|\operatorname{diff}(J,\mathcal G)|+
 \begin{cases}K\lambda\bar w_J+2\Lambda_2^{-20}w_J&\text{if }|V(J)|\le d^3,\\K k_i|V(J)|d^{-5/4}&\text{if }|V(J)|>d^3,\end{cases}
\]
where \(c\) ranges over the colors and \(\mathcal G\) over the groups of cost \(k_{\rm fin}\) of the stage. If \(|V(J)|\le d^3\), then every color \(c\) obtained from a group
\(\mathcal G\) of cost \(k_{\rm fin}\) satisfies \(|\operatorname{diff}(J,c)|\le|\operatorname{diff}(J,\mathcal G)|+K\lambda\bar w_J\).
\end{enumerate}
\end{proposition}

\Needspace{9\baselineskip}
As in Subsection~\ref{sec:splits}, we also need a variant without bipartite expanders.

\begin{proposition}[The last split without bipartite expanders]\label{prop:terminalprimed}
The groups of cost \(k_{\rm fin}'\) obtained in Proposition~\ref{prop:splitsprimed} can be split into colors such that in every color every cycle of real edges has more than
\(d'(\lambda')^{10}\) edges, and every path with \(\ell'\) real edges has at least \(\ell'/10\) clean edges.
\end{proposition}

We prove the two propositions together. As in Subsection~\ref{sec:splits}, we refer to Proposition~\ref{prop:terminalprimed} as the primed case, and in this case the symbols
\(d,\lambda,\Lambda_2,\ell,g,k_{\rm fin}\) stand for the primed parameters. There are no tags in the primed case.
In both cases \(\ell\lambda^6\le g\) and \(\ell\ge\lambda^{20}\). At the beginning the real edges of every group form a graph of girth greater than \(g\), and every path with \(\ell\) edges has at least \(\ell/5\) clean edges, by
Propositions~\ref{prop:splits}(3) and~\ref{prop:splitsprimed}.
The proof has five parts.
\begin{enumerate}
\item \emph{Divide the positions at some vertices (Subsection~\ref{subsec:reserve}).} We choose a few vertices and divide their positions into two parts of equal size, so that a color that takes one position from
each part provides exits. In every split down to cost two, each of these parts is halved (Subsection~\ref{subsec:halveparts}).
\item \emph{Ensure parity (Subsection~\ref{subsec:parity}).} At cost two the divided vertices may make it impossible that all sums are zero. We combine the parts of most of these vertices again and allow a few defects.
\item \emph{Pair the positions (Subsection~\ref{subsec:trails}).} From a first choice of signs we obtain random pairs of positions at every vertex, and hence trails.
\item \emph{Link the trails at the hubs (Subsection~\ref{subsec:links}).} A second choice of signs gives random links between trails. After cutting some links, we choose the signs of the resulting fragments independently. Every path that can occur in a color meets many fragments.
\item \emph{Trace the paths in a color (Subsection~\ref{subsec:trace}).} We show that no short cycle occurs, and complete the proof (Subsection~\ref{subsec:terminalend}).
\end{enumerate}

\subsubsection{Reserving exits}\label{subsec:reserve}

We prepare assertion~(2) of Proposition~\ref{prop:terminal}: for every small family of bipartite expanders we reserve many vertices at which exits of the family will begin. A path that begins at a tag of the family fails to be an exit only if it soon returns to the family. Therefore, we first bound the
number of ways to leave a set of vertices and to return to it on a short path. We use this estimate again in Subsection~\ref{subsec:links}.

\Needspace{8\baselineskip}
\begin{lemma}\label{lem:directions}
Let \(\Gamma\) be a multigraph, let \(s\ge1\), and suppose that the girth of \(\Gamma\) is greater than \(100s\log d\), with loops and pairs of parallel edges regarded as cycles. Let \(S\) be a set of at most \(d^3\) vertices of \(\Gamma\). For
\(v\in S\) let \(r_v\) be the number of edges at \(v\) that are the first edge of a path of length at most \(s\) from \(v\) to another vertex of \(S\). Then \(\sum_{v\in S}r_v\le4|S|\).
\end{lemma}

\begin{proof}
We contract disjoint trees around the vertices of \(S\) and use that a multigraph with large girth has few edges.

Assign every vertex at distance at most \(s\) from \(S\) to a nearest vertex of \(S\), such that the vertices assigned to \(v\in S\) induce a tree \(T_v\) of depth at most \(s\) with root \(v\). To achieve this, we assign the vertices in the order of their distance from \(S\), and we assign every vertex outside \(S\) to the same vertex of \(S\) as one of its neighbors that is closer to \(S\). The tree \(T_v\) is an induced
subgraph because the girth is greater than \(2s+1\). Delete all vertices at distance greater than \(s\) from \(S\), and contract every tree \(T_v\) to a vertex. A cycle of length \(j\) in the resulting multigraph \(\Gamma'\) gives a cycle of length at most \((2s+1)j\) in \(\Gamma\), so the girth of \(\Gamma'\) is greater than \(30\log d\). By Lemma~\ref{lem:basic}(2), every nonempty multigraph with minimum degree at least three and girth greater than \(30\log d\) has more than \(d^3\) vertices. Since \(\Gamma'\) has \(|S|\le d^3\) vertices, Lemma~\ref{lem:basic}(1) gives \(e(\Gamma')\le2|S|\).

All vertices of a path as in the definition of \(r_v\) have distance at most \(s\) from \(S\). The path leaves \(T_v\) for the first time along some edge. Before this edge it follows the unique path in \(T_v\) from \(v\). Hence different first edges give different edges leaving \(T_v\), and \(r_v\le d_{\Gamma'}(v)\). Summing over \(v\) gives the claim.
\end{proof}

We now reserve the exits. We first show that for every small family \(\mathcal U\) there are many vertices that have tags of \(\mathcal U\) and also many other positions. At such a vertex we then divide the positions into two parts and give them scores, such that a color with one position in each part has an exit that begins at this vertex whenever the sum of the two scores is positive. This division depends on \(\mathcal U\), but we can divide the positions at a vertex only once. Therefore, we finally divide the positions at random, and we show that every small family obtains its prescribed division at many vertices.

If there are no tags, and in particular in the primed case, there is nothing to do here, and no vertex is activated in the sense defined below. Suppose that there are tags, and fix a group \(\mathcal G\) of cost \(k_{\rm fin}\) in stage \(i\). For a small family \(\mathcal U\) of bipartite expanders let \(m_v=\sum_{J\in\mathcal U}m_v(J,\mathcal G)\), so that \(m_v=2k_{\rm fin}a_v(\mathcal U,\mathcal G)\), and let \(S=\{v:m_v>0\}\).
Let \(f_v\) be as in~\eqref{eq:familydef}, and write \(a_v\) for \(a_v(\mathcal U,\mathcal G)\) in the following calculation. We have \(a_v(1-a_v)-f_v(1-f_v)=(a_v-f_v)-(a_v-f_v)(a_v+f_v)\). By~\eqref{eq:variance}, \(\sum_v(a_v-f_v)^2\le\iota^2w(\mathcal U)\) and
\(\sum_v(a_v+f_v)^2\le2\sum_v(a_v+f_v)\le5w(\mathcal U)\). Hence the Cauchy--Schwarz inequality and Lemma~\ref{lem:escape} give \(\sum_va_v(1-a_v)\ge(\eta-4\iota)w(\mathcal U)\), and for large \(d\)
\begin{equation}\label{eq:groupescape}
 \sum_vm_v\Bigl(1-\frac{m_v}{2k_{\rm fin}}\Bigr)\ge \eta k_{\rm fin}w(\mathcal U) .
\end{equation}

For \(v\in S\), call a real edge at \(v\) in \(\mathcal G\) \defn{returning} if it is the first edge of a path of real edges of length at most \(\ell\) from \(v\) to another vertex of \(S\), and let \(r_v\) be the number of returning edges at \(v\). We have \(|S|\le2\Lambda_2^{12} d\) and \(100\ell\log d\le g\), so
Lemma~\ref{lem:directions} gives \(\sum_{v\in S}r_v\le4|S|\).

\smallskip\noindent\emph{The prescribed division at a vertex.} Let \(v\in S\) with \(r_v\le k_{\rm fin}\). We form a set \(A_v\) of \(k_{\rm fin}\) positions at \(v\) as follows: we first take the positions of all returning edges, then as many tags of \(\mathcal U\) as possible, and then arbitrary further positions. Let \(A_v'\) be the set of the other \(k_{\rm fin}\) positions. Give every tag of
\(\mathcal U\) in \(A_v\) the score \(1\), every tag of \(\mathcal U\) in \(A_v'\) the score \(-1\), and all other positions the score \(0\). The sum of the scores at \(v\) is \(2\min\{m_v,k_{\rm fin}-r_v\}-m_v\). Let \(s_v\) be the positive part of this number, and let \(s_v=0\) if \(r_v>k_{\rm fin}\).

This division has the following property.
\begin{equation}\label{eq:scoreexit}
\begin{minipage}{.86\linewidth}
If a color contains exactly one position from \(A_v\) and exactly one from \(A_v'\), and if the sum of their scores is positive, then the component of real edges in this color that contains \(v\) is an exit of \(\mathcal U\), and the tag at \(v\) is one of its ends.
\end{minipage}
\end{equation}
Indeed, in this case the first position is a tag of \(\mathcal U\), and the second one is not a tag of \(\mathcal U\). The second one is not the position of a returning edge either, because \(A_v\) contains the positions of all returning edges. The component of real edges in this color that contains \(v\) is a path with the tag at one end.
If it has fewer than \(\ell\) edges, then its other end is not a tag of \(\mathcal U\). This is clear if the path has no edge, because then the other end is the second position. Otherwise the second position is the position of its first edge at \(v\). Since this edge is not returning, the path does not end at a tag of \(\mathcal U\). Hence this path is an exit of \(\mathcal U\).

\smallskip\noindent\emph{The total score.} For every \(v\in S\), we claim that
\[
 m_v\Bigl(1-\frac{m_v}{2k_{\rm fin}}\Bigr)\le s_v+2r_v\qquad\text{and}\qquad1\le s_v+\frac{m_v+r_v}{k_{\rm fin}} .
\]
If \(m_v+r_v\le k_{\rm fin}\), then \(s_v=m_v\ge1\), and both inequalities hold. If \(m_v+r_v>k_{\rm fin}\), then the second one is clear. If in addition \(r_v\le k_{\rm fin}\), then \(s_v\ge2(k_{\rm fin}-r_v)-m_v\), and \(m_v(2k_{\rm fin}-m_v)/(2k_{\rm fin})\le2k_{\rm fin}-m_v\) gives the first one. If \(r_v>k_{\rm fin}\), then \(2r_v>2k_{\rm fin}-m_v\), and the same estimate gives the first one. By~\eqref{eq:variance}, \(\sum_vm_v\le2.01k_{\rm fin}w(\mathcal U)\). Summing the two inequalities and
using~\eqref{eq:groupescape}, we obtain
\[
 \eta k_{\rm fin}w(\mathcal U)\le\sum_{v\in S}s_v+8|S|\qquad\text{and}\qquad|S|\le\sum_{v\in S}s_v+2.01w(\mathcal U)+\frac{4|S|}{k_{\rm fin}} .
\]
If \(k_{\rm fin}\ge36\), then the second inequality gives \(8|S|\le9\sum_{v\in S}s_v+19w(\mathcal U)\), and then the first one gives \((\eta k_{\rm fin}-19)w(\mathcal U)\le10\sum_{v\in S}s_v\). Since \(k_{\rm fin}\ge(\log\omega)/2\), we have \(\eta k_{\rm fin}\ge38\) for large \(d\), and we obtain
\begin{equation}\label{eq:totalscore}
 \sum_{v\in S}s_v\ge\frac{\eta}{20}k_{\rm fin}w(\mathcal U) .
\end{equation}

\smallskip\noindent\emph{Random divisions.} Let \(p_{\rm act}=\Lambda_2^{-100}\). In every group \(\mathcal G\), \defn{activate} every vertex independently with probability \(p_{\rm act}\), and for every activated vertex choose a uniformly random set of \(k_{\rm fin}\) of its \(2k_{\rm fin}\) positions. These positions and the other \(k_{\rm fin}\) positions are the two \defn{parts} of the vertex. For a small family \(\mathcal U\), its \defn{sample} consists of the vertices
\(v\) with \(s_v>0\) that are activated and whose chosen set is \(A_v\). Since \(k_{\rm fin}\le\log\lambda\), a vertex \(v\) with \(s_v>0\) belongs to the sample with probability \(p_{\rm act}/\binom{2k_{\rm fin}}{k_{\rm fin}}\ge\Lambda_2^{-101}\).

Throughout Subsection~\ref{sec:terminal}, we call a family \(\mathcal U\) \defn{connected} if we obtain a connected graph on \(\mathcal U\) by joining two members whenever they share a vertex or the distance between their vertex sets in the graph of real edges of \(\mathcal G\) is at most \(\ell\). In Subsection~\ref{subsec:tests}, in contrast, we joined only members that share a vertex. It suffices to consider connected families. Indeed, every small family is the union of its maximal connected subfamilies. The sets \(S\) of these subfamilies are disjoint, and no path with at most \(\ell\) real edges joins two of them. Hence the numbers \(m_v\), \(r_v\) and \(s_v\) of a vertex are the same for the whole family and for the subfamily whose set \(S\) contains this vertex. We require the following.
\begin{enumerate}
\item For every connected small family \(\mathcal U\), the sum of \(s_v\) over the vertices of its sample is at least \(\frac12\Lambda_2^{-101}\sum_{v\in S}s_v\).
\item Every path of real edges in \(\mathcal G\) with \(\ell\) vertices contains at most \(\ell/10\) activated vertices.
\end{enumerate}
We use~(1) in order to find many exits in Subsection~\ref{subsec:terminalend}. We use~(2) in Subsections~\ref{subsec:parity} and~\ref{subsec:trails}, where long paths have to contain many vertices that are not activated. We now bound the probabilities that these requirements fail. The sum in~(1) has expectation at least \(\Lambda_2^{-101}\sum_{v\in S}s_v\) and depends on at most \(2\Lambda_2^{12}d\) independent choices, each with influence at most \(2k_{\rm fin}\). By~\eqref{eq:totalscore} and \(w(\mathcal U)\ge d\Lambda_2^{-24}\), Lemma~\ref{lem:bdiff} bounds the failure probability by \(\exp(-d^{0.9})\). For a given path, (2) fails with probability at most \(2^\ell p_{\rm act}^{\ell/10}\). A
vertex lies on at most \(\ell^2(2k_{\rm fin})^\ell\) such paths. Since \(\log(1/p_{\rm act})=100(\log\lambda)^2\) and \(k_{\rm fin}\le\log\lambda\), the total probability of these events at one vertex is at most \(\exp(-\ell)\), which is smaller than every inverse power of \(d\). Moreover,
\begin{equation}\label{eq:familycount}
 \text{every vertex lies in members of at most }\exp(d^{0.01})\text{ connected small families,}
\end{equation}
because the graph on the bipartite expanders \(J\) with
\(|V(J)|\le2\Lambda_2^{12} d\) that was used to define connectivity has maximum degree at most \(2\Lambda_2^{12} d\cdot\Lambda_2^{12}(2k_{\rm fin}+1)^{\ell+1}\le\exp(\ell^2)\), and a small family has at most \(2\Lambda_2^{24}\) members, so that Lemma~\ref{lem:basic}(3) applies. Hence Lemma~\ref{lem:local} gives an outcome that satisfies all requirements.

\subsubsection{Halving the parts}\label{subsec:halveparts}

We now split the groups from cost \(k_{\rm fin}\) to cost two such that the parts of every activated vertex are halved in every split.

For a group of cost \(k\ge4\), we modify the incidence graph of Subsection~\ref{subsec:signs} as follows. We represent every activated vertex by two constrained vertices of degree \(k\), one for each part, and every other vertex by one constrained vertex of degree \(2k\). We use one hub for every bipartite expander \(J\) with \(|V(J)|\le d^3\), and we set aside the excess tags. The tags of larger bipartite expanders and the vacancies are edges to free leaves. We verify that no defect is needed. Let \(D\) be a component without free leaves,
let \(n\) be the number of positions at its vertices of \(\widehat G\), and let \(2t\) be the number of its tags. Then \(D\) has \((n-2t)/2\) real edges, each with factor \(-1\), and at every hub half of the tags are on the side \(A_J\) and have factor \(-1\), while the others have factor \(1\). The product of the factors is
\begin{equation}\label{eq:parity}
 (-1)^{n/2-t}(-1)^t=(-1)^{n/2} .
\end{equation}
All degrees at vertices of \(\widehat G\) are divisible by four, so the product is \(1\). By Lemma~\ref{lem:signs}(1), there are signs for which all sums are zero. We cut the walks at marked visits to hubs and choose random signs as in Subsection~\ref{subsec:rounding}.

The splits also have to divide the total score of every sample almost equally. Consider the sample of a small family \(\mathcal U\) in the group \(\mathcal G\) of cost \(k_{\rm fin}\). In every group obtained from \(\mathcal G\), the positions of the vertices in the sample keep their scores. In every split, including the split of groups of cost two in Subsection~\ref{subsec:trace}, we require that the total score of the sample in each child differs from half of the total score in the parent by at most \(d^{0.9}\). As in Subsection~\ref{subsec:tests}, we assume that a sign
decides at most \(\Lambda_2^{600}\) tags of every bipartite expander. Then its influence is at most \(4\Lambda_2^{24}\Lambda_2^{600}\), and the sum of the influences is at most \(4k_{\rm fin}\Lambda_2^{12} d\). By Lemma~\ref{lem:bdiff}, this requirement fails with probability at most \(\exp(-d^{0.7})\). We call these requirements \defn{score tests}. The total score of the sample in every group of cost two is at least
\begin{equation}\label{eq:scoretwo}
 \frac2{k_{\rm fin}}\cdot\frac12\Lambda_2^{-101}\sum_{v\in S}s_v-2d^{0.9}\ge d\Lambda_2^{-126},
\end{equation}
by~\eqref{eq:totalscore} and \(w(\mathcal U)\ge d\Lambda_2^{-24}\). Individual vertices of the sample may now have score \(-1\) or \(0\).

\subsubsection{Parity at cost two}\label{subsec:parity}

We consider the groups of cost two. Every vertex has four positions, and every part of an activated vertex has two positions. If we kept all parts separate, then the product in~\eqref{eq:parity} could be \(-1\), because the degrees are no longer divisible by four. Therefore, we will combine the two parts of most activated vertices again. For the remaining ones we
will control where defects can occur.

We use two transfer rounds, the first one only if there are tags. The first round ensures that every component of the trial graph defined below contains a hub or a free leaf. The second round follows in Subsection~\ref{subsec:trails}, where it makes certain trails short. In each round we apply Lemma~\ref{lem:separation} to certain trails with exactly \(d^{12r_0}\) real edges, such that every edge lies in at most \(d^K\) of them. Any \(\ell\) consecutive edges of such a trail form a path, because the girth is greater than \(g>\ell\). By~\eqref{eq:windowloss}, every path with \(\ell\) real edges still has at least \(\ell/5\) clean
edges after both rounds; here and below we use only that it has at least \(\ell/10\) of them. Hence each of the trails has at least \(d^{12r_0}/20\) clean edges. Give the clean edges of each trail equal weights that add up to one. These weights are at most \(d^{-10r_0}\). By Lemma~\ref{lem:separation}, every trail loses an edge, and the positions of the moved edges become vacancies.

\smallskip\noindent\emph{The trial graph.} To find the components in which a defect may be needed, we first keep all parts separate. Represent every activated vertex by two constrained vertices of degree two and every other vertex by one constrained vertex of degree four, and define hubs and free leaves as in Subsection~\ref{subsec:halveparts}. We call the resulting graph, for all groups of cost two of the stage together, the \defn{trial graph}. We now ensure that every component contains a hub or a free leaf. Let \(D\) be a component
consisting only of real edges. By condition~(2) of Subsection~\ref{subsec:reserve}, any \(\ell\) consecutive vertices on a trail of real edges include a vertex that is not activated. Hence \(D\) contains vertices of degree four. If we replace every maximal path whose internal vertices have degree two by a single edge, then we obtain a \(4\)-regular multigraph of girth greater than \(g/\ell\). By Lemma~\ref{lem:basic}(2) this multigraph has more than \(3^{\lfloor g/(2\ell)\rfloor}>d^{12r_0}\) vertices, so \(D\) has more than \(d^{12r_0}\) edges. Choose a trail with \(d^{12r_0}\) edges in an Euler circuit of each such component, and apply the first transfer round to these trails. After the round, we remove from the trial graph the edges that have been moved to the receiver. Every component that arises from \(D\) then contains a free leaf.

\smallskip\noindent\emph{Combining parts.} By~\eqref{eq:parity}, the product of the factors of a component without free leaves can be \(-1\) only if the component contains exactly one part of some activated vertex, since otherwise the number of its positions at vertices of \(\widehat G\) is divisible by four. We therefore combine the parts of most activated vertices again. For the other activated vertices the parts remain separate, and we permit defects only at
hubs close to them. We make the choices such that every component with product \(-1\) contains such a hub.

Let \(\Gamma\) be the multigraph whose vertices are the components of the trial graph, with one edge for every activated vertex, joining the components that contain its two parts; loops are allowed. If we \defn{combine} an activated vertex, then its two parts become one constrained vertex of degree four, and the corresponding edge of \(\Gamma\) is contracted. If we \defn{keep} it, then
its parts remain separate. For every component of the trial graph without free leaves, choose one of its hubs as its \defn{representative}. We will allow defects only at certain representatives.

We choose a spanning forest of \(\Gamma\) and a root in each of its trees, and we keep every edge outside the forest independently with probability \(p_{\rm act}\). At every vertex of the forest, we divide the edges to its children into pairs and at most one single edge. We then make the following independent choices.
\begin{enumerate}
\item For every pair, with probability \(2p_{\rm act}\) keep one of its two edges, chosen uniformly, combine the other one, and \defn{permit} a defect at the representatives of both children. Otherwise combine both.
\item For every single edge, with probability \(p_{\rm act}\) keep it, and permit a defect at the representatives of its two ends. Otherwise combine it.
\end{enumerate}
We choose the edges in pairs for the following reason. If an edge from a component \(x\) of the trial graph to its child \(y\) is kept, then we need a permitted defect on both sides of this edge. We cannot always permit it at the representative of \(x\) itself, because \(x\) may have many children. Instead, we use the other child of the pair, which remains connected to \(x\).

A component of the trial graph that contains a free leaf has no representative and needs no permission. In all cases, every activated vertex is kept with probability \(p_{\rm act}\).

\begin{localclaim}\label{cl:permit}
After these choices, every component without free leaves on which the product of the factors is \(-1\) contains a hub at which a defect is permitted.
\end{localclaim}

\begin{proof}
We show that a component without free leaves and without a permitted defect contains both parts of every activated vertex that it meets. Its product is then \(1\) by~\eqref{eq:parity}. Consider a tree of the spanning forest and the subtrees into which it is divided by the kept edges. The final components correspond to unions of such subtrees. If no edge of the tree is kept, then the corresponding component contains both parts of every activated vertex that has a part in it. Hence the number \(n\) of its positions at vertices of \(\widehat G\) is divisible by four, and by~\eqref{eq:parity} the product is \(1\) if it has no free leaf. If an edge
of the tree is kept, then every subtree is incident with a kept edge. We show that in this case every subtree without a free leaf contains a hub at which a defect is permitted. Consider a kept edge joining a vertex \(x\) of \(\Gamma\) to its child \(y\). The subtree containing \(y\) contains the representative of \(y\), at which a defect is permitted, or a free leaf in the component \(y\). If the edge belongs to a pair, then the other edge \(xy'\) of the pair is combined, so the subtree containing \(x\) also contains \(y'\), where a defect is
permitted. If it is a single edge, then a defect is permitted at the representative of \(x\) itself.
\end{proof}

We require the following. First, for the sample of every connected small family in every group of cost two, the total score of the vertices in the sample that are kept is at least \(p_{\rm act}/2\) times the total score of the sample. The expected proportion is \(p_{\rm act}\), and one choice concerns at most two vertices, so by Lemma~\ref{lem:bdiff} and~\eqref{eq:scoretwo} this requirement fails with probability at most \(\exp(-d^{0.9})\). Second, for every bipartite expander, defects are permitted at its hub in at most
\(d\Lambda_2^{-90}\) groups of the stage. The hub of a bipartite expander in one group is the representative of at most one component, a defect is permitted there with probability at most \(3p_{\rm act}\), and the choices for different groups are independent, so by Lemma~\ref{lem:chernoff} the second requirement fails with probability at most \(\exp(-d^{0.9})\) as well. A choice concerns at most two representatives. By Lemma~\ref{lem:local} both requirements can be satisfied. We now remove from all samples the vertices
that are not kept.

For every component without free leaves with product \(-1\), choose a hub at which a defect is permitted, and add two \defn{auxiliary edges} from this hub to new free leaves, with coefficients \(1\) and \(-1\) at the hub. Then the hub still has even degree, and the component contains free leaves. The auxiliary edges are not positions; we ignore them in all tests and delete them after the split.

In the primed case, or if there are no tags, all vertices have degree four, and~\eqref{eq:parity} shows that no defect is needed.

\smallskip\noindent\emph{The first signs and the pairs.} By Lemma~\ref{lem:signs}(1), there are signs for which all sums are zero. We call them the \defn{first signs}. At every vertex of degree four, two positions have sign \(1\) and two have sign \(-1\). Choose, independently for all these vertices, a uniformly random bijection between the two positions with sign \(1\) and the two with sign \(-1\). Each position and its image form a \defn{pair}. At a kept vertex, the two positions of each part have different signs, and they form a pair. Thus the four positions
at every vertex are divided into two pairs. From now on we only consider signs for which the two positions of every pair have different signs. Of the objects defined in this subsection, we still need the first signs, the pairs, the auxiliary edges and the kept vertices with their parts. The trial graph and the multigraph \(\Gamma\) are no longer used.

\subsubsection{Trails that follow the pairs}\label{subsec:trails}

The pairs determine how a trail continues at every vertex. We call a trail a \defn{passage} if, at every internal visit to a vertex, the arriving and the leaving edge form a pair. We now show that a passage does not return close to itself after a moderate number of steps. It
follows that the edges of a short path in a color belong to different passages, which is needed for the independence of their signs. We formulate the main estimate in a general form, because we use it again for the hubs.

\Needspace{12\baselineskip}
\begin{lemma}\label{lem:return}
Let \(s\) be a positive integer, let \(n\ge1\) and \(\delta\in(0,1]\) be real numbers, and let \(\Gamma\) be a multigraph with maximum degree at most \(d^K\) and girth greater than \(2s\). Suppose that at some of its vertices some of the edge ends are
divided into pairs, by independent random choices for different vertices. Let \(\mathcal T\) be a set of paths and cycles in \(\Gamma\) of length between \(2s\) and \(d^K\), where every cycle has a specified vertex, its
\defn{base}, that is not regarded as internal. Suppose that the following hold.
\begin{enumerate}[label=\textup{(\roman*)}]
\item For every directed edge \(e\), at most \(n\) directed edges can be the last edge of a member of \(\mathcal T\) with first edge \(e\), and at most \(n\) can be the first edge of a member of \(\mathcal T\) with last edge \(e\).
\item The first \(s\) edges of every member of \(\mathcal T\), and also its last \(s\) edges, contain at least \(s/2\) internal vertices at which every given pair occurs with probability at most \(\delta\).
\end{enumerate}
Then for every vertex \(u\), the sum of the probabilities that \(P\) is a passage, over all \(P\in\mathcal T\) with \(u\) as an internal vertex, is at most \(d^{K}n\delta^{s/2}\).
\end{lemma}

\begin{proof}
We reveal the pairs along a member of \(\mathcal T\) except for those among its last \(s\) edges. Then only few continuations are possible, and each of them has small probability.

Let \(P\in\mathcal T\) be a member with \(u\) as an internal vertex. We specify the two edges of \(P\) at \(u\), the length \(j\) of \(P\), and the position of \(u\) on it; there are at most \(d^K\) choices. The vertex \(u\) divides \(P\) into two sides, and one of them has length at least \(j/2\ge s\). Reveal the pairs along the shorter side, and then along the longer side up to its last \(s\) edges. A passage continues uniquely when the pairs are known, so for fixed specified data
the probabilities of the revealed parts add up to at most one. Traverse \(P\) such that the shorter side comes first. Then the first edge of \(P\) is known after the revealed part, and by~(i) there are at most \(n\) choices for the last edge. Given the last edge, there is at most one path of length \(s\) from the vertex that we have reached to the last vertex of \(P\), because the girth is greater than \(2s\). The pairs at the internal vertices of this path have not been
revealed, since \(P\) is a path or a cycle. By~(ii), the required pairs occur with probability at most \(\delta^{s/2}\). Multiplying this bound by the numbers of choices gives the lemma.
\end{proof}

\smallskip\noindent\emph{Two exclusions for real edges.} We first exclude passages of real edges that are closed or that return close to their beginning. We apply Lemma~\ref{lem:return} with \(s=8\ell\) to the graph of the real edges in a group of cost two; its girth is greater than \(g>16\ell\). Let \(\mathcal T\) consist of all cycles of real edges of length at
most \(d^{12r_0}\), with every choice of a base, and of all paths of real edges of length between \(16\ell\) and \(d^{12r_0}\) whose two ends have distance at most \(\ell\) in the graph of real edges of the group. The maximum degree is at most four. Hence for a given first edge there are at most \(4^{\ell+3}\) choices for the last edge of a path in \(\mathcal T\), and at most
four choices for a cycle. By condition~(2) in Subsection~\ref{subsec:reserve}, at least \(4\ell\) of the internal vertices of a path with \(8\ell\) edges are not activated, and at these vertices every specified pair occurs with probability at most \(1/2\). Hence the sum in Lemma~\ref{lem:return} is at most \(d^{K}4^{\ell+3}2^{-4\ell}\le d^K2^{-\ell}\). This is smaller than every inverse power of \(d\). The event that a given member of \(\mathcal T\) is a passage depends on at most \(d^K\) pairs. By Lemma~\ref{lem:local}, the pairs can be chosen such that the following hold.
\begin{equation}\label{eq:exclusion1}
\begin{minipage}{.86\linewidth}
No passage of real edges is a cycle of length at most \(d^{12r_0}\), and no passage of real edges is a path of length between \(16\ell\) and \(d^{12r_0}\) whose ends have distance at most \(\ell\).
\end{minipage}
\end{equation}
In particular, every passage of at most \(d^{12r_0}\) real edges is a path, since otherwise a portion of it between two visits to the same vertex would be a cycle.

\smallskip\noindent\emph{Raw edges.} We now cut the passages such that all of them become short, and we then treat every maximal passage as a single edge. Apply the second transfer round to all passages with exactly \(d^{12r_0}\) real edges. Every real edge lies in at most \(2d^{12r_0}\) of them, because a passage continues uniquely. Now every maximal passage of real edges has fewer than \(d^{12r_0}\) edges, and by~\eqref{eq:exclusion1} none of them is closed. We regard every maximal passage, together with the positions at which it ends, as one \defn{raw edge}. Its ends are at hubs or at free leaves.

A raw edge may contain
no real edge. In this case it consists of a pair of two positions that are tags or vacancies. The auxiliary edges are also raw edges. Since the two positions of every pair have different signs, the sign of one position of a raw edge determines the signs of all its positions. Hence a raw edge has one sign, its two ends have coefficients in \(\{1,-1\}\), and its factor is the product of the factors of its parts. The first signs, extended to the new vacancies, show that in the
graph of raw edges every component without free leaves admits signs for which all sums are zero. Hence the product of its factors is \(1\). Indeed, half of the contributions at every hub are then \(-1\), so the product of the contributions of all ends in a component with \(j\) raw edges is \((-1)^j\). On the other hand, the product of the two contributions of one raw edge is \(-1\) times its factor. Multiplying over all raw edges of the component and comparing the two results gives the assertion.

Call a path of real edges \defn{eligible} if it does not contain two edges that form a pair. Every path in a color will be eligible, because the two positions of a pair will belong to different colors. Such a path turns from one pair to the other one at every vertex, like the thick path in Figure~\ref{fig:fragments} below.

\begin{localclaim}\label{cl:distinctraw}
The edges of an eligible path with at most \(\ell\) edges belong to distinct raw edges.
\end{localclaim}

\begin{proof}
Suppose that two edges of an eligible path \(P\) belong to the same raw edge \(e\), and choose two such edges that are consecutive among the edges of \(P\) on the passage \(e\). They do not form a pair, so the part of \(e\) between them is a passage with at least one edge that joins two vertices of \(P\) and has no edge in \(P\). By~\eqref{eq:exclusion1} this passage is a path. If its length were at most \(16\ell\), then together with \(P\)
it would contain a cycle of length at most \(17\ell<g\), a contradiction. Hence its length lies between \(16\ell\) and \(d^{12r_0}\), while its ends have distance at most \(\ell\). This contradicts~\eqref{eq:exclusion1}.
\end{proof}

If there are no tags, then every raw edge joins two free leaves, and we give every raw edge its own independent random sign. In this case we continue with Subsection~\ref{subsec:trace}.

\subsubsection{Linking the trails at the hubs}\label{subsec:links}

If we gave every raw edge its own random sign, then the side differences could be as large as the square root of the number of tags. Therefore, we link the raw edges at every hub in pairs with opposite contributions, and we cut only a few links. We must show that the resulting fragments do not contain too many edges of a short path in a color. Let \(h=\lceil\Lambda_2^{100}\rceil\). We will consider such a path in segments of \(h\) edges.

\smallskip\noindent\emph{Removing short closed trails.} We will apply Lemma~\ref{lem:return} to a graph whose edges are raw edges, and this requires a large girth. We therefore first remove short closed trails, but we keep a spanning forest, so that the components do not change. Consider the graph of raw edges, whose vertices are the hubs and the free leaves. Fix a spanning
forest of this graph. Among the edges outside the forest, remove closed trails of length at most \(2h^2\) whose factors have product \(1\), one after another, as long as possible. Every removed trail receives its own random sign: we choose signs along the trail such that all contributions cancel, and reverse all of
them with probability \(1/2\). The next claim describes the short cycles that are left.

\begin{localclaim}\label{cl:negcycles}
Consider the cycles of length at most \(h^2\) that consist of remaining edges outside the forest. On each of these cycles the product of the factors is \(-1\), and the cycles are pairwise disjoint.
\end{localclaim}

\begin{proof}
The first assertion holds because no further trail can be removed. Suppose that two of these cycles share a vertex. If they have no common edge, then their union is a closed trail of length at most \(2h^2\) with product \(1\), a contradiction. Otherwise some path in the second cycle joins two vertices of the first cycle and is internally disjoint from it. Together with the two parts of the first cycle we obtain three internally disjoint paths with
the same ends. The products of the factors agree for two of them, and these two paths form a cycle with product \(1\) and length at most \(2h^2\), a contradiction.
\end{proof}

We call the edges of the forest and the edges of the cycles in Claim~\ref{cl:negcycles} \defn{exceptional}, and all other remaining edges \defn{ordinary}. The graph of the ordinary edges has girth greater than \(h^2\). When we cut links below, we will treat the exceptional edges separately. For this we need that every hub has only few of their ends, if we count only one end of every exceptional edge. Orient every tree of the forest towards a root and every cycle of Claim~\ref{cl:negcycles} cyclically, and \defn{charge} every exceptional edge to its end at the vertex where it starts. Every hub receives at most two charges, because at most one edge of the forest and at most one edge of the disjoint cycles starts there.

\smallskip\noindent\emph{Links.} The graph of all remaining raw edges, including the forest, has the same components as before, all hubs still have even degree, and on every component without free leaves the product of the factors is \(1\). Hence there are signs for which all sums at the hubs are zero; we call them the \defn{second signs}. At every hub choose independently a uniformly random bijection between the ends with contribution
\(1\) and those with contribution \(-1\). We call every pair of matched ends a \defn{link}. If we reverse the signs of all raw edges in a set such that no link joins an edge in the set to an edge outside it, then the contributions of linked ends still cancel.

\smallskip\noindent\emph{Long returns.} A fragment contains many edges of a short path in a color only if it returns to this path many times. We first exclude returns after at least \(10h\) steps, and we then bound the number of returns after fewer steps.

We consider paths and cycles in the graph of the ordinary edges whose internal vertices are hubs with at least \(\lambda^{1/4}\) remaining edge ends, where a cycle has a base as in Lemma~\ref{lem:return}. A passage in this graph follows the links. At such a hub every specified link occurs with probability at most \(2\lambda^{-1/4}\). A path of real edges with \(h\) edges is called a \defn{segment}, and it \defn{meets} the raw edges that contain its edges. Let \(\mathcal T\) consist of these cycles of length at
most \(d^5\), and of these paths of length between \(10h\) and \(d^5\) whose first and last edges meet a common eligible segment. Given one raw edge, there are at most \(d^K4^{h}\) segments that meet it. Hence Lemma~\ref{lem:return} with \(s=4h\), \(\delta=2\lambda^{-1/4}\) and \(n=d^K4^{h}\) bounds the sum of the probabilities at one hub by
\begin{equation}\label{eq:longreturns}
 d^K4^{h}\Bigl(\frac2{\lambda^{1/4}}\Bigr)^{2h} .
\end{equation}
The assumptions of the lemma on the degrees and on the girth hold: the hubs belong to bipartite expanders \(J\) with \(|V(J)|\le d^3\), so all degrees are at most \(d^K\), and the girth is greater than \(h^2>8h\).

\smallskip\noindent\emph{Short returns.} Suppose that an eligible segment meets many edges of one passage. If long returns are excluded, then from almost every one of these edges the passage leads to the next one after fewer than \(10h\) steps. We therefore bound the number of edges from which the passage can return so soon. Fix an eligible segment \(P\), and let \(S\) be the set of the ends of the ordinary raw edges that \(P\) meets. There are at most \(h<h^2\) such edges, so they form a forest. Orient this forest towards roots, so that different edges start at different vertices. This orientation is used only for \(P\). Consider an edge of this forest whose starting vertex \(v\) is a hub with at least \(\lambda^{1/4}\) edge ends. The end of this edge at \(v\) is linked to an end of a raw edge \(e'\). We say that the edge has a \defn{short return} if \(e'\) is an ordinary edge and the first edge of a path of ordinary edges of length at most \(10h\) from \(v\) to another vertex of \(S\). By Lemma~\ref{lem:directions} with \(s=10h\), the number of edges at the vertices of \(S\) that can be such first edges is at most \(4|S|\le8h\). Hence at most \(h/8\) of the starting vertices have more than \(64\) such edges. An edge with one of the other starting vertices has a
short return with probability at most \(64\cdot2\lambda^{-1/4}=128\lambda^{-1/4}\), and these events are independent. There are at most \(2^h\) sets of such edges, so the probability that at least \(h/4\) such edges have a short return is at most
\begin{equation}\label{eq:shortreturns}
 2^{h}\Bigl(\frac{128}{\lambda^{1/4}}\Bigr)^{h/4} .
\end{equation}
The links at a given hub affect this event for at most \(d^K4^{h}\) segments. For large \(d\), the products of~\eqref{eq:longreturns} and~\eqref{eq:shortreturns} with \(d^K4^{h}\) are at most \(d^K\exp(-h)\). This is smaller than every inverse power of \(d\), because \(h\) exceeds every power of \(\lambda=\log d\). Each of these events depends on at most \(d^K\) links. By Lemma~\ref{lem:local}, the links can be chosen such that no member of \(\mathcal T\) is a passage, and every eligible segment meets fewer than \(h/8+h/4=3h/8\) edges with a short return.

\smallskip\noindent\emph{Cutting links.} The estimates for long and short returns do not apply to hubs with few edge ends, where the links are not random enough, or to exceptional edges. We therefore cut the links more often at these places.

We call a link \defn{restricted} if it is at a hub with fewer than \(\lambda^{1/4}\) edge ends, or if one of its two ends carries a charge. Consider the trails and closed trails formed by the raw edges and the links. We mark links by the rule of Subsection~\ref{subsec:rounding} twice, for all groups of the stage together: first with blocks of \(d^3\) consecutive links, and then with blocks of
\(\lceil\Lambda_2^{50}\rceil\) consecutive restricted links, where the other links are ignored. Cut all marked links. Then every interval of \(3d^3\) consecutive links and every interval of \(3\lceil\Lambda_2^{50}\rceil\) consecutive restricted links contains a cut.

In one group there are at most \(Kw_J\) links at a bipartite expander \(J\), by the linear tests for the sides of \(J\), and at most \(K\lambda^{1/4}\) restricted links at \(J\). Since there are at most \(k_i\) groups, the numbers of cuts at \(J\) are at most
\begin{equation}\label{eq:cuts}
 K\Bigl(1+\frac{k_iw_J}{d^3}\Bigr)\quad\text{for the first rule, and}\quad K\bigl(1+k_i\lambda^{1/4}\Lambda_2^{-50}\bigr)\quad\text{for the second rule.}
\end{equation}

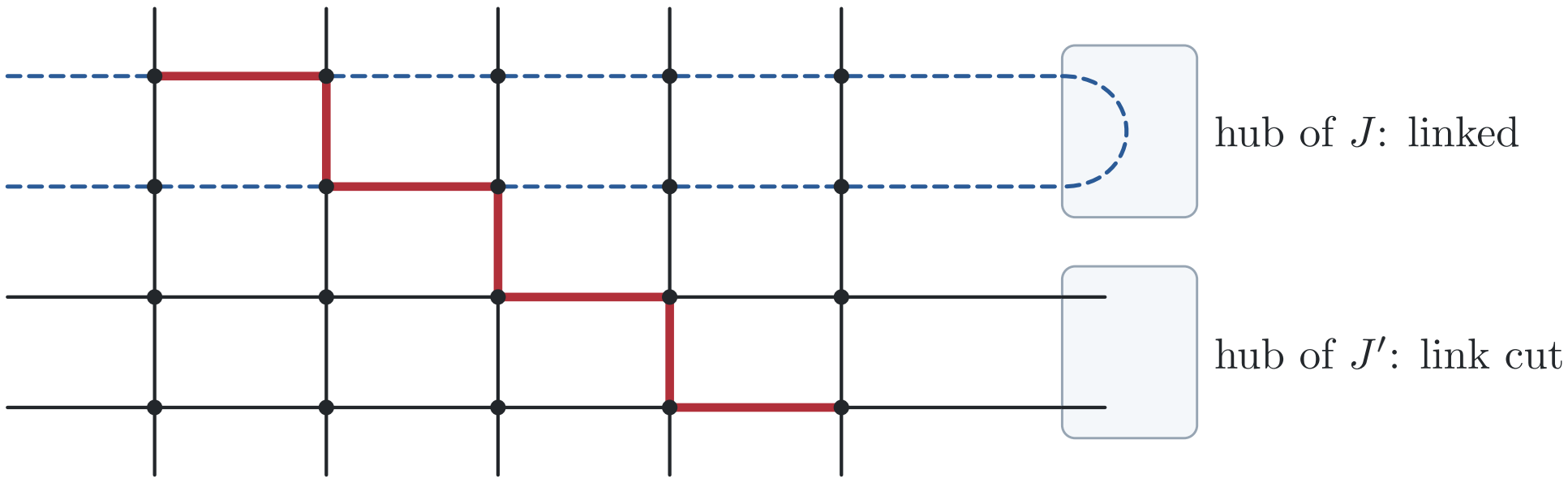
\begin{figure}[!htbp]
\centering
\begin{tikzpicture}[of diagram]
\foreach \x in {1.2,2.6,4,5.4,6.8}{\draw[of edge] (\x,.55)--(\x,-3.25);}
\foreach \y in {-1.8,-2.7}{\draw[of edge] (0,\y)--(8.6,\y);}
\foreach \y in {0,-.9}{\draw[of blue] (0,\y)--(8.6,\y);}
\draw[of red,line width=2pt] (1.2,0)--(2.6,0)--(2.6,-.9)--(4,-.9)--(4,-1.8)--(5.4,-1.8)--(5.4,-2.7)--(6.8,-2.7);
\foreach \x in {1.2,2.6,4,5.4,6.8}{\foreach \y in {0,-.9,-1.8,-2.7}{\node[of vertex] at (\x,\y) {};}}
\draw[of region] (8.6,-1.15) rectangle (9.7,.25);\draw[of region] (8.6,-2.95) rectangle (9.7,-1.55);
\draw[of blue] (8.6,0) .. controls (9.3,0) and (9.3,-.9) .. (8.6,-.9);
\draw[of edge] (8.6,-1.8)--(8.95,-1.8);\draw[of edge] (8.6,-2.7)--(8.95,-2.7);
\node[right=2pt] at (9.7,-.45) {hub of \(J\): linked};\node[right=2pt] at (9.7,-2.25) {hub of \(J'\): link cut};
\end{tikzpicture}
\caption{A path in a color (thick red) and the raw edges that it meets. Horizontal and vertical lines are passages of real edges. At every vertex, the two positions on the same line form a pair, so they belong to different colors.
Hence the path turns at every vertex, and its edges lie on different raw edges. The two dashed blue raw edges are linked at the hub of \(J\); they belong to one fragment and share a random sign. At the hub of \(J'\) the link has been cut, and
the two raw edges there have independent signs if they are not connected elsewhere.}\label{fig:fragments}
\end{figure}

As in Subsection~\ref{subsec:rounding}, we call each of the resulting connected sets of raw edges, and also each of the removed closed trails, a fragment. Every fragment receives its own independent random sign, that is, we use the second signs on the fragment, or the signs chosen for the removed trail, and reverse all of them with probability \(1/2\). Figure~\ref{fig:fragments} shows a path in a color, two raw edges in the same fragment, and a link that has been cut. The next claim collects the bounds for the fragments that we need.

\begin{localclaim}\label{cl:fragments}
Every fragment that is not a removed trail contains at most \(3d^3+1\) raw edges, at most \(K\Lambda_2^{50}\) exceptional edges and at most \(K\Lambda_2^{50}\) restricted links that are not cut. Its ordinary edges form at most \(K\Lambda_2^{50}\) passages whose internal vertices are hubs with at least \(\lambda^{1/4}\) edge ends, and each of these passages is a path. Every fragment contains at most \(\Lambda_2^{600}\) tags of every bipartite expander \(J\) with
\(|V(J)|\le d^3\), and at most two tags of larger bipartite expanders in total.
\end{localclaim}

\begin{proof}
The bounds on the numbers of raw edges and restricted links follow from the marks. For every exceptional edge, the link at the end that carries its charge is restricted. A restricted link accounts for at most two exceptional edges in this way. At most two exceptional edges of the fragment have no uncut link at their charged end, so there are at most \(K\Lambda_2^{50}\) exceptional edges. Delete the exceptional edges and divide the fragment at the restricted
links. This gives the passages in the claim. Each of them is a path, since otherwise a part of it would be a passage and a cycle of length at most \(d^5\) in \(\mathcal T\).

A path visits a hub at most once, so each of these passages contains at most two tags of a given bipartite expander, and the fragment contains at most \(K\Lambda_2^{50}\) tags of it. A removed trail has at most \(2h^2\) raw edges and contains at most \(4h^2\) tags. Tags of bipartite expanders \(J\) with \(|V(J)|>d^3\), and tags that were set aside, end at free leaves, and a fragment has at most two free leaves.
\end{proof}

The next claim states the purpose of this construction: every long path in a color meets many independent signs.

\begin{localclaim}\label{cl:manysigns}
The edges of every eligible path with \(\ell\) edges belong to more than \(3\lambda^3\) different fragments.
\end{localclaim}

\begin{proof}
We show that a path violating the claim would contain a segment that meets too many edges with a short return. If there are no tags, then the \(\ell>3\lambda^3\) edges have different signs by Claim~\ref{cl:distinctraw}. Otherwise suppose to the contrary that the edges of such a path \(P\) belong to at most \(3\lambda^3\) fragments. By Claim~\ref{cl:distinctraw}, they belong to \(\ell\) distinct raw edges. By Claim~\ref{cl:fragments}, at most \(3\lambda^3(2h^2+K\Lambda_2^{50})\le \ell/100\) of these raw edges are in removed trails or exceptional. The others lie on at most
\(K\lambda^3\Lambda_2^{50}\le h/100\) passages as in Claim~\ref{cl:fragments}. Divide \(P\) into segments with \(h\) edges, and ignore fewer than \(h\le \ell/100\) edges at its end. Some segment \(P'\) meets at least \(h/2\) ordinary raw edges on these passages.

Consider one of the passages. Its length is at most \(d^5\), and since no member of \(\mathcal T\) is a passage, the first and the last edge on it that \(P'\) meets are fewer than \(10h\) edges apart. Let \(e\) be an edge between them that \(P'\) meets. If we follow the passage from \(e\) in either direction, then after fewer than \(10h\) edges we reach another edge that \(P'\) meets. In particular, this holds
in the direction given by the link at the starting vertex of \(e\) in the orientation chosen for \(P'\). The passage is a path, so it leads to a different vertex of the set \(S\) for \(P'\), and hence \(e\) has a short return. Thus all but at most two of the edges on each passage that \(P'\) meets have a short return, and \(P'\) meets at least \(h/2-h/50>3h/8\) edges with a short return, a contradiction.
\end{proof}

\subsubsection{Tracing a path in a color}\label{subsec:trace}

The signs of the fragments are the only remaining random choices. They determine the two colors of every group, since each pair of positions contributes one position to each color. From the preceding subsections we need here only the following facts: the graph of real edges in every group of cost two has girth greater than \(g\), the two positions of every pair get different colors, every fragment contains at most \(d^K\) real edges, and Claim~\ref{cl:manysigns} holds.

\Needspace{8\baselineskip}
\begin{lemma}\label{lem:trace}
There is a set of bad events, each of which specifies the signs of at most \(d^K\) fragments, with the following properties.
\begin{enumerate}
\item If no bad event occurs, then every cycle of real edges in a color has more than \(d\lambda^{10}\) edges.
\item For every fragment, the total probability of the bad events that involve its sign is at most \(\exp(-2\lambda^3/3)\).
\end{enumerate}
\end{lemma}

\begin{proof}
We trace a possible cycle edge by edge and show that at least \(\lambda^3\) independent signs must have prescribed values.

For every possible cycle \(C\) of length at most \(d\lambda^{10}\) in one of the two colors of a group, the bad event is that all edges of \(C\) get this color. It specifies the signs of all fragments that contain an edge of \(C\).

Fix one of the two colors of a group, a real edge \(e_1\) with a direction, and an integer \(n\) with \(g<n\le d\lambda^{10}\). We bound the probability that \(e_1\) lies in this color on a cycle of length \(n\). Trace this cycle: reveal the sign of the fragment containing \(e_1\), and stop if \(e_1\) does not get the color. Whenever we arrive at a vertex, consider the pair at this vertex that does not contain the arriving edge. The sign of the fragment that
contains this pair decides which of its two positions has the color, and we continue there. Stop at a tag or a vacancy, or when a vertex is repeated. The trace is \defn{closed} if it stops because it returns to its starting vertex, and if this happens after exactly \(n\) steps. Every sign that is read in a closed trace belongs to a fragment that contains an edge of the trace. We call a step \defn{fresh} if the edge of this step belongs to a fragment whose sign was not read before.

For a closed trace, one of the following two events occurs.
\begin{enumerate}[label=\textup{(E\arabic*)}]
\item For some \(r<j\), the edge of step \(j\) belongs to a fragment whose sign was read for the first time in step \(r\), and at least \(\lambda^3\) of the steps \(\max\{r+1,j-2\ell\},\ldots,j-1\) are fresh.
\item At least \(\lambda^3\) of the last \(2\ell\) steps are fresh.
\end{enumerate}
Indeed, suppose that~(E1) does not occur, and divide the trace into blocks of \(\ell\) steps and a possible shorter last block. Every block of \(\ell\) steps is an eligible path, so by Claim~\ref{cl:manysigns} its edges belong to more than \(3\lambda^3\) fragments. Hence the first block contains more than \(3\lambda^3\) fresh steps. Suppose that some complete block contains at least \(\lambda^3\) fresh steps. We show that the next block, if it is complete, has the same property. Let \(j\) be a step in the next block that uses a sign read before this block began, and let \(r\) be the step in which this sign was read for the first time. We claim that this sign is among the last \(\lceil\lambda^3\rceil\) signs that were read for the first time before the next block. Otherwise at least \(\lambda^3\) fresh steps in the previous block would lie between \(r\) and \(j\). These steps are among the last \(2\ell\) steps before \(j\), so~(E1) would occur. Thus the next block uses at most \(\lceil\lambda^3\rceil\) old signs and more than \(3\lambda^3\) signs in total, and it contains at least \(\lambda^3\) fresh steps. Applying this to the complete blocks one after another, we see that the last complete
block contains at least \(\lambda^3\) fresh steps. It lies within the last \(2\ell\) steps, so~(E2) occurs.

We bound the probability of~(E1) for fixed \(r\) and \(j\). Reveal the trace up to step \(\max\{r,j-2\ell-1\}\). The fragment whose sign is read in step \(r\) contains at most \(d^K\) real edges, so there are at most \(d^K\) choices for the directed edge of step \(j\). For a fixed choice, the path of at most \(2\ell\) steps from the current vertex to this edge is determined, because the girth is greater than \(4\ell\). Every fresh step on this path requires a specified sign. Hence the probability
that this path is followed and contains at least \(\lambda^3\) fresh steps is at most \(2^{-\lambda^3}\). For~(E2), reveal the trace up to step \(n-2\ell\) and use that the trace ends at the given starting vertex. In both cases the total probability is at most \(d^K2^{-\lambda^3}\).

Now consider the bad events that involve a given sign. The fragment with this sign contains at most \(d^K\) real edges. For each of them, each direction, each of the two colors and each length \(n\), the bad events of the corresponding cycles are disjoint, since the trace is determined by the signs, and their union is the event that the trace is closed. Summing over all choices, we see that the total probability is at most \(d^K2^{-\lambda^3}\le\exp(-2\lambda^3/3)\), because \(\log2>2/3\).
\end{proof}

\subsubsection[Completion of the proofs of Propositions~\ref*{prop:terminal} and~\ref*{prop:terminalprimed}]{Completion of the proofs of Propositions~\ref{prop:terminal} and~\ref{prop:terminalprimed}}\label{subsec:terminalend}

We first show that the random signs can satisfy all requirements at the same time, and we then verify the assertions of the two propositions one by one.

\smallskip\noindent\emph{All requirements hold simultaneously.} In the splits of groups of cost at least four, the signs are as in Subsection~\ref{subsec:rounding}, and in the splits of groups of cost two they are the signs of the fragments. In the latter case the hypotheses of Subsection~\ref{subsec:tests} hold by Claim~\ref{cl:fragments}, because every fragment contains at most \(\Lambda_2^{600}\) tags of a bipartite expander \(J\) with \(|V(J)|\le d^3\) and at most two tags of a larger one. Besides the tests of that subsection and the score tests, we require
the following for every bipartite expander \(J\) with \(|V(J)|>d^3\) and every split of a group of cost \(k\): the side difference of \(J\) in each child differs from half of the side difference in the parent by at most \(|V(J)|d^{-5/4}\). At most \(2k|V(J)|\) tags are relevant, and every sign decides at most \(K\) of them, so by Lemma~\ref{lem:bdiff} this requirement fails with probability at most
\begin{equation}\label{eq:largeside}
 2\exp\Bigl(-\frac{|V(J)|d^{-5/2}}{Kk}\Bigr)\le\exp(-d^{0.4}) .
\end{equation}
Thus the additional events are the bad events of Lemma~\ref{lem:trace} and the failures of the score tests and of the requirements in~\eqref{eq:largeside}. For the bad events of Lemma~\ref{lem:trace} we use twice their probabilities as weights, and for the others we use the square roots of the bounds on their probabilities. By~\eqref{eq:familycount}, and because every sign decides at most \(d^K\) tags, the additional events that depend on a given sign have total weight at most \(\exp(-\lambda^3/2)\). Each of them depends on at most \(d^K\) signs, except for those in~\eqref{eq:largeside}, which
depend on at most \(2k|V(J)|\) signs. The total weight adjacent to such an event is at most \(2k|V(J)|\exp(-\lambda^3/2)\le |V(J)|d^{-4}\), and this is less than \(|V(J)|d^{-5/2}/(8Kk)\), since \(k\le k_{\rm fin}\le\lambda\). Hence~\eqref{eq:rootweights} holds for this event. All other additional events are tests of kind~(4) in the list at the end of Subsection~\ref{subsec:tests}, and there we verified the hypothesis of Lemma~\ref{lem:local} for them and for the tests of kinds~(1)--(3). Hence Lemma~\ref{lem:local} gives signs that satisfy all requirements. In the primed case only the bad events of Lemma~\ref{lem:trace} are needed.

\smallskip\noindent\emph{Assertions~\textup{(1)} and~\textup{(3)}: long cycles, clean edges and blocked vertices.} The statement about cycles follows from Lemma~\ref{lem:trace}, and that about clean edges from~\eqref{eq:windowloss}. The tests in~(3) are satisfied by the choice of the signs, and the bound in~(3) holds because we have used two transfer rounds. As soon as the colors of the stage have been formed, and hence before the payments of this stage, we protect the vertex sets of all windows in all these colors. This ensures that later payments and transfer rounds leave a fixed proportion of the edges of every window clean; we use this for the lists in Subsection~\ref{subsec:lists13}. Every vertex lies in at most \(Kd\ell\) of these vertex sets.

\smallskip\noindent\emph{Assertion~\textup{(2)}: exits of small families.} Let \(c\) be a color of the stage and let \(\mathcal U\) be a small family that is connected in the sense of Subsection~\ref{subsec:reserve} for the group of cost \(k_{\rm fin}\) containing \(c\). By~\eqref{eq:scoretwo}, the choice of the kept vertices, and the score test in the last split, the total score of the kept vertices of its sample in the color \(c\) is at least
\[
 \frac12\cdot\frac{p_{\rm act}}2\cdot d\Lambda_2^{-126}-d^{0.9}\ge d\Lambda_2^{-227} .
\]
At every kept vertex, \(c\) contains exactly one position from each part, since the two positions of a part form a pair. The score of a vertex is at most one, and by~\eqref{eq:scoreexit} every vertex with score one is an end of a path component that is an exit of \(\mathcal U\); this remains true if real edges of this path have been moved to the receiver and their positions have become vacancies. Hence there are at least \(d\Lambda_2^{-227}\) vertices of this kind. For an arbitrary small family
\(\mathcal U\), take the union of the samples of its maximal connected subfamilies. Their vertex sets are disjoint, and a path of fewer than \(\ell\) edges cannot join tags of two different maximal connected subfamilies. Hence an exit of a maximal connected subfamily that has been found in this way is also an exit of \(\mathcal U\), and there are again at least \(d\Lambda_2^{-227}\) vertices of this kind.

If at most \(d^{0.2}\) tags of every bipartite expander in \(\mathcal U\) are cancelled, then at most \(2\Lambda_2^{24}d^{0.2}\) of these vertices lose their tag. If the tag at the other end of a path is cancelled, then this end becomes permanent, and the path is still an exit. Every exit is counted for at most two vertices. Hence at least \(\frac12(d\Lambda_2^{-227}-2\Lambda_2^{24}d^{0.2})\ge d\Lambda_2^{-230}\) exits remain.

\smallskip\noindent\emph{Assertion~\textup{(4)}: side differences.} We add the errors of all splits. By~\eqref{eq:hubdefect}, the tags that were set aside do not increase the sum of the absolute values of the side differences.
Each cut at a hub, each defect, and the deletion of the two auxiliary edges at a hub changes the contribution of the active tags in each child by at most one. Suppose
that \(|V(J)|\le d^3\). By~\eqref{eq:marks}, there are at most \(K\lambda\bar w_J\) marks at the hubs of \(J\) in all splits of groups of cost greater than two in the stage. There are auxiliary
edges at the hub of \(J\) in at most \(d\Lambda_2^{-90}\) groups of the stage, and the number of cuts in the last split is bounded by~\eqref{eq:cuts}. Since \(k_i\le d\) and
\(w_J\ge d\Lambda_2^{-24}\), the total number of these errors in the stage is at most \(K\lambda\bar w_J+\Lambda_2^{-20}w_J\), and each of them is counted in two children.
This gives the first bound in~(4). For the second one, consider one color \(c\). In addition to the marks in the splits of groups of cost greater than two, the following errors are relevant: at most one error caused by auxiliary edges, the cuts of the first rule, and at most \(K\lambda^{1/4}\) cuts of the second rule. Together they
contribute at most \(K\lambda\bar w_J\). If \(|V(J)|>d^3\), then the bound in~(4) follows from the requirements in~\eqref{eq:largeside} for the at most \(2k_i\) groups that are split. This completes the proofs of
Propositions~\ref{prop:terminal} and~\ref{prop:terminalprimed}.\hfill\(\square\)

\section[Proof of Theorem~\ref*{thm:budget}, Step~3]{Proof of Theorem~\ref{thm:budget}, Step~3}\label{sec:payments}

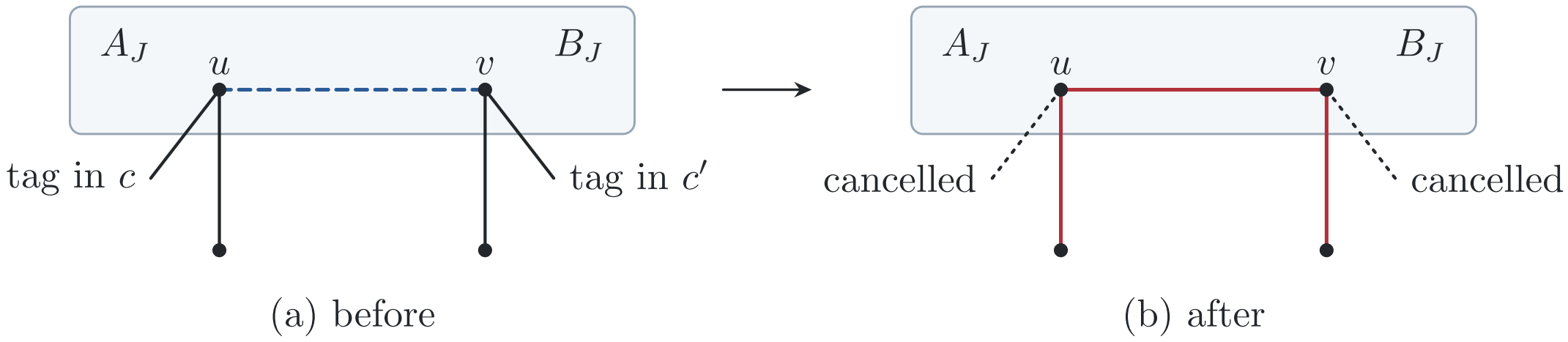
\begin{figure}[!htbp]
\centering
\begin{tikzpicture}[of diagram]
\foreach \s/\n in {0/1,7.6/2}{
\begin{scope}[xshift=\s cm]
\draw[of region] (-1.35,-.4) rectangle (3.75,.75);\node at (-.85,.4) {$A_J$};\node at (3.25,.4) {$B_J$};
\coordinate (u\n) at (0,0);\coordinate (v\n) at (2.4,0);\coordinate (x\n) at (0,-1.45);\coordinate (y\n) at (2.4,-1.45);
\coordinate (p\n) at (-.62,-.8);\coordinate (q\n) at (3.02,-.8);
\end{scope}}
\draw[of edge] (u1)--(p1);\draw[of edge] (v1)--(q1);\draw[of edge,dotted] (u2)--(p2);\draw[of edge,dotted] (v2)--(q2);
\draw[of edge] (u1)--(x1);\draw[of edge] (v1)--(y1);\draw[of blue] (u1)--(v1);
\draw[of red] (x2)--(u2)--(v2)--(y2);
\foreach \n in {1,2}{\foreach \a in {u,v,x,y}{\node[of vertex] at (\a\n) {};}\node[above=2pt] at (u\n) {$u$};\node[above=2pt] at (v\n) {$v$};}
\node[left=2pt] at (p1) {tag in \(c\)};\node[right=2pt] at (q1) {tag in \(c'\)};
\node[left=2pt] at (p2) {cancelled};\node[right=2pt] at (q2) {cancelled};
\draw[of arrow] (4.55,0)--(5.35,0);
\node[of panel] at (1.2,-2.05) {(a) before};\node[of panel] at (8.8,-2.05) {(b) after};
\end{tikzpicture}
\caption{A payment for the bipartite expander \(J\). The short lines without a second end are tags. In~(a), the vertical edges are two units of the receiver, and the dashed blue edge is an unused edge of \(J\). The color \(c\) has too many tags on the side \(A_J\), and \(c'\) has too many on the side \(B_J\). In~(b), \(uv\) belongs to the
receiver, whose edges are solid red, and one tag at each of \(u\) and \(v\) is cancelled (dotted). The absolute values of both side differences have become smaller by one.}\label{fig:payment}
\end{figure}

This section carries out Step~3 of the proof of Theorem~\ref{thm:budget}. After the splits of stage \(i\), a color may contain more tags of a bipartite expander \(J\) on one side of \(J\) than on the other side. In Step~4 we will replace the tags by edges of \(J\), and every such edge replaces one tag on each side. Therefore, the numbers of tags on the two sides have to be equal, and we now correct the differences. Suppose that the color \(c\)
has an excess on the side \(A_J\) and the color \(c'\) has an excess on the side \(B_J\). We choose an unused edge \(uv\) of \(J\) with \(u\in A_J\) and \(v\in B_J\) such that \(u\) has a tag of \(J\) in \(c\) and \(v\) has a
tag of \(J\) in \(c'\), move \(uv\) to the receiver, and cancel these two tags. We call such an operation a \defn{payment}; see Figure~\ref{fig:payment}. A payment decreases the numbers of unused edges and of tags of \(J\) by one at both \(u\) and \(v\), so
statement~(S1) is preserved.

We must choose the payments of a stage such that no unit is used twice, few vertices are blocked, and the estimates~\eqref{eq:scalar} and~\eqref{eq:product} for the tags remain valid, with slightly larger errors, for the tokens that are left after the payments; see~\eqref{eq:tokenscalar} and~\eqref{eq:together}. We bound the number of payments in Subsection~\ref{subsec:paycost}, distribute them in Subsection~\ref{subsec:paydist}, and show in
Subsections~\ref{subsec:paydisjoint} and~\ref{subsec:payschedule} that suitable choices exist and that the blocked vertices do not accumulate over the stages. The following lemma summarizes the result. The number \(\varepsilon_i\) in this lemma measures the number of payments in stage \(i\); see~\eqref{eq:cost}. Its first summand comes from the defects in Subsection~\ref{subsec:separate}, where the factor \((3/4)^i\) is due to the decreasing costs of the groups of the stages. The second summand comes from all other errors.

\Needspace{14\baselineskip}
\begin{lemma}\label{lem:payments}
Let \(\varepsilon_i=(3/4)^i/k_{{\rm sep},i}+\lambda^{-3}\). There is a constant \(K_0\), depending only on \(\rho\) and \(\theta\), such that the payments of stage \(i\) can be chosen with the following properties.
\begin{enumerate}
\item After the payments, every bipartite expander has the same number of tokens on its two sides in every color of the stage. Different payments use different units, and every vertex loses at most one tag.
\item At most \(K_0\varepsilon_i\lceil\lambda^6\rceil\) vertices of every interval of every protected measure become blocked.
\item Let \(J\) be a bipartite expander and let \(c\) be a color of the stage. If \(|V(J)|\le d^3\), then at most \(\Lambda_3w_J/d\) tags of \(J\) are cancelled in \(c\); otherwise at most
\(|V(J)|\Lambda_4^{-3}\) tags are cancelled. For every \(v\in V(J)\), at most \(2q_i/\Lambda_4\) neighbors of \(v\) in \(R_i(J)\) and at most \(t_i/\Lambda_4\) neighbors of \(v\) in
\(Q_i(J)\) lose a tag of \(J\) in \(c\).
\end{enumerate}
\end{lemma}

\subsection{The number of payments}\label{subsec:paycost}

We bound the number of payments for one bipartite expander by adding the errors of all splits of the stage. Fix a bipartite expander \(J\). For a color \(c\) of the stage let \(n_c=|\operatorname{diff}(J,c)|\). The side differences of \(J\) add up to zero over all colors of the stage, by~(S2).
We claim that
\begin{equation}\label{eq:cost}
\begin{aligned}
 \max_cn_c&\le\frac{\Lambda_3w_J}d\quad\text{and}\quad\sum_cn_c\le Kw_J\varepsilon_i&&\text{if }|V(J)|\le d^3,\\
 \sum_cn_c&\le|V(J)|\Lambda_4^{-3}&&\text{if }|V(J)|>d^3 .
\end{aligned}
\end{equation}
Suppose first that \(|V(J)|\le d^3\). By~\eqref{eq:branch} and Proposition~\ref{prop:terminal}(4), every \(n_c\) is at most \(K\lambda\bar w_J\), and this is at most \(\Lambda_3w_J/d\), because \(w_J/d\ge\Lambda_2^{-24}\). To bound the sum, we add the errors of all splits of the stage. The tags that were set aside do not increase the sum of the absolute values, by~\eqref{eq:hubdefect}, and every new error
is counted for both children. The marks contribute at most \(K\lambda\bar w_J\) by~\eqref{eq:marks}, the defects in the three rounds of Subsection~\ref{subsec:separate} contribute at most \(K(k_iw_J/(dk_{{\rm sep},i})+1)\) by Proposition~\ref{prop:splits}(4), and the splits of Subsection~\ref{sec:terminal} contribute at most
\(K\lambda\bar w_J+2\Lambda_2^{-20}w_J\). Since \(k_i\le q_i/2\le(3/4)^id\) by~\eqref{eq:stagecosts}, and since \(\lambda\bar w_J+1\le\lambda^{-3}w_J\), the sum is at most \(Kw_J\varepsilon_i\).

If \(|V(J)|>d^3\), then the marks contribute at most \(K\lambda\bar w_J\), the defects at most \(Kk_i\), since there is at most one in each group, and the splits of Subsection~\ref{sec:terminal} at most \(Kk_i|V(J)|d^{-5/4}\). Since \(|V(J)|>d^3\) and \(w_J\le2|V(J)|\), the sum is at most \(|V(J)|\Lambda_4^{-3}\). This proves~\eqref{eq:cost}.

\subsection{Distributing the payments}\label{subsec:paydist}

We now choose the edges for the payments at random, such that the expected number of payments at every vertex is small. For every bipartite expander \(J\) we first decide which colors are corrected together. Choose pairs \((c,c')\) of colors of the stage, where the same pair may be chosen several times, such that every color \(c\) with \(\operatorname{diff}(J,c)>0\) is the first color of exactly \(n_c\) pairs, every color \(c'\) with \(\operatorname{diff}(J,c')<0\) is the second color of exactly \(n_{c'}\) pairs, and no other color occurs. This is possible because the side differences of \(J\) add up to zero. We call the chosen pairs the \defn{balancing pairs} of \(J\); there are \(\frac12\sum_cn_c\) of them. Every balancing pair \((c,c')\) stands for one payment, which cancels a tag of \(J\) on the side \(A_J\) in \(c\) and a tag of \(J\) on the side \(B_J\) in \(c'\). For this payment we choose a random edge of \(Q_i(J)\). We choose the probabilities such that a vertex is an end of this edge with a probability roughly proportional to the number of its tags in the color concerned; see~\eqref{eq:marginal}.

\smallskip\noindent\emph{The initial distribution.} For a balancing pair \((c,c')\), give every edge \(uv\) of \(Q_i(J)\) with \(u\in A_J\) and \(v\in B_J\) the weight
\[
 \frac{m_u(J,c)\,m_v(J,c')}{p_u(J)p_v(J)} .
\]
If an edge has positive weight, then its ends have the two tags that are needed. By~\eqref{eq:scalar} for the neighborhoods in \(Q_i(J)\) with \(\gamma_v=1/p_v(J)\), and since \(m_v(J,c')=2a_v(J,c')\), the sum of the weights of the edges at \(u\) is
\[
 \frac{m_u(J,c)}{p_u(J)}\bigl(2|N_{Q_i(J)}(u)|\pm2\Lambda_4^{-3/4}t_i\bigr)=\bigl(2\pm\Lambda_4^{-1/2}\bigr)t_im_u(J,c),
\]
where we used Lemma~\ref{lem:pools}(1). The same holds at the vertices of \(B_J\). The total weight is \((2\pm\Lambda_4^{-1/3})t_iw_J\) by~\eqref{eq:scalar} for the sides of \(J\). By~\eqref{eq:blockedmass}, the edges with a blocked end have total weight at most \(10\iota t_iw_J\). Choose an edge without a blocked end with probability proportional to its weight. For large \(d\),
\begin{equation}\label{eq:marginal}
 \Pr(v\text{ is an end of the chosen edge})\le\frac{3m_v(J,c)}{w_J}\qquad\text{for }v\in A_J,
\end{equation}
and the same bound holds with \(c'\) for \(v\in B_J\).

\smallskip\noindent\emph{Excluding some vertices.} A vertex \(v\) may belong to many bipartite expanders. We want the expected number of payments at \(v\) for the bipartite expander \(J\) to be at most of order \(p_v(J)\varepsilon_i\). Since \(\sum_Jp_v(J)\le1\), the expected number of all payments at \(v\) is then at most of order \(\varepsilon_i\). By~\eqref{eq:marginal} the expected number of payments at \(v\) for \(J\) is at most
\begin{equation}\label{eq:payload}
 \frac3{w_J}\sum_cn_cm_v(J,c)=\frac6{w_J}\sum_cn_c\bigl(p_v(J)+\xi_{vc}\bigr),\qquad\text{where }\xi_{vc}=\frac{m_v(J,c)}2-p_v(J) .
\end{equation}
Let \(|V(J)|\le d^3\), and let \(S\) be the set of vertices \(v\in V(J)\) with \(\sum_cn_c\xi_{vc}>w_J/\Lambda_3\). We will not use the vertices in \(S\), and the next claim shows that there are few of them.

\begin{localclaim}\label{cl:excluded}
We have \(|S|\le|V(J)|\Lambda_3^2\Lambda_4^{-1/2}\le\Lambda_4^{-1/3}w_J\).
\end{localclaim}

\begin{proof}
We estimate the sum of \(n_c\xi_{vc}\) over all \(v\in S\) and all colors \(c\) by means of the bounds for the tags at two vertices in the same color.

By~(S2), \(\sum_cm_v(J,c)/2=k_i(p_v(J)\pm4/k_{\min})\) for every \(v\). Expanding the square and using~\eqref{eq:product} for all pairs of distinct vertices of \(S\), we obtain
\[
 \sum_c\Bigl(\sum_{v\in S}\xi_{vc}\Bigr)^2\le Kk_i|S|^2\frac{\lambda^2}{\Lambda_4}+\sum_{u\in S}\Bigl(\sum_{v\in S\setminus\{u\}}\delta_{uv}+Kk_i\Bigr)\le Kk_i|S|^2\frac{\lambda^2}{\Lambda_4}+Kk_i|S|\Lambda_2^{600}\le|S|d|V(J)|\Lambda_4^{-2/3} .
\]
The term \(Kk_i\) for each \(u\) accounts for the squares \(\xi_{uc}^2\le1\). The second inequality uses~\eqref{eq:drift}, and the last one uses \(|S|\le |V(J)|\), \(k_i\le d\) and \(|V(J)|\ge d\Lambda_2^{-12}\). Summing the defining inequality over \(S\) and using the Cauchy--Schwarz inequality and~\eqref{eq:cost}, we obtain
\begin{align*}
 \Bigl(\frac{|S|w_J}{\Lambda_3}\Bigr)^2&\le\sum_cn_c^2\cdot|S|d|V(J)|\Lambda_4^{-2/3}\le\Bigl(\max_cn_c\Bigr)\sum_cn_c\cdot|S|d|V(J)|\Lambda_4^{-2/3}\\
 &\le\frac{\Lambda_3w_J}d\cdot2Kw_J\cdot|S|d|V(J)|\Lambda_4^{-2/3}\le|S||V(J)|w_J^2\Lambda_4^{-1/2} .
\end{align*}
This gives the first inequality of the claim. The second one holds because \(|V(J)|\le\Lambda_2^{12} w_J\).
\end{proof}

For bipartite expanders with \(|V(J)|\le d^3\), exclude all edges with an end in \(S\) from the choices, and divide the probabilities of the other edges, for every balancing pair, by their sum. By~\eqref{eq:marginal} and Claim~\ref{cl:excluded}, at most a proportion \(12\Lambda_4^{-1/3}\le1/2\) of the probability of each balancing pair is excluded. Hence all probabilities increase by a factor of at most two. By~\eqref{eq:payload} and~\eqref{eq:cost}, the expected number of payments
of \(J\) at a vertex \(v\notin S\) is now at most \(\frac{12}{w_J}\sum_cn_c(p_v(J)+\xi_{vc})\le K(p_v(J)\varepsilon_i+1/\Lambda_3)\). For bipartite expanders with \(|V(J)|>d^3\) it is at most \(\frac6{w_J}\sum_cn_c\le6\Lambda_2^{12}\Lambda_4^{-3}\), since \(m_v(J,c)\le2\) and \(|V(J)|\le\Lambda_2^{12} w_J\). Every vertex belongs to at most \(\Lambda_2^{12}\) bipartite expanders and \(\sum_Jp_v(J)\le1\). Hence the expected number of payments that use a given unit is at most
\begin{equation}\label{eq:unitload}
 K\varepsilon_i+\frac{K\Lambda_2^{12}}{\Lambda_3}+\frac{K\Lambda_2^{24}}{\Lambda_4^3}\le K\varepsilon_i .
\end{equation}
Similarly, for a given bipartite expander \(J\) and a given color \(c\), the expected number of tags of \(J\) that are cancelled at \(v\) in \(c\) is at most
\begin{equation}\label{eq:colorload}
 \frac{12n_c}{w_J}\le\frac{12\Lambda_3}d+\frac{12\Lambda_2^{12}}{\Lambda_4^3}\le\Lambda_4^{-2} .
\end{equation}

\subsection{Disjoint choices}\label{subsec:paydisjoint}

We now show that the random choices can satisfy all requirements simultaneously. The number of possible choices of a balancing pair is not bounded by a power of \(d\). A requirement such as ``few vertices of a given interval become blocked'' can therefore depend on very many balancing pairs. For this reason we use smaller bad events, each of which specifies the choices of only a few balancing pairs.

Let \(K_0\) be sufficiently large in terms of \(\rho\) and \(\theta\). We avoid the following bad events. Each of them specifies the choices of \(j\) different balancing pairs, where \(j\ge2\).
\begin{enumerate}
\item Two balancing pairs choose edges that use a common unit. Here \(j=2\).
\item For an interval of a protected measure, \(j\) balancing pairs choose edges with units that meet this interval, where \(j=\lceil K_0\varepsilon_i\lambda^6/8\rceil\).
\item For a bipartite expander \(J\), a vertex \(v\in V(J)\), a color \(c\), and one of the sets \(Y=N_{R_i(J)}(v)\) with \(s_Y=2q_i\) and \(Y=N_{Q_i(J)}(v)\) with \(s_Y=t_i\), \(j\) balancing pairs cancel tags of \(J\) in \(c\) at vertices of \(Y\), where \(j=\lceil s_Y/(8\Lambda_4)\rceil\).
\end{enumerate}
Suppose that no bad event occurs. Then different payments use different units. Every payment blocks at most four vertices, so at most \(4\cdot K_0\varepsilon_i\lambda^6/8\le K_0\varepsilon_i\lceil\lambda^6\rceil\) vertices of an interval become blocked. Similarly, the last assertion of Lemma~\ref{lem:payments}(3) holds. It remains to show that all bad events can be avoided.

\begin{localclaim}\label{cl:paylocal}
With positive probability no bad event occurs.
\end{localclaim}

\begin{proof}
The probability of an event that specifies choices with probabilities \(p_1,\ldots,p_j\) is \(p_1\cdots p_j\). We give this event the weight \(2^jp_1\cdots p_j\) in Lemma~\ref{lem:local}. It suffices to show that for every balancing pair the total weight of the bad events that involve this balancing pair is at most \(1/8\). Indeed, an event with \(j\) balancing pairs is then adjacent to total weight at most \(j/8\), and
\(2^{-j}\le\exp(-2j/8)\).

We treat the bad events in~(2) and~(3) together. In~(2) we fix an interval \(Y\) and let \(s_Y=\lceil\lambda^6\rceil\), and in~(3) we fix a set \(Y\) and a color \(c\). In~(2), a choice of a balancing pair is \defn{relevant} for \(Y\) if the chosen edge meets a unit of a vertex in \(Y\), and in~(3), if it cancels a tag of \(J\) in \(c\) at a vertex of \(Y\). For every vertex of \(Y\), the expected number of choices that are relevant because of this vertex is at most \(\nu\), where \(\nu=K\varepsilon_i\) by~\eqref{eq:unitload} in~(2) and \(\nu=\Lambda_4^{-2}\) by~\eqref{eq:colorload} in~(3). Fix a balancing pair and one possible choice of it, with probability \(p\), that is relevant for \(Y\). A bad event for \(Y\) that contains this choice consists of it and of \(j-1\) relevant choices for other balancing pairs. The expected number of relevant choices is at most \(2s_Y\nu\), because \(|Y|\le2s_Y\), and every choice contributes a factor \(2\) to the weight. Dividing by the number \((j-1)!\) of orders, we see that the bad events for \(Y\) that contain the fixed choice have total weight at most
\[
 2p\,\frac{(2\cdot2s_Y\nu)^{j-1}}{(j-1)!}\le2p\Bigl(\frac{12s_Y\nu}{j-1}\Bigr)^{j-1} .
\]
In~(2) we have \(j\ge\lambda^3\) and \(s_Y\nu/j\le K/K_0\), so for large \(K_0\) the last factor is at most \(2^{-\lambda^3/2}\). In~(3) we have \(j\ge k_{\min}/(16\Lambda_4)\) and \(s_Y\nu/j\le8/\Lambda_4\), so this factor is at most \(2^{-\lambda^3}\). A given choice is relevant for at most \(d^K\) intervals and sets \(Y\), because it uses two units. Hence the total weight of the events in~(2)
and~(3) that contain a given choice is at most \(p\) times a quantity that is smaller than every inverse power of \(d\). Summing over all choices of the balancing pair, whose probabilities add up to one, we obtain a total weight of at most \(1/16\). By~\eqref{eq:unitload}, the events in~(1) that involve a given balancing pair have total weight at most \(4\cdot2\cdot K\varepsilon_i\). This is at most \(1/16\) for large \(d\), since \(\varepsilon_i\le2\omega^{-1/4}+\lambda^{-3}\).
\end{proof}

By Claim~\ref{cl:paylocal} we can choose the payments such that no bad event occurs. The first assertion of Lemma~\ref{lem:payments}(1) holds, because all excess tags are cancelled. The bounds on the numbers of cancelled tags in one color in~(3) follow from~\eqref{eq:cost}. This proves Lemma~\ref{lem:payments}.

\subsection{Blocked vertices and the state after the payments}\label{subsec:payschedule}

We verify that the blocked vertices do not accumulate over the stages, and we record the estimates for the tokens that remain after the payments.

\smallskip\noindent\emph{The proportion of blocked vertices.} By~\eqref{eq:partloss} and Lemma~\ref{lem:payments}(2), the payments of stage \(i\) block at most a proportion \(K_0\varepsilon_i+2\lceil\lambda^6\rceil\lambda^{-12}\le2K_0\varepsilon_i\) of every protected measure. Since \(k_{{\rm sep},i}\ge\omega^{1/4}/2\) and there are at most \(K\lambda\) stages, the sum of these numbers over all stages is at most
\(K(\omega^{-1/4}+\lambda^{-2})\le\iota/8\) for large \(d\). By~\eqref{eq:transfertotal}, all transfer rounds before the remainder is split block at most a proportion \(K/\lambda\le\iota/8\). Hence the following holds.
\begin{equation}\label{eq:totalblocked}
\begin{minipage}{.86\linewidth}
All payments and transfer rounds of all stages together block at most a proportion \(\iota/4\) of every protected measure.
\end{minipage}
\end{equation}
We combine this with the bounds that hold when the coarse groups are formed. First, statement~(S5), which bounds the numbers of tags at blocked vertices in the waiting groups, holds at the beginning of the next stage. Second, for every color \(c\) of stage \(i\) we obtain
\begin{equation}\label{eq:blockedafter}
 \sum_{v\in V_{\rm b}}m_v(J,c)\le3\iota w_J
\end{equation}
after the payments. Third, we obtain the bounds in statement~(S3) for the numbers of blocked neighbors along real edges of the waiting groups, except for the sharper bound for the group of the stage that begins.

We now consider this sharper bound. At the beginning of stage \(i\), every vertex must have at most \(\iota k_i/k_{{\rm sep},i}\) blocked neighbors along real edges of the group of this stage. The initial receiver and all transfer rounds contribute at most \(Kk_i/\lambda\) of them. This is at most a quarter of the required bound, because \(Kk_{{\rm sep},i}/\lambda\le K\lambda^{-1/2}\le\iota/4\). Since a vertex has at most \(2k_i\) neighbors along real edges of this group, the payments of the previous stages contribute at most \(4K_0k_i\sum_{j<i}\varepsilon_j\), and
\[
 4K_0k_{{\rm sep},i}\sum_{j<i}\varepsilon_j\le4K_0\sum_{j<i}\Bigl(\frac34\Bigr)^j\frac{k_{{\rm sep},i}}{k_{{\rm sep},j}}+\frac{Kk_{{\rm sep},i}}{\lambda^2} .
\]
The last term is at most \(\iota/4\), because \(k_{{\rm sep},i}\le\lambda^{1/2}\). In the sum, all ratios are at most one, because \(k_{{\rm sep},j}\) does not increase with \(j\). Moreover, for \(j<i\) the ratio is at most \(k_{{\rm sep},j+1}/k_{{\rm sep},j}\le2\omega^{-1/((j+4)(j+5))}\). Let \(j_0=\lceil(\log\omega)^{1/4}\rceil\). The terms with \(j\ge j_0\) add up to at most
\(4(3/4)^{j_0}\le4\exp(-(\log\omega)^{1/4}/4)\). For \(j<j_0\) and large \(d\) we have \((j+4)(j+5)\le(j_0+4)^2\le2(\log\omega)^{1/2}\), so these terms add up to at most \(8\exp(-(\log\omega)^{1/2}/2)\). Since \(\iota=(\log\omega)^{-1/4}\), the whole sum is at most \(\iota/(8K_0)\) for large \(d\). Hence the payments of the previous stages contribute at most \(3\iota k_i/(4k_{{\rm sep},i})\) blocked neighbors, and~(S3) holds at the beginning of every stage. This calculation is the reason for the exponents in~\eqref{eq:k0k1}. Statement~(S4) holds because every payment and every transfer round uses only units that have not been used before, and different edges that are moved use different units.

\smallskip\noindent\emph{The remaining tokens.} For a color \(c\) of stage \(i\) let \(m'_v(J,c)\) be the number of tokens of \(J\) at \(v\) in \(c\) after the payments. By~\eqref{eq:scalar} and Lemma~\ref{lem:payments}(3), for the sets \(Y\) and the scales \(s_Y\) in~\eqref{eq:scalar},
\begin{equation}\label{eq:tokenscalar}
 \Bigl|\sum_{v\in Y}\gamma_v\Bigl(\frac{m'_v(J,c)}2-p_v(J)\Bigr)\Bigr|\le\Lambda_4^{-2/3}s_Y\qquad\text{for }\gamma_v=1\text{ and for }\gamma_v=\frac1{p_v(J)},
\end{equation}
where \(Y\) is a side of \(J\) or the neighborhood of a vertex in \(R_i(J)\) or \(Q_i(J)\). Indeed, at most \(s_Y/\Lambda_4\) tags are cancelled in \(Y\), and \(1/p_v(J)\le\Lambda_2^{12}\); for the sides we use \(\Lambda_3w_J/d\le |V(J)|/\Lambda_4\).

The cancellations also have little influence on the edge cuts of the pools. For the matrix in~\eqref{eq:poolarray}, or for its transpose, let \(b_S\) and \(\eta_u\) be defined as in~\eqref{eq:ydef}. Since at most \(t_i/\Lambda_4\) tags are cancelled in every neighborhood in \(Q_i(J)\), \eqref{eq:determ} gives
\begin{equation}\label{eq:cancelcut}
 \Bigl|\sum_u\frac{m_u(J,c)-m'_u(J,c)}2\,\varphi(\eta_u)\Bigr|\le\frac{K\Lambda_2^{24}}{\Lambda_4}\,b_S\qquad\text{for every }S .
\end{equation}

Every vertex loses at most one tag in the stage. Hence for two vertices \(u\) and \(v\) of \(J\) the sum \(\frac14\sum_cm_u(J,c)m_v(J,c)\) changes by at most one. By~\eqref{eq:product} and~\eqref{eq:fewlarge}, if \(uv\in E(J)\), then
\begin{equation}\label{eq:together}
 \frac14\sum_cm'_u(J,c)m'_v(J,c)=k_i\bigl(p_u(J)p_v(J)\pm2\Lambda_4^{-1/2}\bigr),
\end{equation}
except for at most \(\Lambda_4\) edges \(uv\) at every vertex \(u\) of \(J\).

\section[Proof of Theorem~\ref*{thm:budget}, Step~4]{Proof of Theorem~\ref{thm:budget}, Step~4}\label{sec:step4}

After the payments, every bipartite expander has the same number of tokens on its two sides in every color of the stage. This section carries out Step~4 of the proof of Theorem~\ref{thm:budget}: in every color of a stage we replace the tokens by edges of the bipartite expanders, and thus we join the paths. Subsection~\ref{sec:directed} proves a lemma on directed Hamilton cycles, and Subsection~\ref{sec:joining} contains the joins.

\subsection{A directed Hamilton cycle in an expanding digraph}\label{sec:directed}

In Subsection~\ref{sec:joining} we have to join many paths into a single cycle by means of edges of a bipartite graph. If we contract
each path to a vertex, then the direction of an arc records which end of the path is used, and the task is to find a directed
Hamilton cycle. In this subsection we prove the result that we need. It does not depend on the assumptions in Subsection~\ref{subsec:setup}, and except for the bipartite graph of arcs and the cut ratio of an unweighted graph, which are defined next, the notation of this subsection is used only here.

The \defn{bipartite graph of arcs} of a digraph \(\Gamma\) has two copies \(u^+\) and \(u^-\) of every vertex \(u\) of \(\Gamma\), and the
edges \(u^+v^-\) for all arcs \(u\to v\) of \(\Gamma\). The cut ratio of an unweighted bipartite graph is the cut ratio defined in
Subsection~\ref{subsec:cuts} with all vertex masses and all edge weights equal to one.

\Needspace{10\baselineskip}
\begin{lemma}\label{lem:directed}
Let \(n\) be a sufficiently large integer, and let \(\zeta\ge\log n\) and
\(\Delta\ge\zeta^{6000}\) be real numbers. Let \(\Gamma\) be a digraph on \(n\) vertices without repeated arcs, where loops and pairs of
opposite arcs are allowed. Suppose that all indegrees and outdegrees of \(\Gamma\) lie between \((1-\zeta^{-4})\Delta\) and
\((1+\zeta^{-4})\Delta\), and that the bipartite graph of arcs of \(\Gamma\) has cut ratio at least \(\zeta^{-1/3}\Delta\). Then
\(\Gamma\) has a directed Hamilton cycle.
\end{lemma}

The proof adapts the argument of M\"uyesser~\cite[Sections~2--6]{Muyesser} for pseudorandom graphs, that is, for regular graphs in which all eigenvalues of the adjacency matrix other than the degree have absolute values that are bounded away from the degree. It also uses the Hamilton routers of Bowtell,
Montgomery, M\"uyesser and Pokrovskiy~\cite[Section~3]{BMMP}. A Hamilton router is a graph with two disjoint sets \(A\) and \(B\) of vertices of the same size such that, for every bijection from \(A\) to \(B\), the vertices of the graph can be covered by disjoint paths between \(A\) and \(B\) that form a Hamilton cycle together with the pairs of the bijection.

We build a directed version of such a graph as follows. We construct a family of disjoint paths from a set \(A_0\) to a set \(B_0\), together with
switches that can exchange the continuations of two consecutive paths and always cover the same vertices. The remaining vertices are covered by paths
from \(B_0\) back to \(A_0\) that induce an arbitrary bijection. After this bijection is known, we set the switches such that all cycles merge into one. Claim~\ref{cl:settings} shows that this is possible; it corresponds to the property of a Hamilton router. The
proof has four steps.
\begin{enumerate}
\item \emph{Choose random layers (Subsection~\ref{subsec:layers}).} We select disjoint sets of vertices such that consecutive sets induce expanding
bipartite graphs.
\item \emph{Connect prescribed pairs (Subsection~\ref{subsec:connect}).} We show that arbitrary disjoint pairs of vertices can be joined by disjoint
directed paths through the layers.
\item \emph{Build the switches (Subsection~\ref{subsec:switches}).} We obtain them from short cycles, and we join them to paths from \(A_0\) to \(B_0\). They are not related to the switches in Section~\ref{sec:layouts}.
\item \emph{Cover the remaining vertices (Subsection~\ref{subsec:return}).} We find perfect matchings between further layers of equal size.
\end{enumerate}

Throughout this subsection \(n\) is sufficiently large, and hence so are \(\zeta\) and \(\Delta\). Since \(\Gamma\) has no repeated arcs, \(n\ge(1-\zeta^{-4})\Delta\).
Let \(\mathbf W\) be the adjacency matrix of \(\Gamma\) divided by \(\Delta\), with rows indexed by tails and columns by heads. We will show that the random sets of vertices chosen below inherit a large cut ratio. For this purpose, Lemma~\ref{lem:sample} allows us to use cut tests for
\(\mathbf W\) and for its transpose with \(r=\zeta^{50}\) and \(t=\Delta\). Indeed, \(\Delta\ge r^{100}\), \(n\le\mathrm e^\zeta\le\mathrm e^r\), all entries of \(\mathbf W\) are at most
\(1/\Delta\), and all row and column sums are at most \(2\). The range of all cut tests in this subsection is \(\lceil2n/\sqrt\Delta\rceil\). This suffices, because in all applications the total mass of the vertices on each side is at most \(2n\).

\subsubsection{Choosing the layers}\label{subsec:layers}

We reserve small random sets of vertices for the different parts of the construction. Choose the following disjoint sets of vertices uniformly at random.
\begin{enumerate}
\item For the connections, choose \(\ell=\lceil\zeta^3\rceil\) sets \(X_1,\ldots,X_\ell\) of size \(n_1=\lfloor n\zeta^{-15}\rfloor\).
\item For the switches, choose two sets \(U_1,U_2\) of size \(\lfloor n\zeta^{-24}\rfloor\).
\item For the ends of the paths, choose two sets \(A_0,B_0\) of size \(m=\lfloor n\zeta^{-40}\rfloor\).
\end{enumerate}
The union of these sets has at most \(2\zeta^{-12}n\) vertices. Let \(\gamma=\zeta^{-1/3}/100\). For sets \(X,Y\) of vertices, let \(\Gamma[X,Y]\) be the bipartite graph with parts \(\{x^+:x\in X\}\) and \(\{y^-:y\in Y\}\) whose edges correspond to the arcs from \(X\) to \(Y\). The next claim states that the chosen sets inherit the properties of \(\Gamma\). Its third part is needed only in the proof of Claim~\ref{cl:return}.

\begin{localclaim}\label{cl:layers}
The sets can be chosen such that the following hold.
\begin{enumerate}
\item For each of the sets \(Y\), every vertex of \(\Gamma\) sends to \(Y\) and receives from \(Y\) between \((1-2\zeta^{-4})\Delta|Y|/n\) and \((1+2\zeta^{-4})\Delta|Y|/n\) arcs.
\item For every \(j\in[\ell-1]\), the cut ratio of \(\Gamma[X_j,X_{j+1}]\) is at least \(\gamma \Delta n_1/n\).
\item For \(Y\in\{A_0,B_0\}\), the vector \((\xi_u)\) with \(\xi_u=n/|Y|-1\) for \(u\in Y\) and \(\xi_u=-1\) for \(u\notin Y\) satisfies the cut tests for \(\mathbf W\) and for its transpose.
\end{enumerate}
\end{localclaim}

\begin{proof}
We bound the probabilities that~(1) and~(3) fail, and we then deduce~(2) from the cut tests and Lemma~\ref{lem:cut}.

Let \(Y\) be one of the sets, and let \(\alpha=|Y|/n\). The number of arcs from a fixed vertex to \(Y\), or from \(Y\) to it, is the number of elements of a fixed set in the random set \(Y\), with expectation \(\alpha\) times an outdegree or an
indegree. By Lemma~\ref{lem:chernoff}, (1) fails for a given vertex and a given set with probability at most \(2\exp(-\zeta^{-8}\alpha \Delta/4)\), and this is less than
\(\exp(-2\zeta)\zeta^{-10}\) because \(\alpha \Delta\ge\zeta^{5900}\). Hence~(1) holds with probability at least \(3/4\) by a union bound.

For~(2) and~(3), let \(Y\) be one of the sets \(X_j,A_0,B_0\), let \(\alpha=|Y|/n\), and define \((\xi_u)\) as in~(3). We show that the cut tests for \((\xi_u)\) fail with
probability at most \(\exp(-\zeta)\). First, replace \(Y\) by a random set that contains every vertex independently with probability \(\alpha\), and let \(\xi_u=1/\alpha-1\) for the vertices \(u\) in this set and \(\xi_u=-1\) for the others. Then \(\mathbb E\xi_u=0\), and \(|\xi_u|\le1/\alpha\le2\zeta^{40}\le r\). A test vector in
\(\mathcal C_k\) has at most \(2rk\sqrt t\) nonzero entries, all at most \(3\), so the sum of the squares of the influences is at most \(2rk\sqrt t\cdot(6\zeta^{40})^2\le r^{10}k\sqrt t\).
By~\eqref{eq:cutfailure}, some test fails with probability at most \(\exp(-\sqrt \Delta/(2r^{22}))\). The expected size of the random set is the integer \(\alpha n=|Y|\), and hence \(|Y|\) is the most likely one among the \(n+1\) possible sizes. Thus the random set has size \(|Y|\) with probability at least \(1/(n+1)\). If we condition on this event, then we obtain a uniformly random set of size \(|Y|\), and the bound increases by a
factor of at most \(n+1\). Since \(\sqrt \Delta/r^{22}\ge\zeta^{1900}\), the claim follows. A union bound
over all sets shows that all these tests hold simultaneously with probability at least \(3/4\).

It remains to deduce~(2). Consider the weighted copy of \(\mathbf W\) with one vertex of mass one in every row and in every column. This weighted graph has cut ratio at least \(\zeta^{-1/3}\), and its weighted degrees are \(1\pm\zeta^{-4}\). Change the masses of
the rows to \(n/n_1\) on \(X_j\) and to zero elsewhere, and then change the masses of the columns in the same way for \(X_{j+1}\). By~(1), all weighted degrees in all these graphs lie between \(1-3\zeta^{-4}\) and
\(1+3\zeta^{-4}\) times the masses. By Lemma~\ref{lem:sample}, the change satisfies~\eqref{eq:cutchange} with \(\varepsilon_2=2r^{-5}\). Thus Lemma~\ref{lem:cut} applies twice, and the cut ratio of the resulting weighted graph
is at least \(\zeta^{-1/3}/64\ge\gamma\). In this graph every vertex has mass \(n/n_1\) and every edge has weight \(n^2/(n_1^2\Delta)\). Dividing the masses and the weights by these two numbers, respectively, we see that the cut ratio of \(\Gamma[X_j,X_{j+1}]\) is at least
\(\gamma(n/n_1)\cdot(n_1^2\Delta/n^2)=\gamma \Delta n_1/n\).
\end{proof}

Fix sets as in Claim~\ref{cl:layers}, and let \(\delta=\Delta n_1/n\).

\subsubsection{Paths with prescribed ends}\label{subsec:connect}

We now show that the sets \(X_1,\ldots,X_\ell\) allow us to connect many pairs simultaneously. The paths may have two different lengths. In Subsection~\ref{subsec:switches} we use this freedom to adjust the number of vertices that remain.

\begin{localclaim}\label{cl:connect}
Let \(x_1,\ldots,x_s,y_1,\ldots,y_s\) be distinct vertices in \(A_0\cup B_0\cup U_1\cup U_2\), and let \(h_1,\ldots,h_s\in\{\ell-1,\ell\}\). Then \(\Gamma\) contains pairwise disjoint directed paths \(P_1,\ldots,P_s\) such that, for every \(i\in[s]\), the path \(P_i\) leads from \(x_i\) to \(y_i\), and its internal vertices are one vertex from each of \(X_1,\ldots,X_{h_i}\), in this order.
\end{localclaim}

\begin{proof}
We choose each path uniformly at random among all paths of the prescribed form and show that Lemma~\ref{lem:local} applies. For this we prove that long paths are spread almost uniformly over the layers.

\smallskip\noindent\emph{An inequality for functions with sum zero.} We will let a mass move from one layer to the next one, and we have to show that it is distributed almost uniformly after few steps. For this we use the following inequality, which expresses that a function on two consecutive layers varies along many edges unless it is almost constant. Let \(E'\) be the edge set of \(\Gamma[X_j,X_{j+1}]\) for some \(j\in[\ell-1]\), and let \(g\) be a real function on its \(2n_1\) vertices with \(\sum_xg_x=0\). We claim that
\begin{equation}\label{eq:cheeger}
 \sum_{xy\in E'}(g_x-g_y)^2\ge\frac{\gamma^2\delta}3\sum_xg_x^2 .
\end{equation}
Subtract from \(g\) a median of its values, that is, a number such that at most half of the values are larger and at most half of them are smaller. This does not decrease the sum of the squares, because the sum of the values of \(g\) is zero. Let \(f\) be the positive part or the absolute value of the negative part of the resulting function. Each of these
functions is nonzero on at most half of the vertices. By Claim~\ref{cl:layers}(2), for every real number \(\beta\ge0\) at least \(\gamma \delta|\{x:f_x^2>\beta\}|\) edges of \(E'\) leave the set \(\{x:f_x^2>\beta\}\). We integrate both numbers over \(\beta\). The integral of \(|\{x:f_x^2>\beta\}|\) is \(\sum_xf_x^2\). An edge \(xy\) leaves the set exactly if \(\beta\) lies between \(f_x^2\) and \(f_y^2\), where the smaller value is included, so the integral of the number of these edges is \(\sum_{xy\in E'}|f_x^2-f_y^2|\). By the
Cauchy--Schwarz inequality, we obtain
\begin{align*}
 \gamma \delta\sum_xf_x^2\le\sum_{xy\in E'}|f_x^2-f_y^2|
 &\le\Bigl(\sum_{xy\in E'}(f_x-f_y)^2\Bigr)^{1/2}\Bigl(\sum_{xy\in E'}(f_x+f_y)^2\Bigr)^{1/2}\\
 &\le\Bigl(\sum_{xy\in E'}(f_x-f_y)^2\Bigr)^{1/2}\Bigl(3\delta\sum_xf_x^2\Bigr)^{1/2} .
\end{align*}
The last step uses \((f_x+f_y)^2\le2(f_x^2+f_y^2)\) and the upper bound on the degrees in Claim~\ref{cl:layers}(1). This proves~\eqref{eq:cheeger} for both functions \(f\), and adding the two inequalities gives~\eqref{eq:cheeger} for
\(g\), because the squared differences of the two parts add up to at most \((g_x-g_y)^2\) on every edge.

\smallskip\noindent\emph{Weights of long paths.} For \(h\in\{\ell-1,\ell\}\), consider the sequence \(x,X_1,\ldots,X_h,y\), where \(x\) is one of the vertices \(x_i\) and \(y\) is one of the vertices \(y_i\). Give every arc weight \(1/\delta\), and let the weight of a path be the product of the
weights of its arcs. We claim that for any two fixed vertices in this sequence that are at least \(\ell/3\) steps apart, the total weight of the paths between them through the intermediate layers lies between
\((1-\zeta^{-1/2})/n_1\) and \((1+\zeta^{-1/2})/n_1\).

To prove this, we let mass move from each of the two fixed vertices towards the other one, and we show that it is distributed almost uniformly over a middle layer. If the entries of a vector of length \(n_1\) have a given sum, then the sum of their squares is smallest when all entries are equal. Therefore, we show that the sum of the squares of the masses in the middle layer comes close to its least possible value.

Let mass one start at the first vertex and move forward, and let mass one start at the second vertex and move backward. In each step, the new mass of a vertex is the sum of the old masses of its neighbors in the previous
layer, divided by \(\delta\). By Claim~\ref{cl:layers}(1), the total mass changes by a factor \(1\pm2\zeta^{-4}\) in each step, so it always lies between \(1-3\zeta^{-1}\) and \(1+3\zeta^{-1}\). Consider a step between two layers, and
let \(\mu\) and \(\nu\) be the old and the new mass vectors, so that \(\delta \nu_y=\sum_{x:xy\in E'}\mu_x\), and write \(\|\mu\|^2=\sum_x\mu_x^2\). Expanding the square and using the bounds on the degrees, we get
\begin{equation}\label{eq:energy1}
 \frac1\delta\sum_{xy\in E'}(\mu_x-\nu_y)^2\le(1+2\zeta^{-4})\bigl(\|\mu\|^2+\|\nu\|^2\bigr)-2\|\nu\|^2
 =(1+2\zeta^{-4})\|\mu\|^2-(1-2\zeta^{-4})\|\nu\|^2.
\end{equation}
Apply~\eqref{eq:cheeger} to the vector \((\mu,\nu)\) minus its mean, and keep only the squares of the entries of \(\mu\). For every real number \(\beta\) we have \(\sum_x(\mu_x-\beta)^2\ge\|\mu\|^2-(\sum_x\mu_x)^2/n_1\). Hence
\begin{equation}\label{eq:energy2}
 \frac1\delta\sum_{xy\in E'}(\mu_x-\nu_y)^2\ge\frac{\gamma^2}3\Bigl(\|\mu\|^2-\frac{1+7\zeta^{-1}}{n_1}\Bigr).
\end{equation}
Since \(\gamma^2=10^{-4}\zeta^{-2/3}\) is much larger than \(\zeta^{-4}\), \eqref{eq:energy1} and~\eqref{eq:energy2} give
\[
 \|\nu\|^2-\frac{1+8\zeta^{-1}}{n_1}\le\Bigl(1-\frac{\gamma^2}4\Bigr)\Bigl(\|\mu\|^2-\frac{1+8\zeta^{-1}}{n_1}\Bigr)
 \qquad\text{if }\|\mu\|^2\ge\frac{1+8\zeta^{-1}}{n_1} ,
\]
and otherwise \(\|\nu\|^2\le(1+9\zeta^{-1})/n_1\). Both masses make at least \(\ell/6-2\) such steps before they meet in a middle layer. At the beginning \(\|\mu\|^2\le2\), and \(\gamma^2\ell/24\ge\zeta^2\ge\zeta\log n_1\). Hence both mass vectors \(\mu\)
in the middle layer satisfy \(\|\mu\|^2\le(1+10\zeta^{-1})/n_1\). A vector \(\mu\) of length \(n_1\) with sum \(1\pm3\zeta^{-1}\) and \(\|\mu\|^2\le(1+10\zeta^{-1})/n_1\) has distance at most \(5\zeta^{-1/2}/\sqrt {n_1}\) from the constant vector with entries equal to its
mean, because the square of this distance is \(\|\mu\|^2-(\sum_x\mu_x)^2/n_1\). The total weight of the paths is the sum of the products of the two masses over all vertices of the middle layer. By the Cauchy--Schwarz inequality, it differs from \(1/n_1\) by at most \((7\zeta^{-1}+25\zeta^{-1})/n_1\le\zeta^{-1/2}/n_1\).

\smallskip\noindent\emph{Avoiding collisions.} For every pair \((x_i,y_i)\), choose one path independently and uniformly from all paths of the prescribed form. By the previous paragraph such paths exist, and all paths for one pair have the same
weight. Consider a vertex \(z\) in the first half of the sequence for \((x_i,y_i)\). The total weight of the paths from \(x_i\) to \(y_i\) through \(z\) is the weight of the paths from \(x_i\) to \(z\) times the weight of the paths from \(z\) to \(y_i\). The probability that the path for \(i\) contains \(z\) is this product
divided by the weight of all paths from \(x_i\) to \(y_i\). This divisor and the weight of the paths from \(z\) to \(y_i\) are both close to \(1/n_1\), so the probability is at most twice the mass at \(z\) that started at \(x_i\). In the second half we use the mass that started at \(y_i\).

The vertices \(x_i\) are distinct and lie in four sets of size at most \(n\zeta^{-24}\). By Claim~\ref{cl:layers}(1), every vertex of \(X_1\) receives at most \(5\zeta^{-24}\Delta\) arcs from these sets, so the sum over \(i\in[s]\) of the masses at this
vertex is at most \(5\zeta^{-24}\Delta/\delta\le6\zeta^{-9}\). In each of the following steps this bound changes by a factor of at most \(1+2\zeta^{-4}\). The same argument applies to the masses starting at the vertices \(y_i\), separately for the two values of
\(h_i\). Hence for every vertex \(z\), the sum over all \(i\in[s]\) of the probabilities that the path for \(i\) contains \(z\) is at most \(100\zeta^{-9}\).

For distinct \(i\) and \(i'\), consider the event that the paths for \(i\) and \(i'\) intersect. For a fixed path for \(i\), the sum of the probabilities over all \(i'\ne i\) is at most \(100\ell\zeta^{-9}\le\zeta^{-5}\). Averaging over the path for \(i\), we see that the total probability of the
events involving \(i\) is at most \(\zeta^{-5}\). Every event depends on two of the independent choices. By Lemma~\ref{lem:local}, with weights equal to twice the probabilities, some outcome avoids all events. No chosen path visits a vertex twice, because the layers are disjoint and do not contain the vertices \(x_i\) and \(y_i\).
\end{proof}

\subsubsection{Directed switches}\label{subsec:switches}

We now construct the switches and connect them to paths from \(A_0\) to \(B_0\). We obtain every switch from a cycle whose edges alternate between two matchings; using one matching or the other gives two ways to pass through the switch. The next claim supplies the cycles. Their lengths have to be divisible by four, because only then does a change of the matching exchange the two outputs of the switch defined below.

\begin{localclaim}\label{cl:cycles4}
The bipartite graph \(\Gamma[U_1,U_2]\) contains \(m-1\) disjoint cycles whose lengths are divisible by four and at most \(100\log n\).
\end{localclaim}

\begin{proof}
We find the cycles one after another. In the graph that remains we find two vertices that are joined by three short internally disjoint paths, and two of these paths form the next cycle.

Suppose that fewer than \(m-1\) disjoint cycles of this kind have been found. They contain at most \(100m\log n\le100\zeta^{-39}n\) vertices. By Claim~\ref{cl:layers}(1), all degrees in \(\Gamma[U_1,U_2]\) lie between \(\zeta^{-24}\Delta/2\) and
\(2\zeta^{-24}\Delta\), and \(|U_1|=|U_2|=\lfloor n\zeta^{-24}\rfloor\). Deleting the vertices of these cycles removes only a small proportion of the edges, so the remaining graph has average degree at least \(200\). By Lemma~\ref{lem:basic}(1) it has a nonempty subgraph \(H\) with minimum degree at least \(100\).

Let \(V_0,V_1,\ldots\) be the sets of vertices at distance \(0,1,\ldots\) from a fixed vertex of \(H\); we call them the \defn{distance classes} of \(H\). Let \(i\ge1\) be the least index with \(|V_{i+1}|\le2|V_i|\). Then \(i\le1+\log_2n\), and \(|V_{i-1}|\le|V_i|\). The graph \(H\) is bipartite, so
every edge at a vertex of \(V_i\) leads to \(V_{i-1}\) or \(V_{i+1}\), and at least \(50|V_i|\) edges join \(V_i\) to one of these two sets. The subgraph \(H'\) formed by these edges has at most \(3|V_i|\) vertices, so by Lemma~\ref{lem:basic}(1) it contains a nonempty subgraph with minimum degree at least \(10\). By Lemma~\ref{lem:basic}(2) this subgraph contains a cycle \(C\) of length at most \(2\lceil\log n\rceil\), because it has at most \(n<9^{\log n}\) vertices.

Choose two distinct vertices \(x\) and \(y\) of \(C\) in the earlier one of the two distance classes that contain the vertices of \(H'\). If we join every vertex of \(V_j\), for every \(j\ge1\), to one of its neighbors in \(V_{j-1}\), then we obtain a tree. It contains a path joining \(x\) and \(y\) whose internal vertices lie in earlier distance classes. This path and the two paths in \(C\) between \(x\) and \(y\) are three internally
disjoint paths, and all of them have even length, because \(x\) and \(y\) are in the same part of a bipartite graph. Two of the three lengths are congruent modulo four, and these two paths form a cycle whose length is divisible by four and at most
\(2\lceil\log n\rceil+2i\le100\log n\).
\end{proof}

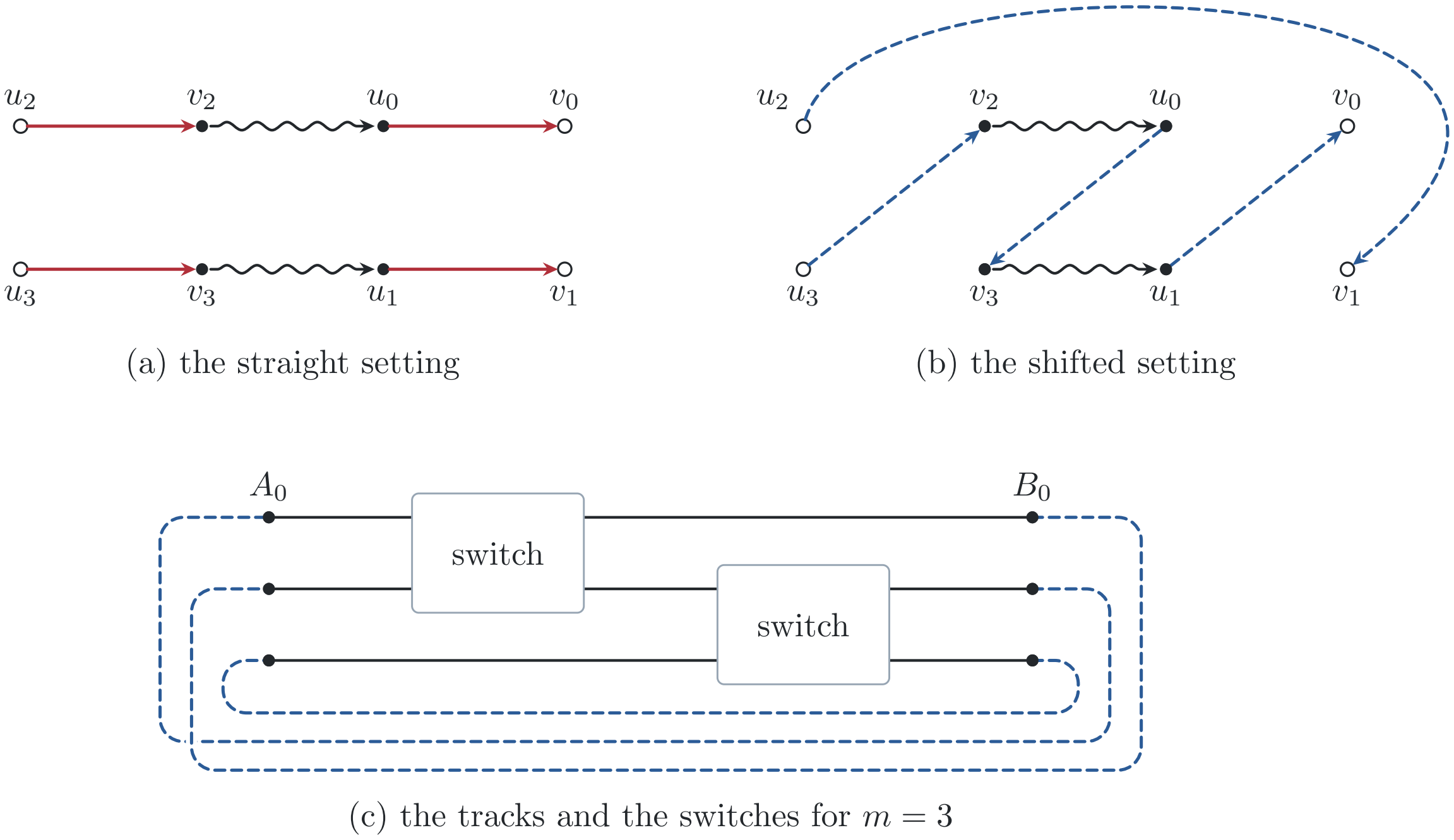
\begin{figure}[!htb]
\centering
\begin{tikzpicture}[of diagram]
\tikzset{of dir/.style={-{Stealth[length=4.5pt,width=4pt]}}}
\foreach \s/\n in {0/1,8.2/2}{
\begin{scope}[xshift=\s cm]
\foreach \x/\y/\l/\p/\k in {0/0/{u_2}/above/o,1.9/0/{v_2}/above/f,3.8/0/{u_0}/above/f,5.7/0/{v_0}/above/o,0/-1.5/{u_3}/below/o,1.9/-1.5/{v_3}/below/f,3.8/-1.5/{u_1}/below/f,5.7/-1.5/{v_1}/below/o}{
 \if\k o \node[of open vertex] (\l\n) at (\x,\y) {};\else \node[of vertex] (\l\n) at (\x,\y) {};\fi \node[\p=3pt,xshift={ifthenelse(\n==2&&\x==0&&\y==0,-9pt,0pt)}] at (\x,\y) {$\l$};}
\foreach \y in {0,-1.5}{\draw[of edge,of dir,decorate,decoration={snake,amplitude=1.2pt,segment length=9pt,post length=5pt,pre length=2pt}] (1.99,\y)--(3.71,\y);}
\end{scope}}
\foreach \a/\b in {u_2/v_2,u_0/v_0,u_3/v_3,u_1/v_1}{\draw[of red,of dir] (\a1)--(\b1);}
\draw[of blue,of dir] (u_32)--(v_22);\draw[of blue,of dir,of gap] (u_12)--(v_02);
\draw[of blue,of dir,of gap] (u_02) -- (v_32);
\begin{pgfinterruptboundingbox}\draw[of blue,of dir] (u_22) .. controls +(.6,2) and +(3.9,3.1) .. (v_12);\end{pgfinterruptboundingbox}
\foreach \l in {v_2,u_0,v_3,u_1}{\node[of vertex] at (\l2) {};}\path (15.4,1.1);
\node[of panel] at (2.85,-2.5) {(a) the straight setting};\node[of panel] at (11.05,-2.5) {(b) the shifted setting};
\begin{scope}[xshift=2.6cm,yshift=-4.1cm]
\foreach \y in {0,-.75,-1.5}{\draw[of edge] (0,\y)--(8,\y);\node[of vertex] at (0,\y) {};\node[of vertex] at (8,\y) {};}
\foreach \a/\b/\c in {1.5/0/-.75,4.7/-.75/-1.5}{\draw[of set] (\a,\b+.25) rectangle (\a+1.8,\c-.25);\node at (\a+.9,{(\b+\c)/2}) {switch};}
\foreach \y/\b/\h/\z/\a in {-1.5/.8/-2.05/-1.5/.8,-.75/1.35/-2.35/0/1.9}{\draw[of blue,rounded corners=7pt] (8,\y)--({8+.6*\b},\y)--({8+.6*\b},\h)--({-.6*\a},\h)--({-.6*\a},\z)--(0,\z);}
\draw[of blue,of gap,rounded corners=7pt] (8,0)--(9.14,0)--(9.14,-2.65)--(-.81,-2.65)--(-.81,-.75)--(0,-.75);
\foreach \y in {0,-.75,-1.5}{\node[of vertex] at (0,\y) {};\node[of vertex] at (8,\y) {};}
\node[above=3pt] at (0,0) {$A_0$};\node[above=3pt] at (8,0) {$B_0$};
\node[of panel] at (4,-3.15) {(c) the tracks and the switches for \(m=3\)};
\end{scope}
\end{tikzpicture}
\caption{The switches in the proof of Lemma~\ref{lem:directed}. Panels~(a) and~(b) show the two settings of a switch from a cycle of length eight, that is, \(p=4\). Wavy arrows are connecting paths, and open circles are the inputs \(u_2,u_3\) and the outputs \(v_0,v_1\).
In both settings two paths cover all vertices. The path from \(u_2\) ends at \(v_0\) in the straight setting (solid red) and at \(v_1\) in the shifted setting (dashed blue). In~(c), every track leads from \(A_0\) to \(B_0\), the \(i\)th switch lies on the tracks \(i\) and
\(i+1\), and the return paths from \(B_0\) to \(A_0\) (dashed blue) cover all other vertices. A return path need not lead back to the track on which it begins; here two of them exchange their tracks.}\label{fig:switch}
\end{figure}

\smallskip\noindent\emph{One switch.} Consider one of the cycles of Claim~\ref{cl:cycles4}, of length \(2p\). Then \(p\) is even. Write its edges as arcs \(u_i\to v_i\) and \(u_i\to v_{i-1}\) with \(u_i\in U_1\), \(v_i\in U_2\) and indices in \(\mathbb Z_p\). For every
\(i\in\mathbb Z_p\setminus\{0,1\}\) we will add a connecting path from \(v_i\) to \(u_{i+2}\). The switch has two \defn{settings}. In the \defn{straight} setting we use the arcs \(u_i\to v_i\), and in the \defn{shifted} setting the arcs \(u_i\to v_{i-1}\), for all \(i\). In both
settings we use all connecting paths; see Figure~\ref{fig:switch}(a) and~(b).

In the straight setting, a path that enters at \(u_2\) visits \(u_2,v_2,u_4,v_4,\ldots,u_0,v_0\), and a path that enters at \(u_3\) visits \(u_3,v_3,\ldots,u_1,v_1\), because \(p\) is even. In the shifted setting, the path entering at \(u_2\) leaves at \(v_1\) after one arc, and the path
entering at \(u_3\) visits \(u_3,v_2,u_4,v_3,\ldots,u_0,v_{p-1},u_1,v_0\). Hence in both settings two paths cover all vertices of the switch and of its connecting paths, with \defn{inputs} \(u_2,u_3\) and \defn{outputs} \(v_0,v_1\), and changing the setting exchanges the two outputs. For
\(p=2\) no connecting path is needed.

\smallskip\noindent\emph{Connecting the switches.} We use \(m\) \defn{tracks}, numbered \(1,\ldots,m\), from \(A_0\) to \(B_0\). For \(i\in[m-1]\), place the \(i\)th switch on the tracks \(i\) and \(i+1\), in the order of increasing \(i\), such that in the straight setting every track keeps its
number; see Figure~\ref{fig:switch}(c). On every track we need a connecting path from its vertex in \(A_0\) to the first input on this track, from each output to the next input, and from the last output to its vertex in \(B_0\). All vertices in these pairs of ends and in the pairs \((v_i,u_{i+2})\) inside the switches are distinct. Let
\(S\) be the set of all vertices used, including \(A_0\), \(B_0\) and the vertices of all switches. If we prescribe \(\ell-1\) instead of \(\ell\) internal vertices for a connecting path, then \(|S|\) decreases by one. Since there are at least \(m\) connecting paths, we can prescribe \(\ell-1\) internal vertices for some of them
and \(\ell\) for the others such that \(m\) divides \(n-|S|\). Claim~\ref{cl:connect} gives disjoint connecting paths. The set \(S\) does not depend on the settings. The next claim explains how the switches are used to obtain a Hamilton cycle.

\begin{localclaim}\label{cl:settings}
Suppose that \(\Gamma\) contains \(m\) disjoint directed paths from \(B_0\) to \(A_0\) whose internal vertices are precisely the vertices outside \(S\). Then the switches can be set such that these paths and the tracks form a directed Hamilton cycle of \(\Gamma\).
\end{localclaim}

\begin{proof}
We consider the switches one after another and use each of them to merge two cycles if necessary. Start with all switches in the straight setting. Then the tracks and the given paths form a union of disjoint directed cycles that covers all vertices, and every cycle contains a vertex of \(B_0\). Consider the switches in the order \(1,\ldots,m-1\). When we consider the \(i\)th switch, all later switches are
straight, so its two outputs lead to the vertices of \(B_0\) on the tracks \(i\) and \(i+1\). If these two vertices lie in different cycles, then change the setting. This exchanges the two continuations and merges the two cycles: a cycle that arrives at one input of the switch now continues along the other cycle, arrives at the other input, and then returns to its own continuation. Otherwise, do nothing. After this step the vertices of \(B_0\) on the tracks
\(1,\ldots,i+1\) lie on one cycle, because no step separates vertices that were on a common cycle. After the last step there is only one cycle.
\end{proof}

\subsubsection{The return paths}\label{subsec:return}

We complete the proof of Lemma~\ref{lem:directed} by constructing the paths required in Claim~\ref{cl:settings}. The set \(S\) is contained in the union of the sets chosen in Subsection~\ref{subsec:layers}. Hence \(|S|\le2\zeta^{-12}n\), and by Claim~\ref{cl:layers}(1) every vertex sends at most
\(3\zeta^{-12}\Delta\) arcs to \(S\) and receives at most \(3\zeta^{-12}\Delta\) arcs from \(S\). By the choice of the lengths of the connecting paths, \(m\) divides \(|V(\Gamma)\setminus S|\). Partition \(V(\Gamma)\setminus S\) uniformly at random into sets \(Y_1,\ldots,Y_k\) of size \(m\), and let \(Y_0=B_0\) and \(Y_{k+1}=A_0\). We will join consecutive sets by perfect matchings, and for this we need the following properties.

\begin{localclaim}\label{cl:return}
With positive probability, for every \(i\in\{0,\ldots,k\}\) all degrees in \(\Gamma[Y_i,Y_{i+1}]\) lie between \((1-4\zeta^{-4})\Delta m/n\) and \((1+4\zeta^{-4})\Delta m/n\), and the cut ratio of \(\Gamma[Y_i,Y_{i+1}]\) is at least \(\gamma \Delta m/n\).
\end{localclaim}

\begin{proof}
We proceed as in the proof of Claim~\ref{cl:layers}, first for the degrees and then for the cut ratio. For the sets \(A_0\) and \(B_0\) the bounds on the degrees hold by Claim~\ref{cl:layers}(1). Let \(i\in[k]\). The set \(Y_i\) is a uniform random subset of \(V(\Gamma)\setminus S\), and the expected number of arcs from a vertex to \(Y_i\) differs from \(m/n\) times its outdegree by at most \(6\zeta^{-12}\Delta m/n\). The
same holds for the arcs in the other direction. The probabilistic estimate in the proof of Claim~\ref{cl:layers}(1) and a union bound over at most \(n\) sets and \(n\) vertices give the bounds on the degrees.

Now consider the cut ratio. Change the masses from one to \(n/m\) on \(Y_i\) and to zero elsewhere. We write this change as the sum of two vectors. The first one is the difference between the constant vector and the vector with value zero on \(S\) and value
\(n/(n-|S|)\) outside \(S\). In every column of \(\mathbf W\), the sum of the entries in the rows of \(S\) is at most \(3\zeta^{-12}\), and the same holds with rows and columns interchanged. Hence for every set of vertices on the opposite side, \eqref{eq:determ} bounds the effect of this vector by \(20\zeta^{-12}\) times the total mass of this set. The second vector has
expectation zero if every vertex outside \(S\) is selected independently with probability \(m/(n-|S|)\). As before, some cut test fails for this vector with probability at most \(\exp(-2\zeta)\), also after conditioning on the number of selected vertices. For \(A_0\) and \(B_0\) we use Claim~\ref{cl:layers}(3). By a union bound, all cut
tests hold with positive probability together with the bounds on the degrees. As in the proof of Claim~\ref{cl:layers}(2), two applications of Lemma~\ref{lem:cut} give the bound on the cut ratio.
\end{proof}

Fix a partition as in Claim~\ref{cl:return}. We show that \(\Gamma[Y_i,Y_{i+1}]\) has a perfect matching for every \(i\in\{0,\ldots,k\}\). Suppose to the contrary that this is false for some \(i\). By Hall's theorem, some set in one part of \(\Gamma[Y_i,Y_{i+1}]\) has fewer neighbors than elements. This set and the set of all vertices in the other part that are not among its neighbors have no edge between them, and together they have more than \(m\) elements. Let \(X\) and \(X'\) be these two sets, where \(|X|\le|X'|\). Let \(X''\) be the complement of \(X'\) in its part, so \(|X''|=m-|X'|<|X|\). All edges at \(X\) go to \(X''\). The set \(X\cup X''\) has at most \(m\) elements, and the number of edges
leaving it is at most
\[
 \frac{\Delta m}n\Bigl((1+4\zeta^{-4})|X''|-(1-4\zeta^{-4})|X|\Bigr)\le8\zeta^{-4}\frac{\Delta m}n|X| .
\]
On the other hand, this number is at least \(\gamma(\Delta m/n)|X|\) by Claim~\ref{cl:return}, and \(\gamma>8\zeta^{-4}\), a contradiction. The union of the perfect matchings for \(i=0,\ldots,k\) consists of \(m\) directed paths from \(B_0\) to \(A_0\) through all vertices outside \(S\). By
Claim~\ref{cl:settings}, \(\Gamma\) has a directed Hamilton cycle. This completes the proof of Lemma~\ref{lem:directed}.\hfill\(\square\)

\subsection{Joining the paths}\label{sec:joining}

We continue with a fixed stage \(i\), after its payments. In every color of the stage, the real edges form paths and cycles, and some ends of the paths are tokens. In this subsection we replace every token by an edge of its bipartite expander in this color.
The first joins, in Subsection~\ref{subsec:triples}, replace most tokens by means of Lemma~\ref{lem:ranks}, without creating a cycle. We keep a small random set of tokens for the last joins and call them \defn{ports}. The few tokens that the first joins miss will also become ports. The last joins, in Subsections~\ref{subsec:onecircuit}--\ref{subsec:joined}, replace the ports such that the following holds for every color. If a cycle in this color contains a port of a bipartite expander \(J\), then it contains all ports of \(J\) in this color. Consider the family of the bipartite expanders whose ports lie on such a cycle. If this family is not small, then the cycle contains many edges of the pools. If it is small, then the cycle contains many exits of the family. In both cases the cycle will offer
many edges for its list.

\subsubsection{Ports and the first matching}\label{subsec:triples}

We first choose the ports and state the properties that they must have, and we then match most of the other tokens. Every token is an end of a path of real edges, where a path with one vertex has two ends. Make every token of the stage a port independently with probability \(\tau\). We match most of the other tokens simultaneously for all bipartite expanders and all colors of the stage.

\smallskip\noindent\emph{The triples.} We describe the possible joins by a hypergraph of triples as in Lemma~\ref{lem:ranks}. For every bipartite expander \(J\), remove from \(R_i(J)\) all edges \(uv\) for which~\eqref{eq:together} does not hold, and all edges \(uv\) such that in more than \(\Lambda_4^{-1/2}k_i\) colors some path of real edges has the ends \(u\) and \(v\). A vertex \(u\) is an end of at most two paths in every color, counting a path with one vertex twice, so
at most \(2\Lambda_4^{1/2}\) edges at \(u\) are removed for the second reason. The removed edges remain unused in this stage. We apply Lemma~\ref{lem:ranks} to the collection \(\mathcal P\) of all paths of real edges in the colors of the stage and to the following hypergraph. Paths in different colors may share vertices, but every triple joins two paths in the same color, so we may regard all paths in \(\mathcal P\) as disjoint. The labels are the remaining edges of the graphs \(R_i(J)\), for all bipartite expanders \(J\). The path ends are the tokens that are not ports. For every label \(uv\in E(R_i(J))\) and every color \(c\), consider the pairs that consist of one token of \(J\) at \(u\) and one token of \(J\) at \(v\), both in \(c\). We have one triple for
every such pair in which neither token is a port and the two tokens are ends of different paths. This triple has the weight
\begin{equation}\label{eq:tripleweight}
 \frac1{\Lambda_2^{24}p_u(J)p_v(J)}\le1 .
\end{equation}
The factors \(1/p_u(J)\) and \(1/p_v(J)\) compensate for the different numbers of tokens at the vertices, so that all weighted degrees are approximately equal; see Claim~\ref{cl:tripledegrees}. Two tokens lie in at most one triple, since they determine the edge \(uv\). An edge \(uv\) and a token at \(u\) lie in at most two triples, one for each token of \(J\) at \(v\) in the same color. Hence all codegrees are at most two. Let
\begin{equation}\label{eq:hM}
 h=\Lambda_4^{1/200},\qquad \mu=\frac{4(1-\tau)^2k_i}{\Lambda_2^{24}} .
\end{equation}

We need the next claim to verify hypothesis~(ii) of Lemma~\ref{lem:ranks}.

\begin{localclaim}\label{cl:tripledegrees}
The expected weighted degree of every label is \(\mu(1\pm h^{-9})\), and the same holds for every token under the condition that it is not a port. Each of these weighted degrees is \(\mu(1\pm h^{-8})\) with probability at least \(1-\exp(-\Lambda_3^{100})\).
\end{localclaim}

\begin{proof}
We compute the expected weighted degrees of a label and of a token, and then we use concentration. Consider a label \(uv\in E(R_i(J))\). By~\eqref{eq:together}, there are \(4k_i(p_u(J)p_v(J)\pm2\Lambda_4^{-1/2})\) pairs of tokens of \(J\) at \(u\) and \(v\) in the same color. By the second condition on the removed edges, at most \(4\Lambda_4^{-1/2}k_i\) of these pairs are ends of the same path. With probability \((1-\tau)^2\), neither of the two tokens of a given pair is a port. Multiplying by~\eqref{eq:tripleweight} and using
\(1/p_u(J),1/p_v(J)\le\Lambda_2^{12}\), we see that the expected weighted degree is \(\mu\) with a relative error of at most \(K\Lambda_2^{24}\Lambda_4^{-1/2}\le h^{-9}\).

Now consider a token of \(J\) at \(v\) in a color \(c\), under the condition that it is not a port. The sum of \(m'_u(J,c)/p_u(J)\) over the neighbors \(u\) of \(v\) in \(R_i(J)\) is, by~\eqref{eq:tokenscalar} and~\eqref{eq:waiting},
\[
 2|N_{R_i(J)}(v)|\pm4\Lambda_4^{-2/3}q_i=4(1-\tau)k_ip_v(J)\pm K\Lambda_4^{-2/3}q_i .
\]
In this sum we have to omit the terms that belong to removed edges, and possibly one further token, namely the one at the other end of the path of the given token. This changes the sum by at most \(K\Lambda_2^{12}\Lambda_4\). A token at \(u\) is not a port with probability \(1-\tau\), so by~\eqref{eq:tripleweight} the expected weighted degree is \(\frac{1-\tau}{\Lambda_2^{24}p_v(J)}\bigl(4(1-\tau)k_ip_v(J)\pm K\Lambda_4^{-2/3}q_i\bigr)\), which is \(\mu\) with a relative error of at most \(h^{-9}\),
since \(q_i\le4k_i\).

Every weighted degree depends on at most \(Kk_i\) independent choices, each with influence at most two. By Lemma~\ref{lem:bdiff}, it deviates from its expectation by more than \(h^{-8}\mu/2\) with probability at most \(2\exp(-h^{-16}\mu^2/(Kk_i))\), and \(\mu^2/k_i\ge k_i/\Lambda_2^{48}\ge\Lambda_4^9\).
\end{proof}

\noindent\emph{Requirements for the ports.} The ports will be joined by edges of the pools. For this we require the following properties of the random choice of the ports, for every bipartite expander \(J\) and every color \(c\) of the stage. For a vertex \(v\) let \(n_v\) be the number of ports of \(J\) at \(v\) in \(c\). We use (T1) and~(T2) for the cut ratio in Subsection~\ref{subsec:rep2}, (T3) for the assignment of the edges of the pools in Subsection~\ref{subsec:rep3}, and~(T4) for the lists and the load in Section~\ref{sec:opening}.
\begin{enumerate}[label=\textup{(T\arabic*)}]
\item If \(Y\) is a side of \(J\) and \(s_Y=|V(J)|\), or if \(Y=N_{Q_i(J)}(u)\) for some \(u\in V(J)\) and \(s_Y=t_i\), then \(\bigl|\sum_{v\in Y}\gamma_v(n_v-2\tau p_v(J))\bigr|\le\Lambda_3^{-32}s_Y\) for \(\gamma_v=1\) and for \(\gamma_v=1/p_v(J)\).
\item The vector with the entries \(n_v/(2\tau)-m'_v(J,c)/2\) satisfies the cut tests for the matrix in~\eqref{eq:poolarray} and its transpose, with \(r=\Lambda_3^9\) and with the same range as in Subsection~\ref{subsec:tests}.
\item For every edge \(uv\) of \(Q_i(J)\), there are at most \(10\tau^2k_i\) colors with ports of \(J\) at both \(u\) and \(v\).
\item At every vertex there are at most \((1+1/\lambda)2\tau k_i\) ports in the stage, over all bipartite expanders and colors. The number of ports of \(J\) in \(c\) at blocked vertices is at most \(4\iota\tau w_J\).
\end{enumerate}
We now bound the probabilities that these requirements fail. For~(T1), we use~\eqref{eq:tokenscalar} for the expected values and Lemma~\ref{lem:bdiff} for the deviations. In~(T2) the entries have expectation zero, and every entry depends on at most two choices with influence \(1/(2\tau)\). Hence for a test vector with at most \(2rk\sqrt t\) nonzero entries, the sum of the squares of the influences is at most \(Krk\sqrt t/\tau^2\le r^{10}k\sqrt t\). In~(T3), the events for
different colors are independent and have probability at most \(4\tau^2\). For the first bound in~(T4) we use that a vertex has at most \(2k_i\) tokens in the stage, and for the second one we use~\eqref{eq:blockedafter}. Every requirement in~(T1), (T3) and~(T4) fails with probability at most \(\exp(-\Lambda_3^{100})\), and by~\eqref{eq:cutfailure} the sum of the square roots of the failure probabilities of the cut tests for one bipartite expander and one color is at most
\(\exp(-\sqrt{t_i}/(2r^{22}))\).

\smallskip\noindent\emph{Requirements for the exits.} We also require that many exits keep all their tokens as ports, and that no vertex lies on too many of the windows selected in~(T6). Let \(c\) be a color of the stage.
\begin{enumerate}[label=\textup{(T\arabic*)},start=5]
\item Let \(\mathcal U\) be a small family of bipartite expanders. Then there are at least \(\tau^2d\Lambda_2^{-230}/2\) exits of \(\mathcal U\) in \(c\) for which every end that is a token is a port. We call these exits \defn{retained}.
\item For every path in \(c\) with at least \(\ell\) edges whose two ends are tokens, choose one window on the path, and \defn{select} this window if both ends of the path are ports. Every vertex lies on at most \(4\tau^2k_i\) selected windows of the stage.
\end{enumerate}
By Lemma~\ref{lem:payments}(3), at most \(\Lambda_3w_J/d\le2\Lambda_3\le d^{0.2}\) tags of a bipartite expander \(J\) in a small family are cancelled in \(c\), so Proposition~\ref{prop:terminal}(2) gives at least \(d\Lambda_2^{-230}\) exits of \(\mathcal U\) after the payments. For different paths, the events that all tokens at the ends are ports are independent and have probability at least \(\tau^2\). By Lemma~\ref{lem:chernoff}, (T5) fails for a given \(\mathcal U\)
with probability at most \(\exp(-d^{0.9})\). In this subsection, in contrast to Subsections~\ref{subsec:tests} and~\ref{sec:terminal}, we call a family \(\mathcal U\) \defn{connected} if we obtain a connected graph on \(\mathcal U\) by joining two members whenever some path of real edges in \(c\) has a token of each of them at its ends. It suffices to consider connected families. Indeed, for an arbitrary \(\mathcal U\) a retained exit of a maximal connected subfamily is also a retained exit of \(\mathcal U\), because no path of real edges in \(c\) has tokens of two different maximal connected subfamilies at its ends. A bipartite expander \(J\) with
\(|V(J)|\le2\Lambda_2^{12} d\) is adjacent to at most \(4\Lambda_2^{12} d\) others, and a small family has at most \(2\Lambda_2^{24}\) members, so by Lemma~\ref{lem:basic}(3) every token is relevant for at most \(\exp(d^{0.01})\) families. For~(T6), a vertex lies on at most one path in every color, so the events are independent for different colors and have probability at most \(\tau^2\). By Lemma~\ref{lem:chernoff}, (T6) fails at a given vertex with probability at most \(\exp(-\tau^2k_i/4)\). This requirement depends on at
most \(2k_i\) choices, although the paths may be arbitrarily long, and every choice is relevant for at most \(\ell+1\) vertices.

\smallskip\noindent\emph{All requirements hold simultaneously.} Use the square roots of the bounds on the failure probabilities as weights in Lemma~\ref{lem:local}. Except for the cut tests and~(T5), a given choice is relevant for at most \(n_0d^K\) requirements, and \(\log n_0\le2\Lambda_2^{2000}\le\Lambda_3\). Every requirement depends on at most \(n_0d^K\) choices. With the bounds for the cut tests and for~(T5), it follows that every requirement is adjacent to total
weight at most \(1/8\). Hence~\eqref{eq:rootweights} holds, and we can fix ports with all these properties and with weighted degrees as in Claim~\ref{cl:tripledegrees}.

\smallskip\noindent\emph{The matching.} We apply Lemma~\ref{lem:ranks} with \(h\) and \(\mu\) as in~\eqref{eq:hM} and with the following control sets, for every bipartite expander \(J\). Tokens that are ports do not belong to these sets.
\begin{enumerate}
\item For every vertex \(v\), the set of the labels in \(R_i(J)\) at \(v\).
\item For every vertex \(v\), the set of the tokens of \(J\) at \(v\) in all colors of the stage.
\item For every vertex \(v\) and every color \(c\), the set of the tokens of \(J\) in \(c\) at the vertices of \(N_{Q_i(J)}(v)\).
\item For every color \(c\) and every side of \(J\), the set of the tokens of \(J\) in \(c\) on this side.
\end{enumerate}
The control sets in~(1)--(3) have scale \(2q_i\), and those in~(4) have scale \(|V(J)|\). Every control set of scale \(m\) has at most \(10m\) elements, and \(m\ge \mu\ge h^{50}\), since \(|V(J)|\ge d/\Lambda_2^{12}\) and \(k_i\ge k_{\min}\). All degrees, the sizes of the control sets and the numbers of control sets containing a given element are at most \(n_0d^K\le\mathrm e^h\). By Claim~\ref{cl:tripledegrees} the weighted degrees are as required. Hence there is a matching that misses at most \(2m/h\) elements of every control set of scale \(m\) and creates only paths.

For every triple of the matching with label \(uv\) and color \(c\), add the edge \(uv\) to the color \(c\); it replaces the two tokens. All tokens that are not matched become ports as well. The only cycles in the colors of the stage are still the cycles of real edges. All other components are paths whose ends are ports or permanent ends. Every added edge of \(J\) replaces one token on each side of \(J\), so by Lemma~\ref{lem:payments}(1), for every bipartite expander \(J\) and every
color \(c\) the numbers of ports of \(J\) on its two sides are equal. Now the following bounds hold.
\begin{enumerate}[label=\textup{(M\arabic*)}]
\item At every vertex, at most \(2\Lambda_4^{-1/300}q_i\) edges of the graphs \(R_i(J)\) remain unused, over all bipartite expanders \(J\).
\item At every vertex, at most \(K\Lambda_2^{12}k_i/h\) tokens become additional ports, over all bipartite expanders and all colors of the stage.
\item For every bipartite expander \(J\) and every color \(c\), at most \(4q_i/h\) tokens of \(J\) in \(c\) at the vertices of any neighborhood \(N_{Q_i(J)}(v)\) and at most \(2|V(J)|/h\) tokens of \(J\) in \(c\) on each side of \(J\) become additional ports.
\item For every edge \(uv\) of a pool \(Q_i(J)\), there are at most \(11\tau^2k_i\) colors with ports of \(J\) at both \(u\) and \(v\).
\end{enumerate}
Indeed, (M1) follows from the control sets in~(1), where we also count the edges that were removed from \(R_i(J)\) and use that every vertex belongs to at most \(\Lambda_2^{12}\) bipartite expanders. The bounds in~(M2) and~(M3) follow from the control sets in~(2)--(4), and~(M4) follows from~(T3) and~(M2). By~(T1), (M3) and \(|V(J)|\le\Lambda_2^{12} w_J\), the number of ports of \(J\) in \(c\) on each side of \(J\) is
\begin{equation}\label{eq:ports}
 \bigl(1\pm\Lambda_3^{-20}\bigr)\tau w_J .
\end{equation}
By~(T4) and~(M3),
\begin{equation}\label{eq:blockedports}
 \text{there are at most }5\iota\tau w_J\text{ ports of }J\text{ in }c\text{ at blocked vertices.}
\end{equation}

\subsubsection{One circuit for every component}\label{subsec:onecircuit}

It remains to replace the ports of every bipartite expander in every color by edges of its pool. If we only had to pair the ports of a bipartite expander \(J\) on the side \(A_J\) with those on \(B_J\), then we could choose the pairs such that all paths lie on few \defn{circuits}, where a circuit is a cyclic sequence of paths in which every two consecutive paths are joined at their ends. We first consider such abstract pairs, and we then replace them by edges of the pool \(Q_i(J)\).

Fix a color \(c\). Every path has two ends, so the number of all ends of paths in \(c\) is even. The number of all ports in \(c\) is even because every bipartite expander has equally many of them on its two sides. Hence the number of permanent ends is even as well. Divide the permanent ends into pairs, and join every pair by a \defn{temporary edge}. We delete the temporary edges again in Subsection~\ref{subsec:joined}. The paths in \(c\) and the temporary edges form circuits, which we ignore, and sequences of paths whose first and last ends are ports. Let \(\Gamma_c\) be the multigraph whose
vertices are the bipartite expanders that have ports in \(c\), with one edge for every such sequence, joining the bipartite expanders of its two ports. For every bipartite expander \(J\), choose a bijection between the ports of \(J\) on the side \(A_J\) and those on the side \(B_J\); we call its pairs \defn{abstract pairs}. The sequences and the abstract pairs form circuits. If two circuits contain abstract pairs of the same bipartite expander \(J\), then exchanging the partners of one pair on each of them merges the circuits. Hence we can choose
the abstract pairs such that there is exactly one circuit for every component of \(\Gamma_c\).

\Needspace{8\baselineskip}
\begin{lemma}\label{lem:replace}
For every bipartite expander \(J\) and every color \(c\) of the stage, the abstract pairs of \(J\) in \(c\) can be replaced by unused edges of \(Q_i(J)\) that match the ports of \(J\) in \(c\) on the two sides of \(J\), such that the edges chosen for different colors are different, and in every color \(c\) there is still exactly one circuit for every component of \(\Gamma_c\).
\end{lemma}

We treat the bipartite expanders one after another, and for each \(J\) we replace its abstract pairs in all colors at the same time. The proof has four parts.
\begin{enumerate}
\item \emph{Reduce to matching problems (Subsection~\ref{subsec:rep1}).} We describe the task in one color as one or two matching problems between ports.
\item \emph{Bound the cut ratio (Subsection~\ref{subsec:rep2}).} We show that, for each problem, the edges of the pool \(Q_i(J)\) between its ports form a graph with large cut ratio.
\item \emph{Assign the edges of the pool (Subsection~\ref{subsec:rep3}).} We assign the edges of \(Q_i(J)\) to the problems at random.
\item \emph{Close one circuit (Subsection~\ref{subsec:rep4}).} We solve every problem by Lemma~\ref{lem:directed}.
\end{enumerate}
In these four parts the bipartite expander \(J\) is fixed.

\subsubsection{The matching problems}\label{subsec:rep1}

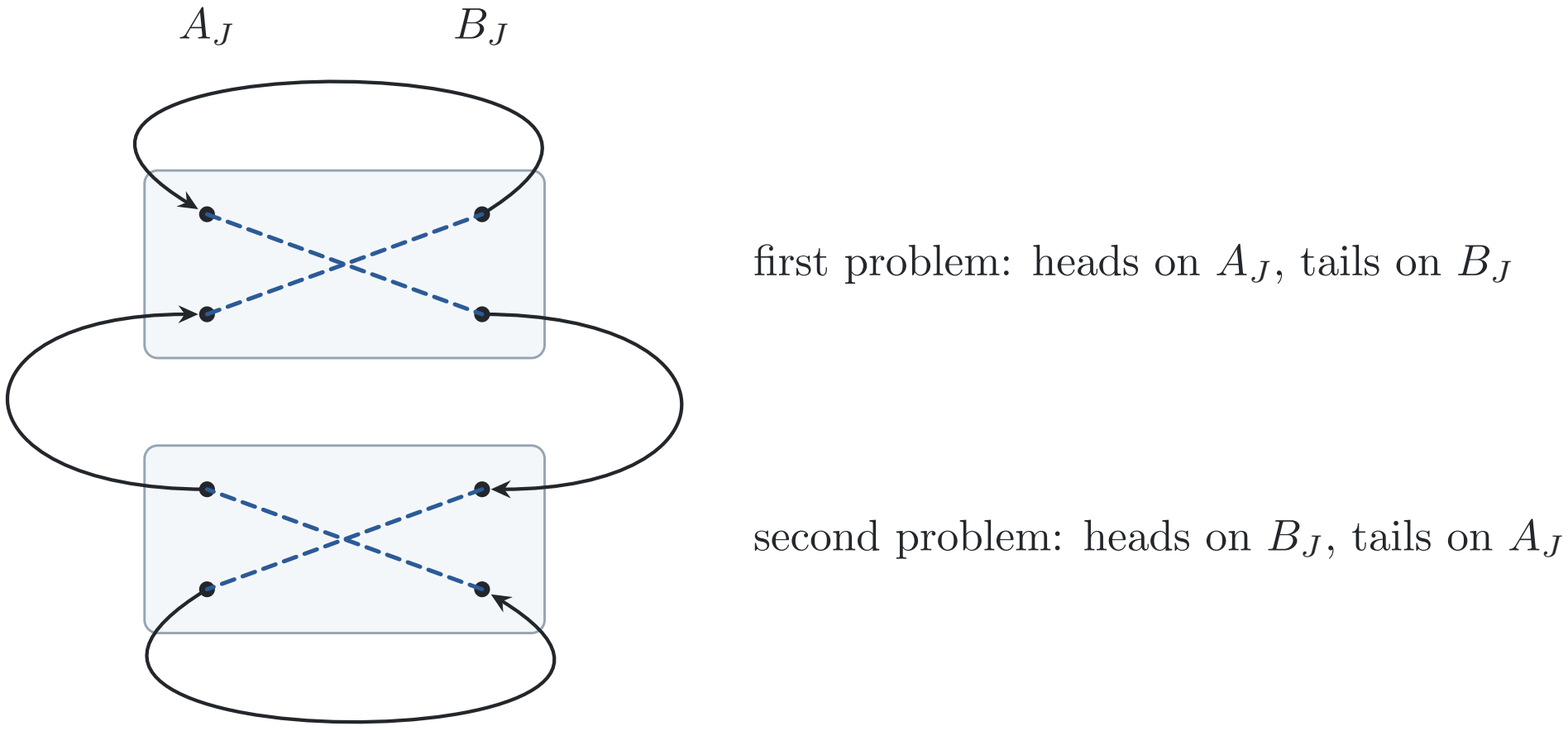
\begin{figure}[!htbp]
\centering
\begin{tikzpicture}[of diagram]
\tikzset{of dir/.style={-{Stealth[length=4.5pt,width=4pt]}}}
\draw[of region] (-1.6,.35) rectangle (1.6,1.85);\draw[of region] (-1.6,-1.85) rectangle (1.6,-.35);
\foreach \x in {-1.1,1.1}{\foreach \y in {1.5,.7,-.7,-1.5}{\node[of vertex] (p\x\y) at (\x,\y) {};}}
\draw[of edge,of dir] (-1.1,-.7) .. controls (-3.2,-.7) and (-3.2,.7) .. (-1.17,.7);
\draw[of edge,of dir] (1.1,.7) .. controls (3.2,.7) and (3.2,-.7) .. (1.17,-.7);
\draw[of edge,of dir] (1.1,1.5) .. controls (3.4,2.9) and (-3.4,2.9) .. (-1.17,1.54);
\draw[of edge,of dir] (-1.1,-1.5) .. controls (-3.4,-2.9) and (3.4,-2.9) .. (1.17,-1.54);
\draw[of blue] (-1.1,.7)--(1.1,1.5);\draw[of blue] (-1.1,1.5)--(1.1,.7);
\draw[of blue] (1.1,-.7)--(-1.1,-1.5);\draw[of blue] (1.1,-1.5)--(-1.1,-.7);
\node at (-1.1,3) {$A_J$};\node at (1.1,3) {$B_J$};
\node[right,align=left] at (3.2,1.1) {first problem: heads on \(A_J\), tails on \(B_J\)};
\node[right,align=left] at (3.2,-1.1) {second problem: heads on \(B_J\), tails on \(A_J\)};
\end{tikzpicture}
\caption{The two matching problems for \(J\) in one color. The left vertices are ports on \(A_J\), and the right vertices are ports on \(B_J\). Dark arrows are the outside paths, each from its tail to its head; there is one of each of the four kinds. A solution of a problem is a perfect
matching in its box (dashed blue), and here the solutions close all outside paths to one circuit.}\label{fig:problems}
\end{figure}

We first describe which ports have to be matched such that only one circuit arises. Fix a color \(c\) in which \(J\) has ports. Remove the abstract pairs of \(J\) in \(c\) from the circuit that contains them. The rest of this circuit consists of paths that join the ports of \(J\) in pairs; we call them the \defn{outside paths}. Orient every outside path. As for arcs, we call its first port a \defn{tail} and its last port a \defn{head}. If we join the head of one outside path to a tail, then a traversal can continue along the outside path that begins at this tail. Hence we have to join every head to one tail. Since edges of \(J\) join \(A_J\) to \(B_J\), we need a perfect
matching between the heads on \(A_J\) and the tails on \(B_J\), and one between the heads on \(B_J\) and the tails on \(A_J\). We call them the first and the second problem; see Figure~\ref{fig:problems}.

Since \(J\) has the same number of ports on \(A_J\) and on \(B_J\), the number of outside paths with both ends on \(A_J\) equals the number of those with both ends on \(B_J\). An outside path with both ends on \(A_J\) contributes one head and one tail on \(A_J\), hence one element to each problem; the same holds for \(B_J\). An outside path from \(B_J\) to \(A_J\) contributes two elements to the first problem, and one from \(A_J\) to \(B_J\) contributes two elements to the second problem. Therefore, in each problem the two
sides have equal size.

If every outside path has one end on \(A_J\) and one end on \(B_J\), then we orient all of them from \(B_J\) to \(A_J\). Then only the first problem occurs, and it contains all ports. We call this the \defn{undivided case}, and let \(\sigma=2\tau\). Otherwise we orient every outside path independently and uniformly at random. We call this the \defn{divided case}, and let \(\sigma=\tau\). The number \(\sigma\) is chosen such that by~\eqref{eq:ports} every problem contains about \(\sigma w_J/2\) ports on each side of \(J\). Since \(\sum_{v\in A_J}p_v(J)=\sum_{v\in B_J}p_v(J)=w_J/2\), it is natural to give every port the mass \(1/\sigma\), and we do this in the next subsection.

\subsubsection{The cut ratio of the pool on the ports}\label{subsec:rep2}

Lemma~\ref{lem:directed} requires a graph with large cut ratio. We therefore show that, for each problem, the edges of the pool \(Q_i(J)\) between the ports of this problem form such a graph. We start from the cut ratio of the pool in Lemma~\ref{lem:pools}(2) and change the masses of the vertices step by step.

Consider one problem. We define a weighted bipartite graph whose vertices are the ports in this problem, each of mass \(1/\sigma\), where a port at \(u\in A_J\) and a port at \(v\in B_J\) are joined by an edge of weight \(\sigma^{-2}W_{uv}\), with \(\mathbf W\) as in~\eqref{eq:poolarray}. It is a weighted copy of \(\mathbf W\). We compare it with the weighted copy of \(\mathbf W\) in which every vertex \(v\) has mass \(p_v(J)\). In the latter graph every edge of \(Q_i(J)\) has weight \(1/t_i\), and by
Lemma~\ref{lem:pools}(2) its cut ratio is at least \(\Lambda_2^{-2100}/2\). We replace the masses first on one side and then on the other side, and apply Lemma~\ref{lem:cut} twice. The change of the masses on one side is a sum of the following vectors.
\begin{enumerate}
\item From \(p_v(J)\) to \(a_v(J,\mathcal G)\) for the coarse group \(\mathcal G\), with entries at most \(4/k_{\min}\) by~(S2), and then the increments of \(a_v\) in all splits on the branch to \(c\). These increments satisfy the cut tests by Subsection~\ref{subsec:tests}.
\item From \(m_v(J,c)/2\) to \(m_v'(J,c)/2\). By~\eqref{eq:cancelcut}, the contribution to~\eqref{eq:cutchange} is at most \(K\Lambda_2^{24}\Lambda_4^{-1}b_S\).
\item From \(m'_v(J,c)/2\) to the number of ports chosen at random at \(v\), divided by \(2\tau\). This vector satisfies the cut tests by~(T2). Next, we add the numbers of additional ports, divided by \(2\tau\). By~(M3) and~\eqref{eq:determ}, their contribution is at most \(K\Lambda_2^{24}q_i/(\tau t_ih)\cdot b_S\).
\item In the divided case, from the number of all ports at \(v\) divided by \(2\tau\) to the number of ports in the problem divided by \(\tau\). This vector has expectation zero and depends on the independent orientations, each of which affects at most two ports. Hence as in~(T1) and~(T2), with probability at least \(1-\exp(-\Lambda_3^{50})\) it satisfies the cut tests and, for the sets \(Y\) and the numbers \(\gamma_v\) in~(T1), the linear tests with error \(\Lambda_3^{-32}s_Y\) for the numbers of ports.
\end{enumerate}
At most \(K\lambda\) of these vectors are controlled by cut tests, and their entries are at most \(\Lambda_3^9\) in absolute value. By~\eqref{eq:cutsum}, \eqref{eq:determ} and \(q_i\le4t_i\), the total change satisfies~\eqref{eq:cutchange} with \(\varepsilon_2\le2\Lambda_3^{-36}+K\Lambda_2^{24}/k_{\min}+K\Lambda_2^{24}/\Lambda_4+K\Lambda_2^{24}/(\tau h)\le\Lambda_3^{-30}\), and this is less than \(\Lambda_2^{-2100}/100\). In (4) we use a union bound over the at most \(d\) colors.

We also need the weighted degrees in all intermediate graphs. The weighted degree of a vertex at \(u\) divided by its mass is the sum of \(1/(t_ip_u(J)p_v(J))\) times the mass at \(v\) over all \(v\in N_{Q_i(J)}(u)\). By Lemma~\ref{lem:pools}(1), \eqref{eq:tokenscalar}, (T1), (M3) and the linear tests in~(4), it is \(1\) with an error of at most
\begin{equation}\label{eq:portdegrees}
 \Lambda_2^{12}\Lambda_4^{-1}+\frac{K\Lambda_2^{24}}\tau\Bigl(\Lambda_3^{-32}+\frac{q_i}{t_ih}\Bigr)\le\Lambda_3^{-18} .
\end{equation}
By Lemma~\ref{lem:cut}, applied twice, the cut ratio of the graph on the ports is at least \(\Lambda_2^{-2100}/128\). Finally, we delete the edges of \(Q_i(J)\) that were used for payments. Every vertex loses at most one edge of \(Q_i(J)\), and hence every port loses edges to at most two ports. This changes every weighted degree divided by the mass by at most \(2\Lambda_2^{24}/(\tau t_i)\), and it decreases the cut ratio by at most the same amount. Hence the cut ratio is still at least \(\Lambda_2^{-2100}/200\).

\subsubsection{Assigning the edges of the pool}\label{subsec:rep3}

The problems of different colors must use different edges of the pool. We therefore assign every edge of the pool to at most one problem at random, and we show that the cut ratios remain large.

Fix the orientations in all colors such that the properties above hold in all problems of \(J\). For every unused edge \(uv\) of \(Q_i(J)\), consider the pairs that consist of a port at \(u\) and a port at \(v\) belonging to the same problem and lying on different sides of it. Independently for different edges \(uv\), choose at most one of these pairs, each of them with probability
\begin{equation}\label{eq:assignprob}
 \frac{\Lambda_3^2}{\sigma t_ip_u(J)p_v(J)} .
\end{equation}
This is possible: by~(M4), there are at most \(11\tau^2k_i\) colors with ports of \(J\) at both \(u\) and \(v\), and each of them has at most four such pairs. Since \(\sigma\ge\tau\) and \(k_i\le2t_i\), the sum of the probabilities is at most \(88\tau\Lambda_2^{24}\Lambda_3^2=88\Lambda_2^{24}\Lambda_3^{-6}<1\).

For each problem let \(D\) be the bipartite graph on its ports formed by the chosen pairs. The probability~\eqref{eq:assignprob} is \(\sigma\Lambda_3^2\) times the weight of the edge joining the two ports. Hence by~\eqref{eq:portdegrees} the expected degree of every port in \(D\) is \((1\pm2\Lambda_3^{-18})\Lambda_3^2\). The expected number of edges of \(D\) that leave a set of \(s\) ports, containing at most half of the ports, is at least \(\Lambda_2^{-2100}\Lambda_3^2s/200\).
Each of these numbers is a sum of independent indicator variables for the edges of \(Q_i(J)\). There are at most \(d\) colors, and at most \((2|V(J)|)^s\) sets of \(s\) ports in one problem. Since \(\Lambda_2^{-80000}\Lambda_3^2\ge\Lambda_3\ge\lambda(\log|V(J)|+\log d)\), Lemma~\ref{lem:chernoff} and a union bound show that with positive probability, in every problem,
\begin{equation}\label{eq:theta}
 \text{all degrees in \(D\) are }(1\pm\Lambda_2^{-40000})\Lambda_3^2,\text{ and the cut ratio of \(D\) is at least }\Lambda_2^{-2101}\Lambda_3^2 .
\end{equation}
Fix such an outcome. Different problems use different edges of \(Q_i(J)\).

\subsubsection{Closing one circuit}\label{subsec:rep4}

We now solve the problems of every color by Lemma~\ref{lem:directed}. We begin with the first problem, and if there are two problems, then we continue with the second one.

Consider a color \(c\). Let \(n\) be the number of heads of the first problem, which is also the number of its tails. Outside paths from \(B_J\) to \(A_J\) lead from a tail of the first problem to a head of the first problem. In the divided case, an outside path with both ends on \(B_J\) leads from a tail of the first problem to a head of the second problem, and an outside path with both ends on \(A_J\) leads from a tail of the second problem to a head of the first
problem. There are equally many paths of these two kinds. Join their loose ends arbitrarily by \defn{shortcuts}, each leading from the last port of a path with both ends on \(B_J\) to the first port of a path with both ends on \(A_J\). Now every tail of the first problem is connected to exactly one head of the first problem. Let \(\Gamma'\) be the digraph with one vertex for each of these \(n\) connections, and with an arc from \(x\) to \(y\) if the head of \(x\) and the tail of \(y\) are adjacent in \(D\). A directed Hamilton
cycle of \(\Gamma'\) corresponds to a perfect matching of \(D\) that closes all connections to one circuit.

The bipartite graph of arcs of \(\Gamma'\) is isomorphic to \(D\). By~\eqref{eq:theta}, Lemma~\ref{lem:directed} applies with \(\zeta=\Lambda_2^{10000}\) and \(\Delta=\Lambda_3^2\). Indeed, \(n\ge\tau w_J/4\ge d^{1/2}\) by~\eqref{eq:ports} and the linear tests, \(\log n\le\log(2|V(J)|)\le\Lambda_2^{10000}\), \(\Lambda_3^2\) exceeds every fixed power of \(\Lambda_2\), and \(2101<10000/3\). Hence \(\Gamma'\) has a directed Hamilton cycle, and we obtain a
perfect matching of the first problem by edges of \(Q_i(J)\).

In the undivided case, all outside paths now lie on one circuit. In the divided case, there is at least one shortcut. Delete all shortcuts from the circuit. It falls apart into paths, each of which starts with an outside path with both ends on \(A_J\) and ends with an outside path with both ends on \(B_J\). Thus each of these paths leads from a tail of the second problem to a head of the second problem. Together with the outside paths from \(A_J\) to \(B_J\), they connect every tail of the second problem to one head of the second
problem. Applying Lemma~\ref{lem:directed} to the second problem in the same way, we obtain a perfect matching by edges of \(Q_i(J)\) that closes all these connections, and hence all outside paths, to one circuit.

Hence the component of \(\Gamma_c\) that contains \(J\) still has exactly one circuit, for every color \(c\). Different bipartite expanders are edge-disjoint. After all bipartite expanders have been treated, this completes the proof of Lemma~\ref{lem:replace}.\hfill\(\square\)

\subsubsection{Joined cycles}\label{subsec:joined}

We finally carry out the replacement, check that the construction can be continued with the next stage, and describe the cycles that arise. Replace the ports according to Lemma~\ref{lem:replace}, and delete the temporary edges. Every token of the stage has now been replaced by an edge of its bipartite expander, so~(S1) holds for the next stage. The joins do not change the receiver, the blocked vertices or the waiting groups. Hence statements~(S3)--(S5), which were verified for the state after the payments in Subsection~\ref{subsec:payschedule}, hold for the next stage. Statements~(S2) and~(S6) still hold, because the tags and the sockets in the waiting groups have not changed. This completes the construction of stage \(i\), and we can continue with the next stage.

It remains to describe the cycles in the colors of stage \(i\). Every circuit that contained a temporary edge becomes a union of paths. All other circuits are cycles in the color, and we call them \defn{joined cycles}. We record what they offer for the lists.

\Needspace{12\baselineskip}
\begin{lemma}\label{lem:joined}
Let \(C\) be a joined cycle in a color \(c\) of stage \(i\), and let \(\mathcal U\) be the family of the bipartite expanders whose ports in \(c\) lie on \(C\).
\begin{enumerate}
\item For every \(J\in\mathcal U\), the cycle \(C\) contains \((1\pm\Lambda_3^{-20})\tau w_J\) edges of \(Q_i(J)\). In total it contains \((1\pm\Lambda_3^{-20})\tau w(\mathcal U)\) edges of the pools.
\item If \(w(\mathcal U)\le(1+\theta/2)d\), then \(C\) contains at least \(\tau^2d\Lambda_2^{-230}/2\) selected windows, and these have at least \(\tau^2d\Lambda_2^{260}\) edges in total.
\end{enumerate}
\end{lemma}

\begin{proof}
By Lemma~\ref{lem:replace}, \(C\) contains all ports in \(c\) of every bipartite expander in \(\mathcal U\), since they belong to the same component of \(\Gamma_c\). Every edge of \(Q_i(J)\) on \(C\) replaces one port on each side of \(J\), so~(1) follows from~\eqref{eq:ports}.

For~(2), consider a retained exit of \(\mathcal U\) as in~(T5). It has a port of a bipartite expander in \(\mathcal U\) at one end, so it lies on \(C\). Its other end is not permanent, since otherwise the circuit would contain a temporary edge. Hence the other end is a port, and it belongs to a member of \(\mathcal U\), because \(\mathcal U\) contains all bipartite expanders with ports on \(C\). By the definition of an exit, the path has at least \(\ell\) edges. Both of its ends are ports, so its window is selected. Different exits are disjoint, and
\(\frac12\tau^2d\Lambda_2^{-230}\ell\ge\tau^2d\Lambda_2^{260}\).
\end{proof}

The factor \(\tau^2\) in~(2) also occurs in~(T6), which bounds the number of selected windows at a vertex. It will cancel when we bound the load.

\section[Proof of Theorem~\ref*{thm:budget}, Step~5]{Proof of Theorem~\ref{thm:budget}, Step~5}\label{sec:opening}

This section carries out Step~5 of the proof of Theorem~\ref{thm:budget} and completes this proof. We color the remainder in Subsection~\ref{subsec:remainder}, define the lists in Subsection~\ref{subsec:lists13}, and bound the load at a vertex in Subsection~\ref{subsec:load}.

\subsection{The remainder}\label{subsec:remainder}

After the last stage, the remainder of cost \(k_{\rm rem}\) is still not colored, and some edges of the bipartite expanders are unused. Let \(\widehat G'\) be the graph formed by the real edges in the remainder and by all unused edges of the bipartite expanders. We color \(\widehat G'\) by the methods of
Subsections~\ref{sec:splits} and~\ref{sec:terminal}, without bipartite expanders and with the primed parameters~\eqref{eq:primed}. We first verify the hypotheses of Proposition~\ref{prop:splitsprimed} one after another, and then we split the remainder into colors.

\smallskip\noindent\emph{The maximum degree.} By~(S1), applied after the last stage, the number of unused edges of the bipartite expanders at a vertex equals the number of tags at this vertex in the remainder. Hence the edges of \(\widehat G'\) at a vertex fit into its \(2k_{\rm rem}\) positions in the remainder: the real edges keep their positions, the unused edges of the bipartite expanders take the positions of the tags, and the other positions are vacancies. In particular, \(\Delta(\widehat G')\le2k_{\rm rem}<d'\). From now on all edges of \(\widehat G'\) count as real edges. Hence the remainder no longer contains tags, and the bipartite expanders play no further role in the construction.

\smallskip\noindent\emph{Sockets.} The sockets in the remainder are among these vacancies. By~(S6), the remainder contains at most \(K(k_{\rm rem}/\omega+1)\) sockets at every vertex and of every class. This is hypothesis~(iii) of Proposition~\ref{prop:splitsprimed}, and it also holds for every group formed by
some of the positions in the remainder.

\smallskip\noindent\emph{Orientations.} We verify hypothesis~(i) of Proposition~\ref{prop:splitsprimed}. Let \(i\) be the last stage. By~\eqref{eq:stagecosts} we have \(q_i\le2k_{\rm rem}\) and \(t_i\le4k_{\rm rem}\). Every edge of \(\widehat G'\) belongs to one of three sets: the edges of the sparse graph \(H\) in the remainder, the unused edges of the pools of stage \(i\),
and the unused edges of the graphs \(R_i(J)\). Consider the vertices at distance at most \(\lceil(\lambda')^{32}\rceil\) from a given vertex in the graph formed by \(\widehat G'\) and the units. This graph has maximum degree at most \(2k_{\rm rem}+2\le3k_{\rm rem}\), so there are at most \((3k_{\rm rem})^{\lceil(\lambda')^{33}\rceil}\le d^{0.01}\) such vertices, because \(\log(3k_{\rm rem})\le K(\log\lambda)^4\). They also have distance at most
\(\lceil\lambda^{32}\rceil\) in \(\widehat G\), because \(\widehat G\) contains \(\widehat G'\) and the units, and \(\lambda'\le\lambda\). Let \(U\) be a nonempty set of these vertices. By Proposition~\ref{prop:splits}(2), Lemma~\ref{lem:pools}(4) and~(M1), the graph \(\widehat G'\) has at most
\[
 \Bigl(k_{\rm rem}\Lambda_2^{-1/5}+2\lceil\Lambda_2^{3000}\rceil+4k_{\rm rem}\Lambda_4^{-1/300}\Bigr)|U|
\]
edges with both ends in \(U\), where the three terms are bounds for the three sets of edges in this order. Since \(k_{\rm rem}\ge2\Lambda_4^{10}\), and since \(\Lambda_2'=\exp((\log\lambda')^2)\) with \(\lambda'\le20(\log\lambda)^4\) is smaller than every fixed power of \(\Lambda_2\), twice the coefficient of \(|U|\) is at most \(d'/(\Lambda_2')^{10}\). Hence the induced subgraph is \(d'/(\Lambda_2')^{10}\)-degenerate and has the required orientation.

\smallskip\noindent\emph{Blocked vertices.} We show that every vertex \(v\) has at most \(K\iota k_{\rm rem}\) blocked neighbors in \(\widehat G'\). For the edges of \(H\) in the remainder this is~(S3). By~(M1), there are at most \(2\Lambda_4^{-1/300}q_i\le\iota k_{\rm rem}\) unused edges of the graphs \(R_i(J)\) at \(v\). For the pools we use that the neighborhoods in the pools are protected. By Lemma~\ref{lem:pools}(1), \(v\) has \(t_i(p_v(J)\pm\Lambda_4^{-1})\ge t_i/(2\Lambda_2^{12})\) neighbors in \(Q_i(J)\). By~\eqref{eq:initialblocked}, Lemma~\ref{lem:pools}(3) and~\eqref{eq:totalblocked}, at
most \(\iota t_i(p_v(J)+\Lambda_4^{-1})\) of them are blocked. Summing over the at most \(\Lambda_2^{12}\) bipartite expanders at \(v\), we obtain at most \(2\iota t_i\le8\iota k_{\rm rem}\) blocked neighbors.

Since \(\iota\) is small for large \(d\), the number of blocked neighbors is at most \(\iota^{3/4}d'/4\). Hence every group formed by some of the positions in the remainder satisfies hypothesis~(ii) of Proposition~\ref{prop:splitsprimed}.

\smallskip\noindent\emph{Splitting the remainder.} In Proposition~\ref{prop:splitsprimed} the cost has to be a power of two. If \(k_{\rm rem}\) is not a power of two, then we proceed in two steps: we first split off a group of cost \(k_{\min}\) and keep only as many of its colors as are needed to reduce the cost of the rest to \(2k_{\min}\), and then we split this rest.

If \(k_{\rm rem}\) is a power of two, that is, \(k_{\rm rem}=2k_{\min}\), then we apply Propositions~\ref{prop:splitsprimed} and~\ref{prop:terminalprimed} to the whole remainder. Suppose now that \(2k_{\min}<k_{\rm rem}<3k_{\min}\). First, split the group of cost \(k_{\rm rem}\) into groups of cost \(k_{\min}\) and \(k_{\rm rem}-k_{\min}\) by means of a directed incidence graph and by rounding: give every edge the value \(k_{\min}/k_{\rm rem}\) and apply
Lemma~\ref{lem:rounding}. Apply the two propositions to the group of cost \(k_{\min}\), and keep only \(k_{\rm rem}-2k_{\min}\) of the resulting \(k_{\min}\) colors. Add the positions of the other \(3k_{\min}-k_{\rm rem}\) colors to the group of cost \(k_{\rm rem}-k_{\min}\). The edges that have been moved to the receiver remain there, and their positions are vacancies. The enlarged group has cost \(2k_{\min}\), and we apply the two propositions to it. In both applications the cost is a power of
two between \(d'/8\) and \(d'\). Before the second application, we delete from \(\widehat G'\) the edges that were moved to the receiver in the first application. Then \(\widehat G'\) has no edge in common with the receiver, as Proposition~\ref{prop:splitsprimed} requires, and hypothesis~(i) remains true, because the deletion does not decrease any distance. In the first application we also protect the neighborhood of every vertex in \(\widehat G'\), with \(\bar\mu=2k_{\rm rem}\) in the notation of Subsection~\ref{subsec:blocking}. Hence by~\eqref{eq:transferprimed} the number of blocked neighbors of a vertex increases by at most \(Kk_{\rm rem}/\lambda'\le\iota^{3/4}d'/4\), since \(\iota\ge(\lambda')^{-1/16}\). Thus hypothesis~(ii) is still satisfied before the second application. In the colors of the remainder we use the word \defn{window} for the paths with \(\ell'\) edges. In the second application we protect the vertex sets of all
windows in the \(k_{\rm rem}-2k_{\min}\) colors that we have kept, with \(\lambda'\) in place of \(\lambda\) as described in Subsection~\ref{sec:splits}.

In both cases we obtain the following.
\begin{equation}\label{eq:remaindercolors}
\begin{minipage}{.86\linewidth}
In each of the \(k_{\rm rem}\) colors obtained from the remainder, every cycle has more than \(d'(\lambda')^{10}\) edges, and every path with \(\ell'\) edges has at least \(\ell'/10\) clean edges at the end of the application in which it was created. Moreover, sockets of the same class in the remainder belong to different colors.
\end{minipage}
\end{equation}
The first statement follows from Proposition~\ref{prop:terminalprimed}. The second one follows from Proposition~\ref{prop:splitsprimed} within one application, and the two applications supply disjoint sets of colors. Together with the receiver and the colors of the stages, we have \(1+\sum_ik_i+k_{\rm rem}=q\) colors.

\subsection{The lists}\label{subsec:lists13}

For every cycle \(C\) in a color other than the receiver, we now define a set \(\widetilde{\mathcal L}_C\subseteq E(C)\). The list \(\mathcal L_C\) will consist of the edges in \(\widetilde{\mathcal L}_C\) that are clean at the end. Theorem~\ref{thm:budget} requires that every list has at least \(\lambda^{201}\) edges and that the load at every vertex is at most \(1-\theta/3\). Hence every list must be long in comparison with the number of listed edges at a vertex. There are four kinds of cycles.
\begin{enumerate}
\item \emph{Joined cycles with large families.} If \(C\) is a joined cycle of stage \(i\) whose family \(\mathcal U\) in Lemma~\ref{lem:joined} satisfies \(w(\mathcal U)>(1+\theta/2)d\), then \(\widetilde{\mathcal L}_C\) consists of the edges of the pools \(Q_i\) on \(C\).
\item \emph{Joined cycles with small families.} If \(w(\mathcal U)\le(1+\theta/2)d\), then \(\widetilde{\mathcal L}_C\) consists of the edges in the selected windows on \(C\).
\item \emph{Cycles of real edges in the colors of the stages.} Here \(\widetilde{\mathcal L}_C=E(C)\).
\item \emph{Cycles in the colors of the remainder.} Here \(\widetilde{\mathcal L}_C=E(C)\).
\end{enumerate}
As soon as such a set has been defined, we protect certain sets of vertices, so that later transfer rounds and payments block the ends of only few of its edges. For a cycle of the first kind and every bipartite expander \(J\in\mathcal U\), we protect the set of the ends of the edges of \(Q_i(J)\) on \(C\). There are \((1\pm\Lambda_3^{-20})\tau w_J\) such edges by Lemma~\ref{lem:joined}(1), and at the time when these sets are defined, at most \(5\iota\tau w_J\) of them have a blocked end by~\eqref{eq:blockedports}. For the other kinds of cycles
we have protected the vertex sets of all windows, as described in Subsections~\ref{subsec:terminalend} and~\ref{subsec:remainder}. Every vertex lies in at most \(d^K\) of these sets.

\smallskip\noindent\emph{Clean edges at the end.} By~\eqref{eq:totalblocked} and~\eqref{eq:transferprimed}, all later transfer rounds and payments block at most a proportion \(\iota/4+K/\lambda'\le\iota\) of every protected set. Hence for a cycle \(C\) of the first kind, at least \((1-10\iota)|\widetilde{\mathcal L}_C|\) edges in \(\widetilde{\mathcal L}_C\) are clean at the end. By Proposition~\ref{prop:terminal}(1), every window in a color of a stage has at least \(\ell/10\) clean edges when it is created, and it loses at most \(4\iota\ell\) of them later. By Proposition~\ref{prop:terminalprimed}, the same holds for the windows in the colors of the remainder with \(\ell'\) in place of \(\ell\). A path of real edges in a color of a stage is not changed by the joins. Dividing a cycle of real edges into windows, we see that in all cases~(2)--(4)
\begin{equation}\label{eq:cleanproportion}
 \text{at least }\frac{|\widetilde{\mathcal L}_C|}{100}\text{ edges of }\widetilde{\mathcal L}_C\text{ are clean at the end.}
\end{equation}

\subsection{The load at a vertex}\label{subsec:load}

We now combine the results of the five steps.

\begin{proof}[Proof of Theorem~\ref{thm:budget}]
We add the new edges, define the set \(M\) and the lists, and verify the five assertions. The main point is the bound for the load in~(4).

\smallskip\noindent\emph{The new edges.} We first verify assertion~(5): the receiver contains \(E_0\) and no new edge, and new edges that replace edges of the same class have distinct colors. Let \(xy\in E_1\setminus E_0\) be a deleted edge with designated end \(x\). Add the new edge that replaces \(xy\) to the color that contains the socket of \(xy\) at \(x\). Since the socket is a position without an edge, every color class other than the receiver still has at most two edges at every vertex.
The color classes now partition \(E(\widehat G^*)\). A new edge has an end of degree one, so it lies on no cycle, and the sets \(\widetilde{\mathcal L}_C\) are not affected. The receiver contains \(E_0\) and no new edge. Consider two sockets of the same class. If they were in different coarse groups, or one of them was in the remainder and the other one was not, then
they have different colors. If they were in the same coarse group, then by Proposition~\ref{prop:splits}(3) they are in different groups of cost \(k_{\rm fin}\), and hence in different colors. If both were in the remainder, then they have different colors by~\eqref{eq:remaindercolors}. This proves~(5).

\smallskip\noindent\emph{The set \(M\) and the lists.} Assertion~(1) says that the receiver is a linear forest and that every other color class has maximum degree at most two. It holds by~(S4) and because every color class other than the receiver
has at most two edges at every vertex. For assertion~(2), we have to find a set \(M\) of components of the receiver with one edge that contain at least nine tenths of the vertices of every \(S\in\mathcal S\). Let \(M\) consist of the edges of those units with one edge that are not blocked at the end of the construction. By~\eqref{eq:initialblocked} and since the sets in \(\mathcal S\) are protected and have at least \(d^{0.04}\) elements, all but at most \((1+|S|/d)\lambda^8+\iota|S|\le|S|/10\) vertices of every \(S\in\mathcal S\) lie on edges in \(M\). This proves~(2).

For every cycle \(C\) in a color other than the receiver, let \(\mathcal L_C\) consist of the clean edges in \(\widetilde{\mathcal L}_C\), or of \(d^2\) of them if there are more than \(d^2\). A clean edge joins ends of two different edges in \(M\). Consider a vertex \(v\) of \(\widehat G^*\). If \(v\) is an additional vertex of degree one, then it lies on no cycle, and the load at \(v\) is zero. Let \(v\in V(\widehat G)\). Table~\ref{tab:loads} gives, for each of the four kinds of cycles, an upper bound for the number of pairs \((C,e)\) with
\(v\in e\in\widetilde{\mathcal L}_C\), over all cycles \(C\) of this kind, and a lower bound for \(|\mathcal L_C|\).

\begin{table}[!htbp]
\centering\small
\renewcommand{\arraystretch}{1.3}
\begin{tabular}{@{}lcc@{}}
\toprule
Kind of cycle & Listed edges at \(v\), at most & Edges in a list, at least\\
\midrule
(1) joined, large family & \((1+2/\lambda)\tau d\) & \((1+0.4\,\theta)\tau d\)\\
(2) joined, small family & \(4\tau^2d\) & \(\tau^2d\Lambda_2^{260}/100\)\\
(3) real edges, stages & \(d\) & \(d\lambda^{10}/100\)\\
(4) remainder & \(d'\) & \(d'(\lambda')^{10}/100\)\\
\bottomrule
\end{tabular}
\caption{The four contributions to the load at a vertex \(v\).}\label{tab:loads}
\end{table}

\smallskip\noindent\emph{The first row.} Every listed edge at \(v\) replaces a port at \(v\). By~(T4) and~(M2), there are at most \((1+2/\lambda)2\tau k_i\) ports at \(v\) in stage \(i\), and \(\sum_i2k_i\le d-1\). By Lemma~\ref{lem:joined}(1), the set \(\widetilde{\mathcal L}_C\) has at least \((1-\Lambda_3^{-20})\tau(1+\theta/2)d\) edges, and at least \((1-10\iota)|\widetilde{\mathcal L}_C|\) of them are clean at the end. For large \(d\) this number is at least \((1+0.4\,\theta)\tau d\).

\smallskip\noindent\emph{The second row.} By~(T6), \(v\) lies on at most \(\sum_i4\tau^2k_i\le2\tau^2d\) selected windows, and each of them has at most two edges at \(v\). The bound for the list follows from Lemma~\ref{lem:joined}(2) and~\eqref{eq:cleanproportion}.

\smallskip\noindent\emph{The last two rows.} The degree of \(v\) is at most \(d\) in \(\widehat G\) and at most \(d'\) in \(\widehat G'\). The bounds for the lists follow from the lengths of the cycles in Proposition~\ref{prop:terminal}(1) and in~\eqref{eq:remaindercolors}, and from~\eqref{eq:cleanproportion}.

All lower bounds in the table are at most \(d^2\), so they remain true for the lists with exactly \(d^2\) edges. They are at least \(\lambda^{201}\), since \(d'\ge4\Lambda_4^{10}\). Thus every list has at least \(\lambda^{201}\) and at most \(d^2\) edges, and all of them are clean. This proves~(3).

It remains to bound the load at \(v\), that is, the sum in~(4). Adding the quotients of the two columns of Table~\ref{tab:loads}, we see that for large \(d\) it is at most
\[
 \frac{1+2/\lambda}{1+0.4\,\theta}+400\Lambda_2^{-260}+\frac{100}{\lambda^{10}}+\frac{100}{(\lambda')^{10}}\le1-\frac\theta3 ,
\]
because \(1/(1+0.4\,\theta)\le1-0.38\,\theta\) for \(0<\theta<1/10\). This proves~(4) and completes the proof of Theorem~\ref{thm:budget}.
\end{proof}

Both theorems used in Section~\ref{sec:extproof} are now established, so the proof of Theorem~\ref{thm:ext} is complete. Theorem~\ref{thm:extend} was proved in Section~\ref{sec:layouts}, and hence the proof of Theorem~\ref{thm:main} is complete as well.

\section*{AI statement}

The authors used ChatGPT Astra 6.3 to help develop the proofs and polish the manuscript. They later used Claude Opus 5.6 to assist with revisions. The authors provided input and direction at every stage and take full responsibility for the content of the manuscript.

\end{document}